\documentclass[a4paper,reqno]{amsart}

\usepackage{amssymb}
\usepackage{mathtools}
\usepackage{a4wide,amsmath}
\usepackage{mathrsfs}
\usepackage{amsthm}
\usepackage{enumerate}
\usepackage[T1]{fontenc}
\usepackage[utf8]{inputenc}
\usepackage{lmodern}
\usepackage{needspace}
\usepackage{graphicx}
\usepackage{booktabs}
\usepackage{hyperref}
\hypersetup{hidelinks,bookmarksdepth=2}
\numberwithin{equation}{section}
\numberwithin{figure}{section}
\numberwithin{table}{section}
\long\def\MSC#1\EndMSC{\def\arg{#1}\ifx\arg\empty\relax\else
	{\narrower\noindent%
		{2020 Mathematics Subject Classification}: #1\par} \fi}
\long\def\KEY#1\EndKEY{\def\arg{#1}\ifx\arg\empty\relax\else
	{\narrower\noindent%
		Keywords: #1\par} \fi}

\theoremstyle{plain}
\newtheorem{theorem}{Theorem}[section]
\newtheorem{lemma}[theorem]{Lemma}

\newtheorem{proposition}[theorem]{Proposition}
\theoremstyle{definition}
\newtheorem{definition}[theorem]{Definition}
\newtheorem{example}[theorem]{Example}
\theoremstyle{remark}
\newtheorem{remark}[theorem]{Remark}

\newcounter{regularsection}
\newcounter{lastappendix}
\newenvironment{partappendices}{%
	\par
	\setcounter{regularsection}{\value{section}}%
	\setcounter{section}{\value{lastappendix}}%

}{%
	\par
	\setcounter{lastappendix}{\value{section}}%
	\setcounter{section}{\value{regularsection}}%
}
\makeatletter
\renewcommand{\part}{\@startsection{part}{0}{\z@}{\linespacing}{.65\linespacing}{\normalfont\large\bfseries\centering}}
\def\l@part{\@tocline{0}{6pt plus1pt}{0pt}{}{\bfseries}}
\makeatother

\newcommand{\proofref}[1]{\hyperref[#1]{Subsection~\ref*{#1}}}
\newcommand{\norm}[1]{\lVert#1\rVert}
\newcommand{\abs}[1]{\lvert#1\rvert}
\newcommand{\inner}[1]{\langle#1\rangle}
\newcommand{\R}{\mathbb{R}}
\newcommand{\C}{\mathbb{C}}
\newcommand{\I}{\mathrm{i}}
\newcommand{\di}{\mathrm{d}}
\newcommand{\DLambda}{\mathrm{D}\mkern-1.5mu\Lambda}
\newcommand{\DPhi}{\mathrm{D}\Phi}
\newcommand{\sym}{\mathbb{S}}
\newcommand{\Sympp}{\sym_{++}}
\newcommand{\T}{\mathcal T}
\newcommand{\V}{\mathcal V_{\T}}
\newcommand{\Z}{\mathcal Z}
\newcommand{\D}{\mathrm{D}}
\newcommand{\dv}{\operatorname{div}}
\newcommand{\Id}{\operatorname{Id}}
\newcommand{\tpose}{\mathrm{T}}
\newcommand{\ee}{\mathrm{e}}
\newcommand{\cL}{\mathcal L}
\newcommand{\cM}{\mathcal M}
\newcommand{\de}{\partial}
\newcommand{\bdy}{\partial\Omega}
\newcommand{\HH}{H^1_0(D)}
\newcommand{\calA}{\mathcal A}
\newcommand{\Ld}{L^2_\diamond(\bdy)}
\DeclareMathOperator{\Ker}{Ker}
\DeclareMathOperator{\Ran}{Ran}
\newcommand{\rank}{\operatorname{rank}}
\newcommand{\dist}{\operatorname{dist}}

\begin{document}
	\title[The piecewise constant anisotropic Calder\'on problem]{Uniqueness, Lipschitz stability, and reconstruction in the piecewise constant anisotropic Calder\'on problem}
	\author[H.~Garde]{Henrik Garde}
	\address[H.~Garde]{Department of Mathematics, Aarhus University, Ny Munkegade 118, 8000 Aarhus C, Denmark.}
	\email{garde@math.au.dk}
	\date{}
	\begin{abstract}
		We reconstruct real symmetric piecewise constant conductivities on a Lipschitz partition from noisy partial boundary data in dimension $d\geq3$. Three accessible tangent hyperplanes per cell with pairwise nonparallel normals yield uniqueness and, on compact classes of conductivities, Lipschitz stability. Energy comparisons yield variational characterizations of the individual cell matrices. We propagate error bounds through all subsequent cells. Under fixed ellipticity bounds, a joint correction gives an $O(\delta)$ error in $O(\log\log(1/\delta))$ linearized minimizations for sufficiently small noise level $\delta$.

		Now focusing on conforming simplicial partitions, we prove that two such conductivities have the same full Neumann-to-Dirichlet (ND) map precisely when one is the pushforward of the other by a unique boundary-fixing bi-Lipschitz homeomorphism. On each fixed partition, almost every such conductivity is uniquely determined. Distinct ND maps differ by an operator of infinite rank, and a single generic current, chosen independently of the partitions, separates all equivalence classes. If each partition has at most $N$ simplices, $O(N)$ scalar measurements of the resulting single voltage suffice even when the partitions are unknown.
	\end{abstract}
	\maketitle
	\begingroup\small
	\KEY
	Anisotropic Calder\'on problem, uniqueness, Lipschitz stability, regularization.
	\EndKEY
	\MSC
	35R30, 35Q60, 47H05.
	\EndMSC
	\endgroup
	{\small\tableofcontents}
	\clearpage

	\section{Introduction and main results}\label{sec:main}

	Under suitable geometric assumptions on the partition, we give a regularized reconstruction of a piecewise constant anisotropic conductivity from noisy partial boundary data (Theorem~\ref{thm:regularization}). Why are these assumptions needed? Even on a fixed simplicial partition, two piecewise constant conductivities may differ on \emph{every} cell while giving identical boundary measurements. Example~\ref{ex:gauge} constructs such conductivities by pulling back the identity through a piecewise affine change of variables that moves a single interior vertex.

	In dimension $d\geq3$ we characterize all such ambiguities, even on different simplicial partitions. Equality of the full boundary measurements forces a unique boundary-fixing change of variables. One current chosen independently of the partitions suffices to distinguish all inequivalent conductivities.

	A central ingredient is the \emph{tangential energy matrix} defined in~\eqref{eq:tangential-energy-matrix}. Its quadratic form gives the squared energy limits for localized voltages. In Part~\ref{part:char}, we use equality of these matrices to continue a change of variables across a flat face. In Parts~\ref{part:unique} and~\ref{part:reg}, the tangential energy matrices at three accessible tangent hyperplanes of the same cell uniquely determine its constant conductivity, provided the normals are pairwise nonparallel. Here the cells may be Lipschitz domains and need not be simplicial. The restriction to dimension $d\geq3$ is essential for this recovery. In dimension $d=2$, the tangential energy matrices depend on the cell conductivity only through its determinant, regardless of the orientation of the tangent line.

	\subsection{The conductivity problem and changes of variables}

	Let $\Omega\subset\R^d$, $d\geq3$, be a bounded Lipschitz domain and let $\Gamma\subseteq\partial\Omega$ be nonempty and relatively open. Write $L^2_\diamond(\Gamma)$ for the subspace of mean-free functions in $L^2(\Gamma)$. Let $A$ be a bounded measurable, uniformly elliptic, real symmetric anisotropic coefficient on $\Omega$. For a current $f\in L^2_\diamond(\Gamma)$, the potential $u_f^A = u$ for $A$ solves
	\begin{equation}\label{eq:conductivity}
		\nabla\cdot(A\nabla u)=0 \quad\text{in }\Omega \qquad\text{and}\qquad \nu\cdot(A\nabla u)=
		\begin{cases}
			f & \text{on }\Gamma,\\
			0 & \text{on }\partial\Omega\setminus\Gamma,
		\end{cases}
	\end{equation}
	where $\nu$ is the outward unit normal. We fix the additive constant by requiring $u_f^A|_\Gamma$ to have mean zero. The data are given by the local Neumann-to-Dirichlet (ND) map
	\begin{equation*}
		\Lambda(A)\colon L^2_\diamond(\Gamma)\to L^2_\diamond(\Gamma)
		\qquad\text{with}\qquad \Lambda(A)f=u_f^A|_\Gamma.
	\end{equation*}
	We keep the notation $\Lambda(A)$ for full data, in which case $\Gamma=\bdy$.

	Let $\sym$ be the space of real symmetric $d\times d$ matrices and $\Sympp$ the matrices that additionally are positive definite. A partition $\mathcal P=\{P_1,\ldots,P_N\}$ consists of disjoint nonempty open cells covering $\Omega$ up to a set of measure zero. We consider conductivities of the form
	\begin{equation}\label{eq:coefficient}
		A=\sum_{j=1}^N A_j\chi_{P_j} \qquad\text{with}\qquad A_j\in\Sympp,
	\end{equation}
	where $\chi_{P_j}$ is the characteristic function of $P_j$. Once the cells are ordered, we identify the conductivity coefficient $A$ with the tuple of its cell matrices,
	\begin{equation*}
		A\ \leftrightarrow\ (A_1,\ldots,A_N)\qquad\text{with}\qquad A|_{P_j}=A_j,\quad j=1,\ldots,N.
	\end{equation*}
	In particular, we write $\Lambda(A)=\Lambda(A_1,\ldots,A_N)$ on this partition.

	We use the same identification for perturbations $H=(H_1,\ldots,H_N)$ with $H_j\in\sym$. Thus the space of piecewise constant symmetric fields and its positive definite cone are
	\begin{equation*}
		W(\mathcal P)=\sym^N\qquad\text{and}\qquad W_+(\mathcal P)=(\Sympp)^N.
	\end{equation*}
	On a fixed partition we abbreviate these to $W$ and $W_+$.

	For an orientation-preserving bi-Lipschitz change of variables $\Phi$ with $J=\DPhi$, the pullback $\Phi^*B$ and the pushforward $\Phi_*A=(\Phi^{-1})^*A$ are given by
	\begin{equation}\label{eq:pull}
		\Phi^*B=\det(J)J^{-1}(B\circ\Phi)J^{-\tpose}
		\qquad\text{and}\qquad
		(\Phi_*A)\circ\Phi=\det(J)^{-1}JAJ^{\tpose}.
	\end{equation}
	We call such a $\Phi\colon\overline\Omega\to\overline\Omega$ \emph{boundary-fixing} if $\Phi|_{\bdy}=\Id$. In this case $A=\Phi^*B$ (equivalently, $B=\Phi_*A$) implies $u_f^A=u_f^B\circ\Phi$ and hence $\Lambda(A)=\Lambda(B)$.

	\subsection{Characterization from full boundary data}\label{sub:intro-char}

	Let $\Omega$ be polyhedral and consider finite conforming simplicial partitions as in Subsection~\ref{sub:simplicial}. We take $\Gamma=\bdy$ here and in the following subsection. Theorem~\ref{thm:two} also applies to finite polyhedral partitions admitting conforming simplicial refinements. The result requires neither a prescribed correspondence between cells nor a jump condition across interior facets.
	\Needspace{10\baselineskip}
	\begin{theorem}[Characterization of equal full data]\label{thm:two}
		Let $A\in W_+(\T_A)$ and $B\in W_+(\T_B)$, where the simplicial partitions may be different. The following are equivalent.
		\begin{enumerate}[\upshape(a)]
			\item $\Lambda(A)-\Lambda(B)$ has finite rank.
			\item $\Lambda(A)=\Lambda(B)$.
			\item $A=\Phi^*B$ for some boundary-fixing map $\Phi$ as in~\eqref{eq:pull}.
		\end{enumerate}
		In this case $\Phi$ is unique. Moreover, there are finite conforming refinements of $\T_A$ and $\T_B$ such that $\Phi$ maps each simplex of the first refinement affinely and bijectively to a simplex of the second.
	\end{theorem}
	\begin{proof}
		See \proofref{sub:equal-data}.
	\end{proof}
	We call $A$ and $B$ \emph{equivalent} if~\textup{(c)} holds. The symmetry assumption is essential for this characterization. If nonsymmetric conductivities are admitted, the same full ND map may correspond to several distinct equivalence classes. Indeed, in dimension three there exists a nonsymmetric piecewise constant conductivity with the same full ND map as $I$, although every pullback of $I$ is symmetric, cf.~Remark~\ref{rem:symmetry}.

	For the symmetric conductivities considered here, Theorem~\ref{thm:two} shows that the ND maps of inequivalent conductivities differ by an operator of infinite rank. Harrach's argument~\cite[Lemma~1]{HarrachSingle} then gives one current separating all equivalence classes.

	Let $\calA$ be the union of $W_+(\T)$ over all finite conforming simplicial partitions of $\Omega$. We take $\Ld$ to be real. A Borel probability measure on this space is \emph{Gaussian} if every continuous linear functional, viewed as a random variable, is normally distributed, possibly with zero variance. It is \emph{nondegenerate} if every nonzero continuous linear functional has positive variance.
	\Needspace{9\baselineskip}
	\begin{theorem}[One current independent of the partition]\label{thm:single}
		There is a dense subset $\mathcal G$ of $\Ld$ such that for every $f\in\mathcal G$ and every $A,B\in\calA$,
		\begin{equation*}
			\Lambda(A)f=\Lambda(B)f
			\quad\Leftrightarrow\quad
			\Lambda(A)=\Lambda(B)
			\quad\Leftrightarrow\quad
			A=\Phi^*B
		\end{equation*}
		for some boundary-fixing map $\Phi$ as in~\eqref{eq:pull}. Moreover, a current drawn from any nondegenerate Gaussian measure on $\Ld$ belongs to $\mathcal G$ almost surely.
	\end{theorem}
	\begin{proof}
		See \proofref{sub:single-current}.
	\end{proof}
	Theorem~\ref{thm:single} does not specify a particular current in $\mathcal G$. For a concrete random choice, let $(\varphi_k)_{k=1}^\infty$ be any orthonormal basis of $\Ld$ and let $(\xi_k)_{k=1}^\infty$ be independent $\mathcal N(0,1)$ random variables. Then the series
	\begin{equation*}
		f=\sum_{k=1}^\infty \frac{\xi_k}{k}\varphi_k
	\end{equation*}
	converges almost surely in $\Ld$ and its sum has a nondegenerate Gaussian distribution. Thus $f\in\mathcal G$ almost surely.

	For unknown partitions with at most $N$ simplices each, Proposition~\ref{prop:finite} gives an explicit bound on the number of scalar measurements of this voltage. The same measurements work for every such pair of partitions.

	\subsection{Uniqueness and stability on a fixed simplicial partition}\label{sub:intro-stability}

	On a fixed simplicial partition $\T$, a pullback need not be constant on the original cells. Moving the interior vertices preserves piecewise constancy for the pullback of $I$. We show that this accounts for \emph{all} conductivities in $W_+(\T)$ with the data of $I$.

	Let $b_1,\ldots,b_n$ be the interior vertices and let $\lambda_j$ be continuous and affine on each simplex, equal to one at $b_j$ and zero at all other vertices. For $w=(w_1,\ldots,w_n)\in(\R^d)^n$ put
	\begin{equation}\label{eq:vertices}
		V_w=\sum_{j=1}^n\lambda_j w_j,\qquad
		\Phi_w=\Id+V_w\qquad\text{and}\qquad
		J_P(w)=I+\sum_{j=1}^n w_j(\nabla\lambda_j|_P)^{\tpose}.
	\end{equation}
	We call $w$ \emph{admissible} if $\det(J_P(w))>0$ for every $P\in\T$. Then $\Phi_w$ is a homeomorphism by Lemma~\ref{lem:homeo}, cf.~\cite[Theorem~1]{Lipman}. Write $\DLambda(A;H)$ for the Fr\'echet derivative of $\Lambda$ at $A$ in the direction $H$, cf.~\eqref{eq:derivative}.
	\Needspace{8\baselineskip}
	\begin{theorem}[All conductivities with the data of the identity]\label{thm:identity}
		Let $A\in W_+(\T)$. Then
		\begin{equation}\label{eq:fibre}
			\Lambda(A)=\Lambda(I)\quad\Leftrightarrow\quad
			A|_P=\det(J_P(w))J_P(w)^{-1}J_P(w)^{-\tpose}
			\quad\text{for every }P\in\T
		\end{equation}
		for a common admissible tuple $w$. This tuple is unique. Moreover,
		\begin{equation}\label{eq:kernel}
			\Ker\bigl(\DLambda(I;\,\cdot\,)|_{W(\T)}\bigr)
			=\{\,\cL V_w:w\in(\R^d)^n\,\}
			\quad\text{with}\quad
			\cL V=(\dv V)I-\D V-(\D V)^{\tpose}.
		\end{equation}
		Every element of the kernel in~\eqref{eq:kernel} admits a unique representation of the form $\cL V_w$. The conductivities in~\eqref{eq:fibre} form a smooth embedded manifold of dimension $dn$, equal to the dimension of the linearized kernel.
	\end{theorem}
	\begin{proof}
		See \proofref{sub:identity-nonlinear} for the nonlinear part and \proofref{sub:identity-linearized} for the linearized part.
	\end{proof}
	Although the image partition $\Phi_w(\T)$ varies with $w$, the pullback $\Phi_w^*I$ is piecewise constant on the original partition $\T$, since $\Phi_w$ is affine on each $P\in\T$. In particular, $I$ is uniquely determined in $W_+(\T)$ if and only if $\T$ has no interior vertices.

	For a unit normal $\nu$ and $T\in\Sympp$, we define the \emph{tangential energy matrix} by
	\begin{equation}\label{eq:tangential-energy-matrix}
		S_\nu(T)=(\nu^{\tpose}T\nu)T-(T\nu)(T\nu)^{\tpose}.
	\end{equation}
	Its restriction to the tangent hyperplane $\nu^\perp$ represents the conormal Schur form introduced in~\cite[Eqs.~(28)--(30)]{Carstea}. The matrix $S_\nu(T)$ is independent of the sign of $\nu$ and satisfies $S_\nu(T)\nu=0$. Its quadratic form on $\nu^\perp$ is the square of the Fourier symbol of the half-space Dirichlet-to-Neumann map for $T$. We obtain this symbol as a limit of rescaled minimum energies for localized voltages, cf.~Subsection~\ref{sub:oneplane} and Lemma~\ref{lem:blowup}. The jump condition below concerns only $A$.
	\begin{theorem}[Uniqueness under a jump condition]\label{thm:jump}
		Let $A\in W_+$. Suppose that for each interior facet with unit normal $\nu$ and adjacent simplices $P_1,P_2$,
		\begin{equation}\label{eq:jump}
			S_\nu(A|_{P_1})\ne S_\nu(A|_{P_2}).
		\end{equation}
		Then $\Lambda(A)=\Lambda(B)$ with $B\in W_+$ implies $A=B$. The set defined by~\eqref{eq:jump} is open and has full Lebesgue measure in $W_+$.
	\end{theorem}
	\begin{proof}
		See \proofref{sub:unique-fixed}.
	\end{proof}
	When $\T_A=\T_B$, the jump condition~\eqref{eq:jump} forces the map $\Phi$ in Theorem~\ref{thm:two} to be the identity. Thus the conductivities in $W_+(\T)$ with the data of $I$ form a $dn$-dimensional manifold, whereas almost every conductivity in $W_+(\T)$ is uniquely determined within this space. Throughout, Lebesgue measure on $W(\T)$ refers to the independent matrix entries.

	For a perturbation $H=(H_1,\ldots,H_N)$ we use the norm
	\begin{equation*}
		\norm H_W=\max_{1\leq j\leq N}\norm{H_j}_{\mathscr L(\R^d)}.
	\end{equation*}
	The family of conductivities in $W_+(\T)$ with the same data as $I$ is
	\begin{equation*}
		\cM=\{\,\Phi_w^*I:w\text{ is admissible}\,\}\subset W_+(\T).
	\end{equation*}
	We first estimate the distance to $\cM$ and then establish Lipschitz stability for almost every conductivity, even with a single generic current.
	\Needspace{12\baselineskip}
	\begin{theorem}[Lipschitz stability on a simplicial partition]\label{thm:simp-stab} \
		\begin{enumerate}[\upshape(a)]
			\item For every compact $\mathcal K\subset W_+$ there is a constant $C_{\mathcal K}$ such that
			\begin{equation}\label{eq:transverse}
				\dist_W(A,\cM)\leq C_{\mathcal K}\norm{\Lambda(A)-\Lambda(I)}_{\mathscr L(L^2_\diamond(\bdy))}
				\qquad\text{for all }A\in\mathcal K.
			\end{equation}
			\item There is an open subset $\mathcal R$ of full measure in $W_+$ on which~\eqref{eq:jump} holds and $\DLambda(A;\,\cdot\,)|_{W}$ is injective. For every compact $\mathcal K\subset\mathcal R$ there is a constant $L_{\mathcal K}$ such that
			\begin{equation}\label{eq:two-point}
				\norm{A-B}_W\leq L_{\mathcal K}\norm{\Lambda(A)-\Lambda(B)}_{\mathscr L(L^2_\diamond(\bdy))}
				\qquad\text{for all }A,B\in\mathcal K.
			\end{equation}
			\item For every $f\in\mathcal G$ there is an open subset $\mathcal R_f\subseteq\mathcal R$ of full measure in $W_+$ on which $H\mapsto\DLambda(A;H)f$ is injective on $W$. For every compact $\mathcal K\subset\mathcal R_f$ there is a constant $L_{\mathcal K,f}$ such that
			\begin{equation}\label{eq:single-stab}
				\norm{A-B}_W\leq L_{\mathcal K,f}\norm{(\Lambda(A)-\Lambda(B))f}_{L^2_\diamond(\bdy)}
				\qquad\text{for all }A,B\in\mathcal K.
			\end{equation}
		\end{enumerate}
	\end{theorem}
	\begin{proof}
		See \proofref{sub:relative} for part~\textup{(a)} and \proofref{sub:regular} for parts~\textup{(b)} and~\textup{(c)}.
	\end{proof}
	On a fixed partition, $2\dim W(\T)$ generic scalar measurements of the same voltage suffice in~\eqref{eq:single-stab}, cf.~Proposition~\ref{prop:finite}. The current $f$ works for every partition, but the set $\mathcal R_f$ and the stability constant in~\eqref{eq:single-stab} may depend on both $f$ and $\T$. If $\T$ has an interior vertex, ellipticity bounds alone do not give uniform constants in~\eqref{eq:two-point} or~\eqref{eq:single-stab}, cf.~Subsection~\ref{sub:regular}.

	\subsection{Uniqueness and successive reconstruction from partial data}\label{sub:intro-unique}

	In Part~\ref{part:char} we continue the change of variables across flat facets. In Part~\ref{part:stability} the interior vertex displacements uniquely determine $\Phi_w$ by piecewise affine interpolation. In Parts~\ref{part:unique} and~\ref{part:reg} it suffices that the rescaled interface approaches its tangent hyperplane at each probing point.

	We now recover \emph{every} cell matrix from the local ND map on $\Gamma$. Let $Q_1\subsetneq\cdots\subsetneq Q_N=\Omega$ be known Lipschitz domains. Set $P_1=Q_1$ and $P_m=Q_m\setminus\overline{Q_{m-1}}$ for $m>1$. 

	After restricting $\Gamma$ if necessary, assume that $\Gamma\subseteq\partial P_1$. We require three tangent hyperplanes with pairwise nonparallel normals on $\Gamma$. For $m>1$, we impose the same condition on the interface between $P_m$ and the previously recovered region $Q_{m-1}$, cf.~Subsection~\ref{sub:accessible}. The normals may be coplanar, cf.~Example~\ref{ex:rough}.

	At step $m$ we keep the recovered matrices, put $T\in\Sympp$ on $P_m$ and make the remaining cells perfectly conducting or perfectly insulating (see e.g.~\cite{GJZ}). This gives the \emph{conducting test} ($s=\infty$) and the \emph{insulating test} ($s=0$), with operators
	\begin{equation*}
		\Lambda_{m,s}(T)=\Lambda(A_1,\ldots,A_{m-1},T,sI,\ldots,sI)
		\qquad\text{for }s\in\{\infty,0\}.
	\end{equation*}
	In both tests $Q_m$ is connected and the conductivity there is uniformly elliptic. 

	For isotropic conductivities each test in~\cite[Section~3]{Garde} has a scalar threshold. Positive definite matrices need not be comparable in the Loewner order. Nevertheless, the two operator inequalities together select a single matrix.
	\Needspace{8\baselineskip}
	\begin{theorem}[Two-sided characterization and uniqueness]\label{thm:main}
		Assume the hypotheses of Subsection~\ref{sub:accessible} on the partition and $\Gamma$, including three distinct accessible tangent hyperplanes for each cell. If $A_1,\ldots,A_{m-1}$ are known, then $A_m$ is the unique matrix $T\in\Sympp$ satisfying the operator bounds
		\begin{equation}\label{eq:test}
			\Lambda_{m,0}(T)\geq\Lambda(A)\geq\Lambda_{m,\infty}(T).
		\end{equation}
		In particular, if $A, B \in W_+$ with $\Lambda(A)=\Lambda(B)$ then $A=B$.
	\end{theorem}
	\begin{proof}
		See \proofref{sub:successive}.
	\end{proof}
	The inequalities are in the Loewner order on $L^2_\diamond(\Gamma)$. The proof uses the three hyperplanes, but evaluating~\eqref{eq:test} requires neither their normals nor prescribed ellipticity bounds. To recover $A_1,\ldots,A_m$ we need the geometric assumptions only through step $m$.

	How do the tests distinguish incomparable matrices? A fixed current on $\Gamma$ can induce different interface voltages. By Proposition~\ref{prop:transfer}, each operator inequality yields a comparison of minimum energies at the same \emph{prescribed voltage}. Localization gives $S_\nu(T)\geq S_\nu(A_m)$ for the conducting test and the reverse for the insulating test, cf.~Lemma~\ref{lem:point-order}. Either test, combined with the following optimization, determines $A_m$.

	\Needspace{10\baselineskip}
	\begin{theorem}[One-sided variational characterization]\label{thm:one-sided}
		Assume the geometric hypotheses of Theorem~\ref{thm:main}. Suppose $A_1,\ldots,A_{m-1}$ are known. Choose three accessible tangent hyperplanes for $P_m$ with pairwise nonparallel unit normals $\nu_1,\nu_2,\nu_3$. For $T\in\Sympp$, let
		\begin{equation*}
			\mathcal J_m(T)=\sum_{\ell=1}^3\operatorname{tr}S_{\nu_\ell}(T)
			=\sum_{\ell=1}^3\bigl((\nu_\ell^{\tpose} T\nu_\ell)\operatorname{tr}T-\abs{T\nu_\ell}^2\bigr).
		\end{equation*}
		Among the matrices satisfying $\Lambda_{m,0}(T)\geq\Lambda(A)$, $A_m$ is the unique maximizer of $\mathcal J_m$. Among those satisfying $\Lambda(A)\geq\Lambda_{m,\infty}(T)$, $A_m$ is the unique minimizer of $\mathcal J_m$.
	\end{theorem}
	\begin{proof}
		See \proofref{sub:one-sided}.
	\end{proof}
	Since $S_{\nu_\ell}(T)\nu_\ell=0$, we may take each trace in any orthonormal basis of $\nu_\ell^\perp$. By Lemma~\ref{lem:blowup}, $\mathcal J_m(T)$ is the sum of the squares of the $3(d-1)$ limiting rescaled energies for localized voltages oscillating in these directions. For $T=tI$ each limit is $t$, so $\mathcal J_m(tI)=3(d-1)t^2$ increases strictly for $t>0$, recovering both isotropic optimization problems in~\cite[Section~3]{Garde}.

	In suitable coordinates the third tangential energy matrix fixes the one mixed entry of the metric left undetermined by the first two, cf.~Lemma~\ref{lem:three}.

	The same geometric assumptions give linearized injectivity at every conductivity.
	\Needspace{10\baselineskip}
	\begin{theorem}[Linearized injectivity and Lipschitz stability]\label{thm:stability}
		Assume the geometric hypotheses of Theorem~\ref{thm:main}. For every $A\in W_+$, the map $\DLambda(A;\,\cdot\,)|_W$ is injective. For every compact $\mathcal K\subset W_+$ there is a constant $L_{\mathcal K}$ such that, for all $A,B\in\mathcal K$,
		\begin{equation}\label{eq:stability}
			\norm{A-B}_W\leq L_{\mathcal K}\norm{\Lambda(A)-\Lambda(B)}_{\mathscr L(L^2_\diamond(\Gamma))}.
		\end{equation}
	\end{theorem}
	\begin{proof}
		See \proofref{sub:ordered-stability}.
	\end{proof}
	To prove linearized injectivity we compare the tangential energy matrices for $A+tH$ and $A$ on the first cell where $H$ is nonzero, using both signs of $t$. We differentiate the matrix polynomial~\eqref{eq:tangential-energy-matrix} only after passing to the limit in the rescaled energies.

	\subsection{Regularized reconstruction from noisy local data}\label{sub:intro-reg}

	By Theorem~\ref{thm:stability}, a fit to within a fixed multiple of the noise level $\delta$ gives an $O(\delta)$ error. How can we find such a fit when an error in the first matrix enters every subsequent test? On each cell we enclose all feasible matrices in a ball. We propagate these bounds through the remaining tests and, at the end, correct the matrices jointly within the product of the balls.

	For the regularization we fix ellipticity bounds $0<\alpha<\beta$ and set
	\begin{equation*}
		\mathcal D=\{\,T\in\Sympp:\alpha I\leq T\leq\beta I\,\}
		\qquad\text{and}\qquad \mathcal K=\mathcal D^N.
	\end{equation*}
	Suppose $A\in\mathcal K$ with the exact data $\Lambda(A)$ and assume we have noisy measurements $\Lambda^\delta$ with $\norm{\Lambda^\delta-\Lambda(A)}_{\mathscr L(L^2_\diamond(\Gamma))}\leq\delta$. Without loss of generality, we use the self-adjoint part of $\Lambda^\delta$, which preserves the noise bound.

	At step $m$ (see below) we have constructed positive definite bounds $B_j^-\leq A_j\leq B_j^+$ for $j<m$. Write $B_{<m}=(B_1,\ldots,B_{m-1})$ for the tuple preceding cell $m$. Set
	\begin{equation}\label{eq:prefix}
		\Lambda_{m,s}(B_{<m},T)=\Lambda(B_1,\ldots,B_{m-1},T,sI,\ldots,sI)
		\qquad\text{for }s\in\{0,\infty\}.
	\end{equation}
	Increasing any preceding matrix decreases both operators. We thus use $B_j^+$ in the conducting test and $B_j^-$ in the insulating test. Let
	\begin{equation}\label{eq:noisy-tests}
		\mathcal F_m^\delta = \{\, T\in\mathcal D : \Lambda_{m,0}(B^-_{<m},T)+\delta \Id \geq\Lambda^\delta\geq\Lambda_{m,\infty}(B^+_{<m},T)-\delta \Id \,\}.
	\end{equation}
	Monotonicity gives $A_m\in\mathcal F_m^\delta$ by the noise bound.

	\Needspace{22\baselineskip}
	Fix $\tau\geq1$. Apply (i) and (ii) below for $m=1,\ldots,N$, then apply (iii) to $\widehat A=(\widehat A_1,\ldots,\widehat A_N)$.
	\begin{enumerate}[(i)]
		\item \emph{Cellwise estimate.} Choose any
		\begin{equation}\label{eq:noisy-center}
			\widehat A_m\in\mathcal F_m^\delta.
		\end{equation}
		\item \emph{Error radius.} Set
		\begin{equation}\label{eq:noisy-radius}
			r_m=\max_{T\in\mathcal F_m^\delta}\norm{T-\widehat A_m}_{\mathscr L(\R^d)}.
		\end{equation}
		Since $A_m\in\mathcal F_m^\delta$, we have $\norm{\widehat A_m-A_m}_{\mathscr L(\R^d)}\leq r_m$. Subsection~\ref{sub:radii} gives a formula for $r_m$ in terms of scalar thresholds. With $\rho_m=1+r_m/\alpha$, the subsequent tests use
		\begin{equation}\label{eq:matrix-envelopes}
			B_m^-=\rho_m^{-1}\widehat A_m \qquad\text{and}\qquad B_m^+=\rho_m\widehat A_m.
		\end{equation}
		These positive definite bounds enclose every $T\in\mathcal D$ with $\norm{T-\widehat A_m}_{\mathscr L(\R^d)}\leq r_m$, cf.~Subsection~\ref{sub:noise-cells}.
		\item \emph{Joint correction.} Find $A^\delta\in\mathcal B^\delta$ satisfying $\norm{\Lambda(A^\delta)-\Lambda^\delta}_{\mathscr L(L^2_\diamond(\Gamma))}\leq\tau\delta$, where
		\begin{equation*}
			\mathcal B^\delta=\{\,B\in\mathcal K:\norm{B_j-\widehat A_j}_{\mathscr L(\R^d)}\leq r_j\text{ for }j=1,\ldots,N\,\}.
		\end{equation*}
	\end{enumerate}
	The centers need not fit the data to within $\tau\delta$. In the shell example of Appendix~\ref{app:shell}, even with exact data and a positive noise bound, a fit can require changing \emph{both} matrices. Since $A\in\mathcal B^\delta$, step~(iii) has a solution.

	We solve~(iii) by a constrained Gauss--Newton iteration with the discrepancy principle as the stopping rule, cf.~\cite[Eqs.~(6) and~(14)]{KPS}. Choose any initial iterate $X_0\in\mathcal B^\delta$, for instance $X_0=\widehat A$. If $\norm{\Lambda(X_k)-\Lambda^\delta}_{\mathscr L(L^2_\diamond(\Gamma))}\leq\tau\delta$, set $A^\delta=X_k$ and stop. Otherwise, choose
	\begin{equation}\label{eq:discrepancy-iteration}
		X_{k+1}\in\operatorname*{arg\,min}_{B\in\mathcal B^\delta}\,
		\norm{\Lambda(X_k)+\DLambda(X_k;B-X_k)-\Lambda^\delta}_{\mathscr L(L^2_\diamond(\Gamma))}
	\end{equation}
	and repeat. The norm of the linearized residual is continuous and convex in $B$, and the minimum is attained since $\mathcal B^\delta$ is nonempty, compact and convex.
	\Needspace{18\baselineskip}
	\begin{theorem}[Successive regularization and joint correction]\label{thm:regularization}
		Assume the geometric hypotheses of Theorem~\ref{thm:main}. Let $A\in\mathcal K=\mathcal D^N$ and suppose $\Lambda^\delta$ is self-adjoint with $\norm{\Lambda^\delta-\Lambda(A)}_{\mathscr L(L^2_\diamond(\Gamma))}\leq\delta$.
		\begin{enumerate}[\upshape(a)]
			\item\label{it:reg-cells} At each step $m$ the set $\mathcal F_m^\delta$ is compact and contains $A_m$. For every choice in~\eqref{eq:noisy-center}, the maximum in~\eqref{eq:noisy-radius} is attained and
			\begin{equation*}
				\norm{\widehat A_m-A_m}_{\mathscr L(\R^d)}\leq r_m \qquad\text{for }m=1,\ldots,N.
			\end{equation*}
			As $\delta\to0^+$, the largest radius $\max_m r_m$ tends to zero uniformly over $A\in\mathcal K$, the admissible data and all choices in~\eqref{eq:noisy-center}.
			\item\label{it:reg-discrepancy} For every $\delta\geq0$ the joint correction in~(iii) has a solution. In fact,
			\begin{equation*}
				\{\,B\in\mathcal K:\norm{\Lambda(B)-\Lambda^\delta}_{\mathscr L(L^2_\diamond(\Gamma))}\leq\delta\,\}\subseteq\mathcal B^\delta.
			\end{equation*}
			For $\tau\geq1$ every solution $A^\delta$ of~(iii) satisfies
			\begin{equation*}
				\norm{A_m^\delta-A_m}_{\mathscr L(\R^d)}\leq\min\{2r_m,(1+\tau)L_{\mathcal K}\delta\}\qquad\text{for }m=1,\ldots,N,
			\end{equation*}
			where $L_{\mathcal K}$ is the constant in Theorem~\ref{thm:stability}.
			\item\label{it:reg-iteration} For fixed $\tau>1$ and sufficiently small $\delta>0$, the iteration~\eqref{eq:discrepancy-iteration} solves~(iii) in $O(\log\log(1/\delta))$ linearized minimizations, uniformly over $A\in\mathcal K$, the admissible data, $X_0\in\mathcal B^\delta$ and all choices in~\eqref{eq:noisy-center} and~\eqref{eq:discrepancy-iteration}.
		\end{enumerate}
	\end{theorem}
	\begin{proof}
		See \proofref{sub:noise-cells} for~\textup{(\ref*{it:reg-cells})}, \proofref{sub:joint-correction} for~\textup{(\ref*{it:reg-discrepancy})} and \proofref{sub:discrepancy} for~\textup{(\ref*{it:reg-iteration})}.
	\end{proof}
	The tests supply the starting set $\mathcal B^\delta$ without an initial estimate of $A$. The algorithm uses neither $L_{\mathcal K}$ nor a rate of decay for the radii. Part~\textup{(\ref{it:reg-iteration})} counts only linearized minimizations. Example~\ref{ex:grid-steps} attains this order for the shifted tests on a sufficiently fine fixed net, even with inexact minimization. For $\tau=1$ the iteration can fail to terminate, cf.~Example~\ref{ex:factor}.
	
	Appendix~\ref{app:shell} shows that without the joint correction, the error can be of order $\delta\abs{\log\delta}$ instead of $O(\delta)$. It also shows that the final $O(\delta)$ error bound is sharp.
	
	\subsection{Previous work}

	\emph{Anisotropic conductivities.} Uniqueness up to a change of variables holds in the plane~\cite{SylvesterPlane,APL} and under real-analytic hypotheses in higher dimensions~\cite{LU,LassasUhlmann}. On a compact connected smooth manifold of dimension $d\geq3$ with smooth boundary, OpenAI has recently claimed to prove that the local Dirichlet-to-Neumann map determines a smooth metric up to a diffeomorphism fixing the boundary on the measurement set~\cite{OpenAICalderon}. C\^arstea and Oksanen~\cite{COLean} have since given a proof of this result in Lean. For an extension to the magnetic Schr\"odinger equation and a characterization of the linearized kernel at smooth metrics see~\cite[Theorems~1.1 and~1.3]{CFKU}.

	For piecewise constant conductivities on possibly unrelated simplicial partitions, Theorem~\ref{thm:two} shows that any finite-rank difference of the full ND maps must vanish. In this case one conductivity is the pushforward of the other by a unique boundary-fixing change of variables, piecewise affine on finite conforming refinements.

	On a fixed simplicial partition with $n$ interior vertices, the conductivities with the data of $I$ form a $dn$-dimensional manifold. Yet on the same partition a single generic current determines almost every conductivity uniquely, with Lipschitz stability on compact subsets of an open set of full measure (Theorems~\ref{thm:single}--\ref{thm:simp-stab}).

	When do local data determine the conductivity itself? Alessandrini, de~Hoop, and Gaburro~\cite{ADG} prove uniqueness from local ND data for piecewise constant conductivities with curved $C^{1,\alpha}$ interfaces. For H\"older stability see~\cite[Corollary~5.3]{CarsteaHolder}. Related results treat unknown nested interfaces~\cite{ADGS} and an additional zeroth-order term~\cite{DG}.

	C\^arstea~\cite{Carstea} proves uniqueness for piecewise polynomial tensors and H\"older stability on compact admissible sets. He uses Runge approximation to propagate local Dirichlet-to-Neumann data through recovered cells. For constant pieces his geometric condition requires three flat faces with linearly independent normals at each step.

	For constant matrices we transfer \emph{inequalities} through the recovered cells, including comparisons with perfect insulators and perfect conductors. Localizing the voltages as in boundary determination~\cite{Brown,LU} allows us to apply the three-plane argument of~\cite[Proposition~5.1]{AGS} at points of differentiability of Lipschitz graphs. The normals need only be pairwise nonparallel. In Example~\ref{ex:rough} they are coplanar and $\Gamma$ contains no relatively open $C^1$ portion.

	Lipschitz stability is known for a scalar factor multiplying a prescribed tensor~\cite{GS}. For full matrices, Alessandrini, Gaburro, and Sincich~\cite[Theorem~2.1]{AGS} prove a H\"older estimate at the boundary. When every cell meets a suitable curved portion of $\Gamma$, this yields Lipschitz stability in trace norms, cf.~\cite[Remark~2.3 and the subsequent example]{AGS}. Theorem~\ref{thm:stability} includes interior cells and gives Lipschitz stability on compact sets in the operator norm on $L^2_\diamond(\Gamma)$. See also~\cite{DHFLNV} for local probabilistic stability on certain planar polygonal decompositions.

	\emph{Isotropic conductivities.} Calder\'on~\cite{Calderon} proved injectivity of the linearization at a constant conductivity. In dimensions $d\geq3$, Sylvester and Uhlmann~\cite{SU} proved global uniqueness for smooth conductivities and Caro and Rogers~\cite{CR} for Lipschitz conductivities. See~\cite{AP} for the planar case. For Lipschitz stability on finite-dimensional classes see~\cite{AV,HarrachStability}, and for measurement bounds using Steklov modes or electrodes see~\cite{AAFS}.

	There is also Lipschitz stability for certain infinite-dimensional classes for both the nonlinear and linearized problems, related to Zernike bases and polyharmonic functions~\cite{GHH,GHlinear,GHsharp}.

	How many measurements suffice? Harrach~\cite[Theorem~1 and Lemma~3]{HarrachSingle} shows that one current distinguishes all piecewise polynomial isotropic conductivities on arbitrary finite polyhedral subdivisions. He proves that distinct conductivities give local ND maps whose difference has infinite rank. For anisotropic conductivities on simplicial partitions we combine Theorem~\ref{thm:two} with a variant of Harrach's argument to distinguish all equivalence classes with one current (Theorem~\ref{thm:single}). As the partitions vary, we use Lipschitz dependence of the full ND maps on the pulled-back matrices and H\"older dependence with exponent $1/2$ on the boundary vertex positions.

	On domains with $C^{1,1}$ boundary, Alberti, Sanna, and Santacesaria~\cite[Theorems~3.1 and~3.2]{ASaS} obtain uniqueness for $q$-dimensional $C^1$ families of isotropic $W^{2,\infty}$ conductivities from one random current and $2q+1$ random scalar measurements of the voltage. On compact subsets of $C^2$ manifolds the recovery is Lipschitz stable. For unknown partitions with at most $N$ simplices each, Proposition~\ref{prop:finite} shows that $O(N)$ scalar measurements of one voltage distinguish inequivalent anisotropic conductivities.

	\emph{Reconstruction and regularization.} Monotonicity tests recover the outer shape of anisotropic inclusions~\cite{GJZ,GJZComplex}, cf.~\cite{Gebauer,HU} for the isotropic case. For isotropic conductivities the tests also recover cell values on known partitions~\cite{Garde} and the interfaces and values of unknown layers~\cite{GardeLayerOriginal,GardeLayer}. See~\cite{CDGH,GardeStaboulis} for extreme conductivities and regularized tests. To our knowledge, Theorem~\ref{thm:regularization} gives the first regularized method for reconstructing the full anisotropic conductivity matrix in every cell of a known partition from noisy partial boundary data.

	Harrach~\cite{HarrachConvex} proves that suitable weights yield a convex optimization problem for recovering the isotropic cell values. In Theorem~\ref{thm:one-sided} the three normals determine a quadratic functional. The full cell matrix is its unique minimizer under the conducting test and its unique maximizer under the insulating test.

	The Ivanov method in~\cite{KPS} constrains each linearized minimization by an a priori bound. In Theorem~\ref{thm:regularization} the error bounds propagated from cell to cell define a constraint set containing every tuple in $\mathcal K$ consistent with the data and noise bound. Its diameter tends to zero uniformly. For fixed $\tau>1$ the joint correction can start anywhere in this set and attain the sharp $O(\delta)$ error bound without an initial estimate of~$A$.

	\subsection{Notation}\label{sub:notation}

	Let $\ee_j$ denote the standard basis vectors and $\abs{\,\cdot\,}$ the Euclidean norm. For complex vectors we set $v\cdot w=v^{\tpose}w$, so $\abs v^2=v\cdot\overline v$. We write $M^{-\tpose}=(M^{-1})^{\tpose} = (M^{\tpose})^{-1}$ for an invertible matrix $M$. For symmetric $M$ and a subspace $H$, $M|_H$ denotes the restriction of $(v,w)\mapsto v^{\tpose}Mw$ to $H\times H$.

	We equip the space $\mathscr L(X,Y)$ of bounded linear maps with the operator norm and put $\mathscr L(X)=\mathscr L(X,X)$. For measurable $H\colon U\to\R^{d\times d}$, $\norm H_{L^\infty(U)}=\operatorname*{ess\,sup}_{x\in U}\norm{H(x)}_{\mathscr L(\R^d)}$, so $\norm H_{L^\infty(\Omega)}=\norm H_{W(\T)}$ for $H\in W(\T)$. Inner products are linear in the first argument. On $L^2(\Gamma)$ we write $\inner{\,\cdot\,,\,\cdot\,}$ for the inner product and $\norm{\,\cdot\,}$ for the norm. For self-adjoint $K_1,K_2\in\mathscr L(X)$ on a Hilbert space $X$, the Loewner order is
	\begin{equation*}
		K_1\leq K_2 \quad\Leftrightarrow\quad \inner{(K_2-K_1)v,v}_X\geq0 \quad\text{for all }v\in X.
	\end{equation*}
	In Parts~\ref{part:char} and~\ref{part:stability} we work over $\R$ unless otherwise specified. In energy comparisons we allow complex currents and voltages, using the complexifications of the real operators. 

	\subsection{Organization of the paper}

	Section~\ref{sec:geometry} presents the forward problem, the two types of partitions and a unique continuation lemma for piecewise constant conductivities. Section~\ref{sec:estimates} derives the energy estimates for localization at a flat interface.

	Part~\ref{part:char} characterizes nonuniqueness for full boundary data. We construct a piecewise affine map from the coordinate potentials in Section~\ref{sec:coord} and compare tangential energy matrices at a flat face in Section~\ref{sec:face}. Section~\ref{sec:identity} combines these results to identify all conductivities with the data of $I$. Section~\ref{sec:pair} proves that a finite-rank difference of the full ND maps implies equivalence, even for different partitions. Section~\ref{sec:one} shows that one current separates inequivalent conductivities and that $O(N)$ scalar measurements of the voltage suffice for partitions with at most $N$ simplices.

	Part~\ref{part:stability} establishes Lipschitz stability on a fixed simplicial partition. Section~\ref{sec:simp-stab} identifies the linearized kernel at $I$ and estimates the distance to $\cM$. Section~\ref{sec:stability} proves generic stability for the full ND map and for one current.

	Part~\ref{part:unique} treats reconstruction from partial boundary data on a known Lipschitz partition. Section~\ref{sec:forms} transfers the operator inequalities through the recovered cells. Section~\ref{sec:boundary} computes the limiting energy of localized voltages at a Lipschitz interface. Section~\ref{sec:proof} uses three tangent hyperplanes per cell to prove uniqueness and Lipschitz stability. Appendix~\ref{app:examples} considers rough interfaces and enclosed cells.

	Part~\ref{part:reg} develops the regularized reconstruction for noisy data. Section~\ref{sec:regularization} propagates error bounds from cell to cell and proves that the joint correction yields an $O(\delta)$ error. Appendix~\ref{app:net} reduces the search to finitely many test matrices. Appendix~\ref{app:shell} gives sharp bounds for the error radii and shows why the correction is needed.

	Readers interested primarily in reconstruction may proceed from Sections~\ref{sec:geometry} and~\ref{sec:estimates} directly to Parts~\ref{part:unique} and~\ref{part:reg}, consulting Subsection~\ref{sub:compact} for the compactness argument.

	\section{The forward problem and the geometry of the partition}\label{sec:geometry}

	\subsection{The local and full ND maps}

	For the normalization in~\eqref{eq:conductivity} set
	\begin{equation*}
		H^1_\diamond(\Omega)=\Bigl\{\,v\in H^1(\Omega):\int_\Gamma v|_\Gamma\,\di S=0\,\Bigr\}.
	\end{equation*}
	Each class in $H^1(\Omega)/\C$ has a unique representative in $H^1_\diamond(\Omega)$. For $v\in H^1_\diamond(\Omega)$ the trace theorem and Poincar\'e's inequality with zero mean on $\Gamma$ give
	\begin{equation*}
		\norm{v|_\Gamma}
		\leq C_{\mathrm{tr}}\norm v_{H^1(\Omega)}
		\leq C\norm{\nabla v}_{L^2(\Omega)^d}.
	\end{equation*}
	For $f\in L^2_\diamond(\Gamma)$ the unique weak solution $u_f^A\in H^1_\diamond(\Omega)$ of~\eqref{eq:conductivity} satisfies
	\begin{equation}\label{eq:weak}
		\int_\Omega (A\nabla u_f^A)\cdot\overline{\nabla v}\,\di x
		=\inner{f,v|_\Gamma}
		\qquad\text{for all }v\in H^1_\diamond(\Omega).
	\end{equation}
	Since $f$ has mean zero on $\Gamma$, the weak form~\eqref{eq:weak} holds for all $v\in H^1(\Omega)$. Coercivity on $H^1_\diamond(\Omega)$ and the trace theorem give a bounded solution operator by the Lax--Milgram lemma. Testing with $v=u_g^A$ gives $\inner{f,\Lambda(A)g}$ on the right, so $\Lambda(A)$ is positive and self-adjoint.

	For a boundary-fixing map $\Phi$ as in~\eqref{eq:pull}, the trace of $v\circ\Phi$ is that of $v$, by approximation by smooth functions and boundedness of composition on $H^1(\Omega)$. Substituting $y=\Phi(x)$ gives
	\begin{equation*}
		\int_\Omega \bigl((\Phi^*B)\nabla(u_f^B\circ\Phi)\bigr)\cdot\overline{\nabla v}\,\di x
		=\int_\Omega(B\nabla u_f^B)\cdot\overline{\nabla(v\circ\Phi^{-1})}\,\di y
		=\inner{f,v|_\Gamma},
	\end{equation*}
	showing the invariance asserted after~\eqref{eq:pull}.

	\subsection{Simplicial partitions}\label{sub:simplicial}

	In Parts~\ref{part:char} and~\ref{part:stability}, $\Omega$ is a polyhedral Lipschitz domain and $\Gamma=\bdy$. The partition $\T$ is conforming. The closures of its open $d$-simplices cover $\overline\Omega$ and meet, if at all, in common faces. Faces of dimension $d-1$ are facets. We ignore conductivity values on faces and retain each simplex's matrix under refinement.
	\begin{example}[Nonuniqueness on a simplicial partition]\label{ex:gauge}
		Take $\Gamma=\bdy$ and let $\Omega$ be the interior of a $d$-simplex with vertices $y_1,\ldots,y_{d+1}$ and opposite closed facets $F_1,\ldots,F_{d+1}$. Join $b\in\Omega$ to each $F_i$ to form the open simplex $P_i$. Write $n_i$ for the inward unit normal to $F_i$ and $h_i$ for the distance from $b$ to its hyperplane.

		Move $b$ to $b+w\in\Omega$, fixing the exterior vertices, cf.~Figure~\ref{fig:deform}. Put $g_i=n_i/h_i$ and define $B(w)$ on the original partition by
		\begin{equation*}
			B_i(w)=\det(J_i)J_i^{-1}J_i^{-\tpose}
			\qquad\text{with}\qquad J_i=I+w g_i^{\tpose}.
		\end{equation*}
		Let $\lambda$ be the continuous piecewise affine function taking the value one at $b$ and zero at the exterior vertices. Since $\nabla\lambda|_{P_i}=g_i$, we have
		\begin{equation*}
			\Phi_w(x)=x+\lambda(x)w,\qquad \DPhi_w|_{P_i}=J_i
			\qquad\text{and}\qquad \det(J_i)=1+g_i^{\tpose}w=\frac{h_i+n_i\cdot w}{h_i}.
		\end{equation*}
		These ratios of signed heights above $F_i$ are all positive precisely when $b+w\in\Omega$. The displaced simplices then form a partition, making $\Phi_w$ a boundary-fixing bi-Lipschitz homeomorphism. Thus $B(w)=\Phi_w^*I$ has the data of $I$.
		
		\begin{figure}[htbp]
			\centering
			\includegraphics[width=.94\linewidth]{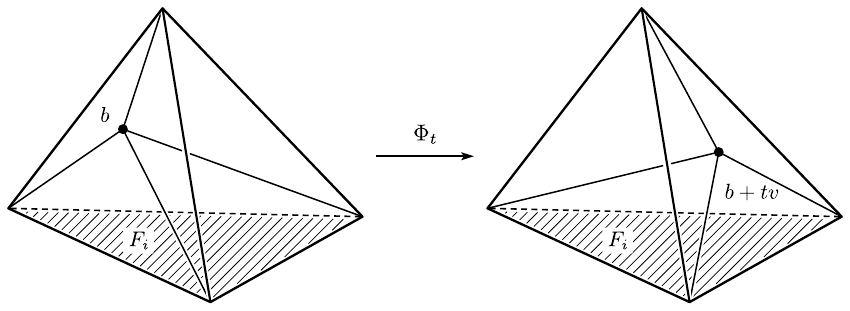}
			\caption{Example~\ref{ex:gauge} in dimension three. Here $\Phi_t$ denotes the map $\Phi_w$ with $w=tv$. It sends $b$ to $b+tv$ and fixes $\bdy$ pointwise. The hatched face $F_i$ is the common base of $P_i$ and $\Phi_t(P_i)$. The pullback is constant on each of the original cells.}\label{fig:deform}
		\end{figure}
		
		Since $J_i^{\tpose}n_i=\det(J_i)n_i$,
		\begin{equation*}
			J_iB_i(w)n_i=n_i\qquad\text{whereas}\qquad J_i n_i=n_i+w/h_i.
		\end{equation*}
		Thus $B_i(w)\ne I$ for every $i$ if $w\ne0$.

		By Theorem~\ref{thm:identity} these are all the conductivities on this partition with the data of $I$. The linearized kernel has dimension $d$ and consists of the derivatives of $B(tv)$ at $t=0$ for $v\in\R^d$. The $d$ coordinate currents $\nu\cdot\ee_j$, $j=1,\ldots,d$, suffice to test both $\Lambda(A)=\Lambda(I)$ and $\DLambda(I;H)=0$, cf.~Subsection~\ref{sub:coordinate-tests}.
	\end{example}

	\subsection{Ordered cells and accessible interfaces}\label{sub:accessible}

	For successive reconstruction in Parts~\ref{part:unique} and~\ref{part:reg} assume Lipschitz domains $Q_1,\ldots,Q_N$ with
	\begin{equation*}
		\varnothing=Q_0\subsetneq Q_1\subsetneq\cdots\subsetneq Q_N=\Omega.
	\end{equation*}
	At step $m$ the cell to be recovered and the region remaining after this step are
	\begin{equation*}
		P_m=Q_m\setminus\overline{Q_{m-1}} \qquad\text{and}\qquad E_m=\Omega\setminus\overline{Q_m},
	\end{equation*}
	respectively. The open cells are pairwise disjoint and cover $\Omega$ up to the sets $\partial Q_m$ of measure zero. For $m>1$, $P_m$ may have cusps or several components, all carrying $A_m$.

	We assume that $\Gamma\subseteq\partial P_1$. For measurements on a larger set $\widetilde\Gamma$, it suffices that $\widetilde\Gamma\cap\partial P_1$ contain a relatively open subset $\Gamma$ of $\partial\Omega$ with three distinct accessible tangent hyperplanes as in Definition~\ref{def:geometry}. Indeed, let
	\begin{equation*}
		J\colon L^2_\diamond(\Gamma)\to L^2_\diamond(\widetilde\Gamma)
	\end{equation*}
	denote extension by zero. Its adjoint restricts a voltage to $\Gamma$ and subtracts the mean there. Thus a map $\widetilde\Lambda$ on the larger set gives the map $J^*\widetilde\Lambda J$ on $\Gamma$. This preserves self-adjointness, and since $J$ is an isometry the error satisfies
	\begin{equation*}
		\norm{J^*(\widetilde\Lambda^\delta-\widetilde\Lambda)J}_{\mathscr L(L^2_\diamond(\Gamma))}
		\leq\norm{\widetilde\Lambda^\delta-\widetilde\Lambda}_{\mathscr L(L^2_\diamond(\widetilde\Gamma))}.
	\end{equation*}

\begin{figure}[htbp]
		\centering
		\includegraphics[width=.94\linewidth]{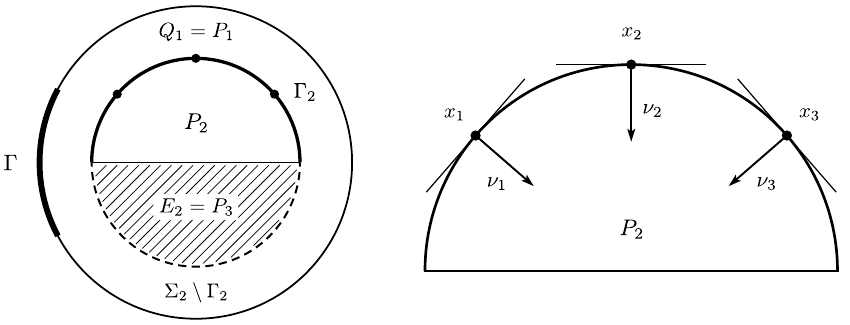}
		\caption{A cross section through the $x_d$-axis at step $m=2$ in Example~\ref{ex:adjacent}. With $A_1$ known, data on $\Gamma$ determine energies for voltages prescribed on the whole inner sphere $\Sigma_2$. In the conducting test the trace on the lower hemisphere must be constant. The enlargement shows three probing points on $\Gamma_2$ with their tangents and pairwise nonparallel normals pointing into $P_2$.}\label{fig:geometry}
	\end{figure}

	We prescribe voltages on $\Sigma_m$ and probe $P_m$ on $\Gamma_m$. For $m=1$ both sets equal $\Gamma$. For~$m>1$~set
	\begin{equation*}
		\Sigma_m=\partial Q_{m-1}\setminus\partial\Omega \qquad\text{and}\qquad \Gamma_m=\Sigma_m\setminus\partial Q_m.
	\end{equation*}
	Each point of $\Gamma_m$ for $m>1$ has a graph neighborhood in $Q_m$ in which the entire side exterior to $Q_{m-1}$ lies in $P_m$.
	\Needspace{6\baselineskip}
	\begin{definition}[Accessible tangent hyperplanes]\label{def:geometry}
		A \emph{probing point} for $P_m$ is a point of $\Gamma_m$ where a local Lipschitz graph function for the interface is differentiable. Its tangent hyperplane, translated to the origin, is an \emph{accessible tangent hyperplane} for $P_m$.
	\end{definition}
	For each $P_m$ we require three probing points with unit normals $\nu_1,\nu_2,\nu_3$ satisfying
	\begin{equation*}
		\nu_i\ne\pm\nu_j\qquad\text{for }i\ne j.
	\end{equation*}
	Since all components of $P_m$ carry the same matrix, the three probing points may all lie on the boundary of one component. A connected nonflat $C^1$ portion of $\Gamma_m$ suffices, as do three planar faces with pairwise nonparallel normals. Figure~\ref{fig:geometry} illustrates the distinction between $\Sigma_m$ and $\Gamma_m$. Example~\ref{ex:rough} gives a Lipschitz geometry with no $C^1$ portion on the measurement set.

	Proposition~\ref{prop:transfer} requires no probing points. A single probing point suffices for Lemmas~\ref{lem:blowup} and~\ref{lem:point-order}. The three distinct hyperplanes first enter in Lemma~\ref{lem:three}.

	The nesting assumption alone does not ensure uniqueness or even that the error radii tend to zero for exact data, cf.~Remark~\ref{rem:nonshrink}. To see the distinction, return to Example~\ref{ex:gauge}. There $\overline{P_i}\cap\partial\Omega=F_i$, so whichever cell comes first, only one tangent hyperplane is available at the first step.

	\subsection{Unique continuation}\label{sub:ucp}

	The following lemma applies to both types of partitions, including at points where several interfaces meet.
	\begin{lemma}[Unique continuation]\label{lem:ucp}
		Let $B\colon\R^d\to\Sympp$ be obtained from a constant coefficient in finitely many steps, each replacing the coefficient on a Lipschitz domain by a constant matrix in $\Sympp$. Let $D\subset\R^d$ be open and connected, and let $c$ be a constant. Suppose $v\in H^1_{\mathrm{loc}}(D)$ is weakly $B$-harmonic. Then $v=c$ throughout $D$ in either of the following cases.
		\begin{enumerate}[\upshape(a)]
			\item $v=c$ on a nonempty open subset of $D$.
			\item $D$ is a Lipschitz domain, $v\in H^1(D)$, and $v$ has trace $c$ and zero conormal derivative on a nonempty relatively open subset of $\partial D$.
		\end{enumerate}
	\end{lemma}
	\begin{proof}
		By subtracting $c$ from $v$, we may assume that $c=0$. We prove \textup{(a)} by induction on the number of replacements, starting with analyticity for constant coefficients.

		Suppose \textup{(a)} holds for $M$ and replace $M$ on a Lipschitz domain $Q$ by $C\in\Sympp$ to obtain $B$. The set of points of $D$ near which $v$ vanishes is open and nonempty. Let $x\in D$ lie in its closure. If $x\notin\partial Q$, analyticity or the induction hypothesis gives $v=0$ on a ball about $x$.

		If $x\in\partial Q$, choose a Lipschitz graph neighborhood $U\subset D$ of $x$ with connected sides
		\begin{equation*}
			U_-=U\cap Q\qquad\text{and}\qquad U_+=U\setminus\overline Q.
		\end{equation*}
		One side contains a nonempty open set where $v=0$, hence $v$ vanishes throughout that side by analyticity on $U_-$ or induction on $U_+$. The gradient vanishes there, so almost everywhere in $U$
		\begin{equation*}
			B\nabla v=
			\begin{cases}
				M\nabla v&\text{if }v=0\text{ in }U_-,\\
				C\nabla v&\text{if }v=0\text{ in }U_+.
			\end{cases}
		\end{equation*}
		Thus $v$ is weakly $M$-harmonic or $C$-harmonic throughout $U$. The induction hypothesis or analyticity now gives $v=0$ in $U$. This proves relative closedness, and connectedness gives \textup{(a)}.

		For \textup{(b)}, extend $v$ by zero across the given boundary portion in a Lipschitz graph neighborhood $U$. On $D\cup U$ the extension is locally $H^1$ by the zero trace and weakly $B$-harmonic by the zero conormal derivative. Apply \textup{(a)} from the exterior side of the graph.
	\end{proof}

	For a simplicial partition we can start with $I$ and prescribe the matrix on each simplex in turn. For the ordered cells of Subsection~\ref{sub:accessible} we successively prescribe $A_r,\ldots,A_1$ on $Q_r,\ldots,Q_1$, respectively. This gives the desired coefficient on $Q_r$ without any regularity assumption on the individual differences $P_k$.

	\section{Energy estimates and localization at a flat interface}\label{sec:estimates}

	Rapidly oscillating voltages on a small portion of an interface determine the tangential energy matrix on one side through the limiting energies for different directions of oscillation. We use this localization to continue a change of variables across a flat facet in Part~\ref{part:char} (Lemma~\ref{lem:local}) and apply the same estimates after rescaling a Lipschitz interface about a differentiability point in Part~\ref{part:unique} (Lemma~\ref{lem:blowup}).

	We first bound the infimum of the energy for prescribed voltages and derive ND map bounds and a quadratic remainder estimate for the linearization for prescribed currents.

	\subsection{Energy and flux}\label{sub:flux}

	Let $M$ be bounded, real and symmetric on an open set $U$, with $M\geq cI$ for some $c>0$. For a potential $v\in H^1(U)$ and a flux $Z\in L^2(U)^d$ set
	\begin{equation*}
		\mathcal E_M(v)=\int_U(M\nabla v)\cdot\overline{\nabla v}\,\di x
		\qquad\text{and}\qquad
		\norm{Z}_{M^{-1}}^2=\int_U(M^{-1}Z)\cdot\overline Z\,\di x.
	\end{equation*}
	Expanding the square gives
	\begin{equation}\label{eq:square}
		\mathcal E_M(v)-2\operatorname{Re}\int_U Z\cdot\overline{\nabla v}\,\di x+\norm Z_{M^{-1}}^2
		=\norm{M\nabla v-Z}_{M^{-1}}^2.
	\end{equation}
	For $w\in H^1(U)$, subtract~\eqref{eq:square} for $v$ from that for $v+w$. Dropping the nonnegative square for $v+w$ and using $M^{-1}\leq c^{-1}I$ for the other gives
	\begin{equation}\label{eq:flux}
		\mathcal E_M(v+w)-\mathcal E_M(v)
		\geq 2\operatorname{Re}\int_U Z\cdot\overline{\nabla w}\,\di x
		-c^{-1}\norm{M\nabla v-Z}_{L^2(U)^d}^2.
	\end{equation}
	Let $v\in H^1(U)$ have the prescribed voltage on $\Sigma\subseteq\partial U$, where the trace is well defined. The admissible potentials form $v+V$ with
	\begin{equation*}
		V=\{\,w\in H^1(U):w|_\Sigma=0\,\}.
	\end{equation*}
	For any flux $Z$ satisfying
	\begin{equation*}
		\int_U Z\cdot\overline{\nabla w}\,\di x=0\qquad\text{for all }w\in V,
	\end{equation*}
	taking the infimum in~\eqref{eq:flux} gives
	\begin{equation*}
		0\leq\mathcal E_M(v)-\inf_{w\in V}\mathcal E_M(v+w)
		\leq c^{-1}\norm{M\nabla v-Z}_{L^2(U)^d}^2.
	\end{equation*}
	\subsection{Prescribed currents and the derivative of the ND map}\label{sub:variational}

	Fix $f\in L^2_\diamond(\Gamma)$, a cell index $m$ and $T\in\Sympp$. We use common notation for $A$ and both tests in~\eqref{eq:test}.
	\begin{center}
		\begin{tabular}{@{}llll@{}}
			\toprule
			$j$ & ND map $\Lambda_j$ & Energy domain $U_j$ & Potential space $V_j$\\
			\midrule
			$A$ & $\Lambda(A)$ & $\Omega$ & $H^1_\diamond(\Omega)$\\
			$0$ & $\Lambda_{m,0}(T)$ & $Q_m$ & $H^1_\diamond(Q_m)$\\
			$\infty$ & $\Lambda_{m,\infty}(T)$ & $Q_m$ & $\{\,v\in H^1_\diamond(\Omega):\nabla v=0\text{ a.e.\ in }E_m\,\}$\\
			\bottomrule
		\end{tabular}
	\end{center}
	Both the insulating ($j=0$) and conducting ($j=\infty$) tests in Subsection~\ref{sub:intro-unique} integrate over $Q_m$. Only the latter requires an extension with zero gradient in $E_m$. All traces on $\Gamma$ have mean zero, cf.~Subsection~\ref{sub:test-maps}.

	Let $M$ be the conductivity on $U_j$, given by $A$ in the first case and by $(A_1,\ldots,A_{m-1},T)$ in the two tests. Write
	\begin{equation*}
		a_j(v,w)=\int_{U_j}(M\nabla v)\cdot\overline{\nabla w}\,\di x
		\qquad\text{and}\qquad\mathcal E_j(v)=a_j(v,v).
	\end{equation*}
	The solution $u_f^j\in V_j$ and its boundary voltage are given by
	\begin{equation*}
		a_j(u_f^j,v)=\inner{f,v|_\Gamma}\quad\text{for all }v\in V_j
		\qquad\text{and}\qquad \Lambda_j f=u_f^j|_\Gamma.
	\end{equation*}

	\emph{Bounds from a potential and a flux.} The measured energy satisfies
	\begin{equation}\label{eq:nd-var}
		\inner{\Lambda_j f,f}=\sup_{v\in V_j}\bigl(2\operatorname{Re}\inner{f,v|_\Gamma}-\mathcal E_j(v)\bigr).
	\end{equation}
	Indeed, the weak form gives
	\begin{equation*}
		2\operatorname{Re}\inner{f,v|_\Gamma}-\mathcal E_j(v)
		=\mathcal E_j(u_f^j)-\mathcal E_j(v-u_f^j).
	\end{equation*}
	The supremum is attained at $v=u_f^j$ and equals $\mathcal E_j(u_f^j)=\inner{\Lambda_j f,f}$.

	For an upper bound take any flux $Z\in L^2(U_j)^d$ carrying $f$ in the weak sense,
	\begin{equation*}
		\int_{U_j} Z\cdot\overline{\nabla w}\,\di x=\inner{f,w|_\Gamma}
		\qquad\text{for all }w\in V_j.
	\end{equation*}
	The exact flux $M\nabla u_f^j$ satisfies this identity. For any such $Z$, taking $v=u_f^j$ in~\eqref{eq:square} gives
	\begin{equation*}
		\norm Z_{M^{-1}}^2-\inner{\Lambda_j f,f}
		=\norm{M\nabla u_f^j-Z}_{M^{-1}}^2\geq0.
	\end{equation*}
	Combining this with~\eqref{eq:nd-var} gives, for every $v\in V_j$,
	\begin{equation}\label{eq:current-flux}
		2\operatorname{Re}\inner{f,v|_\Gamma}-\mathcal E_j(v)
		\leq\inner{\Lambda_j f,f}\leq\norm Z_{M^{-1}}^2.
	\end{equation}
	By~\eqref{eq:square} the difference between the two bounds is exactly $\norm{M\nabla v-Z}_{M^{-1}}^2$. The lower bound falls short of the measured energy by $\mathcal E_j(u_f^j-v)$. In particular,
	\begin{equation*}
		\mathcal E_j(u_f^j-v)\leq\norm{M\nabla v-Z}_{M^{-1}}^2\leq c^{-1}\norm{M\nabla v-Z}_{L^2(U_j)^d}^2.
	\end{equation*}

	\emph{Linearization.} For bounded, uniformly elliptic conductivities, the derivative formula below is also derived in~\cite{GH}. We give an energy argument that additionally yields a quadratic remainder estimate valid for both the insulating and conducting tests.

	Fix $j\in\{A,0,\infty\}$ and vary the conductivity on $U_j$, keeping the extreme part fixed in either test. For two conductivities $X,Y\geq\alpha I$ on $U_j$ with $\alpha>0$, denote the corresponding solutions in $V_j$ by $u_f^X,u_f^Y$ and the ND maps by $\Lambda(X),\Lambda(Y)$.

	For $H=Y-X$ apply~\eqref{eq:current-flux} to $Y$ with
	\begin{equation*}
		v=u_f^X\qquad\text{and}\qquad Z=X\nabla u_f^X.
	\end{equation*}
	The weak form for $X$ shows that $Z$ carries $f$. Subtracting the identity following~\eqref{eq:nd-var} for $X$ from that for $Y$ at $v=u_f^X$ gives, with $w=u_f^Y-u_f^X$,
	\begin{equation}\label{eq:energy-remainder}
		\inner{(\Lambda(Y)-\Lambda(X))f,f}
		=-\int_{U_j}(H\nabla u_f^X)\cdot\overline{\nabla u_f^X}\,\di x+\mathcal E_Y(w).
	\end{equation}
	The integral is linear in $H$. To bound the remaining term, observe that
	\begin{equation*}
		Y\nabla v-Z=H\nabla u_f^X
		\qquad\text{and}\qquad
		\alpha\norm{\nabla u_f^X}_{L^2(U_j)^d}^2\leq\inner{\Lambda(X)f,f}.
	\end{equation*}
	Using the bound following~\eqref{eq:current-flux} and the norm convention in Subsection~\ref{sub:notation}, we obtain
	\begin{equation}\label{eq:energy-rem-bound}
		0\leq\mathcal E_Y(w)
		\leq\alpha^{-1}\norm{H\nabla u_f^X}_{L^2(U_j)^d}^2
		\leq\alpha^{-2}\norm H_{L^\infty(U_j)}^2\inner{\Lambda(X)f,f}.
	\end{equation}
	In particular, the test operators depend continuously in operator norm on their finite matrices.

	For $A\in W_+$ and $H\in W$, polarization of the linear term in~\eqref{eq:energy-remainder} gives the candidate derivative
	\begin{equation}\label{eq:derivative}
		\inner{\DLambda(A;H)f,g}=-\int_\Omega(H\nabla u_f^A)\cdot\overline{\nabla u_g^A}\,\di x\qquad\text{for }f,g\in L^2_\diamond(\Gamma).
	\end{equation}
	For $X,Y\in W_+$ with $X,Y\geq\alpha I$, the self-adjoint operator $\Lambda(Y)-\Lambda(X)-\DLambda(X;Y-X)$ has quadratic form $\mathcal E_Y(w)\geq0$ by~\eqref{eq:energy-remainder}. Its norm is therefore the supremum of $\mathcal E_Y(w)$ over $\norm f=1$. Using $\Lambda(X)\leq\Lambda(\alpha I)$ in~\eqref{eq:energy-rem-bound} gives
	\begin{equation}\label{eq:remainder}
		\norm{\Lambda(Y)-\Lambda(X)-\DLambda(X;Y-X)}_{\mathscr L(L^2_\diamond(\Gamma))}
		\leq \tfrac12 C_{\mathrm{rem}}\norm{Y-X}_W^2,
	\end{equation}
	where $C_{\mathrm{rem}}=2\alpha^{-2}\norm{\Lambda(\alpha I)}_{\mathscr L(L^2_\diamond(\Gamma))}$. This proves Fr\'echet differentiability. By~\eqref{eq:energy-rem-bound} the solution gradients vary continuously, uniformly over unit currents, so~\eqref{eq:derivative} gives continuity of the derivative. In fact, the local ND map is analytic on $W_+$ by~\cite[Theorem~3.3]{GH}.

	\subsection{The information at one hyperplane}\label{sub:oneplane}

	At a flat interface with normal $\nu$, the limiting energies of oscillatory voltages determine $S_\nu(T)$, cf.~Subsection~\ref{sub:wave}. What does this tell us about $T$?

	For a unit vector $\tau\perp\nu$, \eqref{eq:tangential-energy-matrix} gives
	\begin{equation*}
		\tau^{\tpose}S_\nu(T)\tau
		=\det\begin{bmatrix}
			\nu^{\tpose}T\nu&\nu^{\tpose}T\tau\\
			\tau^{\tpose}T\nu&\tau^{\tpose}T\tau
		\end{bmatrix}.
	\end{equation*}
	This is the determinant of the restriction of $T$ to the plane spanned by $\nu$ and $\tau$. In dimension two it is simply $\det(T)$ for every direction. We also use $d\geq3$ to recover the Jacobian determinant of the change of variables from the conductivities, cf.~\eqref{eq:determinants}.

	In orthonormal coordinates $(z',t)\in\R^{d-1}\times\R$ with interface $t=0$, write the conductivity as $M\in\Sympp$. For a tangential frequency $\xi\in\R^{d-1}$ set
	\begin{equation}\label{eq:schur-block}
		M=\begin{bmatrix}M_{\parallel}&b\\b^{\tpose}&a\end{bmatrix},
		\qquad F(M)=aM_{\parallel}-bb^{\tpose}
		\qquad\text{and}\qquad s_M(\xi)=\sqrt{\xi^{\tpose}F(M)\xi}.
	\end{equation}
	Since $M$ is positive definite, $a=\ee_d^{\tpose}M\ee_d>0$ and the Schur complement $F(M)/a$ is positive definite. Hence $F(M)>0$. The function $s_M$ is the Fourier symbol of the half-space Dirichlet-to-Neumann map for the constant conductivity $M$, cf.~\cite{LU}.

	Let $O$ be an orthogonal matrix satisfying $O\ee_d=\nu$. Taking $M=O^{\tpose}TO$ in~\eqref{eq:schur-block}, we obtain from~\eqref{eq:tangential-energy-matrix}
	\begin{equation}\label{eq:frame}
		O^{\tpose}S_\nu(T)O=aM-(M\ee_d)(M\ee_d)^{\tpose}
		=\begin{bmatrix}F(M)&0\\0&0\end{bmatrix}.
	\end{equation}
	Thus $S_\nu(T)$ and $F(M)$ determine one another. The next lemma characterizes the remaining freedom, cf.~\cite[Eqs.~(28)--(31)]{Carstea}.
	\begin{lemma}[Change of variables fixing a hyperplane]\label{lem:oneplane}
		Let $M,N\in\Sympp$ and put $\nu=\ee_d$. The following are equivalent.
		\begin{enumerate}[\upshape(a)]
			\item The tangential energy matrices agree, i.e., $S_\nu(M)=S_\nu(N)$.
			\item $M$ is the pullback $R^*N$ defined in~\eqref{eq:pull} for some linear map $R\colon\R^d\to\R^d$ that fixes the hyperplane $t=0$ pointwise and maps the half-space $t>0$ bijectively onto itself.
		\end{enumerate}
		In this case $R$ is unique and is given by
		\begin{equation}\label{eq:R}
			R=I+\frac{(N-M)\nu\nu^{\tpose}}{\nu^{\tpose}M\nu}
			\qquad\text{with}\qquad \det(R)=\frac{\nu^{\tpose}N\nu}{\nu^{\tpose}M\nu}>0.
		\end{equation}
	\end{lemma}
	\begin{proof}
		A linear map fixing $\nu^\perp$ pointwise has the form
		\begin{equation*}
			R=I+w\nu^{\tpose},\qquad w\in\R^d,\qquad\text{with}\qquad
			\rho=\det(R)=1+\nu^{\tpose}w.
		\end{equation*}
		Thus $R^{\tpose}\nu=\rho\nu$, and $R$ preserves the upper half-space precisely when $\rho>0$. In that case, by~\eqref{eq:pull}, the condition $M=R^*N$ is equivalent to $RMR^{\tpose}=\rho N$. Applying both sides to $\nu$ and canceling $\rho$ gives
		\begin{equation*}
			N\nu=R(M\nu)=M\nu+aw\qquad\text{with}\qquad a=\nu^{\tpose}M\nu>0.
		\end{equation*}
		This determines $w$ uniquely and gives~\eqref{eq:R}, with the determinant obtained by taking normal components.

		Conversely, for any $M,N\in\Sympp$, the map in~\eqref{eq:R} preserves the upper half-space and sends $M\nu$ to $N\nu$. It fixes the columns of $S_\nu(M)$ since they lie in $\nu^\perp$. By symmetry and~\eqref{eq:tangential-energy-matrix},
		\begin{equation*}
			\begin{aligned}
				S_\nu(M)-S_\nu(N)
				&=RS_\nu(M)R^{\tpose}-S_\nu(N)\\
				&=aRMR^{\tpose}-(N\nu)(N\nu)^{\tpose}-S_\nu(N)\\
				&=a\bigl(RMR^{\tpose}-\rho N\bigr)\\
				&=aR\bigl(M-R^*N\bigr)R^{\tpose}.
			\end{aligned}
		\end{equation*}
		Since $a>0$ and $R$ is invertible, this difference vanishes precisely when $M=R^*N$.
	\end{proof}

	For $d\geq3$ we can also express this information in terms of the metric
	\begin{equation*}
		g_T=\det(T)^{1/(d-2)}T^{-1} \qquad\text{for } T\in\Sympp.
	\end{equation*}
	In the orthonormal frame of~\eqref{eq:frame}, the restriction of $g_T$ to $\nu^\perp$ has matrix $g_M|_{\ee_d^\perp}$. By~\eqref{eq:schur-block} the determinant and inverse block formulas give
	\begin{equation*}
		\det(M)=a\det\bigl(F(M)/a\bigr)=a^{2-d}\det\bigl(F(M)\bigr) \qquad\text{and}\qquad (M^{-1})|_{\ee_d^\perp}=aF(M)^{-1}.
	\end{equation*}
	Substitution in $g_M$ cancels the factor $a$ and gives the tangential metric identity of~\cite[Eq.~(34)]{Carstea},
	\begin{equation}\label{eq:metric}
		g_M|_{\ee_d^\perp}=\det\bigl(F(M)\bigr)^{1/(d-2)}F(M)^{-1}.
	\end{equation}
	Conversely, let $K=g_M|_{\ee_d^\perp}$. Taking determinants in~\eqref{eq:metric} and using that $K$ has size $d-1$ gives
	\begin{equation*}
			\det(K)=\det\bigl(F(M)\bigr)^{1/(d-2)}
		\qquad\text{and hence}\qquad F(M)=\det(K)K^{-1}.
	\end{equation*}
	Thus $S_\nu(T)$ and $g_T|_{\nu^\perp}$ determine one another. We use this equivalence for the jump condition in~\eqref{eq:jump} and for recovery from three tangent hyperplanes in Lemma~\ref{lem:three}.

	\Needspace{12\baselineskip}
	\subsection{Localized voltages on a flat interface}\label{sub:wave}

	We construct oscillating voltages for which the minimum energy tends to $s_M(\xi)$ in~\eqref{eq:schur-block} as the wavelength tends to zero. We prescribe the same voltages for all matrices $M$ we compare. Only the extensions into the cell depend on $M$.

	Write $z=(z',t)$. We construct the potential in a cylinder $\mathcal C$ extending to both sides of the interface. For the energy estimates we use the part $\mathcal C_\zeta$ above the plane $t=\zeta$, choosing $\zeta$ so that this part lies entirely within the cell. For an open ball $D'\subset\R^{d-1}$ and $\ell>0$, set
	\begin{equation*}
		\mathcal C=D'\times(-\ell,\ell)
		\qquad\text{and}\qquad
		\mathcal C_\zeta=D'\times(\zeta,\ell),\quad 0\leq\zeta<\ell.
	\end{equation*}
	For a tangential frequency $0\ne\xi\in\R^{d-1}$, a real cutoff $\chi\in C_c^\infty(D')$ and $\varepsilon>0$, prescribe on $t=0$
	\begin{equation*}
		g_\varepsilon(z')=\sqrt{\varepsilon}\,\chi(z')\exp(\I\xi\cdot z'/\varepsilon)
		\qquad\text{with}\qquad \int_{D'}\chi^2\,\di z'=1.
	\end{equation*}
	As $\varepsilon\to0^+$ the support stays fixed while the wavelength $2\pi\varepsilon/\abs\xi$ shrinks. We expect decay over a normal distance of order $\varepsilon$. The amplitude $\sqrt\varepsilon$ then gives a squared gradient of order $\varepsilon^{-1}$ in this layer and energy of order one.

	At a flat face in Subsection~\ref{sub:energies} the decay starts at $t=0$. In Section~\ref{sec:boundary} we choose a radius $r_\varepsilon$ so small that after rescaling about a point of differentiability the Lipschitz interface lies in $\abs t<\varepsilon^3$. We keep the voltage independent of $t$ across this strip and start the decay at $t=\varepsilon^3$. Since $\abs{\nabla g_\varepsilon}^2=O(\varepsilon^{-1})$, the strip contributes only $O(\varepsilon^2)$ to the energy, matching the error in~\eqref{eq:wave-bounds}.

	We treat both cases by letting the decay start at $t=\zeta$, where $0\leq\zeta\leq\varepsilon^3$. Choose a real $\psi\in C_c^\infty(-\ell,\ell)$ equal to one near zero and put $\varphi(z)=\chi(z')\psi(t)$. For $M\in\Sympp$ use the notation of~\eqref{eq:schur-block} and set
	\begin{equation*}
		s=s_M(\xi)\qquad\text{and}\qquad \lambda=\frac{s+\I b^{\tpose}\xi}{a}.
	\end{equation*}
	With $(t-\zeta)_+=\max\{t-\zeta,0\}$, define on $\mathcal C$
	\begin{equation}\label{eq:wave}
		W_\varepsilon(z)=\sqrt{\varepsilon}\exp\bigl((\I\xi\cdot z'-\lambda(t-\zeta)_+)/\varepsilon\bigr)
		\qquad\text{and}\qquad v_\varepsilon=\varphi W_\varepsilon.
	\end{equation}
	Since $\operatorname{Re}\lambda=s/a>0$, the modulus of $W_\varepsilon$ decays exponentially above $t=\zeta$ on the scale $a\varepsilon/s$. We write $\mathcal E_M(v;V)$ for the energy in Subsection~\ref{sub:flux} with domain of integration $V$.
	\Needspace*{14\baselineskip}
	\begin{lemma}[Minimum energy and flux of a localized voltage]\label{lem:wave}
		Let $M\in\Sympp$ and $\xi\in\R^{d-1}\setminus\{0\}$. For all sufficiently small $\varepsilon>0$ and $0\leq\zeta\leq\varepsilon^3$, the function $v_\varepsilon$ in~\eqref{eq:wave} belongs to $H^1_0(\mathcal C)$ and agrees with $g_\varepsilon$ throughout $\abs t\leq\zeta$. Its restriction to $\mathcal C_\zeta$ satisfies
		\begin{equation}\label{eq:wave-bounds}
			s_M(\xi)-C\varepsilon^2
			\leq\min_{\substack{v\in H^1(\mathcal C_\zeta)\\ v|_{t=\zeta}=g_\varepsilon}}\mathcal E_M(v;\mathcal C_\zeta)
			\leq\mathcal E_M(v_\varepsilon;\mathcal C_\zeta)
			\leq s_M(\xi)+C\varepsilon^2.
		\end{equation}
		No boundary values are prescribed on the sides or top of $\mathcal C_\zeta$.

		There is a constant matrix $K\in\C^{d\times d}$, depending only on $M$ and $\xi$, with $K^{\tpose}=-K$ such that $Z_\varepsilon=K\nabla v_\varepsilon$ is divergence-free on all of $\mathcal C$ and
		\begin{equation*}
			\norm K_{\mathscr L(\C^d)}\leq2\norm M_{\mathscr L(\R^d)}
			\qquad\text{and}\qquad
			\norm{M\nabla v_\varepsilon-Z_\varepsilon}_{L^2(\mathcal C_\zeta)^d}\leq C\varepsilon.
		\end{equation*}
		For a fixed cylinder and fixed cutoffs, the estimates are uniform for $0\leq\zeta\leq\varepsilon^3$, $\abs\xi=1$ and $\alpha I\leq M\leq\beta I$, where $0<\alpha<\beta$ are fixed.
	\end{lemma}
	\begin{proof}
		Since $W_\varepsilon$ is Lipschitz, $v_\varepsilon\in H^1_0(\mathcal C)$. For small $\varepsilon$ we have $\psi=1$ and $(t-\zeta)_+=0$ throughout $\abs t\leq\zeta$, giving the prescribed voltage.

		We compute the energy of this extension and use~\eqref{eq:flux} to bound the possible decrease under minimization.

		\emph{The normal exponent.} We chose $\lambda$ so that $W_\varepsilon$ is $M$-harmonic in $\mathcal C_\zeta$. Indeed, in this region
		\begin{equation*}
			p=\begin{bmatrix}\I\xi\\-\lambda\end{bmatrix},\qquad
			\nabla W_\varepsilon=\varepsilon^{-1}pW_\varepsilon
			\qquad\text{and}\qquad
			\dv(M\nabla W_\varepsilon)=\varepsilon^{-2}(p^{\tpose}Mp)W_\varepsilon.
		\end{equation*}
		The transpose here involves no conjugation. Completing the square using~\eqref{eq:schur-block} gives
		\begin{equation*}
			a\,p^{\tpose}Mp=(a\lambda-\I b^{\tpose}\xi)^2-\xi^{\tpose}F(M)\xi
			=(a\lambda-\I b^{\tpose}\xi)^2-s^2.
		\end{equation*}
		Of the two roots only $a\lambda-\I b^{\tpose}\xi=s$ gives decay. On the base with outward normal $-\ee_d$,
		\begin{equation*}
			-\ee_d^{\tpose}M\nabla W_\varepsilon
			=\frac{a\lambda-\I b^{\tpose}\xi}{\varepsilon}W_\varepsilon
			=\frac{s}{\varepsilon}W_\varepsilon.
		\end{equation*}

		\emph{Energy of the extension.} Multiply the equation for $W_\varepsilon$ by $\varphi^2\overline{W_\varepsilon}$ and integrate by parts. The cutoff vanishes near the sides and top. On the base we have $\varphi W_\varepsilon=g_\varepsilon$, so
		\begin{equation*}
			\operatorname{Re}\int_{\mathcal C_\zeta}(M\nabla W_\varepsilon)\cdot\overline{\nabla(\varphi^2 W_\varepsilon)}\,\di z
			=\frac{s}{\varepsilon}\int_{D'}\abs{g_\varepsilon}^2\,\di z'=s.
		\end{equation*}
		The normalization $\norm{g_\varepsilon}_{L^2(D')}^2=\varepsilon$ cancels the factor $\varepsilon^{-1}$. To compute the energy, expand
		\begin{equation*}
			\nabla v_\varepsilon=\varphi\nabla W_\varepsilon+W_\varepsilon\nabla\varphi
			\qquad\text{and}\qquad
			\nabla(\varphi^2 W_\varepsilon)=\varphi^2\nabla W_\varepsilon+2\varphi W_\varepsilon\nabla\varphi.
		\end{equation*}
		Since $M$ is symmetric and $\varphi$ real, the real part captures both mixed terms. Thus
		\begin{equation*}
			\mathcal E_M(v_\varepsilon;\mathcal C_\zeta)
			=s+\int_{\mathcal C_\zeta}\abs{W_\varepsilon}^2(M\nabla\varphi)\cdot\nabla\varphi\,\di z.
		\end{equation*}
		The last integral is $O(\varepsilon^2)$ since $\nabla\varphi$ is bounded and
		\begin{equation*}
			\norm{W_\varepsilon}_{L^2(\mathcal C_\zeta)}^2
			=\varepsilon\abs{D'}\int_\zeta^\ell\exp\bigl(-2s(t-\zeta)/(a\varepsilon)\bigr)\,\di t
			\leq\frac{a\abs{D'}}{2s}\varepsilon^2.
		\end{equation*}
		This proves the upper bound in~\eqref{eq:wave-bounds}.

		\Needspace{10\baselineskip}
		\emph{A divergence-free flux.} The cutoff generally destroys $M$-harmonicity. To apply~\eqref{eq:flux} we seek a divergence-free flux matching the leading term of $M\nabla v_\varepsilon$. In $\mathcal C_\zeta$ we have
		\begin{equation*}
			M\nabla v_\varepsilon=\frac{\varphi W_\varepsilon}{\varepsilon}Mp+W_\varepsilon M\nabla\varphi.
		\end{equation*}
		For $Z_\varepsilon=K\nabla v_\varepsilon$ it suffices to have $K^{\tpose}=-K$ and $Kp=Mp$. For any nonzero $p\in\C^d$ with $p^{\tpose}Mp=0$ take
		\begin{equation}\label{eq:skew}
			K=\frac{(Mp)\overline p^{\tpose}-\overline p(Mp)^{\tpose}}{\abs p^2}.
		\end{equation}
		Indeed, $K$ is skew-symmetric by construction. Multiplying by $p$ and estimating the two rank-one terms separately give
		\begin{equation*}
			Kp=\frac{(Mp)(\overline p^{\tpose}p)-\overline p(p^{\tpose}Mp)}{\abs p^2}=Mp
			\qquad\text{and}\qquad
			\norm K_{\mathscr L(\C^d)}\leq\frac{2\abs{Mp}}{\abs p}\leq2\norm M_{\mathscr L(\R^d)}.
		\end{equation*}
		Since distributional derivatives commute, we have
		\begin{equation*}
			\dv Z_\varepsilon=\sum_{i<j}K_{ij}(\partial_i\partial_j-\partial_j\partial_i)v_\varepsilon=0
			\qquad\text{in }\mathcal C.
		\end{equation*}
		In particular, there is no interface term at $t=\zeta$. In $\mathcal C_\zeta$ the identity $Kp=Mp$ gives
		\begin{equation*}
			M\nabla v_\varepsilon-Z_\varepsilon
			=\frac{\varphi W_\varepsilon}{\varepsilon}(M-K)p+W_\varepsilon(M-K)\nabla\varphi
			=W_\varepsilon(M-K)\nabla\varphi.
		\end{equation*}
		The $L^2(\mathcal C_\zeta)$ bound on $W_\varepsilon$ therefore gives the asserted flux estimate.

		\emph{Lower bound for all extensions.} Let $v$ be admissible in~\eqref{eq:wave-bounds}. Since $w=v-v_\varepsilon$ has zero trace on $t=\zeta$, we may extend it by zero to an $H^1(\mathcal C)$ function. The flux $Z_\varepsilon$ is divergence-free and compactly supported in $\mathcal C$, so
		\begin{equation*}
			\int_{\mathcal C_\zeta}Z_\varepsilon\cdot\overline{\nabla w}\,\di z
			=\int_{\mathcal C}Z_\varepsilon\cdot\overline{\nabla w}\,\di z=0.
		\end{equation*}
		Applying~\eqref{eq:flux} on $\mathcal C_\zeta$ gives
		\begin{equation*}
			\mathcal E_M(v;\mathcal C_\zeta)\geq\mathcal E_M(v_\varepsilon;\mathcal C_\zeta)
			-\lambda_{\min}(M)^{-1}\norm{M\nabla v_\varepsilon-Z_\varepsilon}_{L^2(\mathcal C_\zeta)^d}^2
			\geq s-C\varepsilon^2.
		\end{equation*}
		The minimum is attained since the Poincar\'e inequality gives coercivity on the space of functions with zero trace on the base.

		The estimates are independent of $\zeta$ in the stated range. For $\abs\xi=1$ and $\alpha I\leq M\leq\beta I$, compactness gives a uniform positive lower bound for $s/a$. Since also $\lambda_{\min}(M)\geq\alpha$ and $\norm M_{\mathscr L(\R^d)}\leq\beta$, all estimates are uniform as claimed.
	\end{proof}

	\clearpage
	\part{Uniqueness up to boundary-fixing changes of variables}\label{part:char}

	Throughout this part $\Gamma=\bdy$, with partitions as in Subsection~\ref{sub:simplicial}. For $A$ and $I$ on a fixed $\T$, agreement on the $d$ coordinate currents gives the interior potentials as a candidate change of variables. If the full ND maps agree, comparison at one flat face then proves the nonlinear part of Theorem~\ref{thm:identity}.

	For unrelated partitions, Section~\ref{sec:pair} constructs a global piecewise affine change of variables from finite rank of $\Lambda(A)-\Lambda(B)$. Section~\ref{sec:one} uses the resulting infinite rank for inequivalent conductivities to separate all classes with one current.
	\section{Piecewise affine maps from coordinate potentials}\label{sec:coord}

	Recall from~\eqref{eq:vertices} the nodal map $\Phi_w$ and its Jacobian matrix $J_P(w)=\DPhi_w|_P$ on each simplex $P\in\T$. The displacement $w$ is admissible if $\det(J_P(w))>0$ for every $P\in\T$.
	The following special case of the bijectivity criterion in~\cite[Theorem~1]{Lipman} admits a short proof by integration by parts.
	\begin{lemma}\label{lem:homeo}
		If $w$ is admissible, then $\Phi_w\colon\overline\Omega\to\overline\Omega$ is a bi-Lipschitz homeomorphism.
	\end{lemma}
	\begin{proof}
		Extend $\Phi_w$ by the identity outside $\Omega$. Let $v_0,\ldots,v_{d-1}$ be the vertices of a facet $F$ in a fixed order. For each simplex $P$ with facet $F$, let $v_P$ denote its opposite vertex. The sign of
		\begin{equation*}
			\det[v_1-v_0,\ldots,v_{d-1}-v_0,v_P-v_0]
		\end{equation*}
		determines on which side of the hyperplane containing $F$ the vertex $v_P$ lies. Applying $\Phi_w$ to the vertices multiplies each column by $J_P(w)$ and hence the determinant by $\det(J_P(w))>0$. At an interior facet the two determinants therefore retain their opposite signs. Since the first $d-1$ columns remain common to both matrices, the image simplices lie on opposite sides of $\Phi_w(F)$. At a boundary facet the vertices of $F$ are fixed, so the image simplex remains on the interior side.

		Consequently, when we apply the divergence theorem on each image simplex, the integrals on each pair of interior facets cancel. For any smooth compactly supported vector field $q$ on $\R^d$ this gives
		\begin{equation*}
			\sum_{P\in\T}\int_{\Phi_w(P)}\dv q\,\di y
			=\int_{\bdy}q\cdot\nu\,\di S=\int_\Omega\dv q\,\di y.
		\end{equation*}
		Thus $\sum_{P\in\T}\chi_{\Phi_w(P)}-\chi_\Omega$ has zero distributional gradient in $\R^d$. Such a distribution is constant, and compact support forces this constant to vanish. Hence
		\begin{equation}\label{eq:multiplicity}
			\sum_{P\in\T}\chi_{\Phi_w(P)}=\chi_\Omega\qquad\text{a.e.\ in }\R^d.
		\end{equation}
		The sum counts the image simplices containing each point. We may therefore define $\Psi$ almost everywhere by the affine inverse $\Psi_P$ on each $\Phi_w(P)$ and the identity outside $\Omega$.

		Integrating by parts for $\Psi-\Id$ on the image simplices, we again pair facets by the original adjacency. The facet integrals cancel since both inverse traces on $\Phi_w(F)$ equal $(\Phi_w|_F)^{-1}$, and boundary traces of $\Psi-\Id$ vanish. Thus the weak derivative is piecewise classical. Arguing likewise on the original partition gives
		\begin{equation*}
			\Psi-\Id\in W^{1,\infty}(\R^d)^d\qquad\text{and}\qquad \Phi_w-\Id\in W^{1,\infty}(\R^d)^d.
		\end{equation*}
		The Lipschitz representative of $\Psi$ agrees with $\Psi_P$ almost everywhere in $\Phi_w(P)$ and hence, by continuity, on its closure. Thus
		\begin{equation*}
			\Psi|_{\Phi_w(\overline P)}=(\Phi_w|_{\overline P})^{-1}\qquad\text{for every }P\in\T.
		\end{equation*}
		It follows that $\Psi\circ\Phi_w=\Id$ on $\overline\Omega$, proving injectivity. By~\eqref{eq:multiplicity}, the union of the open image simplices has closure $\overline\Omega$. Since the partition is finite, this closure is precisely $\Phi_w(\overline\Omega)$, proving surjectivity.
	\end{proof}

	For $p\in\R^d$ let $f_p=\nu\cdot p$ and let $\bar x$ denote the average of $x$ on $\bdy$. By the divergence theorem $f_p\in\Ld$ and $u_{f_p}^I=p\cdot(x-\bar x)$. For $K\in W(\T)$ with $I+K>0$, we have $u_{f_p}^{I+K}=u_{f_p}^I$ in $\Omega$ for all $p$ precisely when $K$ belongs to the space
	\begin{equation}\label{eq:Z}
		\Z(\T)=\Bigl\{\,K\in W(\T):
		\int_\Omega(Kp)\cdot\nabla q\,\di x=0
		\text{ for all }p\in\R^d\text{ and }q\in H^1(\Omega)\,\Bigr\}.
	\end{equation}
	Equivalently, $K$ has continuous normal flux $K\nu$ across all interior facets and $K\nu=0$ on all boundary facets. This follows by integration by parts and test functions supported near the relative interior of one facet at a time.
	\begin{proposition}\label{prop:coordinate}
		Let $A\in W_+(\T)$. The equalities $\Lambda(A)f_{\ee_j}=\Lambda(I)f_{\ee_j}$ for $j=1,\ldots,d$ hold if and only if
		\begin{equation}\label{eq:coord}
			A=\Phi_w^*(I+K),\qquad K\in\Z(\Phi_w(\T))
			\qquad\text{and}\qquad I+K>0
		\end{equation}
		for some admissible $w$. The representation is unique.
	\end{proposition}
	\begin{proof}
		Set $\Phi_j=u_{f_{\ee_j}}^A+\bar x_j$ for $j=1,\ldots,d$. By linearity and the assumed trace equalities,
		\begin{equation*}
			p\cdot\Phi=u_{f_p}^A+p\cdot\bar x\quad\text{for every }p\in\R^d
			\qquad\text{and}\qquad \Phi|_{\bdy}=\Id.
		\end{equation*}
		On a simplex with matrix $M$, suppose $\Phi_j$ has affine trace with tangential gradient $g$ and constant conormal derivative $h$ on a facet with normal $\nu$. An affine extension $\ell_j$ with gradient $g+c\nu$ matches both data if
		\begin{equation*}
			\nu^{\tpose}M(g+c\nu)=h
			\qquad\Rightarrow\qquad
			c=\frac{h-\nu^{\tpose}Mg}{\nu^{\tpose}M\nu}.
		\end{equation*}
		Then $\Phi_j-\ell_j$ is $M$-harmonic with zero Cauchy data on the relative interior of the facet, so Lemma~\ref{lem:ucp}\textup{(b)} gives $\Phi_j=\ell_j$ throughout the simplex.

		The boundary trace $x_j$ and conormal derivative $\nu\cdot\ee_j$ start this argument. Across each shared facet the trace agrees by $H^1$ regularity and the conormal derivative by the weak form with a common normal. Thus affine trace and constant flux pass to the next simplex. Every simplex is reached by a polygonal path in $\Omega$ crossing facets only in their relative interiors.

		The zero extension of $\Phi-\Id\in H^1_0(\Omega)^d$ has bounded weak gradient. Its Lipschitz representative shows that the affine formulas agree even on lower-dimensional faces. Thus $\Phi=\Phi_w$ for some~$w$.

		Let $P_+,P_-\in\T$ share a facet $F$ with unit normal $\nu$. With the notation of~\eqref{eq:vertices}, put
		\begin{equation*}
			J_\pm=\DPhi|_{P_\pm}=J_{P_\pm}(w)
			\qquad\text{and}\qquad A_\pm=A|_{P_\pm}.
		\end{equation*}
		Since the tangential derivatives and conormal derivatives of each $\Phi_j$ agree across $F$, for an orthonormal basis $t_1,\ldots,t_{d-1}$ of $\nu^\perp$ we have
		\begin{equation*}
			J_+t_j=J_-t_j\quad (1\leq j<d)
			\qquad\text{and}\qquad J_+A_+\nu=J_-A_-\nu.
		\end{equation*}
		The determinants formed from these common columns agree. After factoring out $\det(J_\pm)$, only the normal component of $A_\pm\nu$ contributes, so
		\begin{equation*}
			\begin{aligned}
				\det[J_\pm t_1,\ldots,J_\pm t_{d-1},J_\pm A_\pm\nu]
				&=\det(J_\pm)\det[t_1,\ldots,t_{d-1},A_\pm\nu]\\
				&=\det(J_\pm)(\nu^{\tpose}A_\pm\nu)\det[t_1,\ldots,t_{d-1},\nu].
			\end{aligned}
		\end{equation*}
		Canceling the common factor $\det[t_1,\ldots,t_{d-1},\nu]=\pm1$ gives
		\begin{equation}\label{eq:orientation}
			\det(J_+)\nu^{\tpose}A_+\nu=\det(J_-)\nu^{\tpose}A_-\nu.
		\end{equation}
		At a boundary facet the prescribed Cauchy data give
		\begin{equation*}
			J_+t_j=t_j\quad (1\leq j<d)
			\qquad\text{and}\qquad J_+A_+\nu=\nu.
		\end{equation*}
		Thus~\eqref{eq:orientation} also holds at boundary facets with $J_-=A_-=I$, giving $\det(J_+)=1/(\nu^{\tpose}A_+\nu)>0$. Since both quadratic forms in~\eqref{eq:orientation} are positive, positivity of the determinant propagates across shared facets to every simplex. Hence $w$ is admissible and Lemma~\ref{lem:homeo} shows that $\Phi_w$ is a bi-Lipschitz homeomorphism.

		We may therefore form the pushforward
		\begin{equation*}
			C=(\Phi_w)_*A\in W_+(\Phi_w(\T)).
		\end{equation*}
		By change of variables, its coordinate potentials satisfy
		\begin{equation*}
			u_{f_p}^C(y)=u_{f_p}^A(\Phi_w^{-1}(y))=p\cdot(y-\bar x)=u_{f_p}^I(y).
		\end{equation*}
		Subtracting the weak forms for $C$ and $I$ as in the characterization preceding~\eqref{eq:Z} gives $K=C-I\in\Z(\Phi_w(\T))$, proving~\eqref{eq:coord}.

		Conversely, under~\eqref{eq:coord} the same characterization gives the coordinate potentials of $I$ for $I+K$. Pulling back gives
		\begin{equation*}
			u_{f_p}^A=p\cdot(\Phi_w-\bar x).
		\end{equation*}
		Since $\Phi_w$ fixes the boundary pointwise, the required trace equalities follow.

		Taking $p=\ee_j$ determines $\Phi_w$ componentwise, hence $w$ by its nodal values and $K=(\Phi_w)_*A-I$.
	\end{proof}

	If $A=\Phi^*B$ as in Theorem~\ref{thm:two} with $B$ constant, then the potentials for the currents $\nu\cdot B\ee_j$ are the components of $\Phi-\bar x$. The same continuation argument shows that $\Phi$ is affine on each simplex of $\T_A$.

	\section{Determination at one flat face}\label{sec:face}

	\enlargethispage{\baselineskip}
	Suppose we have already constructed a change of variables $F$ satisfying $A=F^*B$ on one side of a face. In Section~\ref{sec:identity} we take $F$ to be the identity, and in Section~\ref{sec:pair} we assemble $F$ from the affine maps obtained at earlier crossings. Lemma~\ref{lem:source} transfers the rank bound from the boundary maps to solutions with sources on that side. Lemma~\ref{lem:local} then gives equality of the tangential energy matrices on the other side.

	Let $A$ and $B$ be as in Theorem~\ref{thm:two} and let $D$ be an open cube containing $\overline\Omega$. Extend both conductivities by $I$ in $D\setminus\overline\Omega$ and refine and extend their partitions to finite conforming triangulations of $D$. Both extensions satisfy the hypotheses of Lemma~\ref{lem:ucp}. The ND maps still refer to $\bdy$.

	\subsection{Data on an enclosing cube}\label{sub:cube-data}
	For $g\in H^{1/2}(\de D)$ let $U_g^A$ be the $A$-harmonic function in $D$ with trace $g$. Suppose that $\Lambda(A)-\Lambda(B)$ has rank $r<\infty$. We will show that there exists a closed subspace $\mathcal X_{A,B}$ of $H^{1/2}(\de D)$ of codimension at most $r$ such that
	\begin{equation}\label{eq:exterior}
		U_g^A=U_g^B\qquad\text{in }D\setminus\overline\Omega\qquad\text{for all }g\in \mathcal X_{A,B}.
	\end{equation}
	By~\eqref{eq:weak} and the trace theorem, the full ND maps extend to bounded maps
	\begin{equation*}
		\Lambda(A),\Lambda(B)\colon\bigl(H^{1/2}(\bdy)/\R\bigr)^*\to H^{1/2}(\bdy)/\R.
	\end{equation*}
	These invert the full Dirichlet-to-Neumann maps on the quotient. Let $E$ be the range of $\Lambda(A)-\Lambda(B)$ on $\Ld$. It is finite-dimensional, hence closed in $H^{1/2}(\bdy)/\R$. By density of $\Ld$ in the dual and continuity of the extended maps,
	\begin{equation*}
		\Ran(\Lambda(A)-\Lambda(B))=E\subset H^{1/2}(\bdy)/\R
		\qquad\text{with}\qquad \dim E\leq r.
	\end{equation*}

	Let $f_g$ be the outward conormal derivative of $U_g^A|_\Omega$ on $\bdy$. It annihilates constants and depends continuously on $g$ by the weak form and the trace theorem. We can therefore take
	\begin{equation*}
		\mathcal X_{A,B}=\{\,g\in H^{1/2}(\de D):(\Lambda(A)-\Lambda(B))f_g=0\,\}.
	\end{equation*}
	As the kernel of a bounded map into $E$, $\mathcal X_{A,B}$ is closed of codimension at most $r$. For $g\in \mathcal X_{A,B}$, replace $U_g^A$ in $\Omega$ by the $B$-harmonic potential for $f_g$, adjusting its constant to match the trace on $\bdy$. The conormal derivatives also match, so the resulting function solves the weak Dirichlet problem for $B$ in $D$ with trace $g$. Uniqueness gives~\eqref{eq:exterior} on every exterior component.

	\subsection{Comparison of minimum energies}\label{sub:energies}
	In the rest of this section and in Section~\ref{sec:pair}, $\langle\,\cdot\,,\,\cdot\,\rangle$ denotes duality.

	Let $U$ be an open half-cylinder below $t=0$ in local orthonormal coordinates $x=(z',t)$, with its flat top centered at the origin. Let $L$ be an orientation-preserving affine map with $\overline U,L(\overline U)\subset D$. We compare the solution for $A$ at $x$ with the solution for $B$ at $Lx$, expressing both in the coordinates of the first problem. We assume that $A$ and $L^*B$ agree in $U$ and are constant in some upper half-ball $B^+$ centered at the origin, i.e.,
	\begin{equation*}
		A=L^*B\quad\text{in }U,\qquad
		A=M\quad\text{and}\quad L^*B=N\quad\text{in }B^+.
	\end{equation*}
	For $v\in H^1(D)$ define
	\begin{equation*}
		C_1=A,\qquad R_1v=v|_U,\qquad C_2=B\qquad\text{and}\qquad R_2v=(v\circ L)|_U.
	\end{equation*}
	Even if $A=B$, the two constraints $R_jv=h$ may differ. They prescribe $h$ throughout $U$ and $h\circ L^{-1}$ throughout $L(U)$, respectively. For $h\in H^1(U)$ set
	\begin{equation*}
		E_j(h)=\min_{\substack{v\in\HH\\R_jv=h}}\int_D(C_j\nabla v)\cdot\nabla v\,\di x
		\qquad\text{for }j=1,2.
	\end{equation*}
	For a common source $s\in H^1(U)^*$ let $w_j\in\HH$ solve
	\begin{equation}\label{eq:source}
		\int_D(C_j\nabla w_j)\cdot\nabla q\,\di x=\langle s,R_jq\rangle
		\qquad\text{for all }q\in\HH.
	\end{equation}
	The maps $s\mapsto R_jw_j$ send sources to potentials on $U$ in the same coordinates. We will see that their inverses are the Riesz maps for the minimum energies $E_j$.
	\begin{lemma}\label{lem:local}
		If the map $s\mapsto R_1w_1-R_2w_2$ has finite rank, then $S_{\ee_d}(M)=S_{\ee_d}(N)$ in the local coordinates.
	\end{lemma}
	\begin{proof}
		Fix $j\in\{1,2\}$. By the Sobolev extension theorem and a cutoff in $D$, the restriction $R_j\colon\HH\to H^1(U)$ is a bounded surjection with a bounded right inverse.

		Projecting the values of this right inverse onto $(\Ker R_j)^\perp$ in the energy inner product gives the unique minimizing extension $v_h$, linear in $h\in H^1(U)$ and characterized by
		\begin{equation*}
			R_jv_h=h
			\qquad\text{and}\qquad
			\int_D(C_j\nabla v_h)\cdot\nabla q\,\di x=0
			\quad\text{for all }q\in\Ker R_j.
		\end{equation*}
		Boundedness of $R_j$ and its right inverse, uniform ellipticity and the Poincar\'e inequality give
		\begin{equation*}
			c\norm h_{H^1(U)}^2\leq E_j(h)\leq C\norm h_{H^1(U)}^2.
		\end{equation*}
		Thus $E_j$ is the squared norm associated with an equivalent inner product on $H^1(U)$. Its Riesz map $\mathscr P_j\colon H^1(U)\to H^1(U)^*$ is given by
		\begin{equation*}
			\langle\mathscr P_jh,k\rangle
			=\int_D(C_j\nabla v_h)\cdot\nabla v_k\,\di x.
		\end{equation*}
		Testing~\eqref{eq:source} on $\Ker R_j$ identifies $w_j$ as the minimizing extension of $R_jw_j$. Testing next with $v_k$ for arbitrary $k\in H^1(U)$ gives
		\begin{equation*}
			\langle\mathscr P_j R_jw_j,k\rangle
			=\int_D(C_j\nabla w_j)\cdot\nabla v_k\,\di x
			=\langle s,R_jv_k\rangle
			=\langle s,k\rangle.
		\end{equation*}
		Since $k$ is arbitrary, we obtain
		\begin{equation*}
			\mathscr P_j^{-1}s=R_jw_j.
		\end{equation*}
		Thus $G=\mathscr P_1^{-1}-\mathscr P_2^{-1}$ has finite rank by hypothesis. Since
		\begin{equation*}
			\mathscr P_1-\mathscr P_2=-\mathscr P_1G\mathscr P_2,
		\end{equation*}
		the difference $\mathscr P_1-\mathscr P_2$ also has finite rank. In particular, if $h_\varepsilon\rightharpoonup0$ in $H^1(U)$, then
		\begin{equation*}
			\norm{(\mathscr P_1-\mathscr P_2)h_\varepsilon}_{H^1(U)^*}\to0.
		\end{equation*}
		Since $h_\varepsilon$ is bounded in $H^1(U)$, it follows that
		\begin{equation}\label{eq:null}
			E_1(h_\varepsilon)-E_2(h_\varepsilon)
			=\langle(\mathscr P_1-\mathscr P_2)h_\varepsilon,h_\varepsilon\rangle\to0.
		\end{equation}
		For complex $h$, the minimum of $\mathcal E_{C_j}(v;D)$ under the same constraint is $E_j(h)=E_j(\operatorname{Re}h)+E_j(\operatorname{Im}h)$, since the two parts can be minimized independently. Applying~\eqref{eq:null} to each part gives the same limit for the energy difference.

		Take a cylinder $\mathcal C$ as in Subsection~\ref{sub:wave}, centered at the origin with lower half in $U$ and upper half $\mathcal C_0$ in $B^+$. Choose it so that $\overline{\mathcal C},L(\overline{\mathcal C})\subset D$. For the cutoff $\varphi$ in~\eqref{eq:wave} and $\xi\in\R^{d-1}\setminus\{0\}$, set
		\begin{equation*}
			h_\varepsilon=\sqrt\varepsilon\,\varphi(z',t)\exp\bigl((\I\xi\cdot z'+t)/\varepsilon\bigr)\qquad\text{in }U,
		\end{equation*}
		extending by zero off the cylinder. Direct integration gives
		\begin{equation*}
			\norm{h_\varepsilon}_{L^2(U)}=O(\varepsilon)
			\qquad\text{and}\qquad
			\norm{\nabla h_\varepsilon}_{L^2(U)^d}=O(1).
		\end{equation*}
		Hence $h_\varepsilon$ converges weakly to zero in $H^1(U)$.

		Since $A=L^*B$ in $U$, the prescribed potentials contribute the same energy by change of variables,
		\begin{equation*}
			I_\varepsilon=\mathcal E_A(h_\varepsilon;U)
			=\mathcal E_B(h_\varepsilon\circ L^{-1};L(U)).
		\end{equation*}
		The trace of $h_\varepsilon$ on the base of $\mathcal C_0$ is the voltage $g_\varepsilon$ from Subsection~\ref{sub:wave}. With $v_\varepsilon$ as in~\eqref{eq:wave} for $M$ and $\zeta=0$, we claim that
		\begin{equation*}
			\min_{\substack{v\in H^1(\mathcal C_0)\\v|_{t=0}=g_\varepsilon}}\mathcal E_M(v;\mathcal C_0)
			\leq E_1(h_\varepsilon)-I_\varepsilon
			\leq\mathcal E_M(v_\varepsilon;\mathcal C_0).
		\end{equation*}

		\emph{Lower bound.} Discard the energy outside $U\cup\mathcal C_0$. Every admissible extension has base trace $g_\varepsilon$ and the minimum imposes no side or top conditions.

		\emph{Upper bound.} Use
		\begin{equation*}
			\widetilde v_\varepsilon=
			\begin{cases}
				h_\varepsilon&\text{in }U,\\
				v_\varepsilon&\text{in }\mathcal C_0,\\
				0&\text{elsewhere in }D.
			\end{cases}
		\end{equation*}
		Matching traces at $t=0$ and the cutoff near $\de\mathcal C$ ensure $\widetilde v_\varepsilon\in\HH$ and give the upper bound. By~\eqref{eq:wave-bounds},
		\begin{equation*}
			E_1(h_\varepsilon)-I_\varepsilon=s_M(\xi)+O(\varepsilon^2).
		\end{equation*}

		For $E_2(h_\varepsilon)$, every admissible potential $v$ satisfies $v\circ L=h_\varepsilon$ in $U$. Since $L^*B=N$ in $\mathcal C_0$, a change of variables gives
		\begin{equation*}
			\mathcal E_B(v;L(\mathcal C_0))
			=\mathcal E_N(v\circ L;\mathcal C_0).
		\end{equation*}
		This gives the lower bound with $N$ in place of $M$. For the upper bound, construct $\widetilde v_\varepsilon$ as above using $N$ and take $\widetilde v_\varepsilon\circ L^{-1}$ in $L(\mathcal C)$, extended by zero elsewhere. Consequently,
		\begin{equation*}
			E_2(h_\varepsilon)-I_\varepsilon=s_N(\xi)+O(\varepsilon^2).
		\end{equation*}
		Subtracting the two estimates eliminates the common energy $I_\varepsilon$, giving
		\begin{equation*}
			E_1(h_\varepsilon)-E_2(h_\varepsilon)=s_M(\xi)-s_N(\xi)+O(\varepsilon^2).
		\end{equation*}
		By~\eqref{eq:null}, the left-hand side tends to zero. Hence $s_M(\xi)=s_N(\xi)$ for every nonzero $\xi\in\R^{d-1}$. Squaring gives $F(M)=F(N)$, so~\eqref{eq:frame} yields $S_{\ee_d}(M)=S_{\ee_d}(N)$.
	\end{proof}

	\subsection{Continuation of the source solutions}\label{sub:source}
	Choose a connected collar $\mathcal C_{\partial D}$ of $\de D$ in $D$ disjoint from $\overline\Omega$, $\overline U$ and $L(\overline U)$.
	\begin{lemma}\label{lem:source}
		Suppose that
		\begin{equation*}
			\rank(\Lambda(A)-\Lambda(B))=r<\infty.
		\end{equation*}
		Let $V$ be a connected open subset of $D$ containing $U$, and let $F\colon V\to F(V)$ be an orientation-preserving locally bi-Lipschitz homeomorphism with $F(V)$ open in $D$. Assume that
		\begin{equation*}
			A=F^*B\quad\text{in }V
			\qquad\text{and}\qquad
			F=L\quad\text{in }U,
		\end{equation*}
		and that $F=\Id$ on a nonempty open subset of $V\cap\mathcal C_{\partial D}$. Then the operator
		\begin{equation*}
			\mathscr R\colon H^1(U)^*\to H^1(U)
			\qquad\text{with}\qquad
			\mathscr R s=R_1w_1-R_2w_2,
		\end{equation*}
		where $w_1$ and $w_2$ solve~\eqref{eq:source}, has rank at most $r$.
	\end{lemma}
	\begin{proof}
		For $g\in \mathcal X_{A,B}$, the $A$-harmonic functions $U_g^A$ and $U_g^B\circ F$ agree where $F=\Id$ in the collar by~\eqref{eq:exterior}, hence throughout $V$ by Lemma~\ref{lem:ucp}(a). Since $F=L$ in $U$,
		\begin{equation*}
			R_1U_g^A=R_2U_g^B
			\qquad\text{for all }g\in \mathcal X_{A,B}.
		\end{equation*}

		\emph{The rank bound on $\de D$.} For $g\in H^{1/2}(\de D)$, choose any extension $v\in H^1(D)$ of $g$. The weak conormal derivative of $w_j$ is defined by
		\begin{equation*}
			\langle\nu\cdot C_j\nabla w_j,g\rangle_{\de D}
			=\int_D(C_j\nabla w_j)\cdot\nabla v\,\di x-\langle s,R_jv\rangle.
		\end{equation*}
		Differences of extensions lie in $\HH$, so~\eqref{eq:source} gives independence of the extension. For $v=U_g^{C_j}$ the integral vanishes by symmetry and harmonicity tested against $w_j$. Thus
		\begin{equation}\label{eq:reciprocity}
			\langle \nu\cdot C_j\nabla w_j,g\rangle_{\de D}=-\langle s,R_jU_g^{C_j}\rangle.
		\end{equation}
		Define the operator
		\begin{equation*}
			\mathscr N\colon H^1(U)^*\to H^{-1/2}(\de D)
			\qquad\text{with}\qquad
			\mathscr N s=\nu\cdot A\nabla w_1-\nu\cdot B\nabla w_2.
		\end{equation*}
		By~\eqref{eq:reciprocity} and the equality of the restricted potentials established above,
		\begin{equation*}
			\langle\mathscr N s,g\rangle_{\de D}
			=-\langle s,R_1U_g^A-R_2U_g^B\rangle=0
			\qquad\text{for all }g\in \mathcal X_{A,B}.
		\end{equation*}
		Thus $\Ran\mathscr N$ lies in the annihilator of $\mathcal X_{A,B}$. Since $\mathcal X_{A,B}$ has codimension at most $r$,
		\begin{equation*}
			\rank\mathscr N\leq r.
		\end{equation*}

		\emph{The rank bound in $U$.} It suffices to show that
		\begin{equation*}
			\Ker\mathscr N\subseteq\Ker\mathscr R.
		\end{equation*}
		Indeed, this would imply
		\begin{equation*}
			\rank\mathscr R=\operatorname{codim}\Ker\mathscr R
			\leq\operatorname{codim}\Ker\mathscr N
			=\rank\mathscr N\leq r.
		\end{equation*}
		For $s\in\Ker\mathscr N$, $w_1$ and $w_2$ have zero trace and equal conormal derivatives on $\de D$. Their difference is harmonic in the connected collar $\mathcal C_{\partial D}$. Apply Lemma~\ref{lem:ucp}(b) in a small half-ball centered in the relative interior of a facet of $D$ and then part~(a) to conclude that $w_1=w_2$ throughout the collar.

		To see why the sources cancel, take $q\in C_c^\infty(V)$ and $p=q\circ F^{-1}$ in $F(V)$. Both extend by zero to elements of $\HH$ since $p$ is locally Lipschitz with compact support. As $F=L$ in $U$,
		\begin{equation*}
			R_2p=(p\circ L)|_U=q|_U=R_1q.
		\end{equation*}
		Testing~\eqref{eq:source} with $q$ and $p$, respectively, and changing variables using $A=F^*B$ gives
		\begin{equation*}
			\int_V A\nabla(w_1-w_2\circ F)\cdot\nabla q\,\di x
			=\langle s,R_1q-R_2p\rangle=0.
		\end{equation*}
		Thus $w_1-w_2\circ F\in H^1_{\mathrm{loc}}(V)$ is $A$-harmonic even for sources acting on the traces on $\de U$.

		The difference vanishes where $F=\Id$ in the collar. By Lemma~\ref{lem:ucp}(a),
		\begin{equation*}
			w_1=w_2\circ F\qquad\text{in }V.
		\end{equation*}
		Restricting to $U$, where $F=L$, gives $\mathscr R s=0$ as required.
	\end{proof}

	\section{Conductivities with the data of the identity}\label{sec:identity}

	We use Section~\ref{sec:face} to show that equality of the full ND maps forces $K=0$ in~\eqref{eq:coord} and then ask when the $d$ coordinate currents alone suffice.

	\subsection{Parametrization by interior vertex displacements}\label{sub:identity-nonlinear}

	The linearized part of Theorem~\ref{thm:identity} is proved in Subsection~\ref{sub:identity-linearized}.

	\begin{proof}[Proof of Theorem~\ref{thm:identity}, nonlinear part]
		If $\Lambda(A)=\Lambda(I)$, Proposition~\ref{prop:coordinate} applied to the coordinate currents gives a unique admissible $w$ with
		\begin{equation*}
			A=\Phi_w^*C,\qquad C=I+K
			\qquad\text{with}\qquad
			K\in\Z(\Phi_w(\T)).
		\end{equation*}
		Since $\Phi_w$ fixes $\bdy$, change of variables gives
		\begin{equation*}
			\Lambda(C)=\Lambda(A)=\Lambda(I).
		\end{equation*}
		Extend $C$ by $I$ to the cube $D$ as in Section~\ref{sec:face}. By~\eqref{eq:Z}, $K\nu$ is continuous across interior facets and zero on $\bdy$, so $C\nu$ is continuous across all interior facets of the extended triangulation, even after refinement.

		Let $V$ be the component containing the outer collar after removing from $D$ the closed simplices with $C\ne I$. If any simplices were removed, follow a polygonal path from the collar to the interior of one of them, crossing facets transversely in their relative interiors. At the first exit from $V$ we enter a simplex with matrix $M\ne I$. For the unit normal $\nu$ pointing into this simplex, flux continuity gives
		\begin{equation*}
			M\nu=\nu.
		\end{equation*}
		At this crossing take a small half-cylinder $U\subset V$ as in Subsection~\ref{sub:energies}. Since $C=I$ in $V$ and $\Lambda(C)=\Lambda(I)$, Lemma~\ref{lem:source} with $A=C$, $B=I$, $F=L=\Id$ and $r=0$ gives equality of the source solutions in $U$ for every source. Lemma~\ref{lem:local} and~\eqref{eq:tangential-energy-matrix} with $M\nu=\nu$ now give
		\begin{equation*}
			M-\nu\nu^{\tpose}=S_\nu(M)=S_\nu(I)=I-\nu\nu^{\tpose},
		\end{equation*}
		contradicting $M\ne I$. Thus $K=0$ and $A=\Phi_w^*I$.

		Conversely, if $A=\Phi^*I$ for a boundary-fixing bi-Lipschitz map $\Phi$, then $\Lambda(A)=\Lambda(I)$ by change of variables. Since $u_{f_p}^A=p\cdot(\Phi-\bar x)$ for all $p$, Proposition~\ref{prop:coordinate} gives $\Phi=\Phi_w$ with $w$ unique.

		By~\eqref{eq:fibre}, the map $w\mapsto\Phi_w^*I$ is smooth on the open set of admissible tuples. To construct a smooth left inverse, we use the nodal functions $\lambda_j$ in~\eqref{eq:vertices} and the identity
		\begin{equation*}
			u_{f_{\ee_i}}^{\Phi_w^*I}-u_{f_{\ee_i}}^I
			=\ee_i\cdot(\Phi_w-\Id)=\sum_{j=1}^n\lambda_j\,\ee_i\cdot w_j.
		\end{equation*}
		For $A\in W_+(\T)$, project $u_{f_{\ee_i}}^A-u_{f_{\ee_i}}^I$ orthogonally in $L^2(\Omega)$ onto the span of $\lambda_1,\ldots,\lambda_n$ for each $i$. Inversion of the coercive variational operator gives smooth dependence on $A$, and the positive definite nodal Gram matrix yields unique coefficients defining
		\begin{equation*}
			\Xi\colon W_+(\T)\to(\R^d)^n\qquad\text{with}\qquad \Xi(\Phi_w^*I)=w.
		\end{equation*}
		For $n=0$ we take $\Xi(A)$ to be the empty tuple. Hence the image is an embedded manifold of dimension $dn$.
	\end{proof}

	\enlargethispage{\baselineskip}
	\subsection{When do the coordinate currents suffice?}\label{sub:coordinate-tests}

	\emph{The nonlinear and linearized criteria.} Suppose that $A\in W_+(\T)$ gives the same boundary voltages as $I$ for the $d$ coordinate currents. Does it follow that $\Lambda(A)=\Lambda(I)$?

	By Proposition~\ref{prop:coordinate}, $A$ admits the representation~\eqref{eq:coord}. By Theorem~\ref{thm:identity} and uniqueness of this representation, the full ND maps agree precisely when $K=0$. Thus the coordinate currents suffice for every $A\in W_+(\T)$ if and only if
	\begin{equation}\label{eq:allmeshes}
		\Z(\Phi_w(\T))=\{0\}\qquad\text{for every admissible }w.
	\end{equation}

	If~\eqref{eq:allmeshes} fails, choose an admissible $w$ and a nonzero $K\in\Z(\Phi_w(\T))$. For sufficiently small nonzero $t$,
	\begin{equation*}
		A=\Phi_w^*(I+tK)
	\end{equation*}
	matches the coordinate voltages of $I$. Equality of the full ND maps would give $A=\Phi_{\widetilde w}^*I$ by Theorem~\ref{thm:identity}, contradicting uniqueness of the representation in~\eqref{eq:coord}.

	By Proposition~\ref{prop:coord-linear}, the kernel for the $d$ coordinate currents at $I$ is the direct sum of the full linearized kernel in~\eqref{eq:kernel} and $\Z(\T)$. Thus the linearized criterion is simply $\Z(\T)=\{0\}$ on the original partition. The flux conditions following~\eqref{eq:Z} characterize $\Z(\T)$ by a homogeneous linear system with $d$ scalar equations per facet.

	\emph{A partition on which the coordinate currents suffice.} In Example~\ref{ex:gauge} fix any admissible displacement $w$ of $b$ and $K\in\Z(\Phi_w(\T))$. Let $c_i$ be the centroid of $P_i'=\Phi_w(P_i)$.

	Let $p\in\R^d$ and let $\ell$ be a real affine function. Taking $q=(p\cdot x)\ell$ in~\eqref{eq:Z} gives
	\begin{equation*}
		0=\int_\Omega\ell\,p^{\tpose}Kp\,\di x
		+\int_\Omega(p\cdot x)(Kp)\cdot\nabla\ell\,\di x.
	\end{equation*}
	Since $K$ is symmetric, the second integral vanishes by~\eqref{eq:Z} with $\nabla\ell$ and $q=(p\cdot x)^2/2$. Since the average of $\ell$ on $P_i'$ is $\ell(c_i)$, we obtain
	\begin{equation*}
		\sum_{i=1}^{d+1}\abs{P_i'}\ell(c_i)\,p^{\tpose}K_i p=0
		\qquad\text{with}\qquad K_i=K|_{P_i'}.
	\end{equation*}
	Recall from Example~\ref{ex:gauge} that $P_i$ and $P_i'$ share the base $F_i$, the facet of $\overline\Omega$ opposite the vertex $y_i$. The centroid $c_i$ is therefore the average of $b+w$ and all exterior vertices except $y_i$. Hence
	\begin{equation*}
		c_i-c_j=\frac{y_j-y_i}{d+1}.
	\end{equation*}
	Thus the centroids are affinely independent. Taking their barycentric coordinates in turn for $\ell$ gives $p^{\tpose}K_i p=0$ for all $i$ and $p$, proving~\eqref{eq:allmeshes} by symmetry.

	Without interior vertices the full ND map determines $I$ uniquely by Theorem~\ref{thm:identity}, but~\eqref{eq:allmeshes}, now simply $\Z(\T)=\{0\}$, can fail.
	\begin{example}[Failure of the coordinate currents without interior vertices]\label{ex:grid}
		Let $\Omega=(-2,2)^2\times(0,1)^{d-2}$. There is a conforming simplicial partition $\T$ with no interior vertices and a nonzero $K\in\Z(\T)$ such that for every $0<\tau<1$,
		\begin{equation*}
			\Lambda(I-\tau K)f_p=\Lambda(I)f_p\quad\text{for all }p\in\R^d
			\qquad\text{and}\qquad
			\Lambda(I-\tau K)\ne\Lambda(I).
		\end{equation*}
		Likewise, $\DLambda(I;K)f_p=0$ for every $p\in\R^d$, whereas $\DLambda(I;K)\ne0$.
	\end{example}
	\begin{proof}
		\emph{The planar construction.} In $[-2,2]^2$ join each corner to the two nearest vertices of the diamond with vertices $(\pm1,0)$ and $(0,\pm1)$. Its horizontal diagonal completes the partition into ten triangles shown in Figure~\ref{fig:diamond}.
		\begin{figure}[htbp]
			\centering
			\includegraphics[width=.86\linewidth]{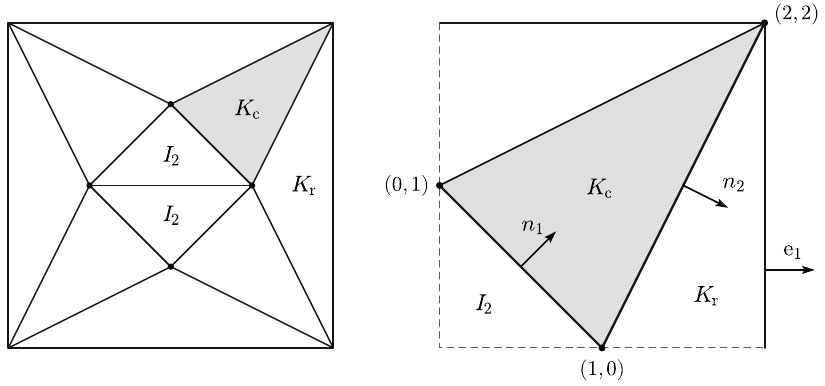}
			\caption{The planar partition in Example~\ref{ex:grid}. The enlargement shows the two interface normals and the outer normal in the upper right quadrant.}\label{fig:diamond}
		\end{figure}

		Set $K_0=I_2$ on the diamond, where $I_2$ denotes the $2\times2$ identity matrix. On the triangles labeled $K_{\mathrm r}$ and $K_{\mathrm c}$ in Figure~\ref{fig:diamond}, let $K_0$ take the respective values
		\begin{equation*}
			K_{\mathrm r}=\begin{bmatrix}0&0\\0&-1\end{bmatrix}
			\qquad\text{and}\qquad
			K_{\mathrm c}=\frac13\begin{bmatrix}1&2\\2&1\end{bmatrix}.
		\end{equation*}
		Extend $K_0$ by $K_0(Qx)=QK_0(x)Q^{\tpose}$, where $Q$ is a quarter turn about the origin.

		With $n_1=(1,1)^{\tpose}$ and $n_2=(2,-1)^{\tpose}$, the two flux conditions determining $K_{\mathrm c}$ are
		\begin{equation*}
			K_{\mathrm c}n_1=I_2n_1=n_1
			\qquad\text{and}\qquad
			K_{\mathrm c}n_2=K_{\mathrm r}n_2=\ee_2.
		\end{equation*}
		Reflection in $x_1=x_2$ gives flux continuity across the third edge of the shaded triangle. On the right edge of the square, $K_{\mathrm r}\ee_1=0$. Rotation gives the remaining flux conditions.

		\emph{A partition without interior vertices.} Take the product with $[0,1]^{d-2}$ one interval at a time, fixing a common vertex order at each step. For each simplex with ordered vertices $v_0,\ldots,v_k$, subdivide its product with $[0,1]$ into the simplices with vertex sets
		\begin{equation*}
			\{\,(v_0,0),\ldots,(v_i,0),(v_i,1),\ldots,(v_k,1)\,\}
			\qquad\text{for }i=0,\ldots,k.
		\end{equation*}
		The common order ensures conformity. Since $d\geq3$, every vertex of the resulting partition $\T$ has last coordinate zero or one and hence lies on $\bdy$.

		Set $K(x)=\operatorname{diag}(K_0(x_1,x_2),0_{d-2})$, where $0_{d-2}$ denotes the $(d-2)\times(d-2)$ zero matrix. The planar flux conditions carry over to the products, and the flux vanishes in the remaining coordinate directions. Since $K$ is constant on each product, subdivision preserves flux continuity. Thus $0\ne K\in\Z(\T)$.

		Since $K$ has spectrum in $[-1,1]$, $I-\tau K>0$ for $0<\tau<1$. Since $\nabla u_{f_p}^I=p$, by~\eqref{eq:Z} the coordinate potentials are unchanged, so their variations vanish at $\tau=0$. Since $\T$ has no interior vertices, Theorem~\ref{thm:identity} gives uniqueness at $I$ and injectivity of the linearization at $I$. As $K\ne0$, we conclude that $\Lambda(I-\tau K)\ne\Lambda(I)$ and $\DLambda(I;K)\ne0$.
	\end{proof}
	\enlargethispage{\baselineskip}
	By Theorem~\ref{thm:single}, one generic current distinguishes $I$ from every $I-\tau K$, whereas no $f_p$ does.

	\section{Characterization of conductivities with identical full data}\label{sec:pair}

	To obtain the single-current result in Theorem~\ref{thm:single}, we first show that the difference of any two distinct full ND maps has infinite rank. We therefore assume that $\Lambda(A)-\Lambda(B)$ has finite rank $r$, as in Theorem~\ref{thm:two}\textup{(a)}, and construct the boundary-fixing change of variables in Theorem~\ref{thm:two}\textup{(c)}.

	Recall from Subsection~\ref{sub:cube-data} that we extend both coefficients by $I$ to the enclosing cube $D$. By~\eqref{eq:exterior}, the solutions $U_g^A$ and $U_g^B$ agree in $D\setminus\overline\Omega$ for every $g$ in a subspace $\mathcal X_{A,B}$ of $H^{1/2}(\de D)$ of codimension at most $r$. If the ND maps agree from the outset, we may take $r=0$ and $\mathcal X_{A,B}=H^{1/2}(\de D)$.

	For a constant reference conductivity, the coordinate potentials in Section~\ref{sec:coord} gave a global change of variables. Here we start with the identity in $D\setminus\overline\Omega$ and continue it into $\Omega$ by local affine maps $L$ satisfying $U_g^A(x)=U_g^B(Lx)$ for every $g\in \mathcal X_{A,B}$. A new affine formula may be needed whenever $x$ crosses a facet of the triangulation for $A$ or $Lx$ crosses one for $B$. After proving consistency on overlaps, we establish continuation across facets in Subsection~\ref{sub:crossing}. Ruling out accumulation along almost every segment gives a global bi-Lipschitz map in Subsection~\ref{sub:global}. Subsection~\ref{sub:finite} reduces it to finitely many affine formulas.

	\subsection{Identification of points in open simplices}\label{sub:point-separation}
	Call the triangulations of $D$ for $A$ and $B$ the source and target triangulations, respectively. Let $S$ and $T$ be open source and target simplices, respectively, and let $L$ be an orientation-preserving affine map. The part of $S$ that $L$ maps into $T$ is the open convex set
	\begin{equation}\label{eq:chart}
		P=S\cap L^{-1}(T)\qquad\text{with}\qquad L(P)=L(S)\cap T.
	\end{equation}
	Both $P$ and $L(P)$ may be proper subsets of $S$ and $T$, respectively. We call the triple $(S,T,L)$ a \emph{match} if $P\ne\varnothing$ and
	\begin{equation}\label{eq:matching}
		A=L^*B\qquad\text{and}\qquad U_g^A=U_g^B\circ L\quad\text{in }P\text{ for every }g\in \mathcal X_{A,B}.
	\end{equation}
	We refer to such a match as $L$ on $P$. The same affine formula may occur in several matches.

	It suffices to verify~\eqref{eq:matching} on a nonempty open subset of $P$. Indeed, $A-L^*B$ is constant on $P$, and $U_g^A-U_g^B\circ L$ is analytic there for each $g\in \mathcal X_{A,B}$ since $P\subseteq S$ and $L(P)\subseteq T$. Both differences therefore vanish throughout $P$ by connectedness.

	In particular, whenever $S\cap T$ meets $D\setminus\overline\Omega$, the triple $(S,T,\Id)$ is a match since $A=B=I$ in the exterior and~\eqref{eq:exterior} holds there.

	In the Poisson embedding of Lassas, Liimatainen, and Salo~\cite{LLS}, points are identified with the functionals evaluating solutions there. By~\eqref{eq:matching}, the functionals
	\begin{equation*}
		g\mapsto U_g^A(x)\qquad\text{and}\qquad g\mapsto U_g^B(Lx)
	\end{equation*}
	agree on $\mathcal X_{A,B}$. For unrestricted Dirichlet data, the target point evaluations distinguish any two distinct points in open target simplices, as we show below. Restricting the data to $\mathcal X_{A,B}$ may destroy this point separation property. Nevertheless, \eqref{eq:matching} on any nonempty open subset of $P$ still determines the entire affine map $L$ uniquely.
	\begin{lemma}\label{lem:consistent}
		Distinct matches have disjoint open domains and disjoint open images.
	\end{lemma}
	\begin{proof}
		\emph{Independent prescription of point values.} For distinct points $y_1,\ldots,y_k$ in open target simplices, we claim that the map
		\begin{equation*}
			H^{1/2}(\de D)\to\R^k\qquad\text{given by}\qquad
			g\mapsto\bigl(U_g^B(y_1),\ldots,U_g^B(y_k)\bigr)
		\end{equation*}
		is surjective.

		To obtain an $L^2(D)$ source term below, we first express each point value as a local average. Let $T_i$ be the target simplex containing $y_i$ and put $M_i=B|_{T_i}$. Choose $r_i>0$ sufficiently small that the closed ellipsoids
		\begin{equation*}
			E_i=y_i+M_i^{1/2}\overline{B_{r_i}(0)}\subset T_i
		\end{equation*}
		are pairwise disjoint. Since $B=M_i$ in $T_i$, the function $z\mapsto U_g^B(y_i+M_i^{1/2}z)$ is harmonic in $B_{r_i}(0)$. The mean value property and a change of variables give
		\begin{equation*}
			\begin{aligned}
				U_g^B(y_i)&=\frac{1}{\abs{B_{r_i}(0)}}\int_{B_{r_i}(0)} U_g^B(y_i+M_i^{1/2}z)\,\di z\\
				&=\frac{1}{\abs{E_i}}\int_{E_i}U_g^B(y)\,\di y.
			\end{aligned}
		\end{equation*}
		Suppose that $\sum_i c_i U_g^B(y_i)=0$ for every $g\in H^{1/2}(\de D)$. Let $w\in\HH$ solve
		\begin{equation*}
			-\dv(B\nabla w)=\sum_{i=1}^k\frac{c_i}{\abs{E_i}}\chi_{E_i}\quad\text{in }D.
		\end{equation*}
		The calculation in~\eqref{eq:reciprocity} gives $\langle\nu\cdot B\nabla w,g\rangle_{\de D}=-\sum_i c_i U_g^B(y_i)=0$. Thus $w$ has zero Cauchy data on $\de D$. Since the closed ellipsoids are pairwise disjoint and compactly contained in $D$, their complement in $D$ is a connected Lipschitz domain. Lemma~\ref{lem:ucp}\textup{(b)} applied there gives
		\begin{equation*}
			w=0\qquad\text{in }D\setminus\bigcup_{i=1}^k E_i.
		\end{equation*}
		For each $i$, choose a smooth cutoff $\varphi_i$ compactly supported in $D$, equal to one near $E_i$ and zero near all other ellipsoids. Testing the equation for $w$ gives
		\begin{equation*}
			c_i=\int_D(B\nabla w)\cdot\nabla\varphi_i\,\di x=0,
		\end{equation*}
		since $\nabla\varphi_i$ is supported where $w$ vanishes. Thus the point evaluations are linearly independent, proving surjectivity.

		\emph{Restriction to $\mathcal X_{A,B}$.} Since $\operatorname{codim}\mathcal X_{A,B}\leq r$, at most $r$ linearly independent functionals on $H^{1/2}(\de D)$ can vanish on $\mathcal X_{A,B}$. We show that two matches differing at even one point of an open overlap would give $r+1$ such functionals.

		If two matches $L_1$ and $L_2$ differ somewhere on the overlap, continuity gives a ball $B_0$ in the overlap with
		\begin{equation*}
			L_1(B_0)\cap L_2(B_0)=\varnothing.
		\end{equation*}
		Choose $r+1$ distinct points $x_1,\ldots,x_{r+1}$ in $B_0$. Since both affine maps are injective and $L_1(B_0)$ and $L_2(B_0)$ are disjoint, the $2(r+1)$ points $L_jx_i$ are pairwise distinct. Consider the linear map
		\begin{equation*}
			\mathcal E\colon H^{1/2}(\de D)\to\R^{r+1}
			\qquad\text{with}\qquad
			\mathcal E g=\bigl(U_g^B(L_1x_i)-U_g^B(L_2x_i)\bigr)_{i=1}^{r+1}.
		\end{equation*}
		Applying the first part of the proof simultaneously to these $2(r+1)$ points, for any $a\in\R^{r+1}$ we can choose $g\in H^{1/2}(\de D)$ such that ${U_g^B(L_1x_i)=a_i}$ and ${U_g^B(L_2x_i)=0}$ for every $i$. Thus $\mathcal E g=a$, proving surjectivity. Yet~\eqref{eq:matching}~gives
		\begin{equation*}
			U_g^B(L_1x_i)=U_g^A(x_i)=U_g^B(L_2x_i)\qquad\text{for every }g\in \mathcal X_{A,B}.
		\end{equation*}
		Consequently, $\mathcal X_{A,B}\subseteq\Ker\mathcal E$, which contradicts
		\begin{equation*}
			\operatorname{codim}\mathcal X_{A,B}\leq r
			\qquad\text{and}\qquad
			\operatorname{codim}\Ker\mathcal E=r+1.
		\end{equation*}
		Thus $L_1=L_2$ on the overlap. If the overlap is nonempty, it contains a ball, so $L_1=L_2$ as affine maps. Moreover, any point $x$ in the overlap determines the common source simplex, and $L_1x=L_2x$ determines the common target simplex. Hence the two matches coincide.

		Interchanging $A$ and $B$ and applying the same argument to the inverse matches for the same $\mathcal X_{A,B}$ proves the assertion for the images.
	\end{proof}
	Each open match domain contains a point with rational coordinates, so there are at most countably many matches, as used in Subsection~\ref{sub:global}.

	Every point of $D\setminus\overline\Omega$ away from the facets of both triangulations belongs to the domain of an exterior identity match. Since such points are dense in the exterior, any match whose open domain meets the exterior must be the identity by Lemma~\ref{lem:consistent}. The same holds if its image meets the exterior, by considering its inverse.

	\subsection{Continuation across a facet}\label{sub:crossing}
	We wish to continue the identity from the exterior into $\Omega$, one facet at a time. To apply Lemma~\ref{lem:source} at each step, we must retain a connection to a nonempty open subset of the collar of $\de D$ where the change of variables is the identity.

	Almost every point of $\de D$ lies in the relative interior of a boundary facet of each triangulation. Fix such a point. A sufficiently small open half-ball in $D$ centered at this point lies outside $\overline\Omega$ and is contained in a single simplex of each triangulation. We take the identity match on the intersection of these two simplices as our \emph{initial match}.

	Let $L_-$ and $L_+$ be distinct matches on $P_-$ and $P_+$, respectively. Consider a ball in $D$ centered at $x_0$ and a plane through $x_0$ dividing it into two open half-balls $B^-$ and $B^+$ with separating disk $F_0$. We say that we can \emph{cross} from $L_-$ to $L_+$ at $x_0$ if the ball and plane can be chosen so that
	\begin{equation*}
		B^-\subset P_-,\qquad B^+\subset P_+\qquad\text{and}\qquad L_-|_{F_0}=L_+|_{F_0}.
	\end{equation*}
	In particular, $F_0\subset\de P_-\cap\de P_+$, although the corresponding facets need not coincide in their entirety. A match is \emph{reachable} if a finite sequence of crossings, possibly empty, leads to it from the initial match.

	At a crossing, we join $L_-$ on $B^-$ and $L_+$ on $B^+$ by their common values on $F_0$. We show that the resulting continuous map is bi-Lipschitz.

	Choose orthonormal coordinates $(z',t)$ centered at $x_0$ with $B^+$ above $t=0$. Composing the joined map with $L_-^{-1}$ reduces the two affine formulas to the identity on $B^-$ and $R=L_-^{-1}\circ L_+$ on $B^+$. Since $R$ fixes $F_0$ pointwise, it fixes the entire plane $t=0$. In particular, $R(0)=0$, so $R$ is linear. Writing $R(0,1)=(b,\rho)$, we have
	\begin{equation*}
		R(z',t)=R(z',0)+tR(0,1)=(z'+tb,\rho t)
		\qquad\text{with}\qquad
		\rho=\det R=\frac{\det(\D L_+)}{\det(\D L_-)}>0.
	\end{equation*}
	In particular, $R$ preserves both half-spaces. Extending the identity and $R$ to their respective half-spaces gives a map whose inverse is the identity on the lower half-space and $R^{-1}$ on the upper half-space. Both maps are Lipschitz across the separating plane, as is seen by splitting a segment joining points on opposite sides at its intersection with the plane.

	Since the original joined map extends to a bi-Lipschitz homeomorphism of $\R^d$, the image of the crossing ball is open. Both half-balls map into $D$, so the entire image lies in $\overline D$ by continuity and hence in $D$ by openness.

	The images $L_-(B^-)$ and $L_+(B^+)$ lie on opposite sides of the plane containing $L_-(F_0)=L_+(F_0)$. Thus a sufficiently small ball centered at $L_-x_0=L_+x_0$ has one open half-ball in each of these images. Since $L_-^{-1}$ and $L_+^{-1}$ agree on the separating disk, this gives a crossing for the inverse matches.

	\emph{Choice of the crossing point.} We now show how to continue a reachable match $L$ on $P=S\cap L^{-1}(T)$ across a facet $G$ of $P$. Let $x_0$ belong to the relative interior of $G$ and assume that $x_0,Lx_0\in D$.

	Since $x_0$ lies in the relative interior of $G$, the plane of $G$ divides a sufficiently small ball centered at $x_0$ into two open half-balls, one contained in $P$ and the other disjoint from $P$. Call the former the lower half-ball.

	Both $S$ and $L^{-1}(T)$ must therefore contain the entire lower half-ball. Any facet plane of either simplex through $x_0$ distinct from the plane of $G$ would cut through this half-ball, which is impossible.

	Consequently, after shrinking the ball if necessary, each simplex occupies either the entire ball or precisely the lower half-ball. Since their intersection occupies only the lower half-ball, they cannot both occupy the entire ball. This leaves three cases.
	\begin{equation*}
		\begin{array}{lcl@{\qquad}l}
			x_0\in\partial S&\text{and}&Lx_0\in T&\text{Only the source simplex changes.}\\[2pt]
			x_0\in S&\text{and}&Lx_0\in\partial T&\text{Only the target simplex changes.}\\[2pt]
			x_0\in\partial S&\text{and}&Lx_0\in\partial T&\text{Both simplices change.}
		\end{array}
	\end{equation*}
	Choose orthonormal source coordinates with $x_0$ at the origin and $P$ locally below $t=0$. For the moment extend the \emph{incoming} affine formula $L$ across this plane. Applying $L^{-1}$ to the target triangulation allows us to consider both triangulations in the source coordinates.

	In either triangulation, we retain the simplex if it occupies the entire ball. If it occupies only the lower half-ball, we pass to its unique neighbor across the facet in $t=0$. Such a neighbor exists since $x_0,Lx_0\in D$.

\begin{figure}[htbp]
		\centering
		\includegraphics[width=.94\linewidth]{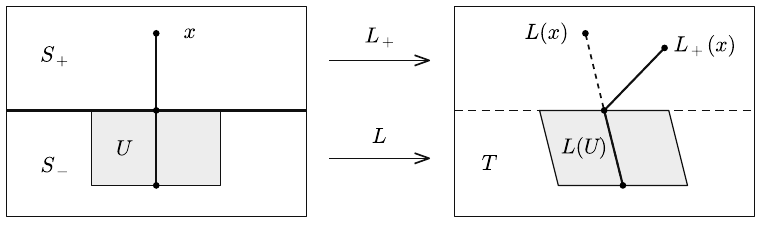}
		\caption{A section through two source simplices $S_-$ and $S_+$ and one target simplex $T$. The shaded regions are the half-cylinder $U\subset S_-$ and its image $L(U)\subset T$. The horizontal dashed line is the image of the indicated part of the facet and lies inside $T$. Extending the incoming formula gives the dashed segment to $L(x)$. The outgoing map $L_+=L\circ R$ agrees with $L$ on the facet and takes $x$ to $L_+(x)$.}\label{fig:crossing}
	\end{figure}

	After shrinking the ball if necessary, the two resulting simplices $S_+$ and $L^{-1}(T_+)$ both contain the upper half-ball $B^+$. Thus
	\begin{equation*}
		B^+\subset S_+\qquad\text{and}\qquad L(B^+)\subset T_+.
	\end{equation*}
	Figure~\ref{fig:crossing} illustrates the first case, with $S_-=S$ and $T_+=T$. Since $Lx_0\in T$, the pullback $L^*B$ is constant in a neighborhood of $x_0$. If $A$ jumps across the facet, any outgoing affine formula $L_+$ satisfying $A=L_+^*B$ must therefore differ from $L$.

	As in Subsection~\ref{sub:energies}, choose a half-cylinder $U\subset P$ with its flat top centered at the crossing point. Take $U$ small enough that $\overline U,L(\overline U)\subset D$. On the outgoing side the matrices
	\begin{equation*}
		M=A|_{B^+}\qquad\text{and}\qquad N=(L^*B)|_{B^+}
	\end{equation*}
	are constant. We seek an outgoing affine formula $L_+=L\circ R$, where $R$ is linear, fixes the plane $t=0$ pointwise and preserves the upper half-space. Then $L_+$ agrees with $L$ on the crossing plane, and the condition $L_+^*B=A$ in a sufficiently small upper half-ball amounts to $R^*N=M$. By Lemma~\ref{lem:oneplane}, such an $R$ exists precisely when
	\begin{equation}\label{eq:matchsymbol}
		S_{\ee_d}(M)=S_{\ee_d}(N).
	\end{equation}
	We therefore first establish~\eqref{eq:matchsymbol}.

	\emph{Comparison of the source solutions.} By Lemma~\ref{lem:local}, it suffices to show that the operator $\mathscr R$ in Lemma~\ref{lem:source} has finite rank. To obtain this rank bound, we construct a change of variables $F$ on a connected open set $V$ containing $U$, with $A=F^*B$ in $V$. Lemma~\ref{lem:source} requires that $F=L$ in $U$ and that $F$ coincide with the identity on a nonempty open subset of $V\cap\mathcal C_{\partial D}$.

	Since $L$ is reachable, there is a finite sequence of matches $L_0,\ldots,L_k$ on $P_0,\ldots,P_k$, respectively, with $L_0=\Id$ the initial match and $L_k=L$ on $P_k=P$. Let $B_j$ be a crossing ball between $P_{j-1}$ and $P_j$. These two open match domains are disjoint by Lemma~\ref{lem:consistent}. Since they already contain the respective open half-balls of $B_j$, adjoining $B_j$ fills in the separating disk and connects the two domains. Set
	\begin{equation*}
		V=\bigcup_{j=0}^k P_j\;\cup\;\bigcup_{j=1}^k B_j.
	\end{equation*}
	Since each $P_j$ is convex, $V$ is open and connected, with $U\subset P_k\subseteq V$.

	Set $F=L_j$ on each $P_j$ and join the affine maps on each crossing ball as above. The crossing balls may overlap. However, every point of $V$ outside the separating disks belongs to a unique match domain by Lemma~\ref{lem:consistent}. Thus the local maps agree on a dense subset of each overlap and hence throughout the overlap by continuity.

	By Lemma~\ref{lem:consistent}, distinct matches also have disjoint open images. The same argument, with the separating disks replaced by their images, therefore shows that the local inverses agree on overlaps. In particular, if $F(x)=F(y)$, applying the local inverses at this common image gives $x=y$.

	Since each local map has open image, $F(V)$ is open in $D$. Thus $F\colon V\to F(V)$ is an orientation-preserving locally bi-Lipschitz homeomorphism.

	By~\eqref{eq:matching}, $A=F^*B$ on each $P_j$ and hence almost everywhere in $V$, since the separating disks have measure zero. Moreover,
	\begin{equation*}
		F=L\quad\text{in }U\subseteq P_k
		\qquad\text{and}\qquad
		F=\Id\quad\text{in }P_0.
	\end{equation*}
	By construction, $P_0$ contains a half-ball centered at a point of $\de D$, so $P_0\cap\mathcal C_{\partial D}$ is nonempty and open. Lemma~\ref{lem:source} therefore gives, for the solutions of~\eqref{eq:source} with common source $s\in H^1(U)^*$,
	\begin{equation*}
		\rank\mathscr R\leq r
		\qquad\text{with}\qquad
		\mathscr R s=w_1|_U-(w_2\circ L)|_U.
	\end{equation*}
	Since $A=L^*B$ in $U$, while $A=M$ and $L^*B=N$ in $B^+$, Lemma~\ref{lem:local} now yields~\eqref{eq:matchsymbol}.

	On the outgoing side, we have used the affine extension of $L$ only to express the target conductivity in source coordinates. Thus~\eqref{eq:matchsymbol} is obtained without assuming the existence of an outgoing match. Each crossing uses the original rank bound $r$ and the same voltage space $\mathcal X_{A,B}$, although the subspace of sources $\Ker\mathscr N$ in Lemma~\ref{lem:source} may vary.

	\emph{Continuation of the match.} We now correct the incoming affine formula $L$ on the outgoing side. By~\eqref{eq:matchsymbol} and Lemma~\ref{lem:oneplane} there is a unique linear map $R$ fixing the plane $t=0$ pointwise, preserving its sides and satisfying $R^*N=M$. It is given by~\eqref{eq:R}.

	Although $R$ preserves the upper half-space, it need not map $B^+$ into itself. Since $R$ is continuous and fixes the origin, we can choose a smaller concentric ball whose image under $R$ lies in the original ball. Its lower half-ball remains in $P$, while its upper half-ball $\widetilde B^+$ satisfies
	\begin{equation*}
		R(\widetilde B^+)\subset B^+.
	\end{equation*}
	Consequently, the corrected affine map $L_+=L\circ R$ satisfies
	\begin{equation*}
		L_+(\widetilde B^+)\subset L(B^+)\subset T_+
		\qquad\text{and}\qquad
		L_+^*B=R^*(L^*B)=R^*N=M=A\quad\text{in }\widetilde B^+.
	\end{equation*}
	Since $R$ fixes the plane pointwise, $L_+=L$ there. Joining $L$ and $L_+$ as above gives a bi-Lipschitz map $\widetilde L$ on the smaller crossing ball. By~\eqref{eq:matching} on the lower half-ball and the preceding calculation on the upper half-ball, $A=\widetilde L^*B$ almost everywhere in the ball.

	For $g\in \mathcal X_{A,B}$, a change of variables in the weak formulation shows that $U_g^B\circ\widetilde L$ is weakly $A$-harmonic throughout the ball. Since it agrees with $U_g^A$ on the lower half-ball by~\eqref{eq:matching}, Lemma~\ref{lem:ucp}\textup{(a)} gives equality throughout the ball.

	Returning to the original coordinates, put
	\begin{equation*}
		P_+=S_+\cap L_+^{-1}(T_+).
	\end{equation*}
	Since $\widetilde B^+\subset S_+$ and $L_+(\widetilde B^+)\subset T_+$, we have $\widetilde B^+\subset P_+$. Both identities in~\eqref{eq:matching} hold on this nonempty open subset and hence throughout $P_+$ by Subsection~\ref{sub:point-separation}.

	Thus $(S_+,T_+,L_+)$ is a match distinct from the incoming one, since at least one simplex has changed. The smaller ball gives a crossing from $L$ to $L_+$ at $x_0$, so $L_+$ is reachable.

	When we interchange $A$ and $B$ while retaining the same $\mathcal X_{A,B}$, each match $(S,T,L)$ on $P$ gives an inverse match $(T,S,L^{-1})$ on $L(P)=T\cap L(S)$. As shown above, a crossing from $L_-$ to $L_+$ at $x_0$ gives a crossing from $L_-^{-1}$ to $L_+^{-1}$ at $L_-x_0=L_+x_0$.

	Consequently, a sequence of crossings through $L_0,\ldots,L_k$ gives a sequence of crossings through $L_0^{-1},\ldots,L_k^{-1}$. Taking the inverse of the initial match as the initial match for the reversed comparison, we conclude that $L$ is reachable if and only if $L^{-1}$ is reachable in the reversed comparison.

	\subsection{A global bi-Lipschitz map}\label{sub:global}
	Let $P_*$ and $T_*$ be the unions of the domains and images of reachable matches, respectively. By Lemma~\ref{lem:consistent}, setting $\Phi=L$ on each reachable match domain $P$ defines a bijection $\Phi\colon P_*\to T_*$.

	Fix $x\in P_*$ and consider the segment from $x$ to a point $z\in D$. We show that for almost every such $z$, we can continue the match at $x$ along this segment to $z$ with only finitely many crossings. This will give $z\in P_*$ and hence full measure of $P_*$ in $D$. Uniform bounds on the derivatives of the affine maps will then yield a Lipschitz estimate by summing along the segment. Applying the same argument to the inverse matches will give the corresponding conclusions for $T_*$ and $\Phi^{-1}$.

	\emph{Uniform bounds on the derivatives.} On a match with $J=\D L$ we have
	\begin{equation}\label{eq:determinants}
		\det(A)=\det(J)^{d-2}\det(B\circ L)
		\qquad\text{and}\qquad
		JAJ^{\tpose}=\det(J)(B\circ L).
	\end{equation}
	At this stage we only know that there are at most countably many reachable matches. However, the two triangulations are finite, so only finitely many pairs of simplices $(S,T)$ occur. Since $d\geq3$, the first identity in~\eqref{eq:determinants} determines $\det(J)$ uniquely from $A|_S$ and $B|_T$. Thus $\det(J)$ takes only finitely many positive values and is uniformly bounded above and away from zero.

	Choose $0<\alpha<\beta$ such that $\alpha I\leq A\leq\beta I$ and $\alpha I\leq B\leq\beta I$ in $D$. The second identity in~\eqref{eq:determinants} gives
	\begin{equation*}
		\frac{\alpha}{\beta}\det(J)I\leq JJ^{\tpose}\leq\frac{\beta}{\alpha}\det(J)I.
	\end{equation*}
	Consequently, there is a constant $C$ independent of the match such that
	\begin{equation}\label{eq:match-bounds}
		\norm{J}_{\mathscr L(\R^d)}\leq C
		\qquad\text{and}\qquad
		\norm{J^{-1}}_{\mathscr L(\R^d)}\leq C.
	\end{equation}
	In dimension two the first identity in~\eqref{eq:determinants} gives no control of $\det(J)$.

	\emph{Continuation along a segment.} To apply Subsection~\ref{sub:crossing} at each crossing, we must ensure that the segment exits each match domain $P$ through the relative interior of a facet. Every other boundary point of $P$ belongs to at least two distinct facets of $P$.

	Recall that $P=S\cap L^{-1}(T)$, so each facet of $P$ lies in a facet plane of either $S$ or $L^{-1}(T)$. Let $\mathcal H$ be the collection of all facet planes of $S$ and $L^{-1}(T)$ over all reachable matches. By Subsection~\ref{sub:point-separation} this collection is at most countable. It therefore suffices to avoid intersections of distinct planes in $\mathcal H$.

	Fix $c\in D$. We wish to exclude endpoints $z$ for which the segment from $c$ to $z$ meets the intersection of two distinct planes $H,H'\in\mathcal H$ at a point other than $c$.

	Since $H\cap H'$ has dimension $d-2$ whenever nonempty, we can choose a hyperplane containing both $c$ and $H\cap H'$. If the segment meets $H\cap H'$ at a point $x\ne c$, this hyperplane contains the entire line through $c$ and $x$, and hence also $z$.

	Let $N_c$ be the union of all planes in $\mathcal H$ and the additional hyperplanes constructed for each intersecting pair. By countability, $N_c$ has measure zero. For $z\in D\setminus N_c$, the segment therefore avoids all pairwise intersections away from $c$. Moreover, every intersection with a plane in $\mathcal H$ is transverse, since otherwise the entire segment would lie in that plane, contradicting $z\notin N_c$.

	At each crossing away from $c$, the segment therefore meets exactly one plane in $\mathcal H$. This plane may, however, contain both a facet of $S$ and a facet of $L^{-1}(T)$ through the crossing point. In this case both simplices change simultaneously, as in the third case of Subsection~\ref{sub:crossing}.

	We impose no restriction on $c$, which may itself lie on several planes in $\mathcal H$. This will be important in Subsection~\ref{sub:finite}, where we follow the segment in the opposite direction, from $z$ toward $c$. We can thus approach even a vertex through successive crossings in relative facet interiors, since no crossing at $c$ is required.

	Now fix $x\in P_*$ and $z\in D\setminus N_x$. Consider the segment
	\begin{equation*}
		\gamma(t)=x+t(z-x)\qquad\text{for }0\leq t\leq1.
	\end{equation*}
	Start with the unique reachable match whose domain contains $x$. Whenever the segment is in a match domain $P$, there are two possibilities. If $z\in P$, the remaining segment lies in $P$ by convexity. Otherwise, since $z\notin N_x$ excludes $z\in\de P$, the segment exits $P$ before reaching $z$.

	The exit point $x_0$ lies in $D$ by convexity of $D$ and in the relative interior of a facet of $P$ by the choice of $z$.

	To apply Subsection~\ref{sub:crossing}, we must also verify that $Lx_0\in D$. If $L(P)$ meets $D\setminus\overline\Omega$, then $L=\Id$ by Subsection~\ref{sub:point-separation}, so $Lx_0=x_0\in D$. Otherwise $L(P)\subseteq\overline\Omega$, and continuity gives $Lx_0\in\overline\Omega\subset D$.

	We can therefore continue the match at each exit. It remains to rule out infinitely many crossings.

	\emph{Nonaccumulation of crossings.} Since the source segment is straight, it crosses each of the finitely many source facet planes at most once. Within each match domain, the corresponding affine map sends the portion of the source segment to a straight segment in the target. Consecutive image segments share an endpoint since the affine formulas agree at the crossing point, but their directions may differ. The resulting polygonal path could therefore encounter the same target facet repeatedly.

	Suppose that the continuation produces infinitely many crossings. We will derive a contradiction by showing that $z\in N_x$. Let $t_i$ be the parameter of the $i$'th crossing along $\gamma$. Since
	\begin{equation*}
		0<t_1<t_2<\cdots<1,
	\end{equation*}
	the sequence converges to some $t_*\leq1$. Writing
	\begin{equation*}
		x_i=\gamma(t_i)\qquad\text{and}\qquad x_*=\gamma(t_*),
	\end{equation*}
	we have $x_i\to x_*$, allowing also for accumulation at the endpoint $x_*=z$.

	Since there are only finitely many source facet planes, the source simplex is eventually fixed and all subsequent crossings occur through target facets.

	At the $i$'th crossing point $x_i$, let $L_{i-1}$ and $L_i$ denote the incoming and outgoing affine formulas, respectively. Since they agree on the separating disk, the image of the crossing point is well defined by
	\begin{equation*}
		y_i=L_{i-1}(x_i)=L_i(x_i).
	\end{equation*}
	Thus $L_i$ maps the segment from $x_i$ to $x_{i+1}$ onto the segment from $y_i$ to $y_{i+1}$. For $j>i$, the uniform derivative bound gives
	\begin{equation*}
		\abs{y_j-y_i}\leq\sum_{k=i}^{j-1}\abs{y_{k+1}-y_k}\leq C\sum_{k=i}^{j-1}\abs{x_{k+1}-x_k}=C\abs{x_j-x_i},
	\end{equation*}
	where the last equality follows since the points occur in order along a straight segment. Thus $y_i\to y_*$ for some $y_*\in\overline D$.

	Since there are only finitely many target facet planes, we can choose a ball centered at $y_*$ so small that it meets only target facet planes containing $y_*$. For all sufficiently large $i$, the crossing point $y_i$ lies in this ball. Denoting the plane of the target facet crossed at $y_i$ by $H_i$, we therefore have
	\begin{equation*}
		y_i,y_*\in H_i\qquad\text{for all sufficiently large }i.
	\end{equation*}
	At each such crossing, the affine maps $L_{i-1}$ and $L_i$ agree on the separating disk $F_i$ centered at $x_i$. Its common image
	\begin{equation*}
		L_{i-1}(F_i)=L_i(F_i)
	\end{equation*}
	is a relatively open neighborhood of $y_i$ in the target facet plane $H_i$. The inverse formulas therefore agree on this neighborhood. Since they are affine maps on the entire target space, they agree on all of $H_i$. In particular, since $y_*\in H_i$,
	\begin{equation*}
		L_{i-1}^{-1}(y_*)=L_i^{-1}(y_*)\qquad\text{for all sufficiently large }i.
	\end{equation*}
	Thus the sequence $L_i^{-1}(y_*)$ is eventually constant. To identify its value, observe that the uniform inverse derivative bound gives
	\begin{equation*}
		\abs{L_i^{-1}(y_*)-x_i}=\abs{L_i^{-1}(y_*)-L_i^{-1}(y_i)}\leq C\abs{y_*-y_i}\to0.
	\end{equation*}
	Since $x_i\to x_*$, we conclude that $L_i^{-1}(y_*)=x_*$ for all sufficiently large $i$. Recalling that $y_i,y_*\in H_i$, we obtain
	\begin{equation*}
		x_i,x_*\in L_i^{-1}(H_i)\qquad\text{for all sufficiently large }i.
	\end{equation*}
	Fix such an $i$ and let $T_i$ be the target simplex entered at $y_i$. Since $H_i$ is a facet plane of $T_i$ and the corresponding match is reachable, $L_i^{-1}(H_i)$ belongs to $\mathcal H$.

	This plane contains two distinct points $x_i$ and $x_*$ of the straight segment $\gamma$. It therefore contains the entire segment, including its endpoint $z$, contradicting $z\notin N_x$. This also excludes accumulation at the endpoint.

	\emph{Lipschitz estimates on the match domains.} Fix $x\in P_*$ and let $z\in D\setminus N_x$. Since continuation is possible at each exit and infinitely many crossings have been excluded, we reach $z$ after finitely many crossings. As $z$ lies on none of the planes in $\mathcal H$, it belongs to the final open match domain. Thus
	\begin{equation*}
		D\setminus P_*\subseteq N_x,
	\end{equation*}
	so $P_*$ has full measure in $D$.

	By~\eqref{eq:match-bounds}, the affine map on each portion of the segment is $C$-Lipschitz. Since consecutive affine formulas agree at each crossing, summing along the segment gives
	\begin{equation*}
		\abs{\Phi(z)-\Phi(x)}\leq C\abs{z-x}.
	\end{equation*}
	It remains to consider $z\in P_*\cap N_x$. Let $P$ be the open match domain containing $z$. Since $N_x$ has measure zero, we can choose a sequence $z_j\in P\setminus N_x$ converging to $z$. Since $\Phi$ is affine on $P$, we have $\Phi(z_j)\to\Phi(z)$. Passing to the limit gives the same estimate for every $z\in P_*$.

	By Subsection~\ref{sub:crossing}, the reachable matches for the reversed comparison are precisely the inverses of the reachable matches. Repeating the argument along straight segments in the target shows that $T_*$ has full measure in $D$ and that $\Phi^{-1}$ is $C$-Lipschitz on $T_*$, with the same constant $C$ by~\eqref{eq:match-bounds}. Applying this estimate to $\Phi(x)$ and $\Phi(z)$ gives
	\begin{equation*}
		C^{-1}\abs{z-x}\leq\abs{\Phi(z)-\Phi(x)}\leq C\abs{z-x}
		\qquad\text{for all }x,z\in P_*.
	\end{equation*}

	\emph{Extension to the entire cube.} Since $P_*$ is dense in $\overline D$, the Lipschitz map $\Phi$ extends uniquely by continuity to $\Phi\colon\overline D\to\overline D$. The two-sided Lipschitz estimate passes to the limit, so the extension is bi-Lipschitz onto its image. This image is compact and contains the dense set $T_*$, hence equals $\overline D$.

	By Subsection~\ref{sub:point-separation}, $\Phi$ agrees with the identity on $P_*\cap(D\setminus\overline\Omega)$. Since $P_*$ is dense in $D$, continuity gives
	\begin{equation*}
		\Phi=\Id\qquad\text{on }\overline{D\setminus\overline\Omega}=\overline D\setminus\Omega.
	\end{equation*}
	Thus $\Phi$ fixes $\bdy$ pointwise and, by bijectivity on $\overline D$, maps $\Omega$ onto itself.

	On each reachable match domain $P$, the map $\Phi$ coincides with the orientation-preserving affine map $L$ satisfying~\eqref{eq:matching}. In particular, $\DPhi=\D L$ throughout $P$. Since $P_*$ has full measure in $D$, we obtain
	\begin{equation*}
		\det(\DPhi)>0\qquad\text{and}\qquad A=\Phi^*B\qquad\text{a.e.\ in }D.
	\end{equation*}
	Thus $B$ is the pushforward of $A$ by $\Phi$. The change of variables~\eqref{eq:pull} gives $\Lambda(A)=\Lambda(B)$, proving that a finite-rank difference of the ND maps vanishes.

	\emph{Uniqueness.} Let $\Phi_1$ and $\Phi_2$ be two boundary-fixing bi-Lipschitz homeomorphisms satisfying $A=\Phi_j^*B$. Extend both by the identity outside $\Omega$. Let $K\geq1$ be a common Lipschitz constant for both maps and their inverses on $\overline\Omega$.

	For $x\in\Omega$ and $y\in\overline D\setminus\Omega$, choose any point $z\in[x,y]\cap\bdy$. Since $\Phi_j(z)=z$, $\Phi_j(y)=y$ and $K\geq1$,
	\begin{equation*}
		\begin{aligned}
			\abs{\Phi_j(x)-\Phi_j(y)}&\leq K\abs{x-z}+\abs{z-y}\\
			&\leq K\bigl(\abs{x-z}+\abs{z-y}\bigr)=K\abs{x-y},
		\end{aligned}
	\end{equation*}
	where the last equality follows from $z\in[x,y]$. The same argument applies to the inverses.

	Since $A=B=I$ outside $\overline\Omega$, the extended maps satisfy $A=\Phi_j^*B$ almost everywhere in $D$. For arbitrary $g\in H^{1/2}(\de D)$, a change of variables shows that $U_g^B\circ\Phi_j$ is weakly $A$-harmonic in $D$. Its trace is $g$ since $\Phi_j$ fixes $\de D$ pointwise. Uniqueness of the Dirichlet problem therefore gives
	\begin{equation*}
		U_g^B\circ\Phi_1=U_g^A=U_g^B\circ\Phi_2\qquad\text{a.e.\ in }D.
	\end{equation*}
	To apply the point separation argument in the proof of Lemma~\ref{lem:consistent}, we first consider points $x$ for which both $\Phi_1(x)$ and $\Phi_2(x)$ lie in open target simplices. Denote the union of these simplices by $O$. Since $O$ is open and dense in $D$ and both maps are homeomorphisms, so is
	\begin{equation*}
		\Phi_1^{-1}(O)\cap\Phi_2^{-1}(O).
	\end{equation*}
	For each $g\in H^{1/2}(\de D)$, the solution $U_g^B$ is analytic in each open target simplex. Thus both compositions are continuous on this set, and their almost everywhere equality implies pointwise equality there.

	If $\Phi_1(x)\ne\Phi_2(x)$ at any such point, the first part of the proof of Lemma~\ref{lem:consistent} allows us to prescribe distinct solution values at these two image points, a contradiction. Thus $\Phi_1=\Phi_2$ on a dense subset of $D$ and hence everywhere.

	\subsection{Finiteness of the subdivision}\label{sub:finite}
	We have shown that $\Phi$ is affine on each reachable match domain $P=S\cap L^{-1}(T)$. It remains to prove that there are only finitely many such domains. Although only finitely many pairs $(S,T)$ occur, the affine formula $L$ may a priori vary even for a fixed pair.

	Since each $\overline P$ is the convex hull of its vertices, it suffices to show that the collection of vertices of all these polytopes is finite. We will show that every $c\in D$ has a neighborhood containing no vertex of any $\overline P$ other than possibly $c$ itself.

	Fix $c\in D$. Since there are only finitely many source facet planes, we can choose an open ball $B_c\subset D$ centered at $c$ meeting only those containing $c$. Similarly, choose a ball centered at $\Phi(c)$ meeting only target facet planes containing $\Phi(c)$. By continuity of $\Phi$, we may shrink $B_c$ so that its image lies entirely within this second ball. Thus for $x\in B_c$ and source and target facet planes $H,H'$, respectively,
	\begin{equation*}
		\bigl(x\in H\quad\Rightarrow\quad c\in H\bigr)
		\qquad\text{and}\qquad
		\bigl(\Phi(x)\in H'\quad\Rightarrow\quad\Phi(c)\in H'\bigr).
	\end{equation*}
	For each reachable match $L$ on $P=S\cap L^{-1}(T)$,
	\begin{equation*}
		\overline P=\overline S\cap L^{-1}(\overline T)
		\qquad\text{and}\qquad
		\Phi=L\quad\text{on }\overline P.
	\end{equation*}
	The inclusion $\overline P\subseteq\overline S\cap L^{-1}(\overline T)$ is immediate. For the reverse inclusion, fix $x\in P$ and let $y\in\overline S\cap L^{-1}(\overline T)$. Since $S$ and $L^{-1}(T)$ are open and convex, the entire segment from $x$ to $y$, except possibly $y$ itself, lies in both sets. Thus $y\in\overline P$. The second assertion follows by continuity.

	The defining planes of $\overline P$ are the facet planes of $S$ and the preimages under $L$ of the facet planes of $T$.

	Suppose for the moment that $c\in\overline P$, and let $x\in\overline P\cap B_c$. We show that every defining plane through $x$ also contains $c$. For a source facet plane this follows directly from the choice of $B_c$. If $x\in L^{-1}(H')$ for a target facet plane $H'$, then
	\begin{equation*}
		Lx=\Phi(x)\in H'\quad\Rightarrow\quad\Phi(c)\in H'\quad\Rightarrow\quad Lc=\Phi(c)\in H'.
	\end{equation*}
	Thus $c\in L^{-1}(H')$, where we have used that $\Phi=L$ at both $x$ and $c$.

	\emph{Which polytopes contain $c$?} We claim that for every reachable match on $P$,
	\begin{equation*}
		\overline P\cap B_c\ne\varnothing\quad\Rightarrow\quad c\in\overline P.
	\end{equation*}
	Suppose that $\overline P$ meets $B_c$ but does not contain $c$. We will derive a contradiction by following a segment from a point of $P\cap B_c$ toward $c$.

	Since $B_c$ is open and meets $\overline P$, the intersection $P\cap B_c$ is nonempty and open. The exceptional set $N_c$ constructed in Subsection~\ref{sub:global} has measure zero, so we may choose
	\begin{equation*}
		z\in(P\cap B_c)\setminus N_c.
	\end{equation*}
	By convexity, the entire segment from $z$ to $c$ lies in $B_c$.

	Since $z\notin N_c$, every crossing along the segment before reaching $c$ occurs in the relative interior of a facet. The nonaccumulation argument of Subsection~\ref{sub:global} also applies in this direction. Indeed, any accumulation of crossings, even at $c$, would force the entire line through $z$ and $c$ to lie in a plane of $\mathcal H$. This would imply $z\in N_c$, a contradiction.

	Since $z\in P$ and $c\notin\overline P$, the segment must leave $P$ before reaching $c$. Thus there is at least one crossing and, by nonaccumulation, only finitely many. Let $x$ be the last crossing point and $P'$ the match domain entered there. The entire open segment from $x$ to $c$ then lies in $P'$. In particular,
	\begin{equation*}
		x\in\partial P'\qquad\text{and}\qquad c\in\overline{P'}.
	\end{equation*}
	Let $H$ be the plane of the facet of $P'$ crossed at $x$. Since $x\in B_c$ and $c\in\overline{P'}$, the preceding observation applied to $P'$ gives $c\in H$. Thus both endpoints of the segment from $x$ to $c$ lie in $H$, and hence so does the entire segment. This contradicts that the open segment lies in $P'$, which lies strictly on one side of $H$.

	The claim also shows that $\Phi$ is affine along each segment from $c$ in $B_c$. First take $z\in P_*\cap B_c$ and let $P$ be the reachable match domain containing $z$. By the claim, $c\in\overline P$, so $[c,z]\subseteq\overline P$ by convexity. Since $\Phi$ agrees with the affine map $L$ throughout $\overline P$, we obtain
	\begin{equation}\label{eq:radial}
		\Phi\bigl(c+t(z-c)\bigr)=(1-t)\Phi(c)+t\Phi(z)
		\qquad\text{for all }0\leq t\leq1.
	\end{equation}
	By density of $P_*\cap B_c$ in $B_c$ and continuity of $\Phi$, the identity extends to every $z\in B_c$.

	\emph{Finiteness of the vertices.} Let $v\in B_c$ be a vertex of $\overline P$ and suppose that $v\ne c$. By the claim, $c\in\overline P$. Every defining plane of $\overline P$ through $v$ therefore contains the entire line through $c$ and $v$. Since there are only finitely many other defining planes, we can choose a ball centered at $v$ meeting none of them. Hence the portion of the line inside this ball lies in $\overline P$. Thus
	\begin{equation*}
		v+\varepsilon(v-c)\in\overline P
		\qquad\text{and}\qquad
		v-\varepsilon(v-c)\in\overline P
	\end{equation*}
	for sufficiently small $\varepsilon>0$. Thus $v$ is the midpoint of a nontrivial segment in $\overline P$, contradicting that $v$ is a vertex. Hence $v=c$.

	By compactness, finitely many balls $B_{c_1},\ldots,B_{c_m}$ cover $\overline\Omega$. If $v\in\overline\Omega$ is a vertex of any of the polytopes $\overline P$, then $v\in B_{c_j}$ for some $j$ and hence $v=c_j$.

	If $v$ is a vertex of $\overline P$ outside $\overline\Omega$, points of $P$ sufficiently close to $v$ lie in $D\setminus\overline\Omega$. Thus $P$ meets the exterior even if $v\in\de D$. By Subsection~\ref{sub:point-separation}, $L=\Id$ and hence $P=S\cap T$. Only finitely many pairs $(S,T)$ occur, so there are only finitely many such vertices.

	Thus only finitely many vertices occur. Each closed polytope $\overline P$ is the convex hull of a subset of this finite set of vertices, so only finitely many distinct polytopes occur. Their union is closed and contains the dense set $P_*$, and hence covers $\overline D$.

	\subsection{Equality of the data and conforming refinements}\label{sub:equal-data}
	\begin{proof}[Proof of Theorem~\ref{thm:two}]
		Under~\textup{(a)}, Subsections~\ref{sub:point-separation}--\ref{sub:global} give the unique map in~\textup{(c)} by continuing the exterior identity matches obtained from~\eqref{eq:exterior}. The change of variables~\eqref{eq:pull} gives~\textup{(b)} from~\textup{(c)}, and~\textup{(b)} implies~\textup{(a)}.

		It remains to construct the two conforming refinements. We first refine the source triangulation so that $\Phi$ is affine on each new simplex and its image lies in a single target simplex. The images will then give the target refinement.

		\emph{Refinement of the source triangulation.} Cut $D$ successively by the facet planes of the finitely many polytopes $\overline P$ from Subsection~\ref{sub:finite}. Since each cut extends across the entire cube, it subdivides any face shared by two cells in the same way on both sides. Thus, after each cut, the cell closures still meet only in common faces.

		Let $C$ be an open cell. Since $P_*$ is dense in $D$, we can choose $x\in C\cap P_*$. Let $P=S\cap L^{-1}(T)$ be the match domain containing $x$. Every point of $C$ lies on the same side as $x$ of each facet plane of $P$. Hence $C\subseteq P$ and
		\begin{equation*}
			\overline C\subseteq\overline S,\qquad
			\Phi=L\quad\text{on }\overline C
			\qquad\text{and}\qquad
			\Phi(\overline C)\subseteq\overline T.
		\end{equation*}
		We construct the barycentric subdivision by first bisecting every edge. In each two-dimensional face, join its barycenter to every vertex and every edge midpoint, obtaining one triangle for each half-edge. We then proceed in increasing dimension up to $d$. For each $k$-dimensional face or cell~$F$, its facets have already been subdivided into $(k-1)$-simplices. Each of these serves as the base of a $k$-simplex with apex at the barycenter of $F$.

		Since each common face is subdivided only once, the subdivisions of neighboring cells agree there. This gives a finite conforming source refinement on which $\Phi$ is piecewise affine.

		\emph{Refinement of the target triangulation.} Since $\Phi$ is affine and invertible on each refined simplex, its image is again a simplex contained in a single target simplex. Moreover, for any two closed refined simplices $K_1$ and $K_2$, injectivity gives
		\begin{equation*}
			\Phi(K_1)\cap\Phi(K_2)=\Phi(K_1\cap K_2).
		\end{equation*}
		If $K_1\cap K_2$ is nonempty, it is a common face of $K_1$ and $K_2$. The affine maps on these simplices agree on that face and carry it to a face of each image simplex. Moreover, the closures of the image simplices cover $\overline D$ since $\Phi$ is surjective. Thus they form a finite conforming refinement of the target triangulation.

		In both triangulations of $D$ constructed in Section~\ref{sec:face}, $\bdy$ is a union of facets. Thus no refined simplex crosses $\bdy$. Since $\Phi(\overline\Omega)=\overline\Omega$, restricting both refined triangulations to $\overline\Omega$ gives the required refinements of $\T_A$ and $\T_B$.
	\end{proof}
	\begin{remark}[Necessity of refinements]\label{rem:refinements}
		In Example~\ref{ex:gauge}, choose $w$ such that the displaced vertex $b+w$ lies strictly inside one of the original simplices $P_k$, cf.~Figure~\ref{fig:deform}. Recall that
		\begin{equation*}
			B(w)=\Phi_w^*I
			\qquad\text{and hence}\qquad
			I=(\Phi_w^{-1})^*B(w).
		\end{equation*}
		Thus, taking $A=I$ and $B=B(w)$ on the same original partition, the unique change of variables in Theorem~\ref{thm:two} is $\Phi_w^{-1}$.

		The vertex $b$ of the original target partition remains a vertex of every target refinement. Since $\Phi_w^{-1}(b+w)=b$ and an affine bijection between simplices induces a bijection between their vertices, $b+w$ must be a vertex of the corresponding source refinement. But $b+w$ lies strictly inside the original source simplex $P_k$, so $P_k$ must be subdivided.

		In fact, $\Phi_w^{-1}$ is not even affine on $P_k$. Choose a ball centered at $b+w$ and contained in $P_k$. Since $b+w$ is a vertex of every displaced simplex $\Phi_w(P_i)$, this ball meets the interior of each of them. On the resulting open subsets of $P_k$, the derivatives of $\Phi_w^{-1}$ are
		\begin{equation*}
			J_i^{-1}=(I+w g_i^{\tpose})^{-1}.
		\end{equation*}
		These are distinct since $w\ne0$ and the $g_i$ are distinct.
	\end{remark}
	\Needspace{8\baselineskip}
	\begin{remark}[Symmetry of the conductivities]\label{rem:symmetry}
		The symmetry assumption in Theorem~\ref{thm:two} is essential. In dimension three let $\lambda$ be a nodal basis function at an interior vertex and put $Kp=\nabla\lambda\times p$. Then $K$ is skew-symmetric, piecewise constant and nonzero. For smooth $u,v$,
		\begin{equation*}
			\int_\Omega(K\nabla u)\cdot\nabla v\,\di x
			=\int_\Omega\nabla\lambda\cdot(\nabla u\times\nabla v)\,\di x=0,
		\end{equation*}
		since $\lambda$ has zero trace and $\dv(\nabla u\times\nabla v)=0$. By density the identity holds for $u,v\in H^1(\Omega)$. Thus $I+K$ is coercive and gives the same weak form as $I$, but every pullback of $I$ is symmetric.
	\end{remark}
	\subsection{Uniqueness on a fixed partition}\label{sub:unique-fixed}

	By~\eqref{eq:metric} the jump condition~\eqref{eq:jump} is equivalent to a jump in the metric induced on the facet. A related hypothesis occurs in the inverse boundary spectral problem on Riemannian polyhedra~\cite[Theorem~1.3]{KK}. Here we use a single static ND map.
	\begin{proof}[Proof of Theorem~\ref{thm:jump}]
		Assume $\Lambda(A)=\Lambda(B)$ and take $\Phi$ and the refinements from Theorem~\ref{thm:two}. Fix an original target simplex $T\in\T$. Since $B$ is constant in $T$, we will show that crossing a refined facet inside $T$ cannot take us across an original source facet under $\Phi^{-1}$. Such a crossing would contradict~\eqref{eq:jump}. We will also see that the affine formula for $\Phi$ stays the same throughout $\Phi^{-1}(T)$.

		\emph{Adjacent refined simplices.} Let $K_-$ and $K_+$ be two refined target simplices in $T$ with common facet $G$. Since $\Phi$ maps the refined source simplices affinely and bijectively onto the refined target simplices, the preimages
		\begin{equation*}
			Q_-=\Phi^{-1}(K_-)\qquad\text{and}\qquad Q_+=\Phi^{-1}(K_+)
		\end{equation*}
		are refined source simplices sharing the facet $F=\Phi^{-1}(G)$.

		Let $L_\pm$ be the affine formulas for $\Phi$ on $Q_\pm$ and put $A_\pm=A|_{Q_\pm}$. Since $B$ is constant throughout $T$, we have
		\begin{equation*}
			A_-=L_-^*(B|_T)\qquad\text{and}\qquad A_+=L_+^*(B|_T).
		\end{equation*}
		Put $R=L_-^{-1}\circ L_+$. Since $L_+=L_-\circ R$ and both affine maps pull back the same constant matrix $B|_T$, we obtain
		\begin{equation*}
			A_+=(L_-\circ R)^*(B|_T)=R^*\bigl(L_-^*(B|_T)\bigr)=R^*A_-.
		\end{equation*}
		By continuity of $\Phi$, $L_-$ and $L_+$ agree on $F$. Since $R$ is affine and fixes $F$ pointwise, it fixes the entire plane containing $F$. Choose orthonormal coordinates centered at a point of $F$ in which this plane is $t=0$. Then $R$ fixes the origin and is therefore linear. As in Subsection~\ref{sub:crossing}, the positivity of $\det R$ implies that $R$ preserves both half-spaces. Lemma~\ref{lem:oneplane} therefore gives
		\begin{equation*}
			S_{\ee_d}(A_-)=S_{\ee_d}(A_+).
		\end{equation*}
		Suppose that $Q_-$ and $Q_+$ belonged to distinct original source simplices $S_-$ and $S_+$. Then
		\begin{equation*}
			F\subseteq\overline{S_-}\cap\overline{S_+}.
		\end{equation*}
		By conformity, this intersection is a common face of $S_-$ and $S_+$. Since it contains the $(d-1)$-dimensional facet $F$, it is itself a facet. The two facets therefore lie in the same plane and have a common unit normal $\nu$. Returning to the original coordinates by~\eqref{eq:frame}, we obtain
		\begin{equation*}
			S_\nu(A|_{S_-})=S_\nu(A|_{S_+}),
		\end{equation*}
		contrary to~\eqref{eq:jump}.

		Hence $Q_-$ and $Q_+$ belong to the same original source simplex, so $A_-=A_+$. The identity map now also satisfies $A_+=\Id^*A_-$ and fixes the plane of $F$ pointwise. Uniqueness in Lemma~\ref{lem:oneplane} therefore gives $R=\Id$, and hence $L_-=L_+$.

		\emph{Correspondence between the original simplices.} We can pass from any refined simplex in $T$ to any other by crossing one shared facet at a time. Indeed, fix a point $x$ in the first simplex. By the same argument as in Subsection~\ref{sub:global}, for almost every point $z$ in the second simplex, the segment $[x,z]$ avoids all faces of the refinement of dimension at most $d-2$. By convexity, the segment stays in $T$.

		At each crossing, the preceding argument shows that the preimages of the two neighboring simplices lie in the same original source simplex and that $\Phi$ has the same affine formula on both. Repeating this argument along the segment shows that the preimages of all refined simplices in $T$ lie in a single original source simplex $S(T)$ with a common affine formula for $\Phi$. The map
		\begin{equation*}
			\T\to\T,\qquad T\mapsto S(T)
		\end{equation*}
		is surjective. Indeed, each original source simplex contains a refined simplex whose image lies in some original target simplex $T$. The source simplex is therefore $S(T)$. Since $\T$ is finite, the map is bijective.

		Now suppose that a refined simplex in $S(T)$ has its image in $T'$. By definition, $S(T')=S(T)$, so injectivity gives $T'=T$. Thus every refined simplex in $S(T)$ maps into $T$.

		Taking the unions of the closures of the refined simplices, we conclude that $\Phi$ is affine on $\overline{S(T)}$ and
		\begin{equation*}
			\Phi\bigl(\overline{S(T)}\bigr)=\overline T.
		\end{equation*}

		\emph{Identification of the change of variables.} Let $F$ be a boundary facet and $S$ the unique original simplex having $F$ as a facet. We have shown that $\Phi(\overline S)=\overline{S'}$ for some $S'\in\T$. Since affine bijections preserve facets and $\Phi$ fixes $F$ pointwise, $F$ is also a facet of $S'$. By uniqueness, $S'=S$. The affine bijection permutes the vertices of $\overline S$ and fixes every vertex on $F$, so it also fixes the sole remaining vertex. It follows that $\Phi=\Id$ on $\overline S$.

		We now show that the identity on $S$ extends to each of its neighbors. Let $S_1$ share an interior facet $G$ with $S$. Since $\Phi$ fixes $G$ pointwise, it permutes the two simplices sharing $G$. But $S$ already maps to itself, so $S_1$ must do so as well. As above, the vertex opposite $G$ must also be fixed, giving $\Phi=\Id$ on $\overline{S_1}$.

		To see that this argument reaches every simplex, join a point in $S$ to a point in any other original simplex by a polygonal path in $\Omega$. Such a path exists since $\Omega$ is open and connected. As in the segment argument above, we may choose the path to avoid all faces of dimension at most $d-2$. Following the path, we conclude at each facet crossing that $\Phi$ is the identity on the simplex we enter. Thus $\Phi=\Id$ throughout $\Omega$, and hence $A=B$.

		Fix an interior facet with unit normal $\nu$ and adjacent simplices $P_1,P_2$. By~\eqref{eq:tangential-energy-matrix}, the squared Frobenius norm of $S_\nu(A|_{P_1})-S_\nu(A|_{P_2})$ is a polynomial in the independent matrix entries. It is not identically zero, since
		\begin{equation*}
			S_\nu(aI)=a^2(I-\nu\nu^{\tpose})
		\end{equation*}
		and we may choose distinct positive values of $a$ on the two simplices. Thus failure of~\eqref{eq:jump} at this facet defines a relatively closed set of measure zero in $W_+(\T)$. Taking the union over the finitely many interior facets shows that the conductivities satisfying~\eqref{eq:jump} form an open set of full measure in $W_+(\T)$.
	\end{proof}

	\section{One current independent of the partition}\label{sec:one}

	For two conductivities $A$ and $B$ with distinct ND maps, a current $f$ distinguishes them precisely when
	\begin{equation*}
		f\notin\Ker\bigl(\Lambda(A)-\Lambda(B)\bigr).
	\end{equation*}
	By Theorem~\ref{thm:two}, each such kernel has infinite codimension and hence has measure zero for every nondegenerate Gaussian measure on $\Ld$. To prove Theorem~\ref{thm:single}, we must show that the union of these kernels over all pairs of conductivities with distinct ND maps also has measure zero. The difficulty is that even on a fixed partition there are uncountably many such pairs.

	We first apply Lemma~\ref{lem:sep-input} to choose a single current outside all these kernels. If the number of simplices is bounded, we apply the lemma again to determine how many scalar measurements of the resulting voltage suffice to distinguish the same pairs (Proposition~\ref{prop:finite}).

	\subsection{Separation by a generic input}\label{sub:separation}
	We adapt~\cite[Lemma~1]{HarrachSingle} to two groups of parameters. On the compact sets below, the ND maps depend Lipschitz continuously on the pulled-back matrix entries and H\"older continuously with exponent $1/2$ on the boundary vertex positions. To approximate the ND maps to order $\varepsilon$, we therefore use a grid with spacing $\varepsilon$ in the matrix entries and $\varepsilon^2$ in the boundary coordinates. For $m$ matrix entries and $\ell$ boundary coordinates, the number of grid boxes needed is
	\begin{equation*}
		O\bigl(\varepsilon^{-m}(\varepsilon^2)^{-\ell}\bigr)=O\bigl(\varepsilon^{-(m+2\ell)}\bigr).
	\end{equation*}
	This explains the threshold $m+2\ell$ in the rank condition below.
	\begin{lemma}[Separation by a generic input]\label{lem:sep-input}
		Let $H_1,H_2$ be real separable Hilbert spaces, let $K\subset\R^m\times\R^\ell$ be nonempty and compact, and let $\Upsilon\colon K\to\mathscr L(H_1,H_2)$. Suppose that, for some $C>0$,
		\begin{equation*}
			\norm{\Upsilon(\theta)-\Upsilon(\theta')}_{\mathscr L(H_1,H_2)}
			\leq C\bigl(\abs{a-a'}+\abs{z-z'}^{1/2}\bigr)
		\end{equation*}
		for all $\theta=(a,z)$ and $\theta'=(a',z')$ in $K$. We allow $\ell=0$.

		If $\rank\Upsilon(\theta)>m+2\ell$ for every $\theta\in K$, then the set
		\begin{equation}\label{eq:good}
			\bigl\{\,h\in H_1:\min_{\theta\in K}\norm{\Upsilon(\theta)h}_{H_2}>0\,\bigr\}
		\end{equation}
		is open and dense in $H_1$ and has measure one for every nondegenerate Gaussian measure on $H_1$.
	\end{lemma}
	\begin{proof}
		Let $X$ have any nondegenerate Gaussian law on $H_1$. By continuity of $\Upsilon$ and compactness of $K$, the minimum in~\eqref{eq:good} is attained. Thus the complement of~\eqref{eq:good} is $\bigcup_{\theta\in K}\Ker\Upsilon(\theta)$. To prove the measure assertion, it therefore suffices to show that
		\begin{equation*}
			\mathbb P\bigl(\Upsilon(\theta)X=0\text{ for some }\theta\in K\bigr)=0.
		\end{equation*}

		\emph{Uniform probability estimate.} Put $s=m+2\ell+1$. We first show that there is a constant $C>0$ such that
		\begin{equation*}
			\mathbb P\bigl(\norm{\Upsilon(\theta)X}_{H_2}\leq t\bigr)\leq Ct^s
			\qquad\text{for all }\theta\in K\text{ and }t>0.
		\end{equation*}
		With $t$ proportional to $\varepsilon$, this choice of $s$ ensures that summing the estimate over $O(\varepsilon^{-(m+2\ell)})$ points still gives a bound of order $\varepsilon$.

		Fix $\theta_0\in K$. Since $\rank\Upsilon(\theta_0)\geq s$, choose an $s$-dimensional subspace $E\subseteq\Ran\Upsilon(\theta_0)$ and let $P\colon H_2\to E$ be the orthogonal projection. Since orthogonal projection can only decrease the norm, it suffices to establish the estimate near $\theta_0$ for the $s$-dimensional Gaussian vector $Z_\theta=P\Upsilon(\theta)X$. If $Q$ is the covariance of $X$, then $Z_\theta$ has covariance
		\begin{equation*}
			Q_\theta=P\Upsilon(\theta)Q\Upsilon(\theta)^*P^*.
		\end{equation*}
		For any nonzero $e\in E$, choose $h_e\in H_1$ such that $\Upsilon(\theta_0)h_e=e$. Since $Pe=e$, the functional $h\mapsto\inner{P\Upsilon(\theta_0)h,e}_E$ takes the value $\norm e_E^2>0$ at $h_e$. Nondegeneracy of $X$ therefore gives
		\begin{equation*}
			\inner{Q_{\theta_0}e,e}_E=\operatorname{Var}\bigl(\inner{Z_{\theta_0},e}_E\bigr)>0.
		\end{equation*}
		Thus $Q_{\theta_0}$ is positive definite, and by continuity $\det Q_\theta\geq c>0$ near $\theta_0$. Hence the density of $Z_\theta$ is uniformly bounded by $(2\pi)^{-s/2}c^{-1/2}$ in this neighborhood. Since $P$ is a contraction and the volume of a ball of radius $t$ in the $s$-dimensional space $E$ is proportional to $t^s$, we obtain
		\begin{equation*}
			\mathbb P\bigl(\norm{\Upsilon(\theta)X}_{H_2}\leq t\bigr)
			\leq\mathbb P\bigl(\norm{Z_\theta}_E\leq t\bigr)\leq C_{\theta_0}t^s.
		\end{equation*}
		A finite cover of $K$ by such neighborhoods proves the uniform probability estimate.

		\emph{Covering the parameter set.} The idea is to apply the probability estimate at only finitely many points of $K$. Indeed, if $\Upsilon(\theta)X$ vanishes somewhere in $K$, then it must be small at a nearby point, provided $\norm X_{H_1}$ is bounded.

		For $0<\varepsilon<1$, use a rectangular grid of spacings $\varepsilon$ in $a$ and $\varepsilon^2$ in $z$. Choose one point of $K$ per box meeting $K$, obtaining $\theta_1,\ldots,\theta_J$ with
		\begin{equation*}
			J\leq C\varepsilon^{-(m+2\ell)}.
		\end{equation*}
		Suppose that $\norm X_{H_1}\leq R$ and $\Upsilon(\theta)X=0$ for some $\theta=(a,z)\in K$. Choose $\theta_j=(a_j,z_j)$ in the same box. By the choice of grid spacings, both $\abs{a-a_j}$ and $\abs{z-z_j}^{1/2}$ are bounded by $C\varepsilon$. The continuity estimate therefore gives
		\begin{equation*}
			\norm{\Upsilon(\theta_j)X}_{H_2}
			\leq\norm{\Upsilon(\theta_j)-\Upsilon(\theta)}_{\mathscr L(H_1,H_2)}\norm X_{H_1}
			\leq CR\varepsilon.
		\end{equation*}
		Thus the uniform probability estimate and the union bound give
		\begin{equation*}
			\begin{aligned}
				&\mathbb P\bigl(\norm X_{H_1}\leq R\text{ and }\Upsilon(\theta)X=0\text{ for some }\theta\in K\bigr)\\
				&\qquad\leq\sum_{j=1}^J\mathbb P\bigl(\norm{\Upsilon(\theta_j)X}_{H_2}\leq CR\varepsilon\bigr)
				\leq C'\varepsilon^{-(m+2\ell)}(R\varepsilon)^s=C'R^s\varepsilon.
			\end{aligned}
		\end{equation*}
		For fixed $R$, the probability on the left is independent of $\varepsilon$, while the upper bound tends to zero as $\varepsilon\to0^+$. Thus this probability is zero for every $R>0$. Since $\norm X_{H_1}<\infty$ almost surely, letting $R\to\infty$ proves the measure assertion.

		Finally, by compactness of $K$ and continuity of $\Upsilon$, the functions $h\mapsto\norm{\Upsilon(\theta)h}_{H_2}$ have a common Lipschitz constant. Their minimum is therefore Lipschitz continuous as well, so the set in~\eqref{eq:good} is open. It is dense since it has full measure and every nonempty open ball has positive measure under any nondegenerate Gaussian measure on $H_1$.
	\end{proof}
	\subsection{Reduction to the boundary vertices}\label{sub:boundary-vertices}
	To apply Lemma~\ref{lem:sep-input}, we need to count the parameters describing the ND maps as the partition varies. By pulling each conductivity back to a suitable reference partition, we can account for the positions of the interior vertices through the resulting conductivity matrices. Only the positions of the boundary vertices need to be recorded separately.

	Let $\mathcal S$ be a reference partition and let $\Psi$ be an orientation-preserving bi-Lipschitz homeomorphism of $\overline\Omega$ that is affine on each simplex of $\mathcal S$. We allow $\Psi$ to move the boundary vertices along $\bdy$. Write $\T=\Psi(\mathcal S)$. For $A\in W_+(\T)$, both $A\circ\Psi$ and $\D\Psi$ are constant on each simplex of $\mathcal S$. Hence the pullback formula~\eqref{eq:pull} gives $M=\Psi^*A\in W_+(\mathcal S)$.

	Now fix $M\in W_+(\mathcal S)$ and consider two such maps $\Psi_1$ and $\Psi_2$ that agree at the boundary vertices. The corresponding conductivities $A_i=(\Psi_i)_*M$ may be defined on different partitions. By affine interpolation, the two maps agree on every boundary facet, so $\Phi=\Psi_2\circ\Psi_1^{-1}$ fixes $\bdy$ pointwise. Since $A_2=\Phi_*A_1$, we obtain $\Lambda(A_1)=\Lambda(A_2)$.

	In Example~\ref{ex:gauge}, $\Phi_w$ moves the interior vertex $b$ to $b+w$. The displacement $w$ is already accounted for by the matrices $B_i(w)$, and the fixed boundary vertices contribute no free parameters. In Example~\ref{ex:moving}, the vertex $t\ee_1$ moves along the edge from $0$ to $\ee_1$, so its position contributes one free parameter, $t$.

	We show that every partition with at most $N$ simplices can be obtained from one of finitely many reference partitions by a map $\Psi$ as above. For each such reference partition, the ND maps can be described using at most $p$ independent matrix entries and at most $b$ boundary coordinates, where
	\begin{equation}\label{eq:parameter}
		p=\frac{Nd(d+1)}2\qquad\text{and}\qquad b=\Bigl\lfloor\frac{(d^2-1)(N-1)}{2d-1}\Bigr\rfloor.
	\end{equation}
	The bound $p$ follows since each symmetric $d\times d$ matrix has $d(d+1)/2$ independent entries. To establish the bound $b$, we first construct the reference partitions and then count the coordinates needed to specify the images of their boundary vertices.

	\emph{Reference partitions.} The convex hull of $\overline\Omega$ is also the convex hull of the vertices of any partition. Its extreme points are therefore vertices of every partition. They lie on $\bdy$, and there are at least $d+1$ of them since the convex hull is $d$-dimensional.

	Two partitions belong to the same class if their vertices can be matched bijectively as follows. The matching fixes each extreme point and carries the simplices of one partition onto those of the other, preserving orientation. Corresponding boundary facets must lie in the same hyperplane. All the partitions $\T_t$ in Example~\ref{ex:moving} belong to one class, since we can match the moving vertices and fix the four corners of the tetrahedron.

	Only finitely many classes occur. To see this, number the vertices, starting with the extreme points in a fixed order. With at most $(d+1)N$ vertices, there are only finitely many ways to form oriented simplices. Moreover, $\bdy$ is covered by finitely many hyperplanes since $\Omega$ is polyhedral. Each boundary facet lies in one of them, as otherwise their intersections with the facet would all have zero $(d-1)$-dimensional measure.

	Choose a reference partition $\mathcal S$ from each class. For any $\T$ in the same class, extend a matching of their vertices affinely over each simplex of $\mathcal S$ to obtain $\Psi$. The affine maps agree on common faces, and reversing the matching gives the inverse.

	To see that $\Psi$ is Lipschitz, refine and extend the triangulation of $\Omega$ to a surrounding cube as in Section~\ref{sec:face}. Retain the values of $\Psi$ on $\overline\Omega$, assign arbitrary values at the exterior vertices and interpolate affinely. The resulting continuous piecewise affine extension has bounded gradients on the cube and is therefore Lipschitz. The same argument applies to $\Psi^{-1}$.

	\emph{Boundary coordinates.} Each boundary facet $F$ of $\mathcal S$ and its image $\Psi(F)$ lie in the same hyperplane $H_F$. Hence a boundary vertex $v$ can move only within the intersection $E_v$ of the hyperplanes corresponding to the boundary facets meeting at $v$. At the fixed extreme points we take $E_v=\{v\}$. In three dimensions, for example, we need two coordinates in the relative interior of a planar face and one along an edge between noncoplanar faces.

	The number of coordinates needed to specify $\Psi(v)$ is $q_v=\dim E_v$. In particular, $q_v=0$ at the fixed extreme points. The total number of boundary coordinates is therefore
	\begin{equation*}
		b_{\mathcal S}=\sum_{v\text{ boundary vertex}}q_v.
	\end{equation*}
	Choose orthonormal coordinates in each $E_v$ and collect the coordinates of the images $\Psi(v)$ in a vector $z\in\R^{b_{\mathcal S}}$, using a fixed order of the boundary vertices of $\mathcal S$.

	\Needspace{5\baselineskip}
	Two maps with the same $z$ may differ at interior vertices. They nevertheless induce the same boundary map
	\begin{equation*}
		\psi_z=\Psi|_{\bdy},
	\end{equation*}
	since affine interpolation on each boundary facet depends only on the images of its vertices.

	\Needspace{7\baselineskip}
	\emph{Counting the boundary coordinates.} Order the $n\leq N$ simplices of $\mathcal S$ so that each after the first shares a facet with an earlier one.

	Start with any simplex. If some simplices remain, join an interior point of a chosen simplex to an interior point of a remaining one by a polygonal path in $\Omega$ avoiding faces of codimension at least two. The first remaining simplex met by the path shares a facet with a chosen one, so we can take it next.

	We say that a simplex \emph{introduces} a vertex if that vertex has not appeared in any earlier simplex. The first simplex introduces $d+1$ vertices. Each subsequent simplex can introduce at most one vertex, namely the vertex opposite the shared facet.

	Let $n_0$ denote the number of simplices that introduce no vertices. Of the $n-1$ simplices following the first, exactly $n-1-n_0$ introduce a vertex. Thus there are $d+1+(n-1-n_0)$ vertices in total. Since at least $d+1$ vertices are fixed extreme points, at most $n-1-n_0$ vertices require boundary coordinates. Each requires at most $d-1$, giving
	\begin{equation*}
		b_{\mathcal S}\leq(d-1)(n-1-n_0).
	\end{equation*}
	The first bound improves as $n_0$ increases. To obtain a complementary bound when $n_0$ is small, we count how many coordinates are needed beyond the first at each boundary vertex with $q_v>0$. The key observation is that each such vertex $v$ must be incident to at least $q_v-1$ of the $n_0$ simplices that introduce no vertices.

	To see this, fix a boundary vertex $v$ with $q_v>0$. The first simplex incident to $v$ introduces $v$ itself. Let $P$ be the last simplex incident to $v$ that introduces a vertex. It therefore suffices to find at least $q_v-1$ later simplices incident to $v$.

	The $d$ facets of $P$ meeting at $v$ have hyperplanes whose intersection is $\{v\}$. Intersect $E_v$ successively with these hyperplanes. Those corresponding to boundary facets contain $E_v$ and hence leave it unchanged. Each of the remaining hyperplanes can reduce the dimension by at most one. Reducing the dimension from $q_v$ to zero therefore requires at least $q_v$ interior facets.

	These interior facets give at least $q_v$ distinct neighbors of $P$, all incident to $v$. Since $P$ introduces a vertex $w$, only the facet opposite $w$ can be shared with an earlier simplex. Thus at least $q_v-1$ of these neighbors follow $P$ and, by the choice of $P$, introduce no vertices.

	Summing $q_v-1$ over all boundary vertices with $q_v>0$ gives at most $(d+1)n_0$, since each of the $n_0$ simplices is counted at most once for each of its $d+1$ vertices. Adding one coordinate for each of the at most $n-1-n_0$ vertices with $q_v>0$ gives
	\begin{equation*}
		b_{\mathcal S}\leq(n-1-n_0)+(d+1)n_0=n-1+dn_0.
	\end{equation*}
	Multiply the first bound by $d$ and the second by $d-1$. Adding eliminates $n_0$ and gives
	\begin{equation*}
		(2d-1)b_{\mathcal S}\leq(d^2-1)(n-1).
	\end{equation*}
	Since $n\leq N$ and $b_{\mathcal S}$ is an integer, we obtain $b_{\mathcal S}\leq b$ as claimed in~\eqref{eq:parameter}.

	\emph{Compact parameter sets.} Simplices can degenerate even within a single class. In Example~\ref{ex:moving}, the tetrahedron $P_t$ collapses as $t\to0^+$. To obtain compact parameter sets for Lemma~\ref{lem:sep-input}, we bound the Lipschitz constants of $\Psi$ and its inverse.

	For each integer $k\geq1$, let $Z_{\mathcal S,k}$ consist of all $z$ for which some map $\Psi$ constructed above has boundary coordinates $z$ and satisfies
	\begin{equation*}
		k^{-1}\abs{x-y}\leq\abs{\Psi(x)-\Psi(y)}\leq k\abs{x-y}
		\qquad\text{for all }x,y\in\overline\Omega.
	\end{equation*}
	Take a sequence $(z_j)$ in $Z_{\mathcal S,k}$ and choose corresponding maps $\Psi_j$ satisfying these bounds. The vector $z_j$ specifies only the images of the boundary vertices. To construct the limiting map, we pass to a subsequence along which the images of all vertices converge. This is possible since $\mathcal S$ has finitely many vertices and $\overline\Omega$ is compact.

	Let $\Psi$ be the piecewise affine interpolant of the limiting vertex images. On each simplex, the values of $\Psi_j-\Psi$ are convex combinations of its values at the vertices. Hence $\Psi_j\to\Psi$ uniformly on $\overline\Omega$, and the same bounds hold for $\Psi$.

	The lower bound gives injectivity. For any $y\in\overline\Omega$, a subsequence of $\Psi_j^{-1}(y)$ converges to some $x\in\overline\Omega$. Uniform convergence gives $\Psi(x)=y$, proving surjectivity.

	Since $\Psi$ is bijective, the closures of the image simplices cover $\overline\Omega$ and meet only in common faces. On each simplex, convergence of the vertex images gives $\D\Psi_j\to\D\Psi$. Thus $\det(\D\Psi)$ is a limit of positive determinants and cannot vanish by injectivity.

	The extreme points remain fixed, and $\Psi(F)\subset H_F$ for each boundary facet $F$ since $H_F$ is closed. Hence $\Psi(\mathcal S)$ belongs to the same class as $\mathcal S$. The boundary coordinates of $\Psi$ therefore belong to $Z_{\mathcal S,k}$ and are the limit of our subsequence. This proves compactness.

	Fix $z\in Z_{\mathcal S,k}$, choose a corresponding map $\Psi$ and set $\T=\Psi(\mathcal S)$. For every $M\in W_+(\mathcal S)$, the conductivity $A=\Psi_*M$ belongs to $W_+(\T)$ and has pullback $M$. Thus the choice of $z$ imposes no restriction on $M$, and we can use the compact product sets
	\begin{equation*}
		K_{\mathcal S,k}=\{\,M\in W(\mathcal S):k^{-1}I\leq M\leq kI\,\}\times Z_{\mathcal S,k},
		\qquad k\geq1.
	\end{equation*}
	Given $M$ and $\Psi$, we can choose $k$ sufficiently large that both $\Psi$ and $\Psi^{-1}$ have Lipschitz constants at most $k$ and
	\begin{equation*}
		k^{-1}I\leq M\leq kI.
	\end{equation*}
	Since there are only finitely many reference partitions and countably many choices of $k$, we have thus represented all the ND maps under consideration using a countable collection of compact parameter sets.

	\emph{The ND map in reference coordinates.} To express a voltage in the original boundary coordinates, we compose its trace on the reference partition with $\psi_z^{-1}$. Since this need not preserve the boundary mean, we subtract the new mean using the orthogonal projection $\Pi\colon L^2(\bdy)\to\Ld$. We therefore define
	\begin{equation*}
		P_z\colon H^1_\diamond(\Omega)\to\Ld
		\qquad\text{by}\qquad
		P_zv=\Pi\bigl((v|_{\bdy})\circ\psi_z^{-1}\bigr).
	\end{equation*}
	For $f\in\Ld$, let $w=u_f^A\circ\Psi-c$, where $c$ is the boundary mean of $u_f^A\circ\Psi$. Then $w\in H^1_\diamond(\Omega)$, and since $u_f^A$ has zero boundary mean,
	\begin{equation*}
		P_zw=\Pi\bigl(u_f^A|_{\bdy}-c\bigr)=u_f^A|_{\bdy}=\Lambda(A)f.
	\end{equation*}

	Recall from Subsection~\ref{sub:notation} that $\inner{\,\cdot\,,\,\cdot\,}$ and $\norm{\,\cdot\,}$ denote the inner product and norm on $L^2(\Gamma)$, here with $\Gamma=\bdy$. We equip $H^1_\diamond(\Omega)$ with the gradient inner product. For $M\in W(\mathcal S)$, define the operator $L_M$ on this space by
	\begin{equation*}
		\inner{L_Mu,v}_{H^1_\diamond(\Omega)}=\int_\Omega(M\nabla u)\cdot\nabla v\,\di x.
	\end{equation*}
	As noted after~\eqref{eq:weak}, the weak form holds for every test function in $H^1(\Omega)$. Thus, for $v\in H^1_\diamond(\Omega)$, we may test with $v\circ\Psi^{-1}$ regardless of its boundary mean. Changing variables in $\Omega$ gives
	\begin{equation*}
		\begin{aligned}
			\inner{L_Mw,v}_{H^1_\diamond(\Omega)}
			&=\int_{\bdy}f\,\bigl((v|_{\bdy})\circ\psi_z^{-1}\bigr)\,\di S\\
			&=\inner{f,P_zv}=\inner{P_z^*f,v}_{H^1_\diamond(\Omega)}.
		\end{aligned}
	\end{equation*}
	Since $f$ has zero mean, the boundary integral is unchanged when we replace the transformed trace by its projection $P_zv$. The last equality follows from the definition of the adjoint $P_z^*$.

	To identify the current on the reference partition, substitute $x=\psi_z(y)$ in the boundary integral. Writing $J_z$ for the surface Jacobian of $\psi_z$, we obtain
	\begin{equation*}
		\inner{P_z^*f,v}_{H^1_\diamond(\Omega)}=\int_{\bdy}(f\circ\psi_z)J_z\,v|_{\bdy}\,\di S.
	\end{equation*}
	Thus the transformed current is $(f\circ\psi_z)J_z$, and $P_z^*f$ is the Riesz representative of the functional it defines. The same change of variables shows that the transformed current has zero mean.

	The weak form thus gives $L_Mw=P_z^*f$. For $M\in W_+(\mathcal S)$, coercivity ensures that $L_M$ is invertible. Substituting $w=L_M^{-1}P_z^*f$ into $P_zw=\Lambda(A)f$ gives
	\begin{equation*}
		\Lambda(A)=\Lambda_{\mathcal S,z}(M)
		\qquad\text{with}\qquad
		\Lambda_{\mathcal S,z}(M)=P_zL_M^{-1}P_z^*.
	\end{equation*}
	Only $P_z$ and its adjoint depend on the boundary coordinates $z$.

	\Needspace{10\baselineskip}
	\subsection{Moving the boundary vertices}\label{sub:boundary-motion}
	We now show that the ND map is $1/2$-H\"older continuous in the boundary coordinates $z$. The independence of this exponent from the ellipticity bounds is essential for the measurement count in Proposition~\ref{prop:finite}. By the representation in Subsection~\ref{sub:boundary-vertices}, it suffices to estimate $P_z-P_{z'}$. The exponent $1/2$ comes from the $H^{1/2}(\bdy)$ regularity of traces of $H^1(\Omega)$ functions. For continuity with respect to the $L^1$ norm of the conductivity, see~\cite[Appendix~A]{Rondi}.

	\emph{Displacement of the boundary points.} Fix a reference partition $\mathcal S$ and an integer $k\geq1$. By the definition of $Z_{\mathcal S,k}$, both $\psi_z$ and its inverse are Lipschitz with constant $k$ for every $z\in Z_{\mathcal S,k}$. Their surface Jacobians are therefore bounded by $k^{d-1}$. A change of variables and the trace theorem give a uniform bound on $\norm{P_z}_{\mathscr L(H^1_\diamond(\Omega),\Ld)}$.

	For $z,z'\in Z_{\mathcal S,k}$, let
	\begin{equation*}
		\rho=\max_{x\in\bdy}\abs{\psi_z^{-1}(x)-\psi_{z'}^{-1}(x)}.
	\end{equation*}
	Writing $x=\psi_{z'}(y)$ and using the Lipschitz bound on $\psi_z^{-1}$, we obtain
	\begin{equation*}
		\begin{aligned}
			\rho&=\max_{y\in\bdy}\abs{\psi_z^{-1}(\psi_{z'}(y))-\psi_z^{-1}(\psi_z(y))}\\
			&\leq k\max_{y\in\bdy}\abs{\psi_{z'}(y)-\psi_z(y)}\\
			&\leq k\abs{z-z'}.
		\end{aligned}
	\end{equation*}
	For the last inequality, observe that on each boundary facet the displacement $\psi_{z'}(y)-\psi_z(y)$ is a convex combination of the displacements of its vertices. Each vertex displacement has norm at most $\abs{z-z'}$.

	\emph{Averaging on the boundary.} Assume $\rho>0$, since otherwise $P_z=P_{z'}$. For $v\in H^1_\diamond(\Omega)$, write $h=v|_{\bdy}$. To estimate $(P_z-P_{z'})v$, we need to compare the values of $h$ at
	\begin{equation*}
		y=\psi_z^{-1}(x)\qquad\text{and}\qquad y'=\psi_{z'}^{-1}(x),
	\end{equation*}
	where $x\in\bdy$ and $\abs{y-y'}\leq\rho$.

	Since $y$ and $y'$ may lie on different facets, we use the fractional Sobolev seminorm on the whole boundary. For a.e.\ $w\in\bdy$, set
	\begin{equation*}
		G_h(w)=\int_{\bdy}\frac{\abs{h(w)-h(t)}^2}{\abs{w-t}^d}\,\di S(t).
	\end{equation*}
	By the definition of the $H^{1/2}(\bdy)$ seminorm and the trace theorem,
	\begin{equation*}
		\int_{\bdy}G_h(w)\,\di S(w)=\abs h_{H^{1/2}(\bdy)}^2\leq C\norm v_{H^1_\diamond(\Omega)}^2.
	\end{equation*}
	Since $h$ need not be continuous, the proximity of $y$ and $y'$ alone gives no control over $\abs{h(y)-h(y')}$. Instead, we compare both values with $h(t)$ and average over the boundary neighborhood
	\begin{equation*}
		D_\rho(y)=\bdy\cap B_\rho(y).
	\end{equation*}
	Since $\bdy$ is Lipschitz, the surface measure of $D_\rho(y)$ is at least $c\rho^{d-1}$, uniformly in $y$ and $0<\rho\leq\operatorname{diam}\Omega$. Moreover, every $t\in D_\rho(y)$ satisfies
	\begin{equation*}
		\abs{y-t}<\rho\qquad\text{and}\qquad\abs{y'-t}\leq\abs{y'-y}+\abs{y-t}<2\rho.
	\end{equation*}
	For a.e.\ $x$ we obtain, by squaring the triangle inequality and averaging over $D_\rho(y)$,
	\begin{equation*}
		\begin{aligned}
			\abs{h(y)-h(y')}^2
			&\leq C\rho^{1-d}\int_{D_\rho(y)}\bigl(\abs{h(y)-h(t)}^2+\abs{h(y')-h(t)}^2\bigr)\,\di S(t)\\
			&\leq C\rho^{1-d}(2\rho)^d\bigl(G_h(y)+G_h(y')\bigr)\\
				&\leq C'\rho\bigl(G_h(y)+G_h(y')\bigr).
		\end{aligned}
	\end{equation*}
	In the second inequality we used the distance bounds to estimate the two integrals by $(2\rho)^dG_h(y)$ and $(2\rho)^dG_h(y')$, respectively. Together with the factor $\rho^{1-d}$ from averaging, this leaves a single power of $\rho$.

	Since $\Pi$ is a contraction, it suffices to integrate the preceding bound in $x$. In the terms containing $G_h(y)$ and $G_h(y')$, we substitute $x=\psi_z(w)$ and $x=\psi_{z'}(w)$, respectively. This gives
	\begin{equation*}
		\begin{aligned}
			\norm{(P_z-P_{z'})v}^2
			&\leq\int_{\bdy}\abs{h(y)-h(y')}^2\,\di S(x)\\
			&\leq C\rho\int_{\bdy}G_h(w)\bigl(J_z(w)+J_{z'}(w)\bigr)\,\di S(w)
			\leq C'\rho\norm v_{H^1_\diamond(\Omega)}^2.
		\end{aligned}
	\end{equation*}
	The last inequality follows from the uniform bounds on the surface Jacobians and the preceding estimate of $\int_{\bdy}G_h(w)\,\di S(w)$. Taking square roots and using $\rho\leq k\abs{z-z'}$, we obtain
	\begin{equation*}
		\norm{P_z-P_{z'}}_{\mathscr L(H^1_\diamond(\Omega),\Ld)}
		=\norm{P_z^*-P_{z'}^*}_{\mathscr L(\Ld,H^1_\diamond(\Omega))}\leq C\abs{z-z'}^{1/2}.
	\end{equation*}

	\emph{Dependence of the ND map on the parameters.} Let $(M,z)$ and $(M',z')$ belong to the compact parameter set $K_{\mathcal S,k}$ defined in Subsection~\ref{sub:boundary-vertices}. By coercivity, both $L_M^{-1}$ and $L_{M'}^{-1}$ have operator norm at most $k$. Moreover, the Cauchy--Schwarz inequality gives
	\begin{equation*}
		\norm{L_H}_{\mathscr L(H^1_\diamond(\Omega))}\leq\norm H_{W(\mathcal S)}
		\qquad\text{for all }H\in W(\mathcal S).
	\end{equation*}
	Applying these bounds to the identity
	\begin{equation*}
		L_M^{-1}-L_{M'}^{-1}=L_M^{-1}L_{M'-M}L_{M'}^{-1}
	\end{equation*}
	gives
	\begin{equation*}
		\norm{L_M^{-1}-L_{M'}^{-1}}_{\mathscr L(H^1_\diamond(\Omega))}\leq k^2\norm{M-M'}_{W(\mathcal S)}.
	\end{equation*}
	In the representation
	\begin{equation*}
		\Lambda_{\mathcal S,z}(M)=P_zL_M^{-1}P_z^*,
	\end{equation*}
	the middle factor is Lipschitz continuous in $M$, while the two outer factors are $1/2$-H\"older continuous in $z$. Since all three factors are uniformly bounded on $K_{\mathcal S,k}$, varying one factor at a time gives
	\begin{equation}\label{eq:holder}
		\norm{\Lambda_{\mathcal S,z}(M)-\Lambda_{\mathcal S,z'}(M')}_{\mathscr L(\Ld)}
		\leq C\bigl(\norm{M-M'}_{W(\mathcal S)}+\abs{z-z'}^{1/2}\bigr).
	\end{equation}
	The exponent is independent of $k$. For the stability assertion in Proposition~\ref{prop:finite}, we also need the linearized voltages. Keeping $z$ fixed and differentiating with respect to $M$ in the direction $H\in W(\mathcal S)$ gives
	\begin{equation*}
		\DLambda_{\mathcal S,z}(M;H)=-P_zL_M^{-1}L_H L_M^{-1}P_z^*.
	\end{equation*}
	Since $H\mapsto L_H$ is bounded and linear, the same argument gives Lipschitz continuity in $(M,H)$ and $1/2$-H\"older continuity in $z$. The constants are uniform for $(M,z)\in K_{\mathcal S,k}$ and $\norm H_{W(\mathcal S)}\leq k$.

	\subsection{Separation of inequivalent conductivities}\label{sub:single-current}
	\begin{proof}[Proof of Theorem~\ref{thm:single}]
		\emph{Compact families of operators.} We will cover all nonzero differences of ND maps by countably many compact families and apply Lemma~\ref{lem:sep-input} to each family separately.

		Fix positive integers $N,k$ and two possibly identical reference partitions $\mathcal S,\widetilde{\mathcal S}$ from Subsection~\ref{sub:boundary-vertices} with at most $N$ simplices each. Take
		\begin{equation*}
			\theta=\bigl((M,z),(\widetilde M,\widetilde z)\bigr)
			\in K_{\mathcal S,k}\times K_{\widetilde{\mathcal S},k}
		\end{equation*}
		and define
		\begin{equation*}
			\Upsilon(\theta)=\Lambda_{\mathcal S,z}(M)-\Lambda_{\widetilde{\mathcal S},\widetilde z}(\widetilde M).
		\end{equation*}
		Simply excluding $\Upsilon(\theta)=0$ may destroy compactness. For each positive integer $j$, we therefore restrict to
		\begin{equation*}
			K=\bigl\{\,\theta\in K_{\mathcal S,k}\times K_{\widetilde{\mathcal S},k}:\norm{\Upsilon(\theta)}_{\mathscr L(\Ld)}\geq1/j\,\bigr\}.
		\end{equation*}
		By continuity of $\Upsilon$ in~\eqref{eq:holder}, this set is compact. Every parameter pair giving distinct ND maps belongs to such a set for sufficiently large $j$. We consider only nonempty sets $K$.

		\emph{Application of Lemma~\ref{lem:sep-input}.} Let $a$ collect the independent matrix entries of $M$ and $\widetilde M$, and put $\zeta=(z,\widetilde z)$. The corresponding numbers of parameters are
		\begin{equation*}
			m=\dim W(\mathcal S)+\dim W(\widetilde{\mathcal S})
			\qquad\text{and}\qquad
			\ell=b_{\mathcal S}+b_{\widetilde{\mathcal S}}.
		\end{equation*}
		Identify $\theta$ with $(a,\zeta)$ and apply~\eqref{eq:holder} to the two ND maps separately. The triangle inequality and equivalence of norms in finite dimensions then give
		\begin{equation*}
			\norm{\Upsilon(\theta)-\Upsilon(\theta')}_{\mathscr L(\Ld)}
			\leq C\bigl(\abs{a-a'}+\abs{\zeta-\zeta'}^{1/2}\bigr).
		\end{equation*}
		By the representation in Subsection~\ref{sub:boundary-vertices}, each $\Upsilon(\theta)$ is the difference of two ND maps. By Theorem~\ref{thm:two}, such a difference can have finite rank only if it vanishes. The definition of $K$ therefore gives
		\begin{equation*}
			\rank\Upsilon(\theta)=\infty\qquad\text{for every }\theta\in K.
		\end{equation*}
		In particular, the rank exceeds $m+2\ell$. Thus Lemma~\ref{lem:sep-input} applies with $H_1=H_2=\Ld$, and the set
		\begin{equation*}
			\mathcal U=\bigl\{\,f\in\Ld:\min_{\theta\in K}\norm{\Upsilon(\theta)f}>0\,\bigr\}
		\end{equation*}
		is open and dense in $\Ld$ and has full measure for every nondegenerate Gaussian measure on this space. For each $f\in\mathcal U$, the minimum above gives a positive lower bound on the $L^2(\bdy)$ distance between the two voltages, uniformly over all pairs represented by $K$.

		\emph{One current for all partitions.} Let $\mathcal G$ be the intersection of the sets $\mathcal U$ obtained for all positive integers $N,k,j$ and all pairs of reference partitions with at most $N$ simplices each. For each $N$ there are only finitely many such pairs, and each $\mathcal U$ imposes the separation condition for every $\theta\in K$. Thus the intersection is countable, so $\mathcal G$ is dense by Baire's theorem and has full measure for every such Gaussian measure.
		\Needspace{8\baselineskip}
		To see that every pair is covered, let $A,B\in\calA$ have distinct ND maps. Choose $N$ so that their possibly different partitions each have at most $N$ simplices. By Subsection~\ref{sub:boundary-vertices}, both ND maps admit representations on the corresponding compact parameter sets for sufficiently large $k$. Since the maps are distinct, we may choose $j$ such that
		\begin{equation*}
			\frac1j\leq\norm{\Lambda(A)-\Lambda(B)}_{\mathscr L(\Ld)}.
		\end{equation*}
		The corresponding parameter pair belongs to one of the compact sets $K$ considered above. Hence
		\begin{equation*}
			\Lambda(A)f\ne\Lambda(B)f\qquad\text{for every }f\in\mathcal G.
		\end{equation*}
		Thus equality of the voltages for any such $f$ implies equality of the ND maps. The converse is~immediate, and Theorem~\ref{thm:two} gives the equivalence with $A=\Phi^*B$ for some boundary-fixing~map~$\Phi$.
	\end{proof}
	\subsection{Scalar measurements of a single voltage}\label{sub:scalar-data}
	Theorem~\ref{thm:single} uses the entire boundary voltage produced by a single current. If the number of simplices is bounded, finitely many scalar measurements of this voltage suffice. For $f\in\Ld$ and $g=(g_1,\ldots,g_r)\in\Ld^r$, define
	\begin{equation*}
		F_{f,g}(A)=\bigl(\inner{\Lambda(A)f,g_j}\bigr)_{j=1}^r\in\R^r.
	\end{equation*}
	We test the voltage $\Lambda(A)f$ against $g_1,\ldots,g_r$, cf.~\cite[Theorems~2.5 and~2.7]{ASaS}. Our aim is to choose these test functions independently of the conductivity and, when the partition is unknown, independently of the partition itself.
	\Needspace{24\baselineskip}
	\begin{proposition}[Finitely many measurements of a single voltage]\label{prop:finite}
		Fix $f\in\mathcal G$ as in Theorem~\ref{thm:single} and let $N$ be a positive integer. As in~\eqref{eq:parameter}, the numbers of independent matrix entries and boundary coordinates are bounded, respectively, by
		\begin{equation*}
			p=\frac{Nd(d+1)}2\qquad\text{and}\qquad b=\Bigl\lfloor\frac{(d^2-1)(N-1)}{2d-1}\Bigr\rfloor.
		\end{equation*}
		Consider either of the following cases.
		\begin{enumerate}[\upshape(a)]
			\item \emph{Known partition.} Fix a simplicial partition $\T$ with $N$ simplices and take $r=2p$.
			\item \emph{Unknown partition.} Allow all simplicial partitions with at most $N$ simplices and take\linebreak $r=2p+4b$.
		\end{enumerate}
		In each case there is a countable intersection $\mathcal U$ of open dense subsets of $\Ld^r$. This intersection has full measure for every nondegenerate Gaussian measure on $\Ld^r$. Every $g\in\mathcal U$ satisfies the following two assertions.

		\emph{Separation of inequivalent conductivities.} For every pair of admissible partitions $\T_A,\T_B$ and all $A\in W_+(\T_A)$ and $B\in W_+(\T_B)$,
		\begin{equation*}
			F_{f,g}(A)=F_{f,g}(B)\quad\Leftrightarrow\quad\Lambda(A)=\Lambda(B).
		\end{equation*}
		In \textup{(a)}, $\T_A=\T_B=\T$. In \textup{(b)}, the same tuple $g$ works simultaneously for all pairs of partitions, including distinct ones.

		\emph{Lipschitz stability on each fixed partition.} For each admissible partition $\T$, let $\mathcal R_f\subseteq W_+(\T)$ be the open set of full measure from Theorem~\ref{thm:simp-stab}\textup{(c)}. For every compact $\mathcal K\subset\mathcal R_f$, there is a constant $C>0$ such that
		\begin{equation*}
			\norm{A-B}_{W(\T)}\leq C\abs{F_{f,g}(A)-F_{f,g}(B)}
			\qquad\text{for all }A,B\in\mathcal K.
		\end{equation*}
	\end{proposition}
	In \textup{(b)}, Theorem~\ref{thm:single} allows us to choose the current $f$ independently of $N$. Once $N$ is specified, we may also choose the test functions $g_1,\ldots,g_r$ before the partition is known. No common bounds on ellipticity or on the shapes of the simplices are required. The same measurements give Lipschitz stability on each fixed partition $\T$. The regular set $\mathcal R_f$ may depend on $\T$ and $f$, and the stability constant may additionally depend on $\mathcal K$ and $g$. Example~\ref{ex:moving} illustrates why the partition is held fixed in the stability estimate.
	\begin{proof}
		\emph{Scalar measurements as a linear operator.} In Subsection~\ref{sub:single-current} we applied Lemma~\ref{lem:sep-input} to choose the current $f$. We now keep $f$ fixed and apply the same lemma to choose the test functions $g_1,\ldots,g_r$. For a given voltage $h\in\Ld$, define
		\begin{equation*}
			T_h\colon \Ld^r\to\R^r\qquad\text{by}\qquad T_hg=\bigl(\inner{h,g_j}\bigr)_{j=1}^r.
		\end{equation*}
		\Needspace{10\baselineskip}
		We seek a single tuple $g$ such that every nonzero voltage $h$ in either of the following two families has a nonzero inner product with at least one $g_j$. Equivalently, we require
		\begin{equation*}
			T_hg=0\quad\Rightarrow\quad h=0
		\end{equation*}
		for both families.
		\begin{enumerate}[\upshape(i)]
			\item For the separation assertion, we consider voltage differences
			\begin{equation*}
				h=\bigl(\Lambda(A)-\Lambda(B)\bigr)f
				\qquad\text{with}\qquad T_hg=F_{f,g}(A)-F_{f,g}(B).
			\end{equation*}
			\item For stability, we also need injectivity of the derivative of $F_{f,g}$ on the regular set $\mathcal R_f$. We therefore consider the linearized voltages
			\begin{equation*}
				h=\DLambda(A;H_0)f
				\qquad\text{with}\qquad T_hg=\D F_{f,g}(A;H_0),
			\end{equation*}
			where $A\in W_+(\T)$ and $H_0\in W(\T)$ for the same admissible partition $\T$.
		\end{enumerate}

		\emph{Application of Lemma~\ref{lem:sep-input}.} The mapping $h\mapsto T_h$ is linear. By the Cauchy--Schwarz inequality,
		\begin{equation*}
			\abs{T_hg}^2\leq\norm h^2\sum_{j=1}^r\norm{g_j}^2,
		\end{equation*}
		with equality for $g=(h,0,\ldots,0)$. Hence
		\begin{equation*}
			\norm{T_h}_{\mathscr L(\Ld^r,\R^r)}=\norm h.
		\end{equation*}
		For $h\ne0$, the $r$ measurements can be prescribed independently. Indeed, given $c\in\R^r$, taking $g_j=c_jh/\norm h^2$ gives $T_hg=c$. Thus $T_h$ is surjective and has rank $r$.

		To express the linearized voltages in reference coordinates, write $\T=\Psi(\mathcal S)$ as in Subsection~\ref{sub:boundary-vertices}. Since $A$ and $H_0$ are defined on the same partition, we may keep $\Psi$ and hence $z$ fixed. By linearity of the pullback,
		\begin{equation*}
			\Lambda(A+tH_0)=\Lambda_{\mathcal S,z}(\Psi^*A+t\Psi^*H_0)
		\end{equation*}
		for sufficiently small $\abs t$. Differentiating at $t=0$ and applying both sides to $f$ gives
		\begin{equation*}
			\DLambda(A;H_0)f=\DLambda_{\mathcal S,z}(\Psi^*A;\Psi^*H_0)f.
		\end{equation*}
		Thus the two families take the form
		\begin{equation*}
			h=\bigl(\Lambda_{\mathcal S,z}(M)-\Lambda_{\widetilde{\mathcal S},\widetilde z}(\widetilde M)\bigr)f
			\qquad\text{and}\qquad
			h=\DLambda_{\mathcal S,z}(M;H)f,
		\end{equation*}
		respectively. In the second family, $H=\Psi^*H_0\in W(\mathcal S)$.

		In \textup{(a)}, we take $\mathcal S=\T$ and $\Psi=\Id$ throughout. In \textup{(b)}, the two conductivities in a voltage difference may have different partitions, so we consider all pairs of reference partitions. For a linearized voltage, the conductivity and its perturbation share the same partition, so a single reference partition suffices at a time.

		Writing $h=h(\theta)$ in terms of the corresponding parameters, we apply Lemma~\ref{lem:sep-input} with
		\begin{equation*}
			H_1=\Ld^r,\qquad H_2=\R^r
			\qquad\text{and}\qquad
			\Upsilon(\theta)=T_{h(\theta)}.
		\end{equation*}
		By linearity and the norm identity for $T_h$,
		\begin{equation*}
			\norm{\Upsilon(\theta)-\Upsilon(\theta')}_{\mathscr L(\Ld^r,\R^r)}
			=\norm{h(\theta)-h(\theta')}.
		\end{equation*}
		Thus Subsection~\ref{sub:boundary-motion} gives Lipschitz continuity in the matrix entries and $1/2$-H\"older continuity in the boundary coordinates, as required by Lemma~\ref{lem:sep-input}.

		\emph{Removing one matrix parameter.} In \textup{(a)}, both families initially involve $2p$ matrix entries and no boundary coordinates, so $m+2\ell=2p=r$. Lemma~\ref{lem:sep-input} requires the strict inequality $m+2\ell<r$. We therefore remove one matrix parameter by scaling.

		Since we only need to determine whether $T_hg$ vanishes, multiplying $h$ by a nonzero scalar does not affect the choice of $g$. Indeed, for $c\ne0$,
		\begin{equation*}
			T_{ch}g=cT_hg\qquad\text{and hence}\qquad \Ker T_{ch}=\Ker T_h.
		\end{equation*}
		Fix the boundary coordinates $z$ and let $t>0$. Since $L_{tM}^{-1}=t^{-1}L_M^{-1}$ and $L_{tH}=tL_H$, the formulas in Subsections~\ref{sub:boundary-vertices} and~\ref{sub:boundary-motion} give
		\begin{equation*}
			\Lambda_{\mathcal S,z}(tM)=t^{-1}\Lambda_{\mathcal S,z}(M)
		\end{equation*}
		and
		\begin{equation*}
			\DLambda_{\mathcal S,z}(tM;tH)f=t^{-1}\DLambda_{\mathcal S,z}(M;H)f.
		\end{equation*}
		In the first family we scale both $M$ and $\widetilde M$ by $t$, and in the second we scale both $M$ and $H$ by $t$. In either case $h$ is multiplied by $t^{-1}$, leaving $\Ker T_h$ unchanged.

		Recall from the notation following~\eqref{eq:coefficient} that $M_1$ is the conductivity matrix on the first simplex of $\mathcal S$. Since $M_1$ is positive definite, we may take $t=1/\operatorname{tr}M_1$. We can therefore restrict both families to $\operatorname{tr}M_1=1$. The last diagonal entry of $M_1$ is then determined by the other $d-1$ diagonal entries, leaving at most $2p-1$ free matrix entries. Since the eliminated entry depends affinely on the remaining entries, the continuity estimates in the remaining parameters are preserved.

		\emph{Counting the remaining parameters.} Since scaling may change the ellipticity bounds, we impose the bounds indexed by $k$ after normalization. In the second family we also require $\norm H_{W(\mathcal S)}\leq k$. As in Subsection~\ref{sub:single-current}, we exclude zero voltages by requiring $\norm h\geq1/j$ for a positive integer $j$. Since $\operatorname{tr}M_1$ and $\norm h$ depend continuously on the parameters, these two restrictions define closed subsets of the compact parameter sets, which are therefore themselves compact.

		In \textup{(a)}, the partition is prescribed, so there are no boundary coordinates to vary. Consequently,
		\begin{equation*}
			m+2\ell\leq2p-1<r.
		\end{equation*}
		\Needspace{5\baselineskip}
		In \textup{(b)}, the boundary vertices of two partitions in the same class may occupy different positions. A voltage difference therefore involves two independent sets of boundary coordinates $z$ and $\widetilde z$. For a linearized voltage, $z$ varies with the partition but is held fixed when differentiating with respect to $M$. Thus the boundary coordinates are counted only once. The trace normalization imposes no condition~on~$H$.

		\Needspace{8\baselineskip}
		Writing $p_{\mathcal S}=\dim W(\mathcal S)\leq p$, we obtain the following parameter counts in \textup{(b)}.
		\begin{center}
			\small
			\begin{tabular}{@{}lccc@{}}
				\toprule
				Family & Matrix entries $m$ & Boundary coordinates $\ell$ & Upper bound on $m+2\ell$\\
				\midrule
				Voltage differences & $p_{\mathcal S}+p_{\widetilde{\mathcal S}}-1$ & $b_{\mathcal S}+b_{\widetilde{\mathcal S}}$ & $2p-1+4b$\\
				Linearized voltages & $2p_{\mathcal S}-1$ & $b_{\mathcal S}$ & $2p-1+2b$\\
				\bottomrule
			\end{tabular}
		\end{center}
		Each boundary coordinate contributes twice to the rank condition because of the H\"older exponent $1/2$ in~\eqref{eq:holder}. The table therefore gives
		\begin{equation*}
			m+2\ell\leq2p-1+4b=r-1
		\end{equation*}
		for both families, as required by Lemma~\ref{lem:sep-input}.

		\emph{Choosing the test functions.} For each nonempty compact parameter set, Lemma~\ref{lem:sep-input} gives an open dense set of tuples $g$ for which $T_hg\ne0$ for every voltage represented by that set. As in Subsection~\ref{sub:single-current}, intersect these sets over both families, the finitely many reference partitions or pairs and all positive integers $k,j$. This countable intersection $\mathcal U$ is dense and has full measure for every nondegenerate Gaussian measure on $\Ld^r$.

		Given a nonzero voltage $h$ in either family, choose $k$ large enough for the normalized parameters and then $j$ large enough that $\norm{t^{-1}h}\geq1/j$. For every $g\in\mathcal U$ we therefore have
		\begin{equation*}
			0\ne T_{t^{-1}h}g=t^{-1}T_hg.
		\end{equation*}
		Thus $g$ detects every nonzero voltage difference and every nonzero linearized voltage. For the first family this gives
		\begin{equation*}
			F_{f,g}(A)=F_{f,g}(B)
			\quad\Leftrightarrow\quad
			\Lambda(A)f=\Lambda(B)f
			\quad\Leftrightarrow\quad
			\Lambda(A)=\Lambda(B),
		\end{equation*}
		where the last equivalence follows from Theorem~\ref{thm:single}.

		\emph{Stability on a fixed partition.} Fix $g\in\mathcal U$, a partition $\T$ in the indicated class and a nonempty compact set $\mathcal K\subset\mathcal R_f$.

		For $A,B\in\mathcal K$, equality of the measurement vectors implies $\Lambda(A)=\Lambda(B)$ by the separation assertion. Since $A\in\mathcal R_f\subseteq\mathcal R$ satisfies the jump condition~\eqref{eq:jump}, Theorem~\ref{thm:jump} gives $A=B$.

		For $A\in\mathcal K$ and nonzero $H_0\in W(\T)$, Theorem~\ref{thm:simp-stab}\textup{(c)}, proved independently in Subsection~\ref{sub:regular}, gives
		\begin{equation*}
			h=\DLambda(A;H_0)f\ne0.
		\end{equation*}
		By the choice of $g$ for the second family of voltages,
		\begin{equation*}
			\D F_{f,g}(A;H_0)=T_hg\ne0.
		\end{equation*}
		Thus the derivative of $F_{f,g}$ is injective at every point of $\mathcal K$. Since $F_{f,g}$ is continuously differentiable by Subsection~\ref{sub:variational}, Lemma~\ref{lem:compact} with $\mathcal Y=\R^r$ gives the desired stability estimate.
	\end{proof}
	If the boundary triangulation is prescribed, including the positions of its vertices, both conclusions of Proposition~\ref{prop:finite}\textup{(b)} hold with $r=2p$, just as in \textup{(a)}. The same test functions work for every admissible triangulation of the interior.

	Indeed, in the construction of Subsection~\ref{sub:boundary-vertices} we now require each boundary vertex to be matched to itself. Numbering the boundary vertices first in a fixed order shows as before that only finitely many classes occur. By affine interpolation, $\Psi$ fixes $\bdy$ pointwise. Thus $\Lambda(A)=\Lambda(\Psi^*A)$ and Lemma~\ref{lem:sep-input} applies to both families with $\ell=0$, since
	\begin{equation*}
		m+2\ell=m\leq2p-1<2p.
	\end{equation*}
	Intersecting over both families, all reference partitions and pairs of reference partitions, and all positive integers $k,j$ gives a single tuple of $2p$ test functions valid for all such partitions.
	\Needspace{12\baselineskip}
	\begin{example}[A moving interface]\label{ex:moving}
		Let $\Omega$ be the interior of the tetrahedron with vertices $0,\ee_1,\ee_2,\ee_3$. For $0<t<1$, divide $\Omega$ into two tetrahedra along the triangle with vertices $t\ee_1,\ee_2,\ee_3$, cf.~Figure~\ref{fig:moving}.

		Denote the resulting partition by $\T_t$ and let $P_t$ be the open tetrahedron with vertices $0,t\ee_1,\ee_2,\ee_3$. For fixed $M_1,M_2\in\Sympp$ with $\det M_1\ne\det M_2$, put
		\begin{equation*}
			A_t=M_2+(M_1-M_2)\chi_{P_t}.
		\end{equation*}
		The moving vertex $t\ee_1$ lies on the intersection of the boundary planes $x_2=0$ and $x_3=0$. Its only free coordinate is therefore $t$. For $d=3$ and $N=2$, we have $p=12$ and $b=1$, so Proposition~\ref{prop:finite}\textup{(b)} gives $r=2p+4b=28$ measurements valid simultaneously for all partitions with at most two tetrahedra.

		\emph{Identification of the interface.} By Proposition~\ref{prop:finite}\textup{(b)}, it suffices to show that distinct values of $t$ give distinct ND maps. We do this by showing that the ND map determines the integral of the determinant of the conductivity.

		If two conductivities $A$ and $B$ have identical full ND maps, Theorem~\ref{thm:two} gives $A=\Phi^*B$ for a boundary-fixing map $\Phi$. Taking determinants in the pullback formula~\eqref{eq:pull} with $d=3$ gives
		\begin{equation*}
			\det A=\det(\DPhi)(\det B)\circ\Phi.
		\end{equation*}
		Consequently, a change of variables gives
		\begin{equation*}
			\int_\Omega\det A\,\di x=\int_\Omega\det B\,\di x.
		\end{equation*}
		The tetrahedra $P_t$ and $\Omega$ share the base with vertices $0,\ee_2,\ee_3$ and have respective heights $t$~and~$1$. Thus $\abs{P_t}=t\abs\Omega$, giving
		\begin{equation*}
			\int_\Omega\det A_t\,\di x=\bigl(t\det M_1+(1-t)\det M_2\bigr)\abs{\Omega}.
		\end{equation*}
		This expression is strictly monotone in $t$. Thus distinct interface positions give distinct ND maps and hence distinct measurement vectors $F_{f,g}(A_t)$. For instance, taking $M_1=2I$ and $M_2=I$ gives the integral $(1+7t)\abs{\Omega}$, cf.~Figure~\ref{fig:moving}.

		\begin{figure}[htbp]
			\centering
			\includegraphics[width=.90\linewidth]{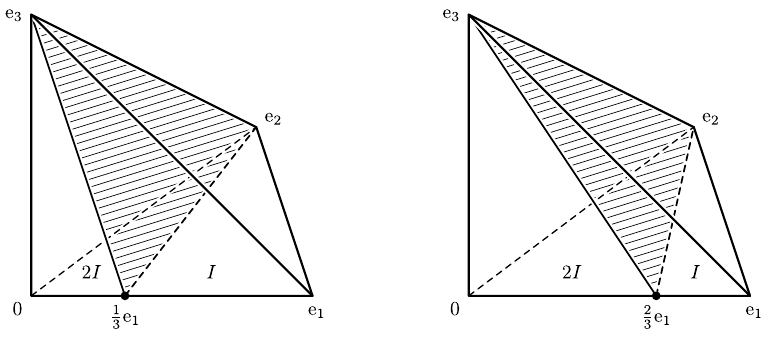}
			\caption{Example~\ref{ex:moving} with $M_1=2I$ and $M_2=I$. As $t$ increases from $1/3$ to $2/3$, the hatched interface moves and the volume of $P_t$ doubles.}\label{fig:moving}
		\end{figure}
		\Needspace{15\baselineskip}
		\emph{Failure of $L^\infty$ stability across partitions.} For $t\in[1/3,2/3]$, take $\T_{1/2}$ as the reference partition. Define $\Psi_t$ by mapping $\ee_1/2$ to $t\ee_1$, fixing the four original vertices and interpolating affinely on each tetrahedron.

		The Jacobian matrix $\D\Psi_t$ is constant on each tetrahedron of $\T_{1/2}$. These two matrices depend affinely on $t$, and their determinants are the volume ratios $2t$ on $P_{1/2}$ and $2(1-t)$ on the other tetrahedron. Both determinants are at least $2/3$, so the Jacobian matrices and their inverses are uniformly bounded. Since $\Omega$ is convex, this gives uniform Lipschitz bounds for $\Psi_t$ and $\Psi_t^{-1}$.

		The pulled-back matrices $\Psi_t^*A_t$ are uniformly elliptic and depend smoothly, hence Lipschitz continuously, on $t$ in this interval. Since the only varying boundary coordinate is $t$, estimate~\eqref{eq:holder}~gives
		\begin{equation*}
			\begin{aligned}
				\norm{\Lambda(A_s)-\Lambda(A_t)}_{\mathscr L(\Ld)}&\leq C\bigl(\abs{s-t}+\abs{s-t}^{1/2}\bigr)\\
				&\leq 2C\abs{s-t}^{1/2}.
			\end{aligned}
		\end{equation*}
		For $s<t$ we have $P_s\subset P_t$. The conductivities differ only on $P_t\setminus P_s$, whose volume is $(t-s)\abs\Omega$. However small this positive volume becomes, the difference there remains $M_1-M_2$. Hence, by Subsection~\ref{sub:notation},
		\begin{equation*}
			\norm{A_s-A_t}_{L^\infty(\Omega)}=\norm{M_1-M_2}_{\mathscr L(\R^3)}>0.
		\end{equation*}
		Thus arbitrarily small displacements of the interface produce a fixed positive distance between the conductivities, while the corresponding ND maps approach one another.

		\emph{Restriction to the regular sets.} The failure of $L^\infty$ stability persists even if each conductivity belongs to the regular set of its own partition. Fix $f\in\mathcal G$ and choose distinct $t_j\in(1/3,1/2)$ tending to $1/2$. We seek a single pair of matrices $M_1,M_2$ for which $A_{1/2}$ and all the $A_{t_j}$ belong to their respective regular sets.

		For each $t$, let $\mathcal R_f(t)$ consist of the pairs $(M_1,M_2)$ for which $A_t$ belongs to the regular set of Theorem~\ref{thm:simp-stab}\textup{(c)} on $\T_t$. By that theorem, each $\mathcal R_f(t)$ has full Lebesgue measure in $(\Sympp)^2$. Hence so does the countable intersection
		\begin{equation*}
			\mathcal R_f(1/2)\cap\bigcap_{j=1}^\infty\mathcal R_f(t_j).
		\end{equation*}
		We may therefore choose a pair $(M_1,M_2)$ in this intersection arbitrarily close to $(2I,I)$, with unequal determinants. For this fixed pair, the preceding estimates give convergence of the full ND maps while the $L^\infty(\Omega)$ distance between the conductivities remains fixed and positive.
	\end{example}

	\clearpage
	\part{Lipschitz stability on simplicial partitions}\label{part:stability}

	Fix $\Gamma=\bdy$ and a simplicial partition $\T$. Recall from Subsection~\ref{sub:identity-nonlinear} that the conductivities in $W_+(\T)$ with the full ND map of $I$ form a smooth manifold $\cM$. For $B\in\cM$, the tangent space $T_B\cM$ consists of the derivatives $A'(0)$ of smooth curves $A(t)$ in $\cM$ with $A(0)=B$. In Section~\ref{sec:simp-stab} we identify $T_B\cM$ with the linearized kernel at $B$ to prove the distance estimate in Theorem~\ref{thm:simp-stab}\textup{(a)}. Section~\ref{sec:stability} combines uniqueness under the jump condition with real analyticity to prove parts~\textup{(b)} and~\textup{(c)}.

	\section{The linearized kernel and stability at the identity}\label{sec:simp-stab}

	For the $d$ coordinate currents we separate infinitesimal changes of variables from perturbations that leave the interior potentials unchanged to first order. Fourier analysis excludes the latter for the full linearized ND map.

	\subsection{The kernel at the identity}\label{sub:identity-linearized}

	Recall from Section~\ref{sec:coord} that the current $f_p=\nu\cdot p$ gives $\nabla u_{f_p}^I=p$ for $p\in\R^d$. For $H\in W(\T)$ let $\dot u_p^H\in H^1_\diamond(\Omega)$ denote the variation of $u_{f_p}^A$ at $A=I$ in the direction $H$. Differentiating~\eqref{eq:weak} and taking the trace gives
	\begin{equation}\label{eq:var}
		\int_\Omega(\nabla\dot u_p^H+Hp)\cdot\nabla q\,\di x=0
		\qquad\text{for all }q\in H^1(\Omega)
		\qquad\text{and}\qquad
		\dot u_p^H|_{\bdy}=\DLambda(I;H)f_p.
	\end{equation}
	Let $\V$ denote the space of continuous piecewise affine vector fields $V_w$ in~\eqref{eq:vertices} vanishing on $\bdy$. We use the operator $\cL V=(\dv V)I-\D V-(\D V)^{\tpose}$ from~\eqref{eq:kernel} and the space $\Z(\T)$ defined in~\eqref{eq:Z}.
	\begin{proposition}\label{prop:coord-linear}
		Let $H\in W(\T)$. The equalities
		\begin{equation*}
			\DLambda(I;H)f_{\ee_j}=0\qquad\text{for }j=1,\ldots,d
		\end{equation*}
		hold if and only if
		\begin{equation*}
			H=\cL V+K\qquad\text{with}\qquad V\in\V\quad\text{and}\quad K\in\Z(\T).
		\end{equation*}
		The representation is unique, so the kernel for the coordinate currents is $\cL\V\oplus\Z(\T)$.
	\end{proposition}
	\begin{proof}
		\emph{The two types of perturbations.} For $V\in\V$ and small $\abs t$, $\Id+tV$ corresponds to an admissible displacement. Set $A(t)=(\Id+tV)^*I$. Invariance under changes of variables gives
		\begin{equation*}
			\Lambda(A(t))=\Lambda(I)\qquad\text{and}\qquad u_{f_p}^{A(t)}=u_{f_p}^I+t\,p\cdot V.
		\end{equation*}
		Since $A'(0)=\cL V$ by~\eqref{eq:pull}, differentiation yields
		\begin{equation*}
			\DLambda(I;\cL V)=0\qquad\text{and}\qquad\dot u_p^{\cL V}=p\cdot V.
		\end{equation*}
		For $K\in W(\T)$, comparison of~\eqref{eq:Z} and~\eqref{eq:var} gives
		\begin{equation*}
			K\in\Z(\T)\quad\Leftrightarrow\quad\dot u_p^K=0\quad\text{for all }p\in\R^d,
		\end{equation*}
		by uniqueness of the solution with zero boundary mean.

		Thus for $H=\cL V+K$ as above, $\dot u_p^H=p\cdot V$ has zero trace for every $p$. Moreover,
		\begin{equation*}
			V=(\dot u_{\ee_1}^H,\ldots,\dot u_{\ee_d}^H)^{\tpose}\qquad\text{and}\qquad K=H-\cL V.
		\end{equation*}
		This proves uniqueness.

		\emph{Affine continuation.} Conversely, suppose that the $d$ measured variations vanish and define $V$ as above. Then $V$ has zero trace and $\dot u_p^H=p\cdot V$ for every $p\in\R^d$ by linearity.

		As in Proposition~\ref{prop:coordinate}, we continue affine solutions across facets. By~\eqref{eq:var}, $\dot u_p^H$ is harmonic on each simplex, with zero trace and constant normal derivative $-\nu\cdot Hp$ on each boundary facet. Subtracting the affine function with these data and applying Lemma~\ref{lem:ucp}\textup{(b)} gives affinity on the adjacent simplex.

		If $\dot u_p^H$ is affine on $P$, its trace on a shared facet is affine from either side by $H^1$ regularity. For the neighboring simplex $P'$ and a common unit normal $\nu$, continuity of the normal component of $\nabla\dot u_p^H+Hp$ in~\eqref{eq:var} gives
		\begin{equation*}
			\de_\nu(\dot u_p^H|_{P'})=\de_\nu(\dot u_p^H|_P)+\nu\cdot\bigl((H|_P-H|_{P'})p\bigr).
		\end{equation*}
		The normal derivative is therefore constant on this facet from $P'$ as well. Continuing across facets gives piecewise affinity of $V$. Its zero extension has bounded weak gradient, so $V$ has a continuous representative in $\V$. Thus
		\begin{equation*}
			\dot u_p^{H-\cL V}=\dot u_p^H-p\cdot V=0\qquad\text{for all }p\in\R^d.
		\end{equation*}
		Hence $H-\cL V\in\Z(\T)$, completing the proof.
	\end{proof}
	\begin{proof}[Proof of Theorem~\ref{thm:identity}, linearized part]
		By Proposition~\ref{prop:coord-linear} and invariance under changes of variables, it remains to show that $K\in\Z(\T)$ and $\DLambda(I;K)=0$ imply $K=0$. We use a Fourier argument, cf.~\cite{CF,Sylvester}. Extend $K$ by zero outside $\Omega$ and write
		\begin{equation*}
			\widehat K(\xi)=\int_\Omega K(x)\exp(\I\xi\cdot x)\,\di x.
		\end{equation*}
		Testing~\eqref{eq:Z} with the real and imaginary parts of the exponential gives, by symmetry of $K$,
		\begin{equation*}
			p^{\tpose}\widehat K(\xi)\xi=0\quad\text{for all }p\in\R^d\qquad\text{and hence}\qquad\widehat K(\xi)\xi=0.
		\end{equation*}

		For $\xi\ne0$ it remains to determine the restriction of $\widehat K(\xi)$ to $\xi^\perp$. By~\eqref{eq:derivative} and $\DLambda(I;K)=0$,
		\begin{equation*}
			\int_\Omega(K\nabla u)\cdot\overline{\nabla v}\,\di x=0
		\end{equation*}
		for all entire harmonic $u,v$. Their normal derivatives have zero mean by the divergence theorem and recover $u,v$ up to constants, allowing complex currents by linearity.

		To obtain the Fourier factor $\exp(\I\xi\cdot x)$, take
		\begin{equation*}
			u=\exp(\zeta\cdot x)\qquad\text{and}\qquad v=\exp(-\zeta\cdot x).
		\end{equation*}
		Since $u\overline v=\exp(2\I\operatorname{Im}\zeta\cdot x)$, we set $\zeta=\eta+\I\xi/2$ with $\eta\in\R^d$. Harmonicity requires $\zeta\cdot\zeta=0$, which is equivalent to
		\begin{equation*}
			\eta\perp\xi\qquad\text{and}\qquad\abs\eta=\abs\xi/2.
		\end{equation*}
		By symmetry of $\widehat K(\xi)$ and the identity $\widehat K(\xi)\xi=0$, the integral identity becomes
		\begin{equation*}
			0=-\zeta^{\tpose}\widehat K(\xi)\overline\zeta=-\eta^{\tpose}\widehat K(\xi)\eta.
		\end{equation*}

		Since $\eta$ can be chosen in every direction in $\xi^\perp$, homogeneity and polarization show that $\widehat K(\xi)$ vanishes on $\xi^\perp\times\xi^\perp$. Together with $\widehat K(\xi)\xi=0$, this gives $\widehat K(\xi)=0$ for every nonzero $\xi$, and hence also at zero by continuity. Fourier uniqueness proves $K=0$.
	\end{proof}

	\subsection{Stability relative to the family with identical data}\label{sub:relative}

	To detect tangent perturbations in the kernel of the linearized ND map, we augment $\Lambda$ by the smooth left inverse $\Xi$ from Subsection~\ref{sub:identity-nonlinear}. Comparing conductivities with the same value of $\Xi$ then eliminates the interior data.
	\begin{proof}[Proof of Theorem~\ref{thm:simp-stab}\textup{(a)}]
		\emph{Identification of the kernel.} Fix $B=\Phi_w^*I\in\cM$ and write $\T_w=\Phi_w(\T)$. Since $\Phi_w$ is a boundary-fixing homeomorphism that is affine on each simplex, $\T_w$ is a conforming simplicial partition with the same number $n$ of interior vertices as $\T$.

		The pushforward by $\Phi_w$ is a linear isomorphism
		\begin{equation*}
			W(\T)\to W(\T_w),\qquad H\mapsto(\Phi_w)_*H.
		\end{equation*}
		For $H\in W(\T)$ and sufficiently small $\abs t$, invariance under changes of variables gives
		\begin{equation*}
			\Lambda(B+tH)=\Lambda\bigl(I+t(\Phi_w)_*H\bigr).
		\end{equation*}
		Differentiating at $t=0$ yields
		\begin{equation*}
			\DLambda(B;H)=\DLambda\bigl(I;(\Phi_w)_*H\bigr).
		\end{equation*}
		Thus the pushforward identifies the linearized kernel at $B$ on $\T$ with that at $I$ on $\T_w$. By Theorem~\ref{thm:identity} applied to $\T_w$, both kernels have dimension $dn$.

		Differentiating the constant restriction of $\Lambda$ to $\cM$ gives
		\begin{equation*}
			T_B\cM\subseteq\Ker\bigl(\DLambda(B;\,\cdot\,)|_{W(\T)}\bigr).
		\end{equation*}
		By Theorem~\ref{thm:identity} the manifold $\cM$ also has dimension $dn$, so the inclusion is an equality.

		\emph{Local stability.} By the smooth parametrization of $\cM$, every $H\in T_B\cM$ can be written as
		\begin{equation*}
			H=\frac{\di}{\di t}\bigg|_{t=0}\Phi_{w+tv}^*I\qquad\text{for some }v\in(\R^d)^n.
		\end{equation*}
		Differentiating $\Xi(\Phi_{w+tv}^*I)=w+tv$ gives $\D\Xi(B;H)=v$, proving injectivity on $T_B\cM$.

		Thus $\widetilde{\mathcal F}(A)=(\Lambda(A),\Xi(A))$ has an injective derivative at $B$. Equip its target space
		\begin{equation*}
			\mathcal Y=\mathscr L(L^2_\diamond(\bdy))\times(\R^d)^n
			\qquad\text{with the norm}\qquad
			\norm{(K,w)}_{\mathcal Y}=\norm{K}_{\mathscr L(L^2_\diamond(\bdy))}+\abs w.
		\end{equation*}
		By compactness of the unit sphere of $W$, there exists $b>0$ such that
		\begin{equation*}
			\norm{\D\widetilde{\mathcal F}(B;H)}_{\mathcal Y}\geq b\norm H_W\qquad\text{for all }H\in W.
		\end{equation*}
		By continuity of the derivative, choose a ball about $B$ in $W_+$ on which the derivative differs from $\D\widetilde{\mathcal F}(B;\,\cdot\,)$ by at most $b/2$ in $\mathscr L(W,\mathcal Y)$. Integrating this difference along the segment from $A'$ to $A$ in the ball gives
		\begin{equation*}
			\norm{\widetilde{\mathcal F}(A)-\widetilde{\mathcal F}(A')-\D\widetilde{\mathcal F}(B;A-A')}_{\mathcal Y}\leq\tfrac b2\norm{A-A'}_W.
		\end{equation*}
		For $A$ sufficiently close to $B$, continuity of $\Xi$ and openness of the set of admissible displacements ensure that $A'=\Phi_{\Xi(A)}^*I$ belongs to the same ball. Since $\Xi(A')=\Xi(A)$ and $\Lambda(A')=\Lambda(I)$, the two estimates give
		\begin{equation*}
			\begin{aligned}
				\tfrac b2\dist_W(A,\cM)&\leq\tfrac b2\norm{A-A'}_W\\
				&\leq\norm{\widetilde{\mathcal F}(A)-\widetilde{\mathcal F}(A')}_{\mathcal Y}\\
				&=\norm{\Lambda(A)-\Lambda(I)}_{\mathscr L(L^2_\diamond(\bdy))}.
			\end{aligned}
		\end{equation*}

		\emph{Uniformity on compact sets.} By Theorem~\ref{thm:identity}, $\cM$ is relatively closed in $W_+$. Hence $\mathcal K\cap\cM$ is compact and covered by finitely many neighborhoods on which the preceding estimate holds. The points of $\mathcal K$ outside these neighborhoods form a compact set disjoint from $\cM$. On this set, the distance to $\cM$ is bounded and, by continuity and Theorem~\ref{thm:identity}, $\norm{\Lambda(A)-\Lambda(I)}_{\mathscr L(L^2_\diamond(\bdy))}$ is bounded away from zero. This proves~\eqref{eq:transverse}.
	\end{proof}

	\section{Generic stability for the full ND map and for one current}\label{sec:stability}

	Under~\eqref{eq:jump}, Theorems~\ref{thm:single} and~\ref{thm:jump} give uniqueness for the full ND map and for a single current $f\in\mathcal G$. We give a stability criterion on compact sets and show that the maps $A\mapsto\Lambda(A)$ and $A\mapsto\Lambda(A)f$ have injective derivatives at almost every $A\in W_+$.

	\subsection{Uniform lower bounds on compact sets}\label{sub:compact}

	We state the compactness argument for a general continuously differentiable mapping, since we will also use it in Parts~\ref{part:unique} and~\ref{part:reg}, cf.~\cite{Bourgeois} and~\cite[Theorem~2.1]{AAS}. For the relative compactness of normalized differences see also~\cite[Lemma~6.3]{ASaS}.
	\begin{lemma}\label{lem:compact}
		Fix a partition $\mathcal P$ and let $\mathcal Y$ be a Banach space. Suppose that
		\begin{equation*}
			\mathcal F\colon W_+\to\mathcal Y
		\end{equation*}
		is continuously differentiable. Let $\mathcal K\subset W_+$ be nonempty and compact, and suppose that
		\begin{enumerate}[\upshape(i)]
			\item $\mathcal F$ is injective on $\mathcal K$,
			\item $\D\mathcal F(X;\,\cdot\,)$ is injective on $W$ for every $X\in\mathcal K$.
		\end{enumerate}
		Then there exists $c>0$ such that
		\begin{equation*}
			\norm{\D\mathcal F(X;H)}_{\mathcal Y}\geq c\norm H_W
			\qquad\text{and}\qquad
			\norm{\mathcal F(Y)-\mathcal F(X)}_{\mathcal Y}\geq c\norm{Y-X}_W
		\end{equation*}
		for all $X,Y\in\mathcal K$ and $H\in W$.
	\end{lemma}
	\begin{proof}
		By homogeneity take $\norm H_W=1$ in the first estimate. For distinct $X,Y\in\mathcal K$ in the second, set
		\begin{equation*}
			t=\norm{Y-X}_W\qquad\text{and}\qquad H=\frac{Y-X}{t}.
		\end{equation*}
		Thus both estimates follow from a uniform positive lower bound on the norm of
		\begin{equation*}
			\mathcal Q(X,H,t)=
			\begin{cases}
				\displaystyle\frac{\mathcal F(X+tH)-\mathcal F(X)}{t} & \text{if }t>0,\\[6pt]
				\D\mathcal F(X;H) & \text{if }t=0,
			\end{cases}
		\end{equation*}
		over the set
		\begin{equation*}
			\mathcal D_{\mathcal K}=\bigl\{\,(X,H,t):X,X+tH\in\mathcal K,\ \norm H_W=1,\ t\geq0\,\bigr\}.
		\end{equation*}
		Since $W$ is finite-dimensional, its unit sphere is compact. Moreover,
		\begin{equation*}
			0\leq t=\norm{X+tH-X}_W\leq\operatorname{diam}_W\mathcal K.
		\end{equation*}
		Hence $\mathcal D_{\mathcal K}$ is a closed subset of a compact set.

		Since $W_+$ is convex, the entire segment from $X$ to $X+tH$ lies in $W_+$, even though $\mathcal K$ need not be convex. The fundamental theorem of calculus therefore gives
		\begin{equation*}
			\mathcal Q(X,H,t)=\int_0^1\D\mathcal F(X+stH;H)\,\di s.
		\end{equation*}
		This formula includes $t=0$, so $\mathcal Q$ is continuous. It never vanishes by \textup{(i)} for $t>0$ and \textup{(ii)} for $t=0$. Hence
		\begin{equation}\label{eq:uniform-derivative}
			c=\min_{(X,H,t)\in\mathcal D_{\mathcal K}}\norm{\mathcal Q(X,H,t)}_{\mathcal Y}>0.
		\end{equation}
		This proves both estimates.
	\end{proof}

	\subsection{Injectivity of the derivative outside a set of measure zero}\label{sub:regular}
	\begin{proof}[Proof of Theorem~\ref{thm:simp-stab}\textup{(b)} and \textup{(c)}]
		Fix $f\in\mathcal G$ and let $\mathcal U\subset W_+$ be the open set of full measure defined by~\eqref{eq:jump}. Let $\mathcal F$ denote either of the maps
		\begin{equation*}
			\mathcal F(A)=\Lambda(A)\in\mathscr L(\Ld)
			\qquad\text{or}\qquad
			\mathcal F(A)=\Lambda(A)f\in\Ld.
		\end{equation*}
		In either case, $\mathcal F$ is injective on $\mathcal U$ by Theorems~\ref{thm:single} and~\ref{thm:jump} and real analytic on $W_+$ by Subsection~\ref{sub:variational}. Write $\mathcal Y$ for the corresponding data space.

		\emph{Reduction to scalar measurements.} To apply the implicit function theorem, we select finitely many measurements that locally preserve the derivative's kernel.

		Let $A_0$ be any point where $\D\mathcal F$ attains its maximum rank $k$ on $\mathcal U$. If $k=0$, then $\mathcal F$ is constant on every ball in $\mathcal U$, contrary to injectivity. Choose a basis of the $k$-dimensional space
		\begin{equation*}
			E=\Ran\D\mathcal F(A_0;\,\cdot\,).
		\end{equation*}
		By the Hahn--Banach theorem, its coordinate functionals extend to bounded linear functionals $\ell_1,\ldots,\ell_k$ on $\mathcal Y$. Define
		\begin{equation*}
			G\colon W_+\to\R^k
			\qquad\text{by}\qquad
			G(A)=\bigl(\ell_1(\mathcal F(A)),\ldots,\ell_k(\mathcal F(A))\bigr).
		\end{equation*}
		Since $\D G(A_0;H)$ gives the coordinates of $\D\mathcal F(A_0;H)$ in the chosen basis, $\D G(A_0;\,\cdot\,)$ has rank $k$. In a fixed basis of $W$, some $k\times k$ submatrix of $\D G(A_0;\,\cdot\,)$ has nonzero determinant. By continuity, this determinant remains nonzero for $A$ sufficiently close to $A_0$ in $\mathcal U$, so $\D G(A;\,\cdot\,)$ still has rank $k$.

		Since $\D G$ factors through $\D\mathcal F$ and $k$ is maximal, throughout this neighborhood we have
		\begin{equation*}
			k=\rank\D G(A;\,\cdot\,)\leq\rank\D\mathcal F(A;\,\cdot\,)\leq k.
		\end{equation*}
		The kernel of $\D\mathcal F$ is contained in that of $\D G$, so the rank-nullity theorem gives
		\begin{equation*}
			\Ker\D G(A;\,\cdot\,)=\Ker\D\mathcal F(A;\,\cdot\,).
		\end{equation*}

		\emph{Maximal rank.} If $k<\dim W$, surjectivity of $\D G(A_0;\,\cdot\,)$ and the implicit function theorem imply that
		\begin{equation*}
			\{\,A\in\mathcal U:G(A)=G(A_0)\,\}
		\end{equation*}
		is a smooth manifold of dimension $\dim W-k>0$ near $A_0$. It therefore contains a nonconstant smooth curve $A(t)$ through $A_0$ within the neighborhood where the kernels coincide.

		Differentiating $G(A(t))=G(A_0)$ gives
		\begin{equation*}
			A'(t)\in\Ker\D G(A(t);\,\cdot\,)=\Ker\D\mathcal F(A(t);\,\cdot\,).
		\end{equation*}
		Hence, by the chain rule,
		\begin{equation*}
			\frac{\di}{\di t}\mathcal F(A(t))=\D\mathcal F(A(t);A'(t))=0.
		\end{equation*}
		Thus $\mathcal F$ is constant along the curve, contradicting injectivity on $\mathcal U$. Consequently, $k=\dim W$ and $\D\mathcal F(A_0;\,\cdot\,)$ is injective.

		As $A_0$ was arbitrary among points of maximal rank, the derivative remains injective on an open neighborhood of each such point.

		\emph{Injectivity almost everywhere.} Keeping the functionals chosen at $A_0$ and fixing a basis of $W$, we see that the determinant
		\begin{equation*}
			q(A)=\det\bigl(\D G(A;\,\cdot\,)\bigr)
		\end{equation*}
		is real analytic on $W_+$ and satisfies $q(A_0)\ne0$. Since $W_+$ is connected by convexity, the zero set of $q$ has Lebesgue measure zero~\cite{Mityagin}.

		The factorization of $\D G$ through $\D\mathcal F$ holds on all of $W_+$, so
		\begin{equation*}
			\{\,A\in W_+:\Ker\D\mathcal F(A;\,\cdot\,)\ne\{0\}\,\}
			\subseteq\{\,A\in W_+:q(A)=0\,\}.
		\end{equation*}
		Thus the derivative of $\mathcal F$ is injective almost everywhere in $W_+$.

		\emph{Lipschitz stability.} For the two choices of $\mathcal F$, define
		\begin{equation*}
			\mathcal R=\{\,A\in\mathcal U:H\mapsto\DLambda(A;H)\text{ is injective on }W\,\}
		\end{equation*}
		and
		\begin{equation*}
			\mathcal R_f=\{\,A\in\mathcal U:H\mapsto\DLambda(A;H)f\text{ is injective on }W\,\}.
		\end{equation*}
		Both sets are open and have full measure in $W_+$, since the same holds for $\mathcal U$ by Theorem~\ref{thm:jump}. Moreover, $\mathcal R_f\subseteq\mathcal R$, since
		\begin{equation*}
			\DLambda(A;H)=0\quad\Rightarrow\quad\DLambda(A;H)f=0.
		\end{equation*}
		Lemma~\ref{lem:compact} now gives~\eqref{eq:two-point} and~\eqref{eq:single-stab} on compact subsets of $\mathcal R$ and $\mathcal R_f$, respectively. The current $f$ can be chosen independently of $\T$, although $\mathcal R_f$ may depend on both $\T$ and $f$.
	\end{proof}
	\emph{Dependence on the compact set for a fixed partition.} If $\T$ has an interior vertex, the manifold $\cM$ has positive dimension by Theorem~\ref{thm:identity}. We may therefore choose $B\in\cM$ sufficiently close to $I$ that
	\begin{equation*}
		B\ne I,\qquad \tfrac12 I<B<2I\qquad\text{and}\qquad \Lambda(B)=\Lambda(I).
	\end{equation*}
	Fix $f\in\mathcal G$. Since $\mathcal R_f$ has full measure in $W_+$, it is dense there. Choose $A_j,B_j\in\mathcal R_f\subseteq\mathcal R$ with all eigenvalues of their cell matrices in $[1/2,2]$ such that
	\begin{equation*}
		A_j\to I\qquad\text{and}\qquad B_j\to B
	\end{equation*}
	in $W$. By continuity of the ND map,
	\begin{equation*}
		\norm{A_j-B_j}_W\to\norm{I-B}_W>0
	\end{equation*}
	and
	\begin{equation*}
		\norm{\Lambda(A_j)-\Lambda(B_j)}_{\mathscr L(\Ld)}\to0.
	\end{equation*}
	The corresponding voltage differences also tend to zero in $\Ld$. Thus even for the two-point compact sets $\mathcal K_j=\{A_j,B_j\}$, the constants in~\eqref{eq:two-point} and~\eqref{eq:single-stab} necessarily tend to infinity. Ellipticity bounds alone cannot give uniform stability constants on this fixed partition.

	\clearpage
	\part{Uniqueness and reconstruction from partial data}\label{part:unique}

	In Part~\ref{part:char} equality of the tangential energy matrices at one facet determined how to continue the change of variables across it, cf.~Lemma~\ref{lem:oneplane} and Figure~\ref{fig:crossing}. Here the same cell matrix must account for the tangential energy matrices at three probing points. When the normals are pairwise nonparallel, this determines the cell matrix itself, cf.~Lemma~\ref{lem:three}. We obtain uniqueness on $W_+$ and Lipschitz stability on its compact subsets without a jump condition.

	With the ordering of Subsection~\ref{sub:accessible}, we recover $A_m$ from the data and the matrices on $Q_{m-1}$, requiring only boundedness, symmetry and uniform ellipticity beyond $Q_m$.

	\section{Transfer of the ND map inequalities through the recovered cells}\label{sec:forms}

	For $m>1$ we prescribe voltages on the entire interface $\Sigma_m$ between $Q_{m-1}$ and the unrecovered region and probe $P_m$ on the part $\Gamma_m$ inside $Q_m$. For $m=1$ both sets equal $\Gamma$.

	The same current on $\Gamma$ may induce different voltages on $\Sigma_m$ for the true conductivity $A$, the insulating test, and the conducting test. Each ND map inequality in~\eqref{eq:test} is equivalent to the reverse inequality between minimum energies in the unrecovered region at every common prescribed voltage on $\Sigma_m$.

	\subsection{The test operators and prescribed currents}\label{sub:test-maps}

	We first justify the tests of Subsection~\ref{sub:intro-unique} when $\overline{E_m}$ meets $\partial\Omega$. For fixed $m$ and $T\in\Sympp$ the common conductivity on $Q_m$ is
	\begin{equation*}
		A_{m,T}=\sum_{k=1}^{m-1}A_k\chi_{P_k}+T\chi_{P_m}.
	\end{equation*}
	On $E_m$ we impose perfect insulation for $j=0$ and perfect conduction for $j=\infty$. We use the potential spaces $V_j$ and energy forms $a_j$ of Subsection~\ref{sub:variational}, with
	\begin{equation*}
		\Lambda_A=\Lambda(A)\qquad\text{and}\qquad
		\Lambda_j=\Lambda_{m,j}(T)\quad\text{for }j=0,\infty.
	\end{equation*}
	In all three cases the trace of the potential has mean zero on $\Gamma$.

	The weak form agrees with~\cite[Eqs.~(11.1)--(11.2)]{GJZ}, where the extreme inclusions are compactly contained in $\Omega$, cf.~\cite[Assumption~11.1]{GJZ}. Here $\overline{E_m}$ may meet $\partial\Omega\setminus\Gamma$. The Lipschitz domains $P_1$ and $\Omega$ agree locally along $\Gamma$. Since $P_1\subseteq Q_m\subseteq\Omega$, we have $\Gamma\subseteq\partial Q_m$ and $\Gamma\cap\overline{E_m}=\varnothing$.

	In the insulating test the conormal derivative vanishes on $\partial Q_m\setminus\Gamma$. Since $Q_m$ is connected, the only compatibility condition is that $f$ have mean zero on $\Gamma$. In the conducting test the weak form determines the constant potential on each component of $E_m$. The gradient vanishes there, so the energy on $Q_m$ controls the gradient throughout $\Omega$.

	The spaces $V_j$ are closed in $H^1$. Ellipticity and Poincar\'e's inequality give coercivity, so the trace theorem and the Lax--Milgram lemma yield unique solutions and bounded ND maps.

	For $T=A_m$ the conducting test satisfies
	\begin{equation*}
		V_\infty\subseteq V_A\qquad\text{and}\qquad
		\mathcal E_\infty(v)=\mathcal E_A(v)\quad\text{for all }v\in V_\infty.
	\end{equation*}
	In the insulating test each $v\in V_A$ restricts to $v|_{Q_m}\in V_0$ with the same trace on $\Gamma$ and
	\begin{equation*}
		\mathcal E_0(v|_{Q_m})\leq\mathcal E_A(v).
	\end{equation*}
	Thus the conducting test can only decrease the supremum in~\eqref{eq:nd-var} and the insulating test can only increase it. This proves~\eqref{eq:test}.

	\emph{Current in the cell under test.} In either test every nonzero current on $\Gamma$ reaches every component of $P_m$. More precisely, for $0\ne f\in L^2_\diamond(\Gamma)$ and any nonempty open set $U\subseteq P_m$,
	\begin{equation*}
		\int_U(T\nabla u_f^j)\cdot\overline{\nabla u_f^j}\,\di x>0
		\qquad\text{for }j=0,\infty.
	\end{equation*}
	Indeed, test functions supported away from $\overline{E_m}$ are admissible in both tests after subtraction of their trace mean on $\Gamma$. Thus $u_f^j|_{Q_m}$ is weakly $A_{m,T}$-harmonic with conormal derivative $f$ on $\Gamma$. If the integral vanishes, $u_f^j$ is constant on a ball in $U$, hence throughout $Q_m$ by Lemma~\ref{lem:ucp}(a). This contradicts $f\ne0$.

	\subsection{The energy in the unrecovered region}\label{sub:unrecovered}

	For $m>1$ define the trace space on $\Sigma_m$ and the sets of extensions to $Q_{m-1}$ by
	\begin{equation*}
		H^{1/2}(\Sigma_m)=\{\,v|_{\Sigma_m}:v\in H^1(Q_{m-1})\,\}\qquad\text{and}\qquad
		\mathcal V(h)=\{\,v\in H^1(Q_{m-1}):v|_{\Sigma_m}=h\,\}.
	\end{equation*}
	No equation or normalization is imposed on extensions $v$. The known form and energy are
	\begin{equation*}
		a_{Q_{m-1}}(v,w)=\int_{Q_{m-1}}(A\nabla v)\cdot\overline{\nabla w}\,\di x\qquad\text{and}\qquad \mathcal E_{Q_{m-1}}(v)=a_{Q_{m-1}}(v,v).
	\end{equation*}
	For $m=1$ we have $Q_0=\varnothing$ and $\Sigma_1=\Gamma$. We define $H^{1/2}(\Sigma_1)$ as the space of traces on $\Gamma$ of functions in $H^1(P_1)$, set $\mathcal V(h)=\{h\}$ and interpret $v|_\Gamma$ as $v$. In this case $a_{Q_0}$ and $\mathcal E_{Q_0}$ vanish.

	For $y\in V_j$ the energy outside $Q_{m-1}$ is
	\begin{equation*}
		\mathcal E_j(y)-\mathcal E_{Q_{m-1}}(y|_{Q_{m-1}})=
		\begin{cases}
			\displaystyle\int_{\Omega\setminus\overline{Q_{m-1}}}(A\nabla y)\cdot\overline{\nabla y}\,\di x&\text{for }j=A,\\[6pt]
			\displaystyle\int_{P_m}(T\nabla y)\cdot\overline{\nabla y}\,\di x&\text{for }j=0,\infty.
		\end{cases}
	\end{equation*}
	For $m<N$ only the conducting test requires an extension with zero gradient in $E_m$. For \mbox{$h\in H^{1/2}(\Sigma_m)$} set
	\begin{equation}\label{eq:cost}
		d_j(h)=\inf\{\,\mathcal E_j(y)-\mathcal E_{Q_{m-1}}(y|_{Q_{m-1}}):y\in V_j\text{ and }y|_{\Sigma_m}-h\text{ is constant}\,\}.
	\end{equation}
	For $m>1$ take the trace from $Q_{m-1}$, even on $\Sigma_m\cap\partial Q_m$ in the insulating test. Normalization on $\Gamma$ shifts all components of $\Sigma_m$ by the same constant, preserving voltage differences. For $m=1$ we prescribe the mean-free part of $h$.

	For $j=A,0$, every $h\in H^{1/2}(\Sigma_m)$ is admissible. Extend a function with trace $h$ from $Q_{m-1}$ or $P_1$ to $\Omega$ by the Sobolev extension theorem for Lipschitz domains, restrict to $Q_m$ if $j=0$ and subtract the trace mean on $\Gamma$. In the conducting test, the potential must be constant on each connected component of $E_m$. The prescribed voltage $h$ may be incompatible with this requirement, cf.~Example~\ref{ex:adjacent}. In that case we set $d_\infty(h)=\infty$.

	\emph{Nonconstant voltages with zero energy in the unrecovered region.} For $m=N=2$, let $Q_1$ be a ball $\Omega$ with two disjoint closed interior balls removed. Prescribe $h=0$ on one inner sphere and $h=1$ on the other. A smooth function equal to these constants near the respective closed balls gives $d_j(h)=0$ after normalization, although $\mathcal E_{Q_1}(v)>0$ for every $v\in\mathcal V(h)$ since $Q_1$ is connected.

	\emph{Replacing the potential in the recovered region.} To derive~\eqref{eq:direct-cost} in Proposition~\ref{prop:transfer}, we need to keep an arbitrary extension $v\in\mathcal V(h)$ fixed while minimizing the energy in the unrecovered region. Let $m>1$ and let $y$ be admissible in~\eqref{eq:cost}. We show that we may replace $y|_{Q_{m-1}}$ by $v$ up to a constant without changing the energy outside $Q_{m-1}$. Set
	\begin{equation*}
		c=y|_{\Sigma_m}-h\qquad\text{and}\qquad w=v+c-y|_{Q_{m-1}}.
	\end{equation*}
	Then $w\in\mathcal V(0)$. For any such $w$, extension by zero from $Q_{m-1}$ to $\Omega$ gives
	\begin{equation*}
		\chi_{Q_{m-1}}w\in H^1(\Omega)\qquad\text{and}\qquad
		\nabla(\chi_{Q_{m-1}}w)=\chi_{Q_{m-1}}\nabla w.
	\end{equation*}
	In integration by parts against a test function in $C_c^\infty(\Omega)$ the boundary term vanishes since $w$ has zero trace on $\Sigma_m$ and the test function vanishes near $\partial\Omega$. To restore the normalization, set
	\begin{equation*}
		\widetilde w=\chi_{Q_{m-1}}w-c_w\qquad\text{with}\qquad
		c_w=\frac{1}{\abs\Gamma}\int_\Gamma w|_\Gamma\,\di S.
	\end{equation*}
	Restricting to $Q_m$ if $j=0$, we have $\widetilde w\in V_j$ in all three cases, including $j=\infty$ since its gradient vanishes in $E_m$. On the domain of $y$ we now have
	\begin{equation*}
		y+\widetilde w=
		\begin{cases}
			v+c-c_w&\text{in }Q_{m-1},\\
			y-c_w&\text{outside }Q_{m-1}.
		\end{cases}
	\end{equation*}
	For $m=1$ the only element of $\mathcal V(0)$ is zero, and we take its extension to be zero in each $V_j$.

	\subsection{Comparison at a common voltage}

	For $m=1$ the voltage $h$ is prescribed on $\Gamma$ itself. We will show that
	\begin{equation*}
		d_j(h)=\sup_{f\in L^2_\diamond(\Gamma)}\bigl(2\operatorname{Re}\inner{f,h}-\inner{\Lambda_j f,f}\bigr).
	\end{equation*}
	For $m>1$ a prescribed voltage on $\Sigma_m$ need not arise from any current on $\Gamma$. For example, when the conductivity is constant, all solution traces on an interior sphere are smooth, whereas $H^{1/2}(\Sigma_m)$ contains nonsmooth functions.

	We therefore vary $v\in\mathcal V(h)$ independently of $f$. For $y$ admissible in~\eqref{eq:cost}, apply~\eqref{eq:nd-var} to $y+\widetilde w$ as above ($y$ for $m=1$). The constant difference between this trace on $\Gamma$ and $v|_\Gamma$ pairs to zero with $f$, giving
	\begin{equation*}
		2\operatorname{Re}\inner{f,v|_\Gamma}-\inner{\Lambda_j f,f}-\mathcal E_{Q_{m-1}}(v)
		\leq\mathcal E_j(y)-\mathcal E_{Q_{m-1}}(y|_{Q_{m-1}}).
	\end{equation*}
	Taking the infimum over $y$ bounds the left-hand side by $d_j(h)$, with no equation in $Q_{m-1}$ or conormal condition on $\Gamma$ imposed on $v$. Taking the supremum over $(f,v)$ recovers $d_j(h)$.
	\begin{proposition}[Transfer of order]\label{prop:transfer}
		Assume the nesting of the Lipschitz domains in Subsection~\ref{sub:accessible} and $\Gamma\subseteq\partial P_1$. Fix $m\in\{1,\ldots,N\}$ and matrices $A_k\in\Sympp$ for $k<m$.

		Consider configurations with conductivity $A_k$ on $P_k$ for each $k<m$. In the unrecovered region $\Omega\setminus\overline{Q_{m-1}}$, we allow either of the following.
		\begin{itemize}
			\item A bounded, measurable, uniformly elliptic, real symmetric conductivity, which may vary spatially even within $P_m$.
			\item A constant conductivity $T\in\Sympp$ on $P_m$, with perfect insulation or perfect conduction in $E_m$, as in Subsection~\ref{sub:test-maps}.
		\end{itemize}
		Let $i$ and $j$ denote any two such configurations, chosen independently.

		With $d_i,d_j\colon H^{1/2}(\Sigma_m)\to[0,\infty]$ defined by~\eqref{eq:cost}, we have
		\begin{equation}\label{eq:order}
			\Lambda_i\leq\Lambda_j\quad\Leftrightarrow\quad d_i(h)\geq d_j(h)\quad\text{for all }h\in H^{1/2}(\Sigma_m).
		\end{equation}
		Moreover, for each $\ell\in\{i,j\}$ and every $h\in H^{1/2}(\Sigma_m)$,
		\begin{equation}\label{eq:direct-cost}
			d_\ell(h)=\sup_{\substack{f\in L^2_\diamond(\Gamma)\\v\in\mathcal V(h)}}
			\bigl(2\operatorname{Re}\inner{f,v|_\Gamma}-\inner{\Lambda_\ell f,f}-\mathcal E_{Q_{m-1}}(v)\bigr).
		\end{equation}
		Whenever $d_\ell(h)<\infty$, the infimum in~\eqref{eq:cost} is attained.
	\end{proposition}
	\begin{proof}
		\emph{Splitting the energy.} For fixed $f$ take $u=u_f^j$ and
		\begin{equation*}
			h=u|_{\Sigma_m}\qquad\text{and}\qquad
			v=\begin{cases}
				u|_{Q_{m-1}}&\text{if }m>1,\\
				h&\text{if }m=1.
			\end{cases}
		\end{equation*}
		Admissibility of $u$ in~\eqref{eq:cost}, identity~\eqref{eq:nd-var} at its maximizer and the preceding bound give
		\begin{equation*}
			d_j(h)\leq\mathcal E_j(u)-\mathcal E_{Q_{m-1}}(v)
			=2\operatorname{Re}\inner{f,v|_\Gamma}-\inner{\Lambda_j f,f}-\mathcal E_{Q_{m-1}}(v)\leq d_j(h).
		\end{equation*}
		Thus the bound is sharp for each $f$, i.e.,
		\begin{equation}\label{eq:dual-split}
			\inner{\Lambda_j f,f}
			=\sup_{\substack{h\in H^{1/2}(\Sigma_m)\\v\in\mathcal V(h)}}
			\bigl(2\operatorname{Re}\inner{f,v|_\Gamma}-\mathcal E_{Q_{m-1}}(v)-d_j(h)\bigr).
		\end{equation}
		If $d_j(h)=\infty$, the corresponding expression is $-\infty$. Since $h$ and $v$ range over the same sets in both configurations, $d_i\geq d_j$ implies $\Lambda_i\leq\Lambda_j$.

		Fix $j$ and $h$. By~\eqref{eq:dual-split} the supremum $b$ in~\eqref{eq:direct-cost} satisfies $b\leq d_j(h)$, with equality if $b=\infty$. We prove the reverse inequality without assuming that the supremum is attained.

		\emph{Constructing a potential.} Suppose $b<\infty$ and fix $v_0\in\mathcal V(h)$. For $m>1$ it suffices to construct $y\in V_j$ satisfying
		\begin{equation*}
			\mathcal E_j(y)\leq b+\mathcal E_{Q_{m-1}}(v_0)
			\qquad\text{and}\qquad
			y|_{Q_{m-1}}-v_0\text{ is constant}.
		\end{equation*}
		Indeed, $y$ then has the prescribed trace up to a constant, and subtracting the energy in $Q_{m-1}$ leaves at most $b$. For $m=1$ we require $\mathcal E_j(y)\leq b$ and $y|_\Gamma-h$ constant.

		Write each $v\in\mathcal V(h)$ as $v_0-w$ with $w\in\mathcal V(0)$. To express the quadratic terms in~\eqref{eq:direct-cost} as a single energy, set
		\begin{equation*}
			z_{f,w}=u_f^j+\widetilde w,
		\end{equation*}
		where $\widetilde w$ is the normalized extension of $w$ from Subsection~\ref{sub:unrecovered}. By the weak form and the zero mean of $f$,
		\begin{equation*}
			a_j(u_f^j,\widetilde w)=\inner{f,w|_\Gamma}.
		\end{equation*}
		Consequently,
		\begin{equation*}
			\mathcal E_j(z_{f,w})=\inner{\Lambda_j f,f}+2\operatorname{Re}\inner{f,w|_\Gamma}+\mathcal E_{Q_{m-1}}(w).
		\end{equation*}
		Expanding $\mathcal E_{Q_{m-1}}(v_0-w)$ in~\eqref{eq:direct-cost} and collecting the linear terms in
		\begin{equation*}
			\ell(f,w)=\inner{f,v_0|_\Gamma}+a_{Q_{m-1}}(w,v_0),
		\end{equation*}
		we obtain
		\begin{equation*}
			C=b+\mathcal E_{Q_{m-1}}(v_0)=\sup_{f,w}\bigl(2\operatorname{Re}\ell(f,w)-\mathcal E_j(z_{f,w})\bigr).
		\end{equation*}
		Taking $f=w=0$ gives $C\geq0$ regardless of the sign of $b$. Since $v_0-\lambda w\in\mathcal V(h)$, scaling $(f,w)$ by $\lambda$ and using linearity gives
		\begin{equation*}
			2\operatorname{Re}\bigl(\lambda\ell(f,w)\bigr)-\abs{\lambda}^2\mathcal E_j(z_{f,w})
			\leq C\qquad\text{for all }\lambda\in\C.
		\end{equation*}
		For $\abs\lambda=t$, choose the phase so that $\lambda\ell(f,w)$ is real and nonnegative. Then
		\begin{equation*}
			2t\abs{\ell(f,w)}-t^2\mathcal E_j(z_{f,w})\leq C
			\qquad\text{for all }t\geq0.
		\end{equation*}
		If $z_{f,w}=0$, letting $t\to\infty$ forces $\ell(f,w)=0$. Otherwise the left-hand side is maximized at
		\begin{equation*}
			t=\frac{\abs{\ell(f,w)}}{\mathcal E_j(z_{f,w})}.
		\end{equation*}
		Thus in either case
		\begin{equation*}
			\abs{\ell(f,w)}^2\leq C\mathcal E_j(z_{f,w}).
		\end{equation*}
		\enlargethispage{\baselineskip}%
		\looseness=-1
		Applying this estimate to the difference of two pairs shows that $\ell(f,w)$ depends only on $z_{f,w}$. Thus
		\begin{equation*}
			L(z_{f,w})=\ell(f,w)
		\end{equation*}
		defines a linear functional on the range of $(f,w)\mapsto z_{f,w}$.

		Let $\mathcal H$ be the closure of this range in $V_j$ with respect to the energy norm $\norm z_{a_j}=\mathcal E_j(z)^{1/2}$. Since $\abs{L(z)}\leq\sqrt C\,\norm z_{a_j}$ on the range, $L$ extends uniquely by continuity to $\mathcal H$ with the same bound. The Riesz representation theorem in $(\mathcal H,a_j)$ gives a representing element $y\in\mathcal H$ with
		\begin{equation*}
			\mathcal E_j(y)=\norm L_{\mathscr L(\mathcal H,\C)}^2\leq C=b+\mathcal E_{Q_{m-1}}(v_0).
		\end{equation*}
		For every $f$ and $w$ we therefore have
		\begin{equation*}
			a_j(u_f^j+\widetilde w,y)=L(z_{f,w})=\inner{f,v_0|_\Gamma}+a_{Q_{m-1}}(w,v_0).
		\end{equation*}

		\emph{Recovering the prescribed trace.} Taking $w=0$ and using the weak form for $u_f^j$ gives
		\begin{equation*}
			\inner{f,y|_\Gamma-v_0|_\Gamma}=0\qquad\text{for all }f\in L^2_\diamond(\Gamma).
		\end{equation*}
		Since the orthogonal complement of $L^2_\diamond(\Gamma)$ in $L^2(\Gamma)$ consists of the constants, we obtain
		\begin{equation*}
			y|_\Gamma-v_0|_\Gamma=c
		\end{equation*}
		for some constant $c$. For $m=1$ this already gives the prescribed trace up to a constant.

		Suppose $m>1$ and set
		\begin{equation*}
			q=y|_{Q_{m-1}}-v_0.
		\end{equation*}
		We now take $f=0$. Since $\nabla\widetilde w$ vanishes outside $Q_{m-1}$ and $A$ is real symmetric, we obtain
		\begin{equation*}
			a_{Q_{m-1}}(q,w)=\overline{a_{Q_{m-1}}(w,q)}=0\qquad\text{for all }w\in\mathcal V(0).
		\end{equation*}
		Taking $w\in H^1_0(Q_{m-1})\subseteq\mathcal V(0)$ gives
		\begin{equation*}
			\dv(A\nabla q)=0\qquad\text{in }Q_{m-1}.
		\end{equation*}
		For an $A$-harmonic function $q$, the weak conormal derivative acts on boundary traces by
		\begin{equation*}
			w|_{\partial Q_{m-1}}\mapsto a_{Q_{m-1}}(q,w).
		\end{equation*}
		This is well defined since the form vanishes for $w\in H^1_0(Q_{m-1})$. Every $w\in H^1(Q_{m-1})$ whose trace is supported in $\Gamma$ belongs to $\mathcal V(0)$, since $\Gamma$ and $\Sigma_m$ are disjoint. Consequently,
		\begin{equation*}
			q=c\qquad\text{and}\qquad \nu\cdot A\nabla q=0\qquad\text{on }\Gamma.
		\end{equation*}
		Since $Q_{m-1}$ is connected and its conductivity is as in Subsection~\ref{sub:ucp}, Lemma~\ref{lem:ucp}(b) gives
		\begin{equation*}
			q=c\qquad\text{in }Q_{m-1}.
		\end{equation*}
		In particular,
		\begin{equation*}
			y|_{\Sigma_m}=h+c\qquad\text{and}\qquad
			\mathcal E_{Q_{m-1}}(y|_{Q_{m-1}})=\mathcal E_{Q_{m-1}}(v_0).
		\end{equation*}

		In both cases $y$ is admissible in~\eqref{eq:cost}, and the energy bound from the construction gives
		\begin{equation*}
			b\leq d_j(h)\leq\mathcal E_j(y)-\mathcal E_{Q_{m-1}}(y|_{Q_{m-1}})=\mathcal E_j(y)-\mathcal E_{Q_{m-1}}(v_0)\leq b.
		\end{equation*}
		This proves~\eqref{eq:direct-cost} and attainment of every finite infimum in~\eqref{eq:cost}. The argument also covers $d_j(h)=0$, even when $h$ is nonconstant.

		Conversely, if $\Lambda_i\leq\Lambda_j$, comparison at the same $(f,v)$ in~\eqref{eq:direct-cost} gives $d_i(h)\geq d_j(h)$, proving~\eqref{eq:order}.
	\end{proof}

	Whenever $T$ satisfies both tests in~\eqref{eq:test}, Proposition~\ref{prop:transfer} gives
	\begin{equation}\label{eq:bracket-cost}
		d_0(h)\leq d_A(h)\leq d_\infty(h)\qquad\text{for all }h\in H^{1/2}(\Sigma_m).
	\end{equation}
	The insulating test alone gives the first inequality and the conducting test alone the second.

	The oscillatory voltages $h_\varepsilon$ localized near a probing point in Section~\ref{sec:boundary} are admissible even in the conducting test, so $d_\infty(h_\varepsilon)<\infty$. Their limiting rescaled energies depend only on the matrix in $P_m$, so~\eqref{eq:bracket-cost} compares the tangential energy matrices of $T$ and $A_m$, cf.~Lemma~\ref{lem:point-order}.

	\section{Minimum energy for localized voltages at a Lipschitz interface}\label{sec:boundary}

	Rescaling about a probing point $x_0$ for $P_m$ brings the interface close to its tangent hyperplane even if the normals fail to converge. We enclose the rescaled interface in a thin strip bounded by two planes parallel to the tangent hyperplane. Keeping the voltage constant along lines normal to these planes lets us apply Lemma~\ref{lem:wave} at the upper and lower faces of the strip to obtain corresponding bounds on the minimum energy with an $O(\varepsilon^2)$ error.

	\subsection{Choice of the voltage}

	Choose a Lipschitz graph neighborhood $U$ of $x_0$ as in Definition~\ref{def:geometry}. For $m>1$ take $U\subseteq Q_m$. For $m=1$ choose $U$ so that $\partial\Omega\cap U\subseteq\Gamma$ and $P_1$ and $\Omega$ agree in $U$, cf.~Subsection~\ref{sub:test-maps}.

	In orthonormal coordinates $x=(x',x_d)$ we may write
	\begin{equation*}
		\Sigma_m\cap U=\{\,x\in U:x_d=\gamma(x')\,\}
		\qquad\text{and}\qquad
		P_m\cap U=\{\,x\in U:x_d>\gamma(x')\,\},
	\end{equation*}
	where $\gamma$ is Lipschitz and differentiable at $x_0'$. We use the normalized defining function
	\begin{equation*}
		\rho(x)=\frac{x_d-\gamma(x')}{\sqrt{1+\abs{\nabla\gamma(x_0')}^2}}.
	\end{equation*}
	Then
	\begin{equation*}
		\rho(x_0)=0,\qquad \nu=\nabla\rho(x_0)\qquad\text{and}\qquad\abs\nu=1.
	\end{equation*}
	The normal $\nu$ points into $P_m$. For $m=1$ it is the negative of the outward normal in~\eqref{eq:conductivity}.

\begin{figure}[!ht]
		\centering
		\includegraphics[width=.94\linewidth]{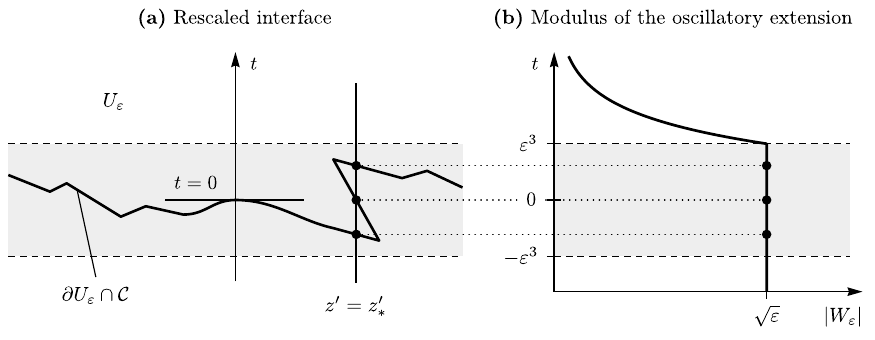}
		\setlength{\captionindent}{.03\linewidth}
		\caption{Both panels use the same vertical coordinate $t$. (a) In this cross section the line $z'=z'_*$ meets the rescaled interface three times. (b) Along this line the modulus of $W_\varepsilon$ in~\eqref{eq:wave} is plotted horizontally. The dotted lines indicate the heights of the three intersections. Both modulus and phase are constant along this line within the shaded strip (shown enlarged), giving all three points the same voltage $g_\varepsilon(z'_*)$.}\label{fig:strip}
	\end{figure}

	To make the tangent hyperplane horizontal, take $O$ orthogonal with $O\ee_d=\nu$ and write
	\begin{equation*}
		x=x_0+rOz\qquad\text{and}\qquad z=(z',t)\in\mathcal C.
	\end{equation*}
	Here we use the cylinder of Subsection~\ref{sub:wave} with
	\begin{equation*}
		\mathcal C=D'\times(-1,1)\qquad\text{and}\qquad D'=\{\,z'\in\R^{d-1}:\abs{z'}<1\,\}.
	\end{equation*}
	Take $r>0$ with $x_0+rO\overline{\mathcal C}\subseteq U$. Even at a probing point the interface need not be a graph over its tangent hyperplane, since a line parallel to $\nu$ may cross it repeatedly, cf.~Figure~\ref{fig:strip}. The sign of $\rho$ distinguishes the sides.

	Since
	\begin{equation*}
		\nabla\rho(x_0)\cdot(rOz)=r\ee_d\cdot z=rt,
	\end{equation*}
	differentiability at $x_0$ and boundedness of $\mathcal C$ give
	\begin{equation*}
		\sup_{z\in\mathcal C}\abs{r^{-1}\rho(x_0+rOz)-t}\to0\qquad\text{as }r\to0^+.
	\end{equation*}

	To choose the strip width, recall from Subsection~\ref{sub:wave} that
	\begin{equation*}
		\abs{\nabla g_\varepsilon}^2=O(\varepsilon^{-1}).
	\end{equation*}
	Extending $g_\varepsilon$ constantly in the $t$-direction through a strip of width $2\varepsilon^3$ therefore costs $O(\varepsilon^2)$ in energy, matching the error estimate of Lemma~\ref{lem:wave}.

	We first fix a sufficiently small oscillation scale $\varepsilon>0$ in the $z$ coordinates. We then choose $0<r_\varepsilon\leq\varepsilon$ using only the known geometry so that
	\begin{equation*}
		\sup_{z\in\mathcal C}\abs{r_\varepsilon^{-1}\rho(x_0+r_\varepsilon Oz)-t}<\varepsilon^3.
	\end{equation*}
	Thus $r_\varepsilon\to0$ without a prescribed rate of flattening. The rescaled interface lies in $\abs t<\varepsilon^3$, and the rescaled part of $P_m$,
	\begin{equation*}
		U_\varepsilon=\{\,z\in\mathcal C:x_0+r_\varepsilon Oz\in P_m\,\},
	\end{equation*}
	satisfies
	\begin{equation}\label{eq:strip}
		D'\times(\varepsilon^3,1)\subseteq U_\varepsilon\subseteq D'\times(-\varepsilon^3,1).
	\end{equation}

	Use the real cutoffs $\chi,\psi$ and their product $\varphi$ of Subsection~\ref{sub:wave}. For $\xi\in\R^{d-1}\setminus\{0\}$ prescribe on $\Sigma_m\cap(x_0+r_\varepsilon O\mathcal C)$
	\begin{equation}\label{eq:probe}
		h_\varepsilon(x_0+r_\varepsilon Oz)=g_\varepsilon(z')
		\qquad\text{with}\qquad g_\varepsilon(z')=\sqrt\varepsilon\,\chi(z')\exp(\I\xi\cdot z'/\varepsilon).
	\end{equation}

	Extend $h_\varepsilon$ by zero elsewhere on $\Sigma_m$. Since $\psi=1$ on the strip for small $\varepsilon$, the smooth zero extension of $\psi(t)g_\varepsilon(z')$ has trace $h_\varepsilon$. Thus $h_\varepsilon$ belongs to the trace space $H^{1/2}(\Sigma_m)$ of Subsection~\ref{sub:unrecovered}.

	All configurations use the same $r_\varepsilon$ and $h_\varepsilon$. As in Figure~\ref{fig:strip}, we start the exponential decay in~\eqref{eq:wave} at $t=\varepsilon^3$. Although $v_\varepsilon$ depends on the local matrix through $\lambda$, Lemma~\ref{lem:wave} gives
	\begin{equation*}
		v_\varepsilon(z',t)=g_\varepsilon(z')\qquad\text{for }\abs t\leq\varepsilon^3.
	\end{equation*}
	Thus $v_\varepsilon$ takes the prescribed value at every interface crossing and decays exponentially above the strip on scale $\varepsilon$.

	For a potential $y$ in the original coordinates and a constant matrix $C\in\Sympp$ on the $P_m$ side near $x_0$, set
	\begin{equation*}
		w(z)=y(x_0+r_\varepsilon Oz)\qquad\text{and}\qquad M=O^{\tpose}CO.
	\end{equation*}
	Since
	\begin{equation*}
		\nabla_x y(x_0+r_\varepsilon Oz)=r_\varepsilon^{-1}O\nabla_z w(z)\qquad\text{and}\qquad \di x=r_\varepsilon^d\,\di z,
	\end{equation*}
	the rescaled energy is
	\begin{equation}\label{eq:chart-energy}
		r_\varepsilon^{2-d}\int_{P_m\cap(x_0+r_\varepsilon O\mathcal C)}(C\nabla y)\cdot\overline{\nabla y}\,\di x
		=\int_{U_\varepsilon}(M\nabla w)\cdot\overline{\nabla w}\,\di z.
	\end{equation}

	\subsection{Comparison with the flat interface}

	\begin{lemma}[Limit of the localized energy]\label{lem:blowup}
		Let $j$ be a configuration as in Proposition~\ref{prop:transfer}. Suppose its conductivity equals $C\in\Sympp$ in $P_m$ near the probing point $x_0$. Set $M=O^{\tpose}CO$ and let $s_M$ and $d_j$ be given by~\eqref{eq:schur-block} and~\eqref{eq:cost}, respectively. For every $\xi\in\R^{d-1}\setminus\{0\}$ there exist $K,\varepsilon_0>0$ such that the voltage in~\eqref{eq:probe} satisfies
		\begin{equation}\label{eq:blowup}
			\bigl|r_\varepsilon^{2-d}d_j(h_\varepsilon)-s_M(\xi)\bigr|\leq K\varepsilon^2
			\qquad\text{for }0<\varepsilon<\varepsilon_0.
		\end{equation}
		For fixed geometry and cutoffs, $K$ may be chosen uniformly for $\abs\xi=1$ and $C$ in the ellipticity class $\mathcal D$ of Subsection~\ref{sub:intro-reg}, independently of the conductivity outside the neighborhood of constancy. If this neighborhood is fixed, $\varepsilon_0$ may also be chosen uniformly.
	\end{lemma}
	\begin{proof}
		For sufficiently small $\varepsilon$ the conductivity equals $C$ throughout
		\begin{equation*}
			P_m\cap(x_0+r_\varepsilon O\mathcal C).
		\end{equation*}
		By~\eqref{eq:strip}, $U_\varepsilon$ contains $\mathcal C_{\varepsilon^3}=D'\times(\varepsilon^3,1)$ and differs from it only in the strip $\abs t\leq\varepsilon^3$. For the upper bound we extend the potential of Lemma~\ref{lem:wave} from $\mathcal C_{\varepsilon^3}$ to $U_\varepsilon$ by $g_\varepsilon(z')$. For the lower bound we subtract the constant in~\eqref{eq:cost} and extend the rescaled potential from $U_\varepsilon$ to $\mathcal C$ by $g_\varepsilon(z')$. Only the energy added within the strip enters either comparison.

		\emph{Energy in the strip.} Since $\chi$ is real,
		\begin{equation*}
			\abs{\nabla g_\varepsilon}^2=\varepsilon\abs{\nabla\chi}^2+\varepsilon^{-1}\abs\xi^2\chi^2.
		\end{equation*}
		Since $\int_{D'}\chi^2\,\di z'=1$, integration over the strip gives
		\begin{equation*}
			\begin{aligned}
				e_\varepsilon&=\mathcal E_M\bigl(g_\varepsilon;D'\times(-\varepsilon^3,\varepsilon^3)\bigr)\\
				&\leq 2\varepsilon^3\lambda_{\max}(M)\Bigl(\varepsilon\norm{\nabla\chi}_{L^2(D')^{d-1}}^2+\varepsilon^{-1}\abs\xi^2\Bigr)
				\leq K_1\varepsilon^2.
			\end{aligned}
		\end{equation*}

		\emph{Upper bound.} For the matrix $M$, take $v_\varepsilon$ in~\eqref{eq:wave} with decay starting at $t=\varepsilon^3$. Set
		\begin{equation*}
			\widetilde y_\varepsilon(x_0+r_\varepsilon Oz)=v_\varepsilon(z)\qquad\text{for }z\in\mathcal C.
		\end{equation*}
		Since $v_\varepsilon\in H^1_0(\mathcal C)$, extension by zero outside the cylinder gives a function in $H^1(\Omega)$ with trace $h_\varepsilon$ on $\Sigma_m$. The cylinder meets $\Omega$ only in $Q_m$, so
		\begin{equation*}
			\nabla\widetilde y_\varepsilon=0\qquad\text{in }E_m.
		\end{equation*}
		This meets the conducting constraint. For insulation restrict to $Q_m$. Subtracting the trace mean on $\Gamma$ shifts $h_\varepsilon$ by one constant, giving an admissible $y_\varepsilon$ in~\eqref{eq:cost}.

		Only $P_m$ inside the cylinder contributes outside $Q_{m-1}$. Since $v_\varepsilon=g_\varepsilon$ in the strip, \eqref{eq:chart-energy}, \eqref{eq:strip} and~\eqref{eq:wave-bounds} yield
		\begin{equation*}
			\begin{aligned}
				r_\varepsilon^{2-d}d_j(h_\varepsilon)
				&\leq r_\varepsilon^{2-d}\bigl(\mathcal E_j(y_\varepsilon)-\mathcal E_{Q_{m-1}}(y_\varepsilon|_{Q_{m-1}})\bigr)\\
				&=\mathcal E_M(v_\varepsilon;U_\varepsilon)
				\leq\mathcal E_M(v_\varepsilon;\mathcal C_{\varepsilon^3})+e_\varepsilon\\
				&\leq s_M(\xi)+(K_1+K_2)\varepsilon^2.
			\end{aligned}
		\end{equation*}

		\emph{Lower bound.} Take any admissible $y$ in~\eqref{eq:cost} and set
		\begin{equation*}
			c=y|_{\Sigma_m}-h_\varepsilon\qquad\text{and}\qquad
			w(z)=y(x_0+r_\varepsilon Oz)-c\quad\text{for }z\in U_\varepsilon.
		\end{equation*}
		Then $w$ has trace $g_\varepsilon$ on the rescaled interface. For $m>1$ the trace from $Q_{m-1}$ in~\eqref{eq:cost} agrees with the trace from $P_m$ across $\Gamma_m$ since $y|_{Q_m}\in H^1(Q_m)$.

		We extend $w$ through the interface by setting
		\begin{equation*}
			\widetilde w=\begin{cases}
				w & \text{in }U_\varepsilon,\\
				g_\varepsilon & \text{in }\mathcal C\setminus U_\varepsilon
			\end{cases}
			\qquad\text{and}\qquad p=\widetilde w-g_\varepsilon.
		\end{equation*}
		Thus $p$ is the extension by zero of $w-g_\varepsilon$, which has zero trace on the interface. In the $z$ coordinates the interface remains a Lipschitz graph in the direction $O^{\tpose}\ee_d$. For $\eta\in C_c^\infty(\mathcal C)$ and $k=1,\ldots,d$, integration by parts in this chart gives
		\begin{equation*}
			\int_{\mathcal C}p\,\partial_k\eta\,\di z
			=-\int_{U_\varepsilon}\partial_k(w-g_\varepsilon)\eta\,\di z.
		\end{equation*}
		Indeed, $w-g_\varepsilon$ has zero trace on the interface and $\eta$ vanishes near $\partial\mathcal C$, regardless of how the interface meets the cylinder boundary. Thus
		\begin{equation*}
			p\in H^1(\mathcal C)\qquad\text{and}\qquad
			\nabla p=\chi_{U_\varepsilon}\nabla(w-g_\varepsilon).
		\end{equation*}
		Hence $\widetilde w\in H^1(\mathcal C)$ with the piecewise gradient.

		The strict bound preceding~\eqref{eq:strip} separates $t=-\varepsilon^3$ from $U_\varepsilon$, so $\widetilde w=g_\varepsilon$ near the bottom of
		\begin{equation*}
			R_\varepsilon=D'\times(-\varepsilon^3,1-\varepsilon^3).
		\end{equation*}
		Translating $R_\varepsilon$ up by $\varepsilon^3$ gives $\mathcal C_0$. The translated potential
		\begin{equation*}
			\widehat w(z',t)=\widetilde w(z',t-\varepsilon^3)\qquad\text{for }(z',t)\in\mathcal C_0
		\end{equation*}
		belongs to $H^1(\mathcal C_0)$ with trace $g_\varepsilon$ at $t=0$. Since the sides and top are free, the lower bound in~\eqref{eq:wave-bounds} on $\mathcal C_0$ gives
		\begin{equation*}
			s_M(\xi)-K_2\varepsilon^2\leq\mathcal E_M(\widehat w;\mathcal C_0)
			=\mathcal E_M(\widetilde w;R_\varepsilon).
		\end{equation*}
		Since $R_\varepsilon\setminus U_\varepsilon$ lies in the strip and the remaining energy outside $Q_{m-1}$ is nonnegative, \eqref{eq:chart-energy} yields
		\begin{equation*}
			\begin{aligned}
				\mathcal E_M(\widetilde w;R_\varepsilon)
				&\leq\mathcal E_M(w;U_\varepsilon)+e_\varepsilon\\
				&\leq r_\varepsilon^{2-d}\bigl(\mathcal E_j(y)-\mathcal E_{Q_{m-1}}(y|_{Q_{m-1}})\bigr)+K_1\varepsilon^2.
			\end{aligned}
		\end{equation*}
		Taking the infimum over $y$ gives
		\begin{equation*}
			s_M(\xi)-(K_1+K_2)\varepsilon^2\leq r_\varepsilon^{2-d}d_j(h_\varepsilon).
		\end{equation*}
		Together with the upper bound this proves~\eqref{eq:blowup} with $K=K_1+K_2$.

		\emph{Uniformity.} Since $C\in\mathcal D$ implies $M\in\mathcal D$, the strip estimate and Lemma~\ref{lem:wave} give uniform $K_1$ and $K_2$ for $\abs\xi=1$ and $C\in\mathcal D$. Outside the cylinder the upper bound uses a constant potential and the lower bound uses only nonnegativity of the energy outside $Q_{m-1}$. Finally,
		\begin{equation*}
			x_0+r_\varepsilon O\mathcal C\subseteq B_{\sqrt{2}r_\varepsilon}(x_0)\subseteq B_{\sqrt{2}\varepsilon}(x_0),
		\end{equation*}
		so a fixed neighborhood of constancy allows a uniform choice of $\varepsilon_0$.
	\end{proof}

	\section{Recovery and Lipschitz stability of the cell matrices}\label{sec:proof}

	Proposition~\ref{prop:transfer} and localization as in Lemma~\ref{lem:blowup} turn ND map inequalities into reverse inequalities for tangential energy matrices. We use three probing points of the same cell to prove Theorems~\ref{thm:main}--\ref{thm:stability}.

	\subsection{From one probing point to three tangent hyperplanes}
	\begin{lemma}[Comparison at a probing point]\label{lem:point-order}
		Let $i$ and $j$ be two configurations as in Proposition~\ref{prop:transfer} agreeing with $A$ on $Q_{m-1}$. Let $x_0$ be a probing point for $P_m$ with unit normal $\nu$. Suppose the conductivities are constant in $P_m$ near $x_0$, with values $C_i$ and $C_j$, respectively. Then
		\begin{equation}\label{eq:point-order}
			\Lambda_i\leq\Lambda_j\quad\Rightarrow\quad S_\nu(C_i)\geq S_\nu(C_j).
		\end{equation}
	\end{lemma}
	\begin{proof}
		Suppose that $\Lambda_i\leq\Lambda_j$. By Proposition~\ref{prop:transfer},
		\begin{equation*}
			d_i(h)\geq d_j(h)\qquad\text{for all }h\in H^{1/2}(\Sigma_m).
		\end{equation*}
		Since $S_{-\nu}=S_\nu$, we may assume that $\nu$ points into $P_m$. In the orthogonal frame of Section~\ref{sec:boundary},
		\begin{equation*}
			O\ee_d=\nu\qquad\text{and}\qquad M_k=O^{\tpose}C_kO\quad\text{for }k=i,j.
		\end{equation*}
		For $\xi\in\R^{d-1}\setminus\{0\}$, use the same $r_\varepsilon$ and voltage~\eqref{eq:probe} for both configurations. By~\eqref{eq:order} and Lemma~\ref{lem:blowup},
		\begin{equation*}
			\begin{aligned}
				s_{M_i}(\xi)&=\lim_{\varepsilon\to0^+}r_\varepsilon^{2-d}d_i(h_\varepsilon)\\
				&\geq\lim_{\varepsilon\to0^+}r_\varepsilon^{2-d}d_j(h_\varepsilon)=s_{M_j}(\xi).
			\end{aligned}
		\end{equation*}
		To express the comparison in the original coordinates, write any $v\in\R^d$ as
		\begin{equation*}
			v=O\begin{bmatrix}\xi\\ t\end{bmatrix}
			\qquad\text{with}\qquad \xi\in\R^{d-1}\quad\text{and}\quad t\in\R.
		\end{equation*}
		Since both limiting energies are nonnegative, \eqref{eq:schur-block} and~\eqref{eq:frame} give
		\begin{equation*}
			\begin{aligned}
				v^{\tpose}S_\nu(C_i)v
				&=\xi^{\tpose}F(M_i)\xi=s_{M_i}(\xi)^2\\
				&\geq s_{M_j}(\xi)^2=\xi^{\tpose}F(M_j)\xi=v^{\tpose}S_\nu(C_j)v.
			\end{aligned}
		\end{equation*}
		This also holds for $\xi=0$, with equality, proving~\eqref{eq:point-order}.
	\end{proof}

	The following argument recovers the conductivity matrix from three restrictions of its associated metric, cf.~\cite[Lemma~3.6]{ADG}, \cite[Proposition~5.1]{AGS} and~\cite[Lemma~2.3]{Carstea}. Here the tangent hyperplanes may be obtained at separate probing points on Lipschitz interfaces.
	\begin{lemma}[Three tangent hyperplanes]\label{lem:three}
		Let $d\geq3$ and $C\in\Sympp$ with associated metric
		\begin{equation*}
			g_C=\det(C)^{1/(d-2)}C^{-1}.
		\end{equation*}
		For every unit normal $\nu$, the tangential energy matrix $S_\nu(C)$ determines the restriction of the quadratic form of $g_C$ to $\nu^\perp$.

		If $\nu_1,\nu_2,\nu_3$ are pairwise nonparallel unit normals, then the three tangential energy matrices
		\begin{equation*}
			S_{\nu_1}(C),\qquad S_{\nu_2}(C)\qquad\text{and}\qquad S_{\nu_3}(C)
		\end{equation*}
		determine $C$ uniquely.
	\end{lemma}
	\begin{proof}
		In an orthonormal basis of $\nu^\perp$, let $F$ and $K$ represent the restrictions of the quadratic forms of $S_\nu(C)$ and $g_C$, respectively. By~\eqref{eq:frame} and~\eqref{eq:metric}, $F$ is positive definite and
		\begin{equation*}
			K=\det(F)^{1/(d-2)}F^{-1}.
		\end{equation*}
		To recover the full metric, set
		\begin{equation*}
			H_\ell=\nu_\ell^\perp,\quad \ell=1,2,3,\qquad\text{and}\qquad p(v)=v^{\tpose}g_Cv.
		\end{equation*}
		Thus $p$ is known on each $H_\ell$. The idea is to recover all but one coefficient of $p$ from its restrictions to $H_1$ and $H_2$, and then use $H_3$ to determine the remaining coefficient.

		Since $\nu_1$ and $\nu_2$ are nonparallel, the linear functionals
		\begin{equation*}
			x_1(v)=\nu_1^{\tpose}v\qquad\text{and}\qquad x_2(v)=\nu_2^{\tpose}v
		\end{equation*}
		are linearly independent and can be completed to a system of linear coordinates $x_1,\ldots,x_d$ on $\R^d$. In these coordinates, $H_1$ and $H_2$ are given by $x_1=0$ and $x_2=0$, respectively.

		The restriction to $H_1$ determines the coefficients of all terms in $p$ that do not contain $x_1$. Similarly, the restriction to $H_2$ determines the coefficients of all terms that do not contain $x_2$. Since $p$ is quadratic, the only term involving both coordinates is a multiple of $x_1x_2$. Hence
		\begin{equation*}
			p(v)=p_0(v)+c\,x_1(v)x_2(v),
		\end{equation*}
		where $p_0$ is the sum of the terms already determined.

		Since the normals are pairwise nonparallel, $H_1\cap H_3$ and $H_2\cap H_3$ are proper subspaces whose union cannot cover $H_3$, even for coplanar normals. Choose
		\begin{equation*}
			w\in H_3\setminus(H_1\cup H_2).
		\end{equation*}
		Then both factors are nonzero and the third restriction gives
		\begin{equation*}
			c=\frac{p(w)-p_0(w)}{x_1(w)x_2(w)}.
		\end{equation*}
		Polarization recovers $g_C$ from $p$, and taking determinants gives
		\begin{equation*}
			\det(g_C)=\det(C)^{2/(d-2)}
			\qquad\text{and}\qquad C=\det(g_C)^{1/2}g_C^{-1}.\qedhere
		\end{equation*}
	\end{proof}

	\emph{Why two tangent hyperplanes are insufficient.} In the notation of the preceding proof, the restrictions of $p$ to $H_1$ and $H_2$ leave the coefficient $c$ undetermined. Indeed, for $\lambda\in\R$, set
	\begin{equation*}
		g_\lambda=g_C+\frac{\lambda}{2}(\nu_1\nu_2^{\tpose}+\nu_2\nu_1^{\tpose}).
	\end{equation*}
	For small $\abs\lambda$, the metric $g_\lambda$ remains positive definite and defines a conductivity matrix
	\begin{equation*}
		C_\lambda=\det(g_\lambda)^{1/2}g_\lambda^{-1}
		\qquad\text{with}\qquad g_{C_\lambda}=g_\lambda.
	\end{equation*}
	Since
	\begin{equation*}
		v^{\tpose}g_\lambda v=p(v)+\lambda x_1(v)x_2(v),
	\end{equation*}
	the quadratic forms of $g_\lambda$ and $g_C$ agree on both $H_1$ and $H_2$. By the equivalence following~\eqref{eq:metric},
	\begin{equation*}
		S_{\nu_1}(C_\lambda)=S_{\nu_1}(C)\qquad\text{and}\qquad S_{\nu_2}(C_\lambda)=S_{\nu_2}(C).
	\end{equation*}
	Thus a one-parameter family of distinct conductivity matrices gives the same tangential energy matrices at both hyperplanes.

	In dimension $d=2$, \eqref{eq:schur-block} gives
	\begin{equation*}
		s_M(\xi)=\sqrt{\det(M)}\abs\xi,
	\end{equation*}
	so varying the orientation of the tangent hyperplane yields only the determinant.

	These limitations concern the information contained in the tangential energy matrices. The local ND map may contain additional information, cf.~Example~\ref{ex:cube}.

	\subsection{Two-sided reconstruction}\label{sub:successive}
	\begin{proof}[Proof of Theorem~\ref{thm:main}]
		\emph{Recovery of $A_m$.} By the variational principle~\eqref{eq:nd-var}, the true matrix $A_m$ satisfies both bounds in~\eqref{eq:test}, as shown in Subsection~\ref{sub:test-maps}.

		Conversely, let $T\in\Sympp$ satisfy~\eqref{eq:test}. All three configurations agree on $Q_{m-1}$, and both tests use $T$ on $P_m$.

		\Needspace{10\baselineskip}
		Choose three probing points for $P_m$ with pairwise nonparallel unit normals $\nu_1,\nu_2,\nu_3$. Applying Lemma~\ref{lem:point-order} first to the conducting bound and then to the insulating bound gives
		\begin{equation*}
			S_{\nu_\ell}(T)\geq S_{\nu_\ell}(A_m)\geq S_{\nu_\ell}(T)\qquad\text{for }\ell=1,2,3.
		\end{equation*}
		Equality holds throughout, so Lemma~\ref{lem:three} gives $T=A_m$.

		Suppose that $A,B\in W_+$ satisfy $\Lambda(A)=\Lambda(B)$ and that $A_k=B_k$ for $k<m$. By~\eqref{eq:prefix}, the test operators $\Lambda_{m,0}(T)$ and $\Lambda_{m,\infty}(T)$ are then the same for $A$ and $B$. Hence $A_m$ and $B_m$ satisfy the same inequalities in~\eqref{eq:test}, so $A_m=B_m$ by the uniqueness just proved. Induction~gives~$A=B$.
	\end{proof}

	\begin{remark}[Direct reconstruction from exact data]\label{rem:direct}
		Given $\Lambda(A)$ and $A_1,\ldots,A_{m-1}$, we can recover $A_m$ without searching over test matrices. At each of the three probing points, \eqref{eq:direct-cost} gives the minimum energies $d_A(h_\varepsilon)$ for the localized voltages in~\eqref{eq:probe}. By Lemma~\ref{lem:blowup} and~\eqref{eq:schur-block}--\eqref{eq:frame}, the squares of the limiting rescaled energies give the quadratic form of $S_{\nu_\ell}(A_m)$ on $\nu_\ell^\perp$ as the tangential frequency varies. Since $S_{\nu_\ell}(A_m)\nu_\ell=0$, polarization determines the full matrix. We then recover $A_m$ from the three matrices as in the proof of Lemma~\ref{lem:three}.
	\end{remark}

	\subsection{One-sided reconstruction}\label{sub:one-sided}
	\begin{proof}[Proof of Theorem~\ref{thm:one-sided}]
		The true matrix $A_m$ satisfies both tests by Subsection~\ref{sub:test-maps}.

		Suppose first that $T\in\Sympp$ satisfies the conducting test. By Lemma~\ref{lem:point-order},
		\begin{equation*}
			S_{\nu_\ell}(T)-S_{\nu_\ell}(A_m)\geq0\qquad\text{for }\ell=1,2,3.
		\end{equation*}
		Taking traces and summing gives
		\begin{equation*}
			\mathcal J_m(T)-\mathcal J_m(A_m)
			=\sum_{\ell=1}^3\operatorname{tr}\bigl(S_{\nu_\ell}(T)-S_{\nu_\ell}(A_m)\bigr)\geq0.
		\end{equation*}
		Equality forces each nonnegative trace to vanish, hence each positive semidefinite difference to vanish. Thus
		\begin{equation*}
			S_{\nu_\ell}(T)=S_{\nu_\ell}(A_m)\qquad\text{for }\ell=1,2,3.
		\end{equation*}
		By Lemma~\ref{lem:three}, $T=A_m$, so $A_m$ is the unique minimizer.

		For the insulating test, Lemma~\ref{lem:point-order} gives the reverse matrix inequalities. The same argument shows that $A_m$ is the unique maximizer of $\mathcal J_m$.
	\end{proof}

	\emph{The role of the extremum.} By the variational principle~\eqref{eq:nd-var}, both test operators decrease in the Loewner order as the cell matrix increases. Since $A_m$ satisfies both tests, we have
	\begin{equation*}
		T\leq A_m\quad\Rightarrow\quad\Lambda_{m,0}(T)\geq\Lambda(A)
	\end{equation*}
	and
	\begin{equation*}
		T\geq A_m\quad\Rightarrow\quad\Lambda(A)\geq\Lambda_{m,\infty}(T).
	\end{equation*}
	Thus either test alone admits infinitely many feasible matrices. Selecting the extremum of $\mathcal J_m$ is therefore essential in Theorem~\ref{thm:one-sided}.

	For an isotropic conductivity $A_m=a_mI$ and isotropic test matrices $T=tI$ we have
	\begin{equation*}
		S_\nu(tI)=t^2(I-\nu\nu^{\tpose}).
	\end{equation*}
	Consequently, a single probing point suffices for Lemma~\ref{lem:point-order} to give the converse implications. The two tests reduce to the scalar thresholds
	\begin{equation*}
		\Lambda_{m,0}(tI)\geq\Lambda(A)\quad\Leftrightarrow\quad t\leq a_m
	\end{equation*}
	and
	\begin{equation*}
		\Lambda(A)\geq\Lambda_{m,\infty}(tI)\quad\Leftrightarrow\quad t\geq a_m.
	\end{equation*}

	\emph{Convexity of the conducting constraint.} By~\eqref{eq:nd-var}, the conducting test is equivalent to
	\begin{equation*}
		2\operatorname{Re}\inner{f,v|_\Gamma}-\mathcal E_{Q_{m-1}}(v|_{Q_{m-1}})
		-\int_{P_m}(T\nabla v)\cdot\overline{\nabla v}\,\di x
		\leq\inner{\Lambda(A)f,f}
	\end{equation*}
	for every $f\in L^2_\diamond(\Gamma)$ and $v\in V_\infty$. Since $V_\infty$ is independent of $T$ and each inequality is affine in $T$, the feasible set in $\Sympp$ is convex.

	The objective $\mathcal J_m$ is nonconvex even on this feasible set. To see this, take
	\begin{equation*}
		T=2A_m\qquad\text{and}\qquad H=\nu_1\nu_1^{\tpose}-\frac1d I.
	\end{equation*}
	Since $T-A_m$ is positive definite, $T\pm tH\geq A_m$ for sufficiently small $t>0$, so both matrices are feasible.

	In the second expression for $\mathcal J_m$ in Theorem~\ref{thm:one-sided}, each product involving $\operatorname{tr}(T+tH)$ is affine in $t$ since $\operatorname{tr}H=0$. Expanding the squared norms gives
	\begin{equation*}
		\begin{aligned}
			\frac{\mathcal J_m(T+tH)+\mathcal J_m(T-tH)}2
			&=\mathcal J_m(T)-t^2\sum_{\ell=1}^3\abs{H\nu_\ell}^2\\
			&<\mathcal J_m(T),
		\end{aligned}
	\end{equation*}
	since $H\nu_1\ne0$. This contradicts convexity.

	\emph{Recovery of the first $m$ cells.} The recovery of $A_1,\ldots,A_m$ by Theorems~\ref{thm:main} and~\ref{thm:one-sided} requires the geometric assumptions only through step $m$. On $E_m$, the conductivity may be any bounded, uniformly elliptic, real symmetric anisotropic coefficient.

	Indeed, at each step $j\leq m$, the bounds at the true matrix follow from the variational principle as in Subsection~\ref{sub:test-maps}. Proposition~\ref{prop:transfer} uses unique continuation only in the recovered region $Q_{j-1}$, and Lemma~\ref{lem:blowup} requires constancy only near the probing point on the $P_j$ side of the interface.

	\subsection{Tests on a finite-dimensional space of currents}

	On simplicial partitions with at most $N$ cells, finitely many scalar measurements of one voltage distinguish different full ND maps, cf.~Proposition~\ref{prop:finite}. For the ordered cells of Subsection~\ref{sub:accessible}, restricting~\eqref{eq:test} to the span of finitely many currents leaves an entire neighborhood of $A_m$ feasible before the last step. For fixed ellipticity bounds on $E_m$, the same neighborhood works for all admissible conductivities there.
	\Needspace*{17\baselineskip}
	\begin{proposition}[Uniform strict inequalities before the last step]\label{prop:finite-tests}
		Let $1\leq m<N$, fix $0<\alpha<\beta$ and let $F$ be a nonzero finite-dimensional subspace of $L^2_\diamond(\Gamma)$. Let $\mathcal K_m$ be a nonempty compact subset of $(\Sympp)^m$.

		There exist $r,c>0$ with the following property. For every $(A_1,\ldots,A_m)\in\mathcal K_m$, let $A$ be any measurable real symmetric conductivity coefficient satisfying
		\begin{equation*}
			A|_{P_k}=A_k\quad\text{for }k=1,\ldots,m
			\qquad\text{and}\qquad
			\alpha I\leq A\leq\beta I\quad\text{a.e.\ in }E_m.
		\end{equation*}
		Then every $T\in\Sympp$ with
		\begin{equation*}
			\norm{T-A_m}_{\mathscr L(\R^d)}<r
		\end{equation*}
		satisfies
		\begin{equation*}
			\inner{\Lambda_{m,0}(T)f,f}-c
			\geq\inner{\Lambda(A)f,f}
			\geq\inner{\Lambda_{m,\infty}(T)f,f}+c
		\end{equation*}
		for all $f\in F$ with $\norm f=1$.

		In particular, when the inequalities in Theorem~\ref{thm:one-sided} are restricted to $F$, $A_m$ is neither a local maximizer for the insulating test nor a local minimizer for the conducting test.
	\end{proposition}
	\begin{proof}
		\enlargethispage*{2\baselineskip}
		\emph{Comparison with constant conductivities on $E_m$.} For $s\in\{\alpha,\beta\}$, define
		\begin{equation*}
			A^{(s)}=\begin{cases}
				A & \text{in }Q_m,\\
				sI & \text{in }E_m.
			\end{cases}
		\end{equation*}
		By monotonicity and the variational principle~\eqref{eq:nd-var},
		\begin{equation*}
			\Lambda_{m,0}(A_m)\geq\Lambda(A^{(\alpha)})\geq\Lambda(A)
			\geq\Lambda(A^{(\beta)})\geq\Lambda_{m,\infty}(A_m).
		\end{equation*}
		Thus the insulating inequality is most restrictive for $A^{(\alpha)}$ and the conducting inequality is most restrictive for $A^{(\beta)}$. All four operators in the two outer inequalities are independent of $A|_{E_m}$. We first bound the gaps in these inequalities from below for each nonzero current.

		\emph{Strict inequalities at the true matrix.} Fix $0\ne f\in L^2_\diamond(\Gamma)$ and set
		\begin{equation*}
			u_s=u_f^{A^{(s)}}\qquad\text{and}\qquad e_s(f)=s\int_{E_m}\abs{\nabla u_s}^2\,\di x.
		\end{equation*}
		We claim that $e_s(f)>0$. If it vanished, then $u_s$ would be constant on a ball in $E_m$ since $m<N$. Starting from $sI$, we obtain $A^{(s)}$ by successively replacing the coefficient in
		\begin{equation*}
			Q_m,Q_{m-1},\ldots,Q_1\qquad\text{by}\qquad A_m,A_{m-1},\ldots,A_1,
		\end{equation*}
		respectively. Hence Lemma~\ref{lem:ucp}(a) gives constancy throughout $\Omega$, contradicting $f\ne0$. Thus we need unique continuation only for the two comparison conductivities.

		For the insulating test, inserting $u_\alpha|_{Q_m}$ into~\eqref{eq:nd-var} preserves the boundary term and removes precisely the energy $e_\alpha(f)$. Consequently,
		\begin{equation*}
			\inner{\bigl(\Lambda_{m,0}(A_m)-\Lambda(A^{(\alpha)})\bigr)f,f}\geq e_\alpha(f).
		\end{equation*}
		For the conducting test, let $u_\infty$ be the potential corresponding to $\Lambda_{m,\infty}(A_m)$ and the current $f$. Since the two energy forms agree on $V_\infty$, the identity following~\eqref{eq:nd-var} gives
		\begin{equation*}
			\begin{aligned}
				\inner{\bigl(\Lambda(A^{(\beta)})-\Lambda_{m,\infty}(A_m)\bigr)f,f}
				&=\mathcal E_{A^{(\beta)}}(u_\beta-u_\infty)\\
				&\geq e_\beta(f),
			\end{aligned}
		\end{equation*}
		where the inequality follows from $\nabla u_\infty=0$ in $E_m$.

		\emph{Uniformity.} By~\eqref{eq:energy-remainder}--\eqref{eq:energy-rem-bound}, the energies $e_\alpha(f)$ and $e_\beta(f)$ depend continuously on the first $m$ matrices and on $f$. Since $\mathcal K_m$ and the unit sphere of $F$ are compact, we can define $c>0$ by
		\begin{equation*}
			2c=\min_{\substack{(A_1,\ldots,A_m)\in\mathcal K_m\\ f\in F,\ \norm f=1}}
			\min\{e_\alpha(f),e_\beta(f)\}>0.
		\end{equation*}
		Both margins are therefore at least $2c$ for each unit current in $F$, uniformly over $\mathcal K_m$ and all admissible conductivities on $E_m$. Uniform continuity of the test operators on a compact neighborhood of $\mathcal K_m$ in $(\Sympp)^m$ gives $r>0$ such that
		\begin{equation*}
			\max_{j\in\{0,\infty\}}\norm{\Lambda_{m,j}(T)-\Lambda_{m,j}(A_m)}_{\mathscr L(L^2_\diamond(\Gamma))}<c
		\end{equation*}
		whenever
		\begin{equation*}
			\norm{T-A_m}_{\mathscr L(\R^d)}<r.
		\end{equation*}
		For unit currents in $F$, perturbing $A_m$ to $T$ therefore reduces either margin by at most $c$. This proves the asserted inequalities.

		Finally, for sufficiently small $t>0$, both $(1-t)A_m$ and $(1+t)A_m$ satisfy the restricted inequalities. Since
		\begin{equation*}
			\mathcal J_m(sA_m)=s^2\mathcal J_m(A_m)\quad\text{for }s>0
			\qquad\text{and}\qquad \mathcal J_m(A_m)>0,
		\end{equation*}
		we obtain
		\begin{equation*}
			\mathcal J_m\bigl((1-t)A_m\bigr)<\mathcal J_m(A_m)<\mathcal J_m\bigl((1+t)A_m\bigr).
		\end{equation*}
		This proves the last assertion.
	\end{proof}

	At the last step, $E_N=\varnothing$, so the conducting and insulating test operators coincide. Restricting~\eqref{eq:test} to $F$ then amounts to requiring
	\begin{equation*}
		\inner{\Lambda(A_1,\ldots,A_{N-1},T)f,f}=\inner{\Lambda(A)f,f}\qquad\text{for all }f\in F.
	\end{equation*}
	Thus the strict inequalities in Proposition~\ref{prop:finite-tests} cannot hold at $T=A_N$.

	\Needspace{9\baselineskip}
	\subsection{Linearized injectivity and Lipschitz stability}\label{sub:ordered-stability}
	\emph{Stability for one cell.} Fix three accessible tangent hyperplanes for $P_m$ with pairwise nonparallel unit normals $\nu_1,\nu_2,\nu_3$. We first show that the linearization of
	\begin{equation*}
		T\mapsto\bigl(S_{\nu_1}(T),S_{\nu_2}(T),S_{\nu_3}(T)\bigr)
	\end{equation*}
	is injective at every $T\in\Sympp$.

	For $M\in\Sympp$ and $H\in\sym$, the terms even in $t$ in the quadratic polynomial~\eqref{eq:tangential-energy-matrix} cancel in the difference
	\begin{equation*}
		S_\nu(M+tH)-S_\nu(M-tH)=2t\,\D S_\nu(M;H).
	\end{equation*}
	Suppose that
	\begin{equation*}
		\D S_{\nu_\ell}(M;H)=0\qquad\text{for }\ell=1,2,3.
	\end{equation*}
	Then for small $t>0$, $M\pm tH$ are positive definite with identical tangential energy matrices. Lemma~\ref{lem:three} gives $M+tH=M-tH$, hence $H=0$.

	Recall from Subsection~\ref{sub:intro-reg} that $\mathcal D=\{\,M\in\Sympp:\alpha I\leq M\leq\beta I\,\}$. For $M\in\mathcal D$ and $H\in\sym$ of unit operator norm, the maximum on the left below is positive by injectivity. Since the set of such pairs is compact, continuity gives a positive minimum $c_1$. By homogeneity in $H$,
	\begin{equation*}
		\max_{\ell=1,2,3}\norm{\D S_{\nu_\ell}(M;H)}_{\mathscr L(\R^d)}
		\geq c_1\norm H_{\mathscr L(\R^d)}
	\end{equation*}
	for all $M\in\mathcal D$ and $H\in\sym$.

	Since $\mathcal D$ is convex, this bound applies at the midpoint of any $T,C\in\mathcal D$. The quadratic identity above gives
	\begin{equation*}
		S_{\nu_\ell}(T)-S_{\nu_\ell}(C)=\D S_{\nu_\ell}\Bigl(\frac{T+C}{2};T-C\Bigr).
	\end{equation*}
	The uniform lower bound therefore yields
	\begin{equation}\label{eq:matrix-inverse-bound}
		\norm{T-C}_{\mathscr L(\R^d)}\leq C_1\max_{\ell=1,2,3}\norm{S_{\nu_\ell}(T)-S_{\nu_\ell}(C)}_{\mathscr L(\R^d)}.
	\end{equation}
	Here $C_1=1/c_1$ depends only on the ellipticity bounds, the dimension and the three tangent hyperplanes. It may grow as two hyperplanes approach each other.

	Suppose that $A_m,T\in\mathcal D$ and that $T$ satisfies either of the two bounds in~\eqref{eq:test}. By Lemma~\ref{lem:point-order}, the three matrices
	\begin{equation*}
		D_\ell=S_{\nu_\ell}(T)-S_{\nu_\ell}(A_m),\qquad \ell=1,2,3,
	\end{equation*}
	are either all positive semidefinite or all negative semidefinite. Consequently,
	\begin{equation*}
		\max_{\ell=1,2,3}\norm{D_\ell}_{\mathscr L(\R^d)}
		\leq\sum_{\ell=1}^3\abs{\operatorname{tr}D_\ell}
		=\abs{\mathcal J_m(T)-\mathcal J_m(A_m)}.
	\end{equation*}
	Applying~\eqref{eq:matrix-inverse-bound} with $C=A_m$ gives
	\begin{equation*}
		\norm{T-A_m}_{\mathscr L(\R^d)}\leq C_1\abs{\mathcal J_m(T)-\mathcal J_m(A_m)}.
	\end{equation*}

	\Needspace{11\baselineskip}
	\emph{Stability on the whole partition.} On domains with smooth boundary, Harrach and Seo~\cite[Corollary~3.5(b)]{HS} prove injectivity of the linearized full ND map on piecewise analytic isotropic perturbations when the isotropic background conductivity satisfies unique continuation. Here the sign of the remainder in~\eqref{eq:energy-remainder} allows us to apply Lemma~\ref{lem:point-order} directly.
	\begin{proposition}[Linearized injectivity]\label{prop:lin}
		Suppose the partition and $\Gamma$ satisfy the assumptions of Theorem~\ref{thm:main}, and let $A\in W_+$. If $\DLambda(A;H)=0$ for $H\in W$, then $H=0$.
	\end{proposition}
	\begin{proof}
		If $\DLambda(A;H)=0$, then for small $\abs t$ we have $A+tH\in W_+$ and~\eqref{eq:energy-remainder} gives
		\begin{equation*}
			\inner{\bigl(\Lambda(A+tH)-\Lambda(A)\bigr)f,f}
			=\mathcal E_{A+tH}(u_f^{A+tH}-u_f^A)\geq0
		\end{equation*}
		for every $f\in L^2_\diamond(\Gamma)$. In particular,
		\begin{equation}\label{eq:convex-lower}
			\Lambda(A+tH)\geq\Lambda(A)\qquad\text{for both signs of }t.
		\end{equation}

		If $H\ne0$, take the first $m$ with $H_m\ne0$. Since $A+tH=A$ on $Q_{m-1}$, Lemma~\ref{lem:point-order} at three probing points for $P_m$ with pairwise nonparallel unit normals gives
		\begin{equation*}
			S_{\nu_\ell}(A_m+tH_m)\leq S_{\nu_\ell}(A_m)
			\qquad\text{for }\ell=1,2,3.
		\end{equation*}
		The difference quotients of $S_{\nu_\ell}$ at $A_m$ in the direction $H_m$ are negative semidefinite for $t>0$ and positive semidefinite for $t<0$. Their common limit therefore satisfies
		\begin{equation*}
			\D S_{\nu_\ell}(A_m;H_m)=0\qquad\text{for }\ell=1,2,3.
		\end{equation*}
		This contradicts $H_m\ne0$ by the linearized injectivity proved above.
	\end{proof}

	\begin{proof}[Proof of Theorem~\ref{thm:stability}]
		Proposition~\ref{prop:lin} proves the first assertion. Since $\Lambda$ is continuously differentiable by Subsection~\ref{sub:variational} and injective by Theorem~\ref{thm:main}, both hypotheses of Lemma~\ref{lem:compact} are satisfied. Thus, for every nonempty compact $\mathcal K\subset W_+$, there exists $c>0$ such that
		\begin{equation*}
			\norm{\DLambda(A;H)}_{\mathscr L(L^2_\diamond(\Gamma))}\geq c\norm H_W
		\end{equation*}
		and
		\begin{equation*}
			\norm{\Lambda(A)-\Lambda(B)}_{\mathscr L(L^2_\diamond(\Gamma))}\geq c\norm{A-B}_W
		\end{equation*}
		for all $A,B\in\mathcal K$ and $H\in W$. The second estimate gives~\eqref{eq:stability} with $L_{\mathcal K}=1/c$. In Part~\ref{part:reg} we use both estimates with $c$ as in~\eqref{eq:uniform-derivative}, together with the quadratic remainder estimate~\eqref{eq:remainder}.
	\end{proof}
	\begin{remark}[Local series reversion]
		Fix a known $A\in W_+$ and choose a bounded real-linear projection $\Pi$ with finite-dimensional range $\Ran\bigl(\DLambda(A;\,\cdot\,)|_W\bigr)$. By Proposition~\ref{prop:lin}, the analytic mapping
		\begin{equation*}
			H\mapsto\Pi\bigl(\Lambda(A+H)-\Lambda(A)\bigr)
		\end{equation*}
		from a neighborhood of zero in $W$ into this range has an invertible derivative at zero. Its local inverse therefore admits a convergent power series, cf.~\cite[Theorems~6.3 and~6.5]{GH}.
	\end{remark}
	\begin{partappendices}
		\section{Special cases illustrating the role of geometry}\label{app:examples}

		\begin{example}[A Lipschitz graph with no relatively open $C^1$ portion]\label{ex:rough}
			Let $(r_k)_{k\geq1}$ enumerate the rationals in $(-1,1)$ without repetition and set
			\begin{equation*}
				g(t)=t^2+\sum_{k=1}^\infty 2^{-k}\abs{t-r_k}\qquad\text{for }-1<t<1.
			\end{equation*}
			The $k$'th summand is convex and $2^{-k}$-Lipschitz. Since $\sum_{k=1}^\infty 2^{-k}=1$, $g(t)-t^2$ is convex and \mbox{$1$-Lipschitz}. These Lipschitz constants also bound the absolute values of the corresponding difference quotients, so dominated convergence permits termwise one-sided differentiation. Only the $k$'th summand contributes to the jump
			\begin{equation*}
				g'_+(r_k)-g'_-(r_k)=2^{1-k}.
			\end{equation*}
			The corners at the dense set of $r_k$ rule out any relatively open $C^1$ portion of the graph of $x'\mapsto g(x_1)$.

			At every irrational $t$ the one-sided derivatives agree. Since $g(t)-t^2$ is convex,
			\begin{equation*}
				g'(s)-g'(t)\geq2(s-t)>0\qquad\text{for irrational }s>t.
			\end{equation*}
			Thus the normals $-g'(t)\ee_1+\ee_d$ at distinct irrational $t$ are pairwise nonparallel and coplanar.

			For a partition with interior cells, take the bounded convex domain
			\begin{equation*}
				\Omega=\{\,(x',x_d):x'\in(-1,1)^{d-1}\text{ and }g(x_1)-4<x_d<4\,\}.
			\end{equation*}
			Since $0\in\Omega$, convexity gives $\overline{\rho^2\Omega}\subset\rho\Omega$ and $\overline{\rho\Omega}\subset\Omega$ for $0<\rho<1$. Set
			\begin{equation*}
				P_1=\Omega\setminus\overline{\rho\Omega},\qquad
				P_2=\rho\Omega\setminus\overline{\rho^2\Omega}\qquad\text{and}\qquad
				P_3=\rho^2\Omega.
			\end{equation*}
			Both $Q_1=P_1$ and $Q_2=\Omega\setminus\overline{\rho^2\Omega}$ are Lipschitz domains.

			Let $\Gamma$ be a nonempty relatively open set compactly contained in the lower graph of $\partial\Omega$. Choose three points of $\Gamma$ with distinct irrational first coordinates. Since
			\begin{equation*}
				\rho\Gamma\subseteq\Gamma_2\qquad\text{and}\qquad \rho^2\Gamma\subseteq\Gamma_3,
			\end{equation*}
			their dilates give probing points with the same normals at the next two steps. Theorems~\ref{thm:main} and~\ref{thm:stability} therefore apply to the three independent cell matrices.
		\end{example}
		\Needspace{10\baselineskip}
		\begin{example}[Two opposite faces of a cube]\label{ex:cube}
			Let $A$ be constant on $\Omega=(0,1)^d$ and let $\Gamma$ be the union of the relative interiors of the two faces perpendicular to $\ee_d$. Although only $\ee_d^\perp$ is accessible as a tangent hyperplane, the local ND map determines $A$.

			Localize on the lower face with $O=I$. By~\eqref{eq:direct-cost} and Lemma~\ref{lem:blowup}, the squared limiting rescaled energies give, in the notation of~\eqref{eq:schur-block},
			\begin{equation*}
				s_A(\xi)^2=\xi^{\tpose}F\xi\qquad\text{with}\qquad F=aA_\parallel-bb^{\tpose}.
			\end{equation*}
			Polarization determines $F$.

			To find the remaining entries, use the constant flux $\ee_d$. Its outward normal component $f=\nu\cdot\ee_d$ is $1$ on the upper face, $-1$ on the lower face and zero elsewhere. Thus $f$ has mean zero on $\Gamma$ and
			\begin{equation*}
				u_f^A(x)=p\cdot x+c\qquad\text{with}\qquad p=A^{-1}\ee_d.
			\end{equation*}
			The tangential slopes of the measured voltage on either face give $p_\parallel$. Since each face has unit area, the mean voltage on the upper face minus that on the lower face gives
			\begin{equation*}
				p_d=\inner{\Lambda(A)f,f}=\ee_d^{\tpose}A^{-1}\ee_d>0.
			\end{equation*}
			The two block equations in $Ap=\ee_d$ are
			\begin{equation*}
				A_\parallel p_\parallel+bp_d=0
				\qquad\text{and}\qquad b^{\tpose}p_\parallel+ap_d=1.
			\end{equation*}
			Multiplying the first by $a$ and subtracting $b$ times the second gives $Fp_\parallel=-b$. Thus
			\begin{equation*}
				b=-Fp_\parallel,\qquad
				a=\frac{1+p_\parallel^{\tpose}Fp_\parallel}{p_d}
				\qquad\text{and}\qquad A_\parallel=\frac{F+bb^{\tpose}}{a}.
			\end{equation*}
		\end{example}
		\Needspace{8\baselineskip}
		\begin{example}[Localization next to a perfectly conducting cell]\label{ex:adjacent}
			Let $\Omega=B_R(0)$ and take any nonempty open spherical cap $\Gamma\subset\partial\Omega$. For $0<r<R$, take the shell
			\begin{equation*}
				P_1=B_R(0)\setminus\overline{B_r(0)}
			\end{equation*}
			and the two half-balls
			\begin{equation*}
				P_2=\{\,x\in B_r(0):x_d>0\,\}\qquad\text{and}\qquad
				P_3=\{\,x\in B_r(0):x_d<0\,\}.
			\end{equation*}
			At step $m=2$ we have $Q_1=P_1$ and $Q_2=\Omega\setminus\overline{P_3}$. We prescribe voltages on the entire inner sphere of $P_1$, but only the upper hemisphere borders $P_2$, cf.~Figure~\ref{fig:geometry}. Thus
			\begin{equation*}
				\Sigma_2=\partial B_r(0)\qquad\text{and}\qquad
				\Gamma_2=\{\,x\in\Sigma_2:x_d>0\,\}.
			\end{equation*}
			The open equatorial disk separating $P_2$ and $P_3$ lies outside $\Sigma_2$. For $h\in H^{1/2}(\Sigma_2)$ we claim that
			\begin{equation}\label{eq:hemisphere}
				d_\infty(h)<\infty\quad\Leftrightarrow\quad h\text{ is constant a.e.\ on the lower hemisphere}.
			\end{equation}
			Indeed, every admissible potential is constant in $P_3$, so its trace on the lower hemisphere is constant. By~\eqref{eq:cost}, this trace differs from $h$ only by an additive constant.

			Conversely, suppose $h=c$ a.e.\ on the lower hemisphere. Since $h\in H^{1/2}(\Sigma_2)$, the Sobolev extension theorem applied in $P_1$ gives $z\in H^1(\Omega)$ with trace $h$ on $\Sigma_2$. For $x=(x',x_d)$ write $x^*=(x',-x_d)$ and set
			\begin{equation*}
				y(x)=\begin{cases}
					z(x)&\text{in }P_1,\\
					c+z(x)-z(x^*)&\text{in }P_2,\\
					c&\text{in }P_3.
				\end{cases}
			\end{equation*}
			The traces of $z$ agree across the disk, so both traces of $y$ there equal $c$. On the upper hemisphere $z(x^*)$ has trace $c$, so $y$ matches $h$ on the entire sphere. Gluing across the disk and then the sphere gives $y\in H^1(\Omega)$. Since $\nabla y=0$ in $P_3$, subtracting the trace mean on $\Gamma$ gives an admissible potential.

			Choose three points of $\Gamma_2$ with pairwise nonparallel normals. For sufficiently small $\varepsilon$ the localized voltages~\eqref{eq:probe} vanish on the lower hemisphere and are therefore admissible in the conducting test by~\eqref{eq:hemisphere}. Once $A_1$ is known, \eqref{eq:direct-cost} gives $d_A(h_\varepsilon)$ from $\Lambda(A)$ for each of these voltages. Lemmas~\ref{lem:blowup} and~\ref{lem:three} then determine $A_2$. The affine voltages in Remark~\ref{rem:enclosed} suffice to recover $A_3$.
		\end{example}
		\Needspace{15\baselineskip}
		\begin{remark}[An enclosed final cell]\label{rem:enclosed}
			Suppose $N\geq2$, $\overline{P_N}\subset\Omega$ and $A,B\in W_+$ agree on $Q_{N-1}$. Then
			\begin{equation}\label{eq:enclosed-order}
				\Lambda(A)\leq\Lambda(B)\quad\Leftrightarrow\quad A_N\geq B_N.
			\end{equation}
			To see this, observe that $\Sigma_N=\Gamma_N=\partial P_N$. Locally along $\Sigma_N$, the sets $P_N$ and $Q_{N-1}$ lie on opposite sides of the same Lipschitz graph. For every $h\in H^{1/2}(\Sigma_N)$ we have
			\begin{equation*}
				d_A(h)=\min_{\substack{u\in H^1(P_N)\\ u|_{\partial P_N}=h}}
				\int_{P_N}(A_N\nabla u)\cdot\overline{\nabla u}\,\di x.
			\end{equation*}
			Indeed, restricting an admissible $y$ in~\eqref{eq:cost} to $P_N$ and subtracting the constant $y|_{\Sigma_N}-h$ gives such a $u$. Conversely, glue $u$ to any $v\in\mathcal V(h)$ along their common trace and subtract the trace mean on $\Gamma$. Both operations preserve the energy in $P_N$. Proposition~\ref{prop:transfer} gives attainment.

			For $p\in\R^d$ prescribe $h_p(x)=p\cdot x$. The affine extension has constant flux $A_Np$, so it is $A_N$-harmonic and attains the minimum. Thus
			\begin{equation*}
				d_A(h_p)=\abs{P_N}p^{\tpose}A_Np.
			\end{equation*}
			When the conductivity on $Q_{N-1}$ is known, \eqref{eq:direct-cost} gives the left-hand side from $\Lambda(A)$. Polarization therefore determines $A_N$ without localization.

			If $\Lambda(A)\leq\Lambda(B)$, Proposition~\ref{prop:transfer} gives
			\begin{equation*}
				\abs{P_N}p^{\tpose}A_Np=d_A(h_p)\geq d_B(h_p)=\abs{P_N}p^{\tpose}B_Np
				\qquad\text{for all }p\in\R^d.
			\end{equation*}
			Hence $A_N\geq B_N$. The converse follows from agreement on $Q_{N-1}$ and~\eqref{eq:nd-var}.

			The same characterization gives a direct proof of Proposition~\ref{prop:lin} when only the final matrix varies. Suppose $H\in W$ satisfies
			\begin{equation*}
				\DLambda(A;H)=0\qquad\text{and}\qquad H=0\quad\text{on }Q_{N-1}.
			\end{equation*}
			Since $A+tH$ and $A$ agree on $Q_{N-1}$, \eqref{eq:convex-lower} and~\eqref{eq:enclosed-order} give, for both signs of sufficiently small $t$,
			\begin{equation*}
				\Lambda(A)\leq\Lambda(A+tH)\quad\Rightarrow\quad A_N\geq A_N+tH_N.
			\end{equation*}
			Thus $tH_N\leq0$ for both signs of $t$, so $H_N=0$.

			These arguments also apply in dimension two if the known conductivity on $Q_{N-1}$ satisfies the boundary continuation property in Lemma~\ref{lem:ucp}\textup{(b)}, as used in Proposition~\ref{prop:transfer}.
		\end{remark}
	\end{partappendices}

	\clearpage
	\part{Regularized reconstruction}\label{part:reg}

	We retain the ordered partition and the local ND map of Part~\ref{part:unique}. The successive tests in Theorem~\ref{thm:regularization} give a product of balls. Its intersection $\mathcal B^\delta$ with $\mathcal K$ contains every conductivity in $\mathcal K$ compatible with the noise bound. The radii tend to zero uniformly, but the centers need not approximate the conductivity with an $O(\delta)$ error, cf.~Appendix~\ref{app:shell}.

	Nevertheless, the initial residual norm $R_0$ tends to zero uniformly over $X_0\in\mathcal B^\delta$ as $\delta\to0^+$. For fixed $\tau>1$, whenever two successive iterates fail the discrepancy test, their residual norms satisfy
	\begin{equation*}
		R_{k+1}\leq C_\tau R_k^2.
	\end{equation*}
	This bounds the iteration count independently of the decay rate of the radii. At stopping,~\eqref{eq:stability} gives the $O(\delta)$ error.

	\section{Error radii and joint correction}\label{sec:regularization}

	Assume the geometric hypotheses of Theorem~\ref{thm:main}. Let $A\in\mathcal K=\mathcal D^N$ as in Subsection~\ref{sub:intro-reg} and suppose $\Lambda^\delta$ is self-adjoint with
	\begin{equation}\label{eq:data-noise}
		\norm{\Lambda^\delta-\Lambda(A)}_{\mathscr L(L^2_\diamond(\Gamma))}\leq\delta.
	\end{equation}

	\subsection{Propagation of the cellwise error bounds}\label{sub:noise-cells}

	Using the preceding estimates $\widehat A_j$ directly in the test operators~\eqref{eq:prefix} may exclude $A_m$. We need positive definite bounds accounting for the error radii $r_j$.

	Fix $j<m$. Every $S\in\mathcal D$ satisfying
	\begin{equation*}
		\norm{S-\widehat A_j}_{\mathscr L(\R^d)}\leq r_j
	\end{equation*}
	also satisfies
	\begin{equation*}
		\widehat A_j-r_jI\leq S\leq\widehat A_j+r_jI.
	\end{equation*}
	The lower bound may lose positive definiteness. Applying the upper bound in both directions and using the common lower bound $\alpha I$ gives
	\begin{equation*}
		S\leq\widehat A_j+r_j I\leq\rho_j\widehat A_j
	\end{equation*}
	and
	\begin{equation*}
		\widehat A_j\leq S+r_j I\leq\rho_j S,
	\end{equation*}
	where $\rho_j=1+r_j/\alpha$. This gives the multiplicative bounds in~\eqref{eq:matrix-envelopes},
	\begin{equation*}
		B_j^-=\rho_j^{-1}\widehat A_j\leq S\leq\rho_j\widehat A_j=B_j^+.
	\end{equation*}
	These bounds are positive definite for all $r_j\geq0$ and approach $\widehat A_j$ as $r_j\to0$, though they may lie outside $\mathcal D$. By~\eqref{eq:nd-var}, both test operators decrease in each preceding matrix. We therefore use $B_j^+$ in the lower bound in~\eqref{eq:test} and $B_j^-$ in the upper bound. Allowing for the noise in~\eqref{eq:data-noise}, we obtain the feasible set $\mathcal F_m^\delta$ in~\eqref{eq:noisy-tests} of matrices $T\in\mathcal D$ satisfying
	\begin{equation*}
		\Lambda_{m,0}(B^-_{<m},T)+\delta\Id\geq\Lambda^\delta
		\geq\Lambda_{m,\infty}(B^+_{<m},T)-\delta\Id.
	\end{equation*}
	We choose any center $\widehat A_m\in\mathcal F_m^\delta$ as in~\eqref{eq:noisy-center} and compute $r_m$ by~\eqref{eq:noisy-radius}. For fixed preceding bounds, varying the center changes the radius by at most a factor of two, since
	\begin{equation}\label{eq:diameter}
		\tfrac12\operatorname{diam}_{\mathscr L(\R^d)}\mathcal F_m^\delta\leq r_m\leq\operatorname{diam}_{\mathscr L(\R^d)}\mathcal F_m^\delta.
	\end{equation}
	The triangle inequality gives the lower bound for any enclosing ball, and $\widehat A_m\in\mathcal F_m^\delta$ gives the upper bound.
	\begin{proof}[Proof of Theorem~\ref{thm:regularization}\textup{(\ref{it:reg-cells})}]
		\emph{Feasibility and error bounds.} Suppose the radius bounds hold for $j<m$. By the preceding argument,
		\begin{equation*}
			B_j^-\leq A_j\leq B_j^+\qquad\text{for }j<m.
		\end{equation*}
		Thus monotonicity and~\eqref{eq:test} give
		\begin{equation*}
			\Lambda_{m,0}(B^-_{<m},A_m)\geq\Lambda(A)\geq\Lambda_{m,\infty}(B^+_{<m},A_m).
		\end{equation*}
		Thus~\eqref{eq:data-noise} gives $A_m\in\mathcal F_m^\delta$, also for $m=1$ when there are no preceding matrices.

		By~\eqref{eq:energy-remainder} and~\eqref{eq:energy-rem-bound} the tests depend continuously on the finite matrices, so $\mathcal F_m^\delta$ is a closed subset of the compact set $\mathcal D$. Thus the maximum in~\eqref{eq:noisy-radius} is attained and
		\begin{equation*}
			\norm{\widehat A_m-A_m}_{\mathscr L(\R^d)}\leq r_m.
		\end{equation*}
		This proves the radius bounds by induction.

		\emph{Uniform convergence of the radii.} We argue by contradiction. Let $m$ be the first index for which $r_m$ fails to converge uniformly to zero as $\delta\to0^+$. By~\eqref{eq:diameter} applied also with center $A_m\in\mathcal F_m^\delta$, there exist $\varepsilon>0$, $\delta_n\to0^+$, $A^{(n)}\in\mathcal K$, admissible data, successive centers and $T_n\in\mathcal F_m^{\delta_n}$ with
		\begin{equation*}
			\norm{T_n-A_m^{(n)}}_{\mathscr L(\R^d)}\geq\varepsilon.
		\end{equation*}
		By compactness, pass to a subsequence along which
		\begin{equation*}
			A^{(n)}\to A\quad\text{in }W
			\qquad\text{and}\qquad T_n\to T\quad\text{in }\mathscr L(\R^d).
		\end{equation*}
		By the choice of $m$, all preceding radii tend to zero. The radius bounds and~\eqref{eq:matrix-envelopes} give
		\begin{equation*}
			B_j^{-,(n)}\to A_j\qquad\text{and}\qquad B_j^{+,(n)}\to A_j
			\qquad\text{for }j<m.
		\end{equation*}
		Moreover, by~\eqref{eq:data-noise} and continuity of the forward map the noisy data converge to $\Lambda(A)$ in $\mathscr L(L^2_\diamond(\Gamma))$. Passing to the limit in the two tests~\eqref{eq:noisy-tests} for $T_n$ gives
		\begin{equation*}
			\Lambda_{m,0}(A_{<m},T)\geq\Lambda(A)\geq\Lambda_{m,\infty}(A_{<m},T).
		\end{equation*}
		Theorem~\ref{thm:main} now gives $T=A_m$, contradicting the choice of $T_n$.
	\end{proof}
	\emph{An estimate for the final radius.} Since $E_N=\varnothing$, both tests use the ordinary ND map. To compare them, set
	\begin{equation*}
		Y_T=(\widehat A_{<N},T)\in\mathcal K
		\qquad\text{for }T\in\mathcal F_N^\delta.
	\end{equation*}
	Let
	\begin{equation*}
		\rho=\max_{j<N}\rho_j=1+\frac1\alpha\max_{j<N}r_j
	\end{equation*}
	for $N>1$, and set $\rho=1$ for $N=1$. By~\eqref{eq:matrix-envelopes},
	\begin{equation*}
		\rho^{-1}Y_T\leq(B_{<N}^-,T)
		\qquad\text{and}\qquad (B_{<N}^+,T)\leq\rho Y_T.
	\end{equation*}
	Thus monotonicity and the homogeneity $\Lambda(tY_T)=t^{-1}\Lambda(Y_T)$ for $t>0$ give, by~\eqref{eq:noisy-tests},
	\begin{equation*}
		\rho^{-1}\Lambda(Y_T)-\delta\Id\leq\Lambda^\delta\leq\rho\Lambda(Y_T)+\delta\Id.
	\end{equation*}
	For $T,U\in\mathcal F_N^\delta$, combining the lower bound for $T$ with the upper bound for $U$ gives
	\begin{equation*}
		\rho^{-2}\Lambda(Y_T)\leq\Lambda(Y_U)+\frac{2\delta}{\rho}\Id.
	\end{equation*}
	Consequently,
	\begin{equation*}
		\begin{aligned}
			\Lambda(Y_T)-\Lambda(Y_U)
			&\leq(1-\rho^{-2})\Lambda(Y_T)+\frac{2\delta}{\rho}\Id\\
			&\leq(1-\rho^{-2})\Lambda(\alpha I)+\frac{2\delta}{\rho}\Id.
		\end{aligned}
	\end{equation*}
	The same estimate holds with $T$ and $U$ interchanged. Since $Y_T,Y_U\in\mathcal K$ differ only on $P_N$, Theorem~\ref{thm:stability} gives
	\begin{equation}\label{eq:last-radius}
		r_N\leq\operatorname{diam}_{\mathscr L(\R^d)}\mathcal F_N^\delta
		\leq L_{\mathcal K}\Bigl((1-\rho^{-2})\norm{\Lambda(\alpha I)}_{\mathscr L(L^2_\diamond(\Gamma))}+\frac{2\delta}{\rho}\Bigr).
	\end{equation}
	Since $1-\rho^{-2}\leq2(\rho-1)$, we obtain for $N>1$
	\begin{equation*}
		r_N=O\Bigl(\delta+\max_{j<N}r_j\Bigr).
	\end{equation*}
	For $N=2$, the supporting hyperplane assumption~\eqref{eq:contact} gives $r_1=O(\delta\abs{\log\delta})$ by Proposition~\ref{prop:sharp-radius}\textup{(\ref{it:contact-rate})}, hence the same bound for $r_2$.
	\begin{remark}[Failure of convergence without accessibility]\label{rem:nonshrink}
		In Example~\ref{ex:gauge}, let $Q_m=\operatorname{int}(\bigcup_{i=1}^m\overline{P_i})$. The barycenter of $\bigcap_{i=1}^m\overline{P_i}$ lies strictly on the inner side of every boundary facet of $Q_m$. Hence $Q_m$ is star-shaped with respect to a small ball about this point and is therefore a Lipschitz domain.

		Take a nonempty relatively open set $\Gamma$ compactly contained in the relative interior of $F_1$. The first cell has only one accessible tangent hyperplane. Since $I$ and $B(w)$ have identical full ND maps, their local ND maps on $\Gamma$ also agree, cf.~Subsection~\ref{sub:accessible}.

		Fix $\alpha<1<\beta$ and choose a sufficiently small nonzero displacement $w$ such that $B(w)\in\mathcal K$. Use the exact data
		\begin{equation*}
			\Lambda^\delta=\Lambda(I)=\Lambda(B(w))\qquad\text{for every }\delta\geq0.
		\end{equation*}
		The feasibility induction above uses only monotonicity and~\eqref{eq:matrix-envelopes}, so it applies to both conductivities with common centers despite the failure of accessibility. Thus
		\begin{equation*}
			I,B_i(w)\in\mathcal F_i^\delta\qquad\text{for }i=1,\ldots,d+1.
		\end{equation*}
		By~\eqref{eq:diameter} and Example~\ref{ex:gauge},
		\begin{equation*}
			r_i\geq\tfrac12\norm{B_i(w)-I}_{\mathscr L(\R^d)}>0\qquad\text{for }i=1,\ldots,d+1.
		\end{equation*}
		Thus every radius stays bounded away from zero even for exact data.
	\end{remark}

	\subsection{Solvability and accuracy of the joint correction}\label{sub:joint-correction}
	\begin{proof}[Proof of Theorem~\ref{thm:regularization}\textup{(\ref{it:reg-discrepancy})}]
		Fix $\Lambda^\delta$, $\delta$ and the successive choices of centers in~\eqref{eq:noisy-center}. By~\eqref{eq:matrix-envelopes}, \eqref{eq:noisy-tests} and~\eqref{eq:noisy-radius}, the feasible sets and radii are then determined recursively, independently of which $B\in\mathcal K$ satisfies~\eqref{eq:data-noise} in place of $A$. Applying part~\textup{(\ref{it:reg-cells})} to every such $B$ with these same centers gives
		\begin{equation*}
			\norm{\widehat A_m-B_m}_{\mathscr L(\R^d)}\leq r_m\qquad\text{for }m=1,\ldots,N.
		\end{equation*}
		Consequently,
		\begin{equation*}
			\{\,B\in\mathcal K:\norm{\Lambda(B)-\Lambda^\delta}_{\mathscr L(L^2_\diamond(\Gamma))}\leq\delta\,\}
			\subseteq\mathcal B^\delta.
		\end{equation*}
		In particular, $A\in\mathcal B^\delta$, so step~(iii) has a solution for every $\tau\geq1$.

		For any $A^\delta\in\mathcal K$ satisfying the discrepancy bound, Theorem~\ref{thm:stability} and the triangle inequality give
		\begin{equation}\label{eq:noise-rate}
			\norm{A^\delta-A}_W
			\leq L_{\mathcal K}\norm{\Lambda(A^\delta)-\Lambda(A)}_{\mathscr L(L^2_\diamond(\Gamma))}
			\leq(1+\tau)L_{\mathcal K}\delta.
		\end{equation}
		For a solution of~(iii), we additionally have $A,A^\delta\in\mathcal B^\delta$. Hence, for each $m$,
		\begin{equation*}
			\norm{A_m^\delta-A_m}_{\mathscr L(\R^d)}
			\leq\norm{A_m^\delta-\widehat A_m}_{\mathscr L(\R^d)}+\norm{\widehat A_m-A_m}_{\mathscr L(\R^d)}
			\leq2r_m.\qedhere
		\end{equation*}
	\end{proof}
	By this inclusion every global residual minimizer over $\mathcal K$ belongs to $\mathcal B^\delta$, since $A$ achieves residual at most $\delta$. By part~\textup{(\ref{it:reg-cells})}, every $X_0\in\mathcal B^\delta$ satisfies
	\begin{equation*}
		\norm{X_0-A}_W\leq2r_{\max}\to0
		\qquad\text{with}\qquad r_{\max}=\max_{1\leq m\leq N}r_m
	\end{equation*}
	as $\delta\to0^+$, uniformly over admissible conductivities, data and choices of centers.

	\Needspace{13\baselineskip}
	\subsection{Number of linearized minimizations}\label{sub:discrepancy}

	At each iteration we minimize the norm of the linearized residual, whereas the stopping criterion concerns the nonlinear residual. Write
	\begin{equation*}
		p_k(B)=\Lambda(X_k)+\DLambda(X_k;B-X_k)-\Lambda^\delta
	\end{equation*}
	and
	\begin{equation*}
		R_k=\norm{\Lambda(X_k)-\Lambda^\delta}_{\mathscr L(L^2_\diamond(\Gamma))}.
	\end{equation*}
	Whenever $R_k>\tau\delta$, we choose $X_{k+1}$ by~\eqref{eq:discrepancy-iteration}. The quadratic remainder estimate~\eqref{eq:remainder} gives
	\begin{equation}\label{eq:residual-bound}
		R_{k+1}\leq\norm{p_k(X_{k+1})}_{\mathscr L(L^2_\diamond(\Gamma))}
		+\tfrac12 C_{\mathrm{rem}}\norm{X_{k+1}-X_k}_W^2.
	\end{equation}
	We control the length of the correction by comparison with the current iterate $X_k$ and the linearized residual by comparison with the true conductivity $A$.
	\begin{proof}[Proof of Theorem~\ref{thm:regularization}\textup{(\ref{it:reg-iteration})}]
		Fix $\tau>1$ and let $c>0$ be the common lower bound in the proof of Theorem~\ref{thm:stability}, cf.~\eqref{eq:uniform-derivative}. Suppose $R_k>\tau\delta$.

		\emph{Comparison with the current iterate.} Since $X_k\in\mathcal B^\delta$, minimality in~\eqref{eq:discrepancy-iteration} gives
		\begin{equation*}
			\norm{p_k(X_{k+1})}_{\mathscr L(L^2_\diamond(\Gamma))}
			\leq\norm{p_k(X_k)}_{\mathscr L(L^2_\diamond(\Gamma))}=R_k.
		\end{equation*}
		Hence, by the derivative lower bound,
		\begin{equation}\label{eq:correction-length}
			\begin{aligned}
				c\norm{X_{k+1}-X_k}_W
				&\leq\norm{\DLambda(X_k;X_{k+1}-X_k)}_{\mathscr L(L^2_\diamond(\Gamma))}\\
				&=\norm{p_k(X_{k+1})-p_k(X_k)}_{\mathscr L(L^2_\diamond(\Gamma))}\leq2R_k.
			\end{aligned}
		\end{equation}

		\emph{Comparison with the true conductivity.} Since $A\in\mathcal B^\delta$ by part~\textup{(\ref{it:reg-discrepancy})}, minimality, \eqref{eq:data-noise} and~\eqref{eq:remainder} give
		\begin{equation}\label{eq:linearized-residual}
			\begin{aligned}
				\norm{p_k(X_{k+1})}_{\mathscr L(L^2_\diamond(\Gamma))}
				&\leq\norm{p_k(A)}_{\mathscr L(L^2_\diamond(\Gamma))}\\
				&\leq\delta+\tfrac12 C_{\mathrm{rem}}\norm{A-X_k}_W^2.
			\end{aligned}
		\end{equation}
		By Lipschitz stability, the noise bound~\eqref{eq:data-noise} and $R_k>\tau\delta>\delta$,
		\begin{equation}\label{eq:iterate-error}
			c\norm{A-X_k}_W\leq\norm{\Lambda(A)-\Lambda(X_k)}_{\mathscr L(L^2_\diamond(\Gamma))}
			\leq\delta+R_k\leq2R_k.
		\end{equation}

		\emph{Reduction of the nonlinear residual.} We insert~\eqref{eq:linearized-residual} into~\eqref{eq:residual-bound} and then apply~\eqref{eq:correction-length} and~\eqref{eq:iterate-error} to obtain
		\begin{equation}\label{eq:step-bound}
			\begin{aligned}
				R_{k+1}&\leq\delta+\tfrac12 C_{\mathrm{rem}}\bigl(\norm{A-X_k}_W^2+\norm{X_{k+1}-X_k}_W^2\bigr)\\
				&\leq\delta+\frac{4C_{\mathrm{rem}}}{c^2}R_k^2.
			\end{aligned}
		\end{equation}
		If $R_{k+1}>\tau\delta$, substituting $\delta<R_{k+1}/\tau$ in~\eqref{eq:step-bound} and rearranging gives
		\begin{equation}\label{eq:failed-pair}
			R_{k+1}\leq C_\tau R_k^2
			\qquad\text{with}\qquad C_\tau=\frac{4\tau C_{\mathrm{rem}}}{(\tau-1)c^2}.
		\end{equation}

		\emph{Number of minimizations.} Since $\Lambda$ is continuously differentiable on the compact convex set $\mathcal K$, it is Lipschitz continuous there. Thus, by Subsection~\ref{sub:joint-correction},
		\begin{equation*}
			R_0\leq\delta+C\norm{X_0-A}_W\leq\delta+2Cr_{\max}\to0
		\end{equation*}
		uniformly as $\delta\to0^+$. Hence $C_\tau R_0\leq1/2$ for sufficiently small $\delta>0$.

		If $R_0\leq\tau\delta$, no minimization is needed. Otherwise, by~\eqref{eq:failed-pair},
		\begin{equation*}
			\frac{R_{k+1}}{2R_0}
			\leq2C_\tau R_0\Bigl(\frac{R_k}{2R_0}\Bigr)^2
			\leq\Bigl(\frac{R_k}{2R_0}\Bigr)^2
		\end{equation*}
		whenever both iterates fail the test. Repeated squaring from $1/2$ gives
		\begin{equation}\label{eq:squaring}
			\tau\delta<R_k\leq2^{1-2^k}R_0
		\end{equation}
		at every index before termination. Consequently,
		\begin{equation*}
			2^k<\log_2\Bigl(\frac{2R_0}{\tau\delta}\Bigr).
		\end{equation*}
		Since $R_0\to0$ uniformly as $\delta\to0^+$, we have $2R_0\leq\tau$ for sufficiently small $\delta>0$. Taking logarithms once more gives
		\begin{equation*}
			k<\log_2\log_2\Bigl(\frac{2R_0}{\tau\delta}\Bigr)\leq\log_2\log_2(1/\delta).
		\end{equation*}
		\emergencystretch=1em
		Since each such index requires one linearized minimization, the number of minimizations is $O(\log\log(1/\delta))$.
	\end{proof}

	\emph{A one-step termination criterion from the radii.} If $X_k$ fails the test, we can estimate both remainders in~\eqref{eq:step-bound} before computing $X_{k+1}$. For $X\in\mathcal B^\delta$, set
	\begin{equation*}
		d_{X,j}=r_j+\norm{X|_{P_j}-\widehat A_j}_{\mathscr L(\R^d)}
		\qquad\text{for }j=1,\ldots,N.
	\end{equation*}
	By the triangle inequality, every $Y\in\mathcal B^\delta$ satisfies
	\begin{equation*}
		\norm{(Y-X)|_{P_j}}_{\mathscr L(\R^d)}\leq d_{X,j}\leq2r_j.
	\end{equation*}
	In particular, $d_{\widehat A,j}=r_j$. To retain the individual bounds when estimating the linearization error, introduce the piecewise constant isotropic perturbation
	\begin{equation*}
		H_X=\sum_{j=1}^N d_{X,j}^2 I\chi_{P_j}.
	\end{equation*}
	Indeed, for every $f\in L^2_\diamond(\Gamma)$,
	\begin{equation*}
		\begin{aligned}
			\norm{(Y-X)\nabla u_f^X}_{L^2(\Omega)^d}^2
			&\leq\sum_{j=1}^N d_{X,j}^2\norm{\nabla u_f^X}_{L^2(P_j)^d}^2\\
			&=-\inner{\DLambda(X;H_X)f,f},
		\end{aligned}
	\end{equation*}
	where the equality follows from~\eqref{eq:derivative}. Thus the first upper bound in~\eqref{eq:energy-rem-bound} gives
	\begin{equation*}
		0\leq\Lambda(Y)-\Lambda(X)-\DLambda(X;Y-X)
		\leq-\alpha^{-1}\DLambda(X;H_X)
	\end{equation*}
	for every $Y\in\mathcal B^\delta$. Applying this estimate at $X=X_k$ with $Y=A$ and $Y=X_{k+1}$ in the derivation of~\eqref{eq:step-bound} yields
	\begin{equation*}
		R_{k+1}\leq\delta+\frac{2}{\alpha}\norm{\DLambda(X_k;H_{X_k})}_{\mathscr L(L^2_\diamond(\Gamma))}.
	\end{equation*}
	Consequently,
	\begin{equation}\label{eq:one-step}
		\frac{2}{\alpha}\norm{\DLambda(X_k;H_{X_k})}_{\mathscr L(L^2_\diamond(\Gamma))}
		\leq(\tau-1)\delta
		\qquad\Rightarrow\qquad R_{k+1}\leq\tau\delta.
	\end{equation}
	This criterion requires a single directional derivative at the current iterate and is independent of the Lipschitz stability constant.

	\emph{Bounds using the largest radius.} Set $d_X=\max_j d_{X,j}$ for $X\in\mathcal B^\delta$. For $X\in\mathcal K$, let
	\begin{equation*}
		b_X=\norm{\DLambda(X;I)}_{\mathscr L(L^2_\diamond(\Gamma))}
		\qquad\text{and}\qquad C_{\mathrm{rem}}(X)=\frac{2b_X}{\alpha},
	\end{equation*}
	where $I$ denotes the constant identity coefficient. For $X\in\mathcal B^\delta$ we have $0\leq H_X\leq d_X^2I$, so~\eqref{eq:derivative} gives
	\begin{equation*}
		0\leq-\DLambda(X;H_X)\leq-d_X^2\DLambda(X;I).
	\end{equation*}
	Moreover, $X\geq\alpha I$ implies
	\begin{equation*}
		-\DLambda(X;I)\leq\alpha^{-1}\Lambda(X)\leq\alpha^{-1}\Lambda(\alpha I).
	\end{equation*}
	Thus, with $C_{\mathrm{rem}}$ as defined after~\eqref{eq:remainder},
	\begin{equation*}
		\frac{2}{\alpha}\norm{\DLambda(X;H_X)}_{\mathscr L(L^2_\diamond(\Gamma))}
		\leq C_{\mathrm{rem}}(X)d_X^2\leq C_{\mathrm{rem}}d_X^2.
	\end{equation*}
	Since $d_{\widehat A}=r_{\max}$ and $d_X\leq2r_{\max}$ throughout $\mathcal B^\delta$, termination after at most one correction is guaranteed if
	\begin{equation*}
		C_{\mathrm{rem}}(\widehat A)r_{\max}^2\leq(\tau-1)\delta
		\qquad\text{for }X_0=\widehat A,
	\end{equation*}
	or
	\begin{equation*}
		4C_{\mathrm{rem}}r_{\max}^2\leq(\tau-1)\delta
		\qquad\text{for arbitrary }X_0\in\mathcal B^\delta.
	\end{equation*}
	The latter condition requires only the computed radii, the lower ellipticity bound and the ND map for the known conductivity $\alpha I$, cf.~\eqref{eq:remainder}.

	\Needspace{6\baselineskip}
	In particular, for fixed $\tau>1$,
	\begin{equation*}
		r_{\max}=o(\sqrt\delta)
	\end{equation*}
	suffices for termination after at most one correction for sufficiently small $\delta>0$, uniformly over all starting points in $\mathcal B^\delta$. For two cells under~\eqref{eq:contact}, Proposition~\ref{prop:sharp-radius}\textup{(\ref{it:contact-rate})} gives $r_{\max}=O(\delta\abs{\log\delta})$.

	\enlargethispage*{2\baselineskip}%
	\emph{Termination after at most $q$ corrections.} For fixed $\tau>1$ and integer $q\geq1$, the initial residual estimate gives
	\begin{equation*}
		r_{\max}=o(\delta^{1/2^q})\qquad\Rightarrow\qquad R_0=o(\delta^{1/2^q}).
	\end{equation*}
	If the test fails through index $q$, iterating~\eqref{eq:failed-pair} then gives
	\begin{equation*}
		\tau\delta<R_q\leq C_\tau^{2^q-1}R_0^{2^q}=o(\delta),
	\end{equation*}
	a contradiction for sufficiently small $\delta>0$. Thus the iteration terminates after at most $q$ corrections, uniformly whenever the assumed bound on the radii is uniform.

	In particular, any algebraic rate $r_{\max}=O(\delta^\gamma)$ with $\gamma>0$ gives a bounded number of corrections, since we may choose $q$ such that $2^q\gamma>1$. For the general iteration bound in Theorem~\ref{thm:regularization}\textup{(\ref{it:reg-iteration})}, it suffices that $C_\tau R_0\leq1/2$. Appendix~\ref{app:net} obtains this bound even on a sufficiently fine fixed net.

	\emph{A local error bound.} To avoid estimating $L_{\mathcal K}$ in~\eqref{eq:noise-rate}, we use the radii and the derivative at $X\in\mathcal B^\delta$. Let
	\begin{equation*}
		c_X=\min_{\norm H_W=1}\norm{\DLambda(X;H)}_{\mathscr L(L^2_\diamond(\Gamma))}.
	\end{equation*}
	Thus $c_X$ measures the smallest linearized change in the ND map produced by a unit perturbation of $X$. By the proof of Theorem~\ref{thm:stability}, $c_X\geq c>0$ uniformly on $\mathcal K$.

	In the first upper bound in~\eqref{eq:energy-rem-bound} with $Y=A$, bound each cellwise perturbation by $\norm{A-X}_W$. By~\eqref{eq:derivative} with $H=I$, this gives
	\begin{equation*}
		\norm{\Lambda(A)-\Lambda(X)-\DLambda(X;A-X)}_{\mathscr L(L^2_\diamond(\Gamma))}
		\leq\tfrac12 C_{\mathrm{rem}}(X)\norm{A-X}_W^2.
	\end{equation*}
	Consequently,
	\begin{equation*}
		\begin{aligned}
			c_X\norm{A-X}_W
			&\leq\norm{\DLambda(X;A-X)}_{\mathscr L(L^2_\diamond(\Gamma))}\\
			&\leq\delta+\norm{\Lambda(X)-\Lambda^\delta}_{\mathscr L(L^2_\diamond(\Gamma))}
			+\tfrac12 C_{\mathrm{rem}}(X)\norm{A-X}_W^2.
		\end{aligned}
	\end{equation*}
	Bounding one factor by $\norm{A-X}_W\leq d_X$ and rearranging gives
	\begin{equation*}
		\bigl(c_X-\tfrac12 C_{\mathrm{rem}}(X)d_X\bigr)\norm{A-X}_W
		\leq\delta+\norm{\Lambda(X)-\Lambda^\delta}_{\mathscr L(L^2_\diamond(\Gamma))}.
	\end{equation*}
	We now bound $c_X$ from below using finitely many perturbation directions. For \mbox{$\norm H_W\leq1$} we have $-I\leq H\leq I$, so~\eqref{eq:derivative} gives
	\begin{equation*}
		\pm\DLambda(X;H)\leq-\DLambda(X;I).
	\end{equation*}
	Taking the supremum and using equality of the norms for $H=I$, we obtain
	\begin{equation*}
		\norm{\DLambda(X;\,\cdot\,)}_{\mathscr L(W,\mathscr L(L^2_\diamond(\Gamma)))}=\norm{\DLambda(X;I)}_{\mathscr L(L^2_\diamond(\Gamma))}=b_X.
	\end{equation*}
	Let $\mathcal N_\varepsilon$ be a finite $\varepsilon$-net of the unit sphere in $W$ and set
	\begin{equation*}
		c_{X,\varepsilon}=\min_{H\in\mathcal N_\varepsilon}\norm{\DLambda(X;H)}_{\mathscr L(L^2_\diamond(\Gamma))}.
	\end{equation*}
	Approximating a minimizing direction by a net point changes the derivative norm by at most $\varepsilon b_X$, so
	\begin{equation*}
		c_{X,\varepsilon}-\varepsilon b_X\leq c_X\leq c_{X,\varepsilon}.
	\end{equation*}
	We conclude that
	\begin{equation*}
		\norm{A-X}_W\leq
		\frac{\delta+\norm{\Lambda(X)-\Lambda^\delta}_{\mathscr L(L^2_\diamond(\Gamma))}}
		{c_{X,\varepsilon}-\varepsilon b_X-\tfrac12 C_{\mathrm{rem}}(X)d_X},
	\end{equation*}
	provided that the denominator is positive.

	The denominator depends on $\delta$ through the centers, the radii and the choice of $X\in\mathcal B^\delta$. Let \mbox{$b=\sup_{Y\in\mathcal K}b_Y<\infty$}. Since $c_{X,\varepsilon}\geq c$, $C_{\mathrm{rem}}(X)=2b_X/\alpha$ and $d_X\leq2r_{\max}$, we have
	\begin{equation*}
		c_{X,\varepsilon}-\varepsilon b_X-\tfrac12 C_{\mathrm{rem}}(X)d_X
		\geq c-\varepsilon b-\frac{2b}{\alpha}r_{\max}.
	\end{equation*}
	Fix $\varepsilon>0$ with $\varepsilon b\leq c/4$. By Theorem~\ref{thm:regularization}\textup{(\ref{it:reg-cells})}, $r_{\max}\to0$ uniformly as $\delta\to0^+$, so $2br_{\max}/\alpha\leq c/4$ for all sufficiently small $\delta>0$. Thus the denominator is at least $c/2$ for every $X\in\mathcal B^\delta$. The finite net $\mathcal N_\varepsilon$ of perturbation directions can therefore be fixed independently of $\delta$. The estimate still requires the full operator norms on $L^2_\diamond(\Gamma)$.

	\emph{The discrepancy factor.} For $\tau=1$ the joint correction in~(iii) has a solution by Theorem~\ref{thm:regularization}\textup{(\ref{it:reg-discrepancy})}. Example~\ref{ex:factor} gives compact positive data for which the iteration~\eqref{eq:discrepancy-iteration} starting at $\widehat A$ fails to terminate although every linearized minimization has a unique solution.

	\begin{remark}[Inexact minimization]\label{rem:inexact}
		Fix $\tau>1$ and $0<\eta<\tau-1$. An additive error of $\eta\delta$ in~\eqref{eq:discrepancy-iteration} suffices.

		\emph{Accuracy of the minimization.} Recall the linearized residual $p_k$ defined at the beginning of Subsection~\ref{sub:discrepancy}. Write
		\begin{equation*}
			\varphi_k(B)=\norm{p_k(B)}_{\mathscr L(L^2_\diamond(\Gamma))}
			\qquad\text{for }B\in\mathcal B^\delta.
		\end{equation*}
		Choose an approximate minimizer in $\mathcal B^\delta$ with this accuracy and retain $X_k$ if it gives a smaller value of $\varphi_k$. Since $\varphi_k(X_k)=R_k$ and $A\in\mathcal B^\delta$,
		\begin{equation*}
			\begin{aligned}
				\varphi_k(X_{k+1})&\leq\min\Bigl\{R_k,\min_{B\in\mathcal B^\delta}\varphi_k(B)+\eta\delta\Bigr\}\\
				&\leq\min\{R_k,\varphi_k(A)+\eta\delta\}.
			\end{aligned}
		\end{equation*}
		Comparison with $X_k$ still gives $c\norm{X_{k+1}-X_k}_W\leq2R_k$. Comparison with $A$ adds $\eta\delta$ to the right-hand side of~\eqref{eq:step-bound}, so
		\begin{equation*}
			R_{k+1}\leq(1+\eta)\delta+\frac{4C_{\mathrm{rem}}}{c^2}R_k^2.
		\end{equation*}
		If the next iterate also fails the discrepancy test, then
		\begin{equation*}
			(1+\eta)\delta<\frac{1+\eta}{\tau}R_{k+1}.
		\end{equation*}
		Since $1+\eta<\tau$, we can again absorb this term into the left-hand side. Thus~\eqref{eq:failed-pair} holds with
		\begin{equation*}
			C_\tau=\frac{4\tau C_{\mathrm{rem}}}{(\tau-1-\eta)c^2}.
		\end{equation*}
		For sufficiently small noise, retaining $X_k$ cannot cause stagnation, since $C_\tau R_0\leq1/2$ and~\eqref{eq:failed-pair} imply by induction that $R_{k+1}\leq R_k/2$ whenever both iterates fail the discrepancy test.

		The stopping criterion, the final error bound and the order of the iteration count are unchanged. In the sufficient condition in~\eqref{eq:one-step}, replace $\tau-1$ by $\tau-1-\eta$. The result on termination after at most $q$ corrections also remains valid.

		\emph{Minimization over a finite net.} For $\delta>0$ one finite net suffices for all iterations. By the derivative norm estimate,
		\begin{equation*}
			\begin{aligned}
				\abs{\varphi_k(B)-\varphi_k(Y)}
				&\leq\norm{\DLambda(X_k;B-Y)}_{\mathscr L(L^2_\diamond(\Gamma))}\\
				&\leq b\norm{B-Y}_W.
			\end{aligned}
		\end{equation*}
		By homogeneity, equality holds in $-\DLambda(X;I)\leq\alpha^{-1}\Lambda(\alpha I)$ at $X=\alpha I$. Hence
		\begin{equation*}
			b=b_{\alpha I}=\alpha^{-1}\norm{\Lambda(\alpha I)}_{\mathscr L(L^2_\diamond(\Gamma))}.
		\end{equation*}
		It therefore suffices to construct a $2\varepsilon$-net of $\mathcal B^\delta$ with $2\varepsilon b\leq\eta\delta$.

		\Needspace{11\baselineskip}
		Take a finite $\varepsilon$-net $\mathcal D_\varepsilon\subseteq\mathcal D$ in the operator norm, cf.~Appendix~\ref{app:net}. On $P_j$ the radius constraint may exclude every net point. Move each excluded $S$ toward $\widehat A_j$ to the boundary of the ball by setting
		\begin{equation*}
			S_j'=\begin{cases}
				S&\text{if }\norm{S-\widehat A_j}_{\mathscr L(\R^d)}\leq r_j,\\[6pt]
				\displaystyle\widehat A_j+\frac{r_j(S-\widehat A_j)}{\norm{S-\widehat A_j}_{\mathscr L(\R^d)}}&\text{otherwise}.
			\end{cases}
		\end{equation*}
		Convexity gives $S_j'\in\mathcal D$. For $T\in\mathcal D$ satisfying the radius constraint, choose $S\in\mathcal D_\varepsilon$ within $\varepsilon$ of $T$. Then
		\begin{equation*}
			\norm{S-\widehat A_j}_{\mathscr L(\R^d)}\leq\varepsilon+r_j.
		\end{equation*}
		Thus $S$ is moved by at most $\varepsilon$, so
		\begin{equation*}
			\norm{S_j'-T}_{\mathscr L(\R^d)}
			\leq\norm{S_j'-S}_{\mathscr L(\R^d)}+\norm{S-T}_{\mathscr L(\R^d)}\leq2\varepsilon.
		\end{equation*}
		Since $W$ uses the maximum norm, the product $\mathcal G$ of these modified nets is a finite $2\varepsilon$-net of $\mathcal B^\delta$.

		Approximating an exact minimizer by a point of $\mathcal G$ therefore gives
		\begin{equation*}
			\min_{B\in\mathcal G}\varphi_k(B)
			\leq\min_{B\in\mathcal B^\delta}\varphi_k(B)+2\varepsilon b.
		\end{equation*}
		Hence minimizing over $\mathcal G\cup\{X_k\}$ gives the required accuracy. This finite search still requires the full operator norm on $L^2_\diamond(\Gamma)$.
	\end{remark}

	\subsection{Scalar thresholds for the two tests}\label{sub:radii}

	Fix the data and preceding bounds at step $m$. For a given trace-free part of the test matrix, the two tests reduce to scalar thresholds. Both thresholds are $1$-Lipschitz on the set of feasible trace-free parts and together determine the radius.

	Every symmetric matrix $T$ has a unique decomposition
	\begin{equation*}
		T=H+tI,\qquad \operatorname{tr}H=0
		\qquad\text{and}\qquad t=\frac{\operatorname{tr}T}{d}.
	\end{equation*}
	For fixed $H$, the ellipticity constraint $T\in\mathcal D$ amounts to $t\in J_H$, where
	\begin{equation*}
		J_H=[\,\alpha-\lambda_{\min}(H),\beta-\lambda_{\max}(H)\,].
	\end{equation*}

	\emph{The two thresholds.} Suppose that $J_H$ is nonempty and write
	\begin{equation*}
		K_\infty(t)=\Lambda_{m,\infty}(B^+_{<m},H+tI)
	\end{equation*}
	and
	\begin{equation*}
		K_0(t)=\Lambda_{m,0}(B^-_{<m},H+tI).
	\end{equation*}
	For $s\in\{0,\infty\}$ and nonzero current $f$, the quadratic form $\inner{K_s(t)f,f}$ decreases strictly in $t$. Indeed, for $t_1<t_2$ in $J_H$, testing~\eqref{eq:nd-var} at $t_1$ with the potential $u_2$ for $t_2$ and $f$ gives
	\begin{equation*}
		\inner{\bigl(K_s(t_1)-K_s(t_2)\bigr)f,f}
		\geq(t_2-t_1)\norm{\nabla u_2}_{L^2(P_m)^d}^2>0,
	\end{equation*}
	where the strict inequality follows from Subsection~\ref{sub:test-maps}.

	Increasing $t$ therefore preserves the conducting test, whereas decreasing $t$ preserves the insulating test. By continuity of the test operators, cf.~\eqref{eq:energy-remainder} and~\eqref{eq:energy-rem-bound}, the corresponding thresholds
	\begin{equation*}
		t_-(H)=\min\{\,t\in J_H:K_\infty(t)\leq\Lambda^\delta+\delta\Id\,\}
	\end{equation*}
	and
	\begin{equation*}
		t_+(H)=\max\{\,t\in J_H:K_0(t)\geq\Lambda^\delta-\delta\Id\,\}
	\end{equation*}
	are attained whenever the respective sets are nonempty. Existence amounts to passing the conducting test at the right endpoint for $t_-(H)$ and the insulating test at the left endpoint for $t_+(H)$.

	Let $\mathcal H_m$ consist of the trace-free symmetric matrices $H$ for which both thresholds exist and $t_-(H)\leq t_+(H)$. Then
	\begin{equation*}
		\mathcal F_m^\delta=\{\,H+tI:H\in\mathcal H_m\text{ and }t_-(H)\leq t\leq t_+(H)\,\}.
	\end{equation*}
	Thus $\mathcal H_m$ is compact as the image of $\mathcal F_m^\delta$ under the continuous projection
	\begin{equation*}
		T\mapsto T-\frac{\operatorname{tr}T}{d}I.
	\end{equation*}
	\Needspace{14\baselineskip}
	\emph{Lipschitz continuity of the thresholds.} We claim that
	\begin{equation*}
		\abs{t_\pm(H)-t_\pm(G)}\leq\norm{H-G}_{\mathscr L(\R^d)}
		\qquad\text{for all }H,G\in\mathcal H_m.
	\end{equation*}
	Fix either sign and put
	\begin{equation*}
		T_H=H+t_\pm(H)I\qquad\text{and}\qquad T_G=G+t_\pm(G)I.
	\end{equation*}
	Suppose that
	\begin{equation*}
		t_\pm(G)-t_\pm(H)>\norm{G-H}_{\mathscr L(\R^d)}.
	\end{equation*}
	Then $T_G-T_H$ is positive definite, so for sufficiently small $\varepsilon>0$,
	\begin{equation*}
		\alpha I\leq T_H\leq T_H+\varepsilon I\leq T_G-\varepsilon I\leq T_G\leq\beta I.
	\end{equation*}
	For the lower threshold, $T_H$ passes the conducting test. By monotonicity, $T_G-\varepsilon I$ also passes, contradicting the minimality of $t_-(G)$.

	For the upper threshold, $T_G$ passes the insulating test. Thus $T_H+\varepsilon I$ also passes, contradicting the maximality of $t_+(H)$.

	Interchanging $H$ and $G$ proves the claim.

	\emph{Determination of the error radius.} For each $H\in\mathcal H_m$, either endpoint of the feasible interval gives an admissible choice in step~(i). Moreover, since
	\begin{equation*}
		t\mapsto\norm{H+tI-\widehat A_m}_{\mathscr L(\R^d)}
	\end{equation*}
	is convex, its maximum over the interval is attained at an endpoint. Consequently,
	\begin{equation}\label{eq:radius-thresholds}
		r_m=\max_{H\in\mathcal H_m}\max\bigl\{\norm{H+t_-(H)I-\widehat A_m}_{\mathscr L(\R^d)},\norm{H+t_+(H)I-\widehat A_m}_{\mathscr L(\R^d)}\bigr\}.
	\end{equation}
	By the Lipschitz estimate above, the function being maximized over $\mathcal H_m$ is Lipschitz continuous with constant at most two.

	With exact operator comparisons, bisection approximates each threshold but need not decide equality in finitely many steps. Formula~\eqref{eq:radius-thresholds} still requires a search over trace-free matrices. Appendix~\ref{app:net} gives a finite search bounding $r_m$ from above.
	\begin{partappendices}
		\section{Approximation of the error radii by finitely many test matrices}\label{app:net}

		Assume the hypotheses of Theorem~\ref{thm:regularization} and exact operator comparisons and residual norms on $\Gamma$. For fixed $\tau>1$ and all sufficiently small noise levels, one sufficiently fine fixed net suffices for steps~(i) and~(ii) of Subsection~\ref{sub:intro-reg}. The radii are bounded below by the mesh size, but Theorem~\ref{thm:regularization}\textup{(\ref{it:reg-iteration})} requires only sufficiently accurate initial estimates. The joint correction still gives an $O(\delta)$ error. The separate net in Remark~\ref{rem:inexact} for linearized minimizations may have spacing proportional to $\delta$.

		\emph{Construction of a finite net.} Fix $0<h<\alpha$. A finite set $\mathcal D_h\subseteq\mathcal D$ is an $h$-net if every $T\in\mathcal D$ lies within distance $h$ of some $S\in\mathcal D_h$ in the operator norm. For $h\geq\beta-\alpha$, we may take $\mathcal D_h=\{\alpha I\}$, since $\norm{T-\alpha I}_{\mathscr L(\R^d)}\leq\beta-\alpha$ for every $T\in\mathcal D$.

		Otherwise take all matrices in $\mathcal D$ with entries in $(h/d)\mathbb Z$. First truncate the eigenvalues of $T$ to $[\,\alpha+h/2,\beta-h/2\,]$, changing $T$ by at most $h/2$ in operator norm. Then round the entries symmetrically to the nearest multiples of $h/d$. Each entry changes by at most $h/(2d)$, so the rounding error is at most $h/2$ in the Frobenius norm and hence in the operator norm. Thus the rounded matrix belongs to $\mathcal D$ and lies within distance $h$ of $T$.

		\emph{Shifting the tests.} Simply restricting the tests in~\eqref{eq:noisy-tests} to $\mathcal D_h$ may leave no feasible matrices. For instance, if $\delta=0$ and $B_j^-=B_j^+=A_j$ for $j<m$, Theorem~\ref{thm:main} gives
		\begin{equation*}
			\mathcal F_m^0=\{A_m\},
		\end{equation*}
		and $A_m$ need not belong to the net.

		We wish to retain every $S\in\mathcal D_h$ within distance $h$ of some $T\in\mathcal F_m^\delta$. Since $h<\alpha$, such pairs satisfy
		\begin{equation*}
			0<S-hI\leq T\leq S+hI.
		\end{equation*}
		Thus both shifted matrices are positive definite even if they lie outside $\mathcal D$. By monotonicity,
		\begin{equation*}
			\Lambda_{m,0}(B^-_{<m},S-hI)\geq\Lambda_{m,0}(B^-_{<m},T)
		\end{equation*}
		and
		\begin{equation*}
			\Lambda_{m,\infty}(B^+_{<m},T)\geq\Lambda_{m,\infty}(B^+_{<m},S+hI).
		\end{equation*}
		We therefore let $\mathcal F_m^{\delta,h}$ consist of the matrices $S\in\mathcal D_h$ satisfying
		\begin{equation}\label{eq:net-tests}
			\Lambda_{m,0}(B^-_{<m},S-hI)+\delta\Id\geq\Lambda^\delta
			\geq\Lambda_{m,\infty}(B^+_{<m},S+hI)-\delta\Id.
		\end{equation}
		Every feasible matrix is now within distance $h$ of a retained net point. To account for this additional uncertainty when estimating the error radius about a center $Z\in\mathcal D$, we set
		\begin{equation}\label{eq:net-radius}
			R_{m,h}(Z)=h+\max_{S\in\mathcal F_m^{\delta,h}}\norm{S-Z}_{\mathscr L(\R^d)}.
		\end{equation}

		\emph{Reducing the number of tests.} As in Subsection~\ref{sub:radii}, group the matrices by their trace-free part $H$. Within each group write $S_i=H+t_iI$ with $t_1<\cdots<t_p$. By monotonicity in~\eqref{eq:net-tests}, the insulating test holds on an initial segment and the conducting test on a final segment. Two binary searches find their intersection in $O(\log(p+1))$ operator comparisons. If it is nonempty, either endpoint may serve as the center in~\eqref{eq:net-estimates} below. As in~\eqref{eq:radius-thresholds}, convexity gives the largest distance to $Z$ at an endpoint, so~\eqref{eq:net-radius} requires at most two matrix norm evaluations per group.

		\Needspace{8\baselineskip}
		\begin{proposition}[Approximation of the error radii]\label{prop:net-radii} \
			\begin{enumerate}[\upshape(a)]
				\item\label{it:net-fixed} Fix the admissible data, the noise level $\delta$ and positive definite bounds $B_j^-\leq A_j\leq B_j^+$ for $j<m$. Use the same bounds in~\eqref{eq:noisy-tests} and~\eqref{eq:net-tests}. Then $\mathcal F_m^{\delta,h}$ is nonempty and
				\begin{equation*}
					\max_{T\in\mathcal F_m^\delta}\norm{T-Z}_{\mathscr L(\R^d)}
					\leq R_{m,h}(Z)\qquad\text{for every }Z\in\mathcal D.
				\end{equation*}
				As $h\to0^+$, the right-hand side converges to the left-hand side uniformly in $Z\in\mathcal D$.

				\item\label{it:net-successive} Starting at $m=1$, choose successively
				\begin{equation}\label{eq:net-estimates}
					\widehat A_{m,h}\in\mathcal F_m^{\delta,h}\qquad\text{and}\qquad r_{m,h}=R_{m,h}(\widehat A_{m,h}).
				\end{equation}
				Use~\eqref{eq:matrix-envelopes} for subsequent cells. These choices are always possible and satisfy
				\begin{equation*}
					\norm{\widehat A_{m,h}-A_m}_{\mathscr L(\R^d)}\leq r_{m,h}
					\qquad\text{for }m=1,\ldots,N.
				\end{equation*}
				Moreover,
				\begin{equation*}
					\max_{1\leq m\leq N}r_{m,h}\to0\qquad\text{as }\delta,h\to0^+,
				\end{equation*}
				uniformly over $A\in\mathcal K$, the admissible data, the finite $h$-nets in $\mathcal D$ and all choices in~\eqref{eq:net-estimates}.
			\end{enumerate}
		\end{proposition}
		\begin{proof}
			\textup{(\ref{it:net-fixed})} Each $T\in\mathcal F_m^\delta$, in particular $A_m$, has a retained point $S$ within distance $h$. Hence
			\begin{equation*}
				\norm{T-Z}_{\mathscr L(\R^d)}\leq h+\norm{S-Z}_{\mathscr L(\R^d)}\leq R_{m,h}(Z).
			\end{equation*}
			Conversely, for any $\varepsilon>0$, all retained points lie within $\varepsilon$ of $\mathcal F_m^\delta$ for sufficiently small $h$. Otherwise choose $h_n\to0^+$ and $S_n\in\mathcal F_m^{\delta,h_n}$ at least $\varepsilon$ away. By compactness of $\mathcal D$, along a subsequence
			\begin{equation*}
				S_n\to S\qquad\text{and}\qquad S_n\pm h_n I\to S.
			\end{equation*}
			Continuity in~\eqref{eq:net-tests} gives $S\in\mathcal F_m^\delta$, a contradiction. Thus for sufficiently small $h$,
			\begin{equation*}
				R_{m,h}(Z)\leq h+\varepsilon+\max_{T\in\mathcal F_m^\delta}\norm{T-Z}_{\mathscr L(\R^d)}.
			\end{equation*}
			This proves uniform convergence in $Z$.

			\textup{(\ref{it:net-successive})} Suppose that the radius bounds hold for the preceding cells. Then~\eqref{eq:matrix-envelopes} gives $B_j^-\leq A_j\leq B_j^+$ for $j<m$. By part~\textup{(\ref{it:net-fixed})} we can choose $\widehat A_{m,h}$ in~\eqref{eq:net-estimates} and obtain
			\begin{equation*}
				\norm{\widehat A_{m,h}-A_m}_{\mathscr L(\R^d)}
				\leq\max_{T\in\mathcal F_m^\delta}\norm{T-\widehat A_{m,h}}_{\mathscr L(\R^d)}\leq r_{m,h}.
			\end{equation*}
			This proves the radius bounds by induction.

			Even for fixed data the preceding bounds may vary with $h$. Since the center is itself retained,
			\begin{equation*}
				r_{m,h}\leq h+2\max_{S\in\mathcal F_m^{\delta,h}}\norm{S-A_m}_{\mathscr L(\R^d)}.
			\end{equation*}
			Use the compactness argument in Theorem~\ref{thm:regularization}\textup{(\ref{it:reg-cells})}. At the first cell where uniform convergence fails, the last bound gives sequences of conductivities $A^{(n)}\in\mathcal K$, admissible data, nets and centers with $\delta_n,h_n\to0^+$ and $S_n\in\mathcal F_m^{\delta_n,h_n}$ such that, along a subsequence,
			\begin{equation*}
				A^{(n)}\to A,\qquad S_n\pm h_nI\to S
				\qquad\text{and}\qquad \norm{S_n-A_m^{(n)}}_{\mathscr L(\R^d)}\geq\varepsilon>0.
			\end{equation*}
			As before, vanishing preceding radii give convergence of the bounds to $A_{<m}$, and the data converge to $\Lambda(A)$. Since both shifts vanish, \eqref{eq:net-tests} gives
			\begin{equation*}
				\Lambda_{m,0}(A_{<m},S)\geq\Lambda(A)\geq\Lambda_{m,\infty}(A_{<m},S).
			\end{equation*}
			Theorem~\ref{thm:main} gives $S=A_m$, a contradiction.
		\end{proof}

		\subsection*{Choice of the mesh size}

		\emph{Accuracy of the joint correction.} Form $\mathcal B^{\delta,h}$ as in step~(iii), using the centers and radii in~\eqref{eq:net-estimates}. Although a center passing the shifted tests~\eqref{eq:net-tests} need not pass the original tests~\eqref{eq:noisy-tests}, we still have
		\begin{equation*}
			\{\,B\in\mathcal K:\norm{\Lambda(B)-\Lambda^\delta}_{\mathscr L(L^2_\diamond(\Gamma))}\leq\delta\,\}\subseteq\mathcal B^{\delta,h}.
		\end{equation*}
		Indeed, for fixed data, noise level, net and ellipticity bounds, retaining the same centers gives the same radii and subsequent feasible sets, as in Subsection~\ref{sub:joint-correction}. Thus Proposition~\ref{prop:net-radii}\textup{(\ref{it:net-successive})} applies to every such $B$ with the same choices.

		Theorem~\ref{thm:regularization}\textup{(\ref{it:reg-discrepancy})} therefore holds with the new balls for every $0<h<\alpha$. The joint correction ranges over $\mathcal B^{\delta,h}$ without restricting its matrices to $\mathcal D_h$. Every solution satisfies
		\begin{equation*}
			\norm{A^\delta-A}_W\leq(1+\tau)L_{\mathcal K}\delta.
		\end{equation*}

		\emph{Why a fixed net suffices.} Fix $\tau>1$. Although $r_{m,h}\geq h$ precludes convergence of the radii to zero on a fixed net, the repeated squaring estimate~\eqref{eq:squaring} requires only a sufficiently small initial residual. For any $X_0\in\mathcal B^{\delta,h}$, Lipschitz continuity gives
		\begin{equation*}
			\begin{aligned}
				R_0&\leq\delta+b\norm{X_0-A}_W\\
				&\leq\delta+2b\max_{1\leq m\leq N}r_{m,h},
			\end{aligned}
		\end{equation*}
		where $b$ is as in Remark~\ref{rem:inexact}. By Proposition~\ref{prop:net-radii}\textup{(\ref{it:net-successive})}, the right-hand side tends to zero uniformly as $\delta,h\to0^+$. Hence there exist $h_0,\delta_0>0$ such that
		\begin{equation*}
			C_\tau R_0\leq1/2\qquad\text{whenever}\qquad
			0<h\leq h_0\quad\text{and}\quad 0<\delta\leq\delta_0.
		\end{equation*}
		We may therefore fix any $0<h\leq h_0$ independently of the noise level. The proof of Theorem~\ref{thm:regularization}\textup{(\ref{it:reg-iteration})} then gives termination after $O(\log\log(1/\delta))$ linearized minimizations for all sufficiently small $\delta>0$, uniformly over the admissible conductivities, data, centers and starting points.

		\emph{Adaptive refinement.} The residuals tell us when to refine the net even if $h_0$ and $C_\tau$ are unknown. Start with any fixed $0<h<\alpha$. On each net compute the centers and radii by~\eqref{eq:net-estimates} and choose any $X_0\in\mathcal B^{\delta,h}$. Stop as soon as the discrepancy bound holds. If a new iterate fails this bound and
		\begin{equation*}
			R_{k+1}>\frac{R_k^2}{2R_0},
		\end{equation*}
		halve $h$ and restart from the first cell, resetting $R_0$ to the initial residual norm on the new net.

		For $0<\delta\leq\delta_0$ and $h\leq h_0$, the bound $C_\tau R_0\leq1/2$ and~\eqref{eq:failed-pair} rule out further refinement. Thus the number of refinements is bounded independently of $\delta$, as is the total number of cellwise operator comparisons for a prescribed sequence of nets. On each net the retained iterates above the tolerance satisfy~\eqref{eq:squaring} by construction. Since $R_0\leq2\norm{\Lambda(\alpha I)}_{\mathscr L(L^2_\diamond(\Gamma))}+\delta$, the argument in Subsection~\ref{sub:discrepancy} gives $O(\log\log(1/\delta))$ linearized minimizations in total, including the last one on each net. The same rule and conclusions apply to inexact minimization with the modified $C_\tau$ in Remark~\ref{rem:inexact}.

		\Needspace{12\baselineskip}
		\begin{example}[Number of corrections on a fixed net]\label{ex:grid-steps}
			Fix $\tau>1$ and $0<\eta<\tau-1$. On every sufficiently fine fixed net we construct a conductivity and centers for which the iteration starting at these centers requires
			\begin{equation*}
				\log_2\log(1/\delta)+O(1)
			\end{equation*}
			linearized minimizations as $\delta\to0^+$, uniformly over admissible data and approximate minimizers in Remark~\ref{rem:inexact}. Hence the order in Theorem~\ref{thm:regularization}\textup{(\ref{it:reg-iteration})} is sharp for the shifted tests.

			\emph{Construction of the conductivity and centers.} We choose the centers proportional to $A$ so that each exact correction squares the relative error. Take $0<h<\min\{\alpha,(\beta-\alpha)/2,\beta/3\}$, choose $S\in\mathcal D_h$ within distance $h$ of $\alpha I$ and set
			\begin{equation*}
				s_0=\frac h\beta\qquad\text{and}\qquad A_m=\frac{S}{1-s_0}\quad\text{for }m=1,\ldots,N.
			\end{equation*}
			Since $\alpha I\leq S\leq(\alpha+h)I\leq(1-s_0)\beta I$, we have $A\in\mathcal K$ and
			\begin{equation*}
				\norm{A_m-S}_{\mathscr L(\R^d)}=s_0\norm{A_m}_{\mathscr L(\R^d)}\leq h.
			\end{equation*}
			Thus $S$ passes~\eqref{eq:net-tests} whenever the preceding bounds enclose the true matrices. By induction using Proposition~\ref{prop:net-radii}\textup{(\ref{it:net-successive})}, we may take $\widehat A_{m,h}=S$ for every $m$. We fix $A$ and $X_0=(S,\ldots,S)=(1-s_0)A$ on each net and recompute the radii for each datum. By convexity, $\mathcal B^{\delta,h}$ contains the segment from $X_0$ to $A$.

			For fixed $h$ and sufficiently small noise, $S$ fails the original tests~\eqref{eq:noisy-tests} on the first cell. Indeed, $\norm{A_1-S}_{\mathscr L(\R^d)}\geq\alpha h/\beta$, whereas the diameter of $\mathcal F_1^\delta$ tends to zero by Theorem~\ref{thm:regularization}\textup{(\ref{it:reg-cells})} and~\eqref{eq:diameter}.

			\emph{The reference iteration.} Set $Y_k=(1-s_k)A$ with $s_{k+1}=s_k^2$, so $s_k=s_0^{2^k}$ and $Y_{k+1}=(1+s_k)Y_k$. All $Y_k$ lie on the segment from $X_0$ to $A$. Differentiating $\Lambda(tY_k)=t^{-1}\Lambda(Y_k)$ at $t=1$ gives $\DLambda(Y_k;Y_k)=-\Lambda(Y_k)$. Hence
			\begin{equation}\label{eq:scalar-correction}
				\Lambda(Y_k)+\DLambda(Y_k;Y_{k+1}-Y_k)=(1-s_k)\Lambda(Y_k)=\Lambda(A).
			\end{equation}
			Thus for exact data $Y_{k+1}$ is the unique minimizer at $Y_k$ by Proposition~\ref{prop:lin}. We use the entire sequence for comparison, with residual norms
			\begin{equation*}
				\bar R_k=\norm{\Lambda(Y_k)-\Lambda(A)}_{\mathscr L(L^2_\diamond(\Gamma))}
				=s_k\norm{\Lambda(Y_k)}_{\mathscr L(L^2_\diamond(\Gamma))}
				=\frac{s_k}{1-s_k}\norm{\Lambda(A)}_{\mathscr L(L^2_\diamond(\Gamma))}.
			\end{equation*}

			\emph{Comparison up to termination.} Take any admissible data and any sequence of approximate minimizers allowed by Remark~\ref{rem:inexact}. Since $X_0=Y_0$, monotonicity gives
			\begin{equation*}
				R_0\leq\bar R_0+\delta\leq\frac h\beta\norm{\Lambda(\alpha I)}_{\mathscr L(L^2_\diamond(\Gamma))}+\delta.
			\end{equation*}
			For sufficiently small $h,\delta>0$ this gives $C_\tau R_0\leq1/2$ with the modified $C_\tau$ in Remark~\ref{rem:inexact}, so no restart occurs.

			We show that $e_k=\norm{X_k-Y_k}_W$ is $O(\delta)$ uniformly up to and including termination. At $X_k$ we use $Y_{k+1}$ as a competitor. Recall the linearized residual $p_k$ from Subsection~\ref{sub:discrepancy}. Since $Y_{k+1}-X_k=s_kX_k+(1+s_k)(Y_k-X_k)$, homogeneity and~\eqref{eq:scalar-correction} give
			\begin{equation*}
				\begin{aligned}
					p_k(Y_{k+1})={}&(1-s_k)\Lambda(X_k)+(1+s_k)\DLambda(X_k;Y_k-X_k)-\Lambda^\delta\\
					={}&\Lambda(A)-\Lambda^\delta+2s_k\DLambda(X_k;Y_k-X_k)\\
					&+(1-s_k)\bigl(\Lambda(X_k)+\DLambda(X_k;Y_k-X_k)-\Lambda(Y_k)\bigr).
				\end{aligned}
			\end{equation*}
			The last line contains the quadratic remainder. By~\eqref{eq:remainder} and~\eqref{eq:data-noise}, with $b$ as in Remark~\ref{rem:inexact},
			\begin{equation*}
				\norm{p_k(Y_{k+1})}_{\mathscr L(L^2_\diamond(\Gamma))}
				\leq\delta+2bs_0e_k+\tfrac12 C_{\mathrm{rem}}e_k^2.
			\end{equation*}
			By~\eqref{eq:uniform-derivative} at $t=0$ and the accuracy requirement in Remark~\ref{rem:inexact},
			\begin{equation*}
				\begin{aligned}
					c e_{k+1}&\leq\norm{p_k(X_{k+1})-p_k(Y_{k+1})}_{\mathscr L(L^2_\diamond(\Gamma))}\\
					&\leq2\norm{p_k(Y_{k+1})}_{\mathscr L(L^2_\diamond(\Gamma))}+\eta\delta\\
					&\leq(2+\eta)\delta+(4bs_0+C_{\mathrm{rem}}e_k)e_k.
				\end{aligned}
			\end{equation*}
			Set $C=2(2+\eta)/c$ and take $h,\delta$ so small that $4bs_0+C_{\mathrm{rem}}C\delta\leq c/2$. Then $e_k\leq C\delta$ implies $e_{k+1}\leq C\delta$. Since $e_0=0$, induction and Lipschitz continuity give
			\begin{equation}\label{eq:net-residual}
				\abs{R_k-\bar R_k}\leq b e_k+\delta\leq(1+bC)\delta.
			\end{equation}

			\emph{Number of corrections.} Let $n$ be the first index with $R_n\leq\tau\delta$. To locate $n$, we compare $s_k$ with a fixed multiple of $\delta$. Choose $\kappa\geq1$ with $\kappa\norm{\Lambda(\beta I)}_{\mathscr L(L^2_\diamond(\Gamma))}\geq\tau+1+bC$ and set
			\begin{equation*}
				j_*=\min\{\,k\geq0:s_k\leq\kappa\delta\,\}.
			\end{equation*}
			We claim that $j_*\leq n\leq j_*+1$. Indeed, monotonicity and~\eqref{eq:net-residual} give
			\begin{equation*}
				s_n\norm{\Lambda(\beta I)}_{\mathscr L(L^2_\diamond(\Gamma))}
				\leq\bar R_n\leq(\tau+1+bC)\delta.
			\end{equation*}
			Thus $s_n\leq\kappa\delta$ and $n\geq j_*$. We may therefore apply~\eqref{eq:net-residual} at $j_*$ to obtain
			\begin{equation*}
				R_{j_*}\leq\bigl(\kappa\norm{\Lambda(\alpha I)}_{\mathscr L(L^2_\diamond(\Gamma))}+1+bC\bigr)\delta.
			\end{equation*}
			If $n>j_*+1$, then~\eqref{eq:failed-pair} gives $\tau\delta<R_{j_*+1}\leq C_\tau R_{j_*}^2=O(\delta^2)$, a contradiction for sufficiently small $\delta$. Thus the count varies by at most one over all admissible data and permitted approximate minimizers.

			Since $s_k=(h/\beta)^{2^k}$, for $\kappa\delta<1$ we have
			\begin{equation*}
				j_*=\max\biggl\{0,\biggl\lceil\log_2\frac{\log(1/(\kappa\delta))}{\log(\beta/h)}\biggr\rceil\biggr\}.
			\end{equation*}
			For fixed $h$ this gives $n=\log_2\log(1/\delta)+O(1)$, with dependence on $h$ through $-\log_2\log(\beta/h)$.

			\emph{Dependence on the mesh size.} Fix an integer $q\geq1$ and allow $h$ to vary with $\delta$. The conductivity and centers may now depend on the net. If $h=o(\delta^{1/2^q})$, the bound on $R_0$ gives $R_0=o(\delta^{1/2^q})$, so Subsection~\ref{sub:discrepancy} and Remark~\ref{rem:inexact} give $n\leq q$. Conversely, if $(h/\beta)^{2^q}>\kappa\delta$, then $s_q>\kappa\delta$ and $n\geq j_*>q$. Thus, uniformly over the admissible data and permitted approximate minimizers,
			\begin{equation*}
				h=o(\delta^{1/2^q})\quad\Rightarrow\quad n\leq q,
			\end{equation*}
			whereas
			\begin{equation*}
				h/\delta^{1/2^q}\to\infty\quad\Rightarrow\quad n>q
			\end{equation*}
			for sufficiently small noise.
		\end{example}

		\Needspace{12\baselineskip}
		\section{Sharp bounds for the cellwise error radii}\label{app:shell}

		The one-step criterion in Subsection~\ref{sub:discrepancy} leads us to ask whether the radii are $o(\sqrt\delta)$. For the first cell we use exponential solutions whose energy concentrates near the contact set of a supporting hyperplane as the parameter $\ell\geq1$ increases. Condition~\eqref{eq:contact} makes the entire contact set accessible. The cutoff error is $O(e^{-c\ell})$ for some $c>0$, while noise contributes $O(\ell\delta)$. For small $\delta>0$, choosing $\ell=c^{-1}\abs{\log\delta}$ gives $e^{-c\ell}=\delta$ and hence a combined error of $O(\delta\abs{\log\delta})$.

		In the notation of Appendix~\ref{app:net}, we include the continuous tests~\eqref{eq:noisy-tests} in~\eqref{eq:net-tests} by setting $h=0$ and writing
		\begin{equation*}
			\mathcal D_0=\mathcal D,\qquad
			\mathcal F_m^{\delta,0}=\mathcal F_m^\delta,\qquad
			\widehat A_{m,0}=\widehat A_m,\qquad
			r_{m,0}=r_m
			\qquad\text{and}\qquad
			\mathcal B^{\delta,0}=\mathcal B^\delta.
		\end{equation*}

		\begin{proposition}[Error radii under a supporting hyperplane assumption]\label{prop:sharp-radius}
			Assume the hypotheses of Theorem~\ref{thm:regularization}. Suppose that for some unit vector $\xi_0$,
			\begin{equation}\label{eq:contact}
				\{\,x\in\overline\Omega:\xi_0\cdot x=t_0\,\}\subseteq\Gamma
				\qquad\text{with}\qquad t_0=\max_{y\in\overline\Omega}\xi_0\cdot y.
			\end{equation}
			\begin{enumerate}[\upshape(a)]
				\item\label{it:contact-rate} For $\delta>0$ and $h\geq0$ sufficiently small,
				\begin{equation*}
					r_{1,h}\leq C\bigl(h+\delta\abs{\log\delta}\bigr).
				\end{equation*}
				If $N=2$, the same estimate holds for $r_{2,h}$. The bounds are uniform over $A\in\mathcal K$, the admissible data, the finite $h$-nets for $h>0$ and all choices of centers.

				\item\label{it:contact-count} Let $N=2$ and fix $\tau>1$. For the continuous tests the iteration~\eqref{eq:discrepancy-iteration} terminates after at most one correction for sufficiently small $\delta>0$. More generally, for any fixed integer $q\geq1$,
				\begin{equation*}
					h=o(\delta^{1/2^q})
				\end{equation*}
				suffices for termination after at most $q$ corrections. For a prescribed choice of $h=h(\delta)$ satisfying this condition, both conclusions hold uniformly as in~\textup{(\ref{it:contact-rate})} and over all starting points $X_0\in\mathcal B^{\delta,h}$. They extend to inexact minimization as in Remark~\ref{rem:inexact} with fixed $0<\eta<\tau-1$.
			\end{enumerate}
		\end{proposition}

		Condition~\eqref{eq:contact} holds for full data. If $\Omega$ is strictly convex, any supporting hyperplane at a point of $\Gamma$ meets $\overline\Omega$ only at that point. If the contact set in~\eqref{eq:contact} contains a flat face, then $\Gamma$ must contain a relative neighborhood of the entire face, extending onto the adjacent faces.

		\begin{proof}
			\textup{(\ref{it:contact-rate})} Take $0\leq h\leq\alpha/2$ and $T,S\in\mathcal F_1^{\delta,h}$. Write $H=T-S$. Combining the conducting test for $T$ with the insulating test for $S$ gives
			\begin{equation}\label{eq:shell-comparison}
				\Lambda_{1,\infty}(T+hI)\leq\Lambda_{1,0}(S-hI)+2\delta\Id.
			\end{equation}
			The same inequality holds with $T$ and $S$ interchanged.

			\emph{Choice of the cutoff.} We need exponential solutions concentrating near $\Gamma$ for an open set of directions. By Subsection~\ref{sub:test-maps}, $\Gamma$ is disjoint from $\overline{E_1}$. By~\eqref{eq:contact} and compactness, we can therefore choose $\rho>0$ so small that
			\begin{equation*}
				\{\,x\in\overline\Omega:\xi_0\cdot x\geq t_0-3\rho\,\}
			\end{equation*}
			is disjoint from both $\overline{E_1}$ and $\partial\Omega\setminus\Gamma$. Choose a smooth cutoff $0\leq\chi\leq1$ depending only on $\xi_0\cdot x$, with
			\begin{equation*}
				\chi(x)=0\quad\text{for }\xi_0\cdot x\leq t_0-3\rho
				\qquad\text{and}\qquad
				\chi(x)=1\quad\text{for }\xi_0\cdot x\geq t_0-2\rho.
			\end{equation*}
			Since points of $\Omega$ approach the contact set, there is a ball $B$ with
			\begin{equation*}
				\overline B\subset\{\,y\in\Omega:\xi_0\cdot y>t_0-\rho\,\},
			\end{equation*}
			cf.~Figure~\ref{fig:contact}. The separation of $B$ from $\overline\Omega\cap\operatorname{supp}(1-\chi)$ persists in all directions in
			\begin{equation*}
				V=\Bigl\{\,\xi\in\R^d:\abs\xi=1,\ \abs{\xi-\xi_0}<\frac{\rho}{2\operatorname{diam}\Omega}\,\Bigr\}.
			\end{equation*}
			Indeed, for $\xi\in V$, $x\in\overline\Omega\cap\operatorname{supp}(1-\chi)$ and $y\in B$,
			\begin{equation*}
				\xi\cdot(y-x)\geq\rho-\abs{\xi-\xi_0}\operatorname{diam}\Omega\geq\rho/2.
			\end{equation*}

			\begin{figure}[!ht]
				\centering
				\includegraphics[width=.88\linewidth]{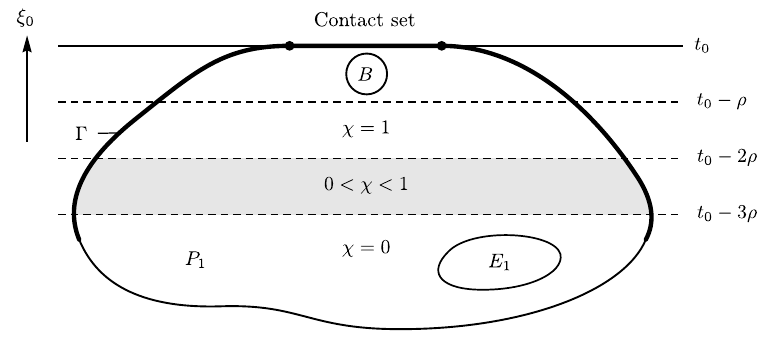}
				\caption{A cross section of $\Omega$ with $\Gamma$ drawn in bold. The horizontal lines indicate levels of $\xi_0\cdot x$. The cutoff varies in the shaded strip. In the direction $\xi_0$ the ball $B$ lies at least $\rho$ above the support of $1-\chi$ in $\overline\Omega$.}\label{fig:contact}
			\end{figure}

			\emph{An exponential solution and its flux.} For $\xi\in V$, take any $\eta\in\R^d$ with
			\begin{equation*}
				\xi^{\tpose}S\eta=0
				\qquad\text{and}\qquad
				\eta^{\tpose}S\eta=\xi^{\tpose}S\xi.
			\end{equation*}
			For $\ell\geq1$ let
			\begin{equation*}
				p=\xi+\I\eta,\qquad v(x)=c_\ell\exp(\ell p\cdot x)
				\qquad\text{and}\qquad z=\chi v,
			\end{equation*}
			where $c_\ell>0$ is chosen so that $\ell\norm v_{L^2(\Omega)}=1$. Since $p^{\tpose}Sp=0$, the function $v$ is $S$-harmonic. The bound $\abs\eta^2\leq\beta/\alpha$ gives a uniform bound on $\nabla v=\ell pv$ in $L^2(\Omega)^d$. The normalization and symmetry of $H$ give
			\begin{equation*}
				\mathcal E_H(v)=\int_\Omega(H\nabla v)\cdot\overline{\nabla v}\,\di x
				=p^{\tpose}H\overline p=\xi^{\tpose}H\xi+\eta^{\tpose}H\eta.
			\end{equation*}
			We use this energy notation also for indefinite $H$.

			Set $c=\rho/2$. For $x\in\overline\Omega\cap\operatorname{supp}(1-\chi)$, comparison with $y\in B$ and integration over $B$ give
			\begin{equation*}
				\ell^2\abs{v(x)}^2\abs B
				\leq e^{-2c\ell}\ell^2\int_B\abs{v(y)}^2\,\di y
				\leq e^{-2c\ell}.
			\end{equation*}
			Thus $\nabla(z-v)=(\chi-1)\ell pv+v\nabla\chi$ satisfies
			\begin{equation*}
				\norm{\nabla(z-v)}_{L^2(\Omega)^d}\leq Ce^{-c\ell}
				\qquad\text{and hence}\qquad
				\abs{\mathcal E_H(z)-\mathcal E_H(v)}\leq Ce^{-c\ell}.
			\end{equation*}

			As in the proof of Lemma~\ref{lem:wave}, take $K$ from~\eqref{eq:skew} with $M=S$ and set
			\begin{equation*}
				Z=K\nabla z\qquad\text{and}\qquad f=\nu\cdot Z|_\Gamma.
			\end{equation*}
			Since $K^{\tpose}=-K$, the flux $Z$ is divergence-free. Its normal component vanishes off $\Gamma$, so $f$ has mean zero. Moreover, $Kp=Sp$ and $\norm K_{\mathscr L(\C^d)}\leq2\beta$, whence
			\begin{equation*}
				\norm{S\nabla z-Z}_{L^2(\Omega)^d}
				=\norm{(S-K)\nabla(z-v)}_{L^2(\Omega)^d}\leq Ce^{-c\ell}.
			\end{equation*}
			Using $\nabla\abs v^2=2\ell\xi\abs v^2$ and the trace theorem for $W^{1,1}(\Omega)$ gives
			\begin{equation*}
				\norm f^2\leq C\ell^2\int_{\partial\Omega}\abs v^2\,\di S
				\leq C\ell^2(1+\ell)\int_\Omega\abs v^2\,\di x\leq C\ell.
			\end{equation*}

			\emph{Bounding the energy.} Since $z$ and $Z$ vanish near $\overline{E_1}$, we may integrate over $\Omega$ and use $z$ in the conducting test after subtracting its trace mean on $\Gamma$, leaving the pairing with $f$ unchanged. Integration by parts on $P_1$ gives the flux identity preceding~\eqref{eq:current-flux} for every insulating test potential. In particular,
			\begin{equation*}
				\inner{f,z|_\Gamma}=\int_\Omega Z\cdot\overline{\nabla z}\,\di x.
			\end{equation*}
			Keeping $z,Z,f$ fixed, take $(L,M)$ in turn equal to $(T,S)$ and $(S,T)$. By~\eqref{eq:current-flux} and~\eqref{eq:shell-comparison},
			\begin{equation*}
				\begin{aligned}
					2\operatorname{Re}\inner{f,z|_\Gamma}-\mathcal E_{L+hI}(z)
					&\leq\inner{\Lambda_{1,\infty}(L+hI)f,f}\\
					&\leq\inner{\Lambda_{1,0}(M-hI)f,f}+2\delta\norm f^2\\
					&\leq\norm Z_{(M-hI)^{-1}}^2+2\delta\norm f^2.
				\end{aligned}
			\end{equation*}
			Completing the square by~\eqref{eq:square} gives
			\begin{equation*}
				\begin{aligned}
					\mathcal E_{M-L}(z)-2h\norm{\nabla z}_{L^2(\Omega)^d}^2
					&=\mathcal E_{M-hI}(z)-\mathcal E_{L+hI}(z)\\
					&\leq\norm{(M-hI)\nabla z-Z}_{(M-hI)^{-1}}^2+2\delta\norm f^2.
				\end{aligned}
			\end{equation*}
			In both cases
			\begin{equation*}
				(M-hI)\nabla z-Z=(S\nabla z-Z)+(M-S)\nabla z-h\nabla z.
			\end{equation*}
			Since $M-S$ is either $H$ or zero, $M-hI\geq(\alpha/2)I$ and $\nabla z$ is uniformly bounded in $L^2(\Omega)^d$, both flux errors satisfy
			\begin{equation*}
				\norm{(M-hI)\nabla z-Z}_{(M-hI)^{-1}}^2
				\leq C\bigl(e^{-2c\ell}+\norm H_{\mathscr L(\R^d)}^2+h^2\bigr).
			\end{equation*}
			Since $M-L$ takes both values $\pm H$, using the bound on $f$ and replacing $z$ by $v$ in $\mathcal E_H$ gives, uniformly in $T,S,\xi,\eta$ and $\ell\geq1$,
			\begin{equation}\label{eq:contact-energy}
				\abs{\xi^{\tpose}H\xi+\eta^{\tpose}H\eta}\leq C\varepsilon
				\qquad\text{with}\qquad
				\varepsilon=h+\ell\delta+e^{-c\ell}+\norm H_{\mathscr L(\R^d)}^2.
			\end{equation}

			\emph{Recovering the matrix bound.} To compare different directions in $V$, introduce the Rayleigh quotient
			\begin{equation*}
				R(\zeta)=\frac{\zeta^{\tpose}H\zeta}{\zeta^{\tpose}S\zeta}
				\qquad\text{for }\zeta\in\R^d\setminus\{0\}.
			\end{equation*}
			For $\xi\in V$ and any nonzero $\zeta$ with $\xi^{\tpose}S\zeta=0$, take
			\begin{equation*}
				\eta=\sqrt{\frac{\xi^{\tpose}S\xi}{\zeta^{\tpose}S\zeta}}\,\zeta.
			\end{equation*}
			Dividing~\eqref{eq:contact-energy} by $\xi^{\tpose}S\xi\geq\alpha$ yields
			\begin{equation}\label{eq:contact-rayleigh}
				\abs{R(\xi)+R(\zeta)}\leq C\varepsilon.
			\end{equation}
			Only $\xi$ needs to belong to $V$. Since $d\geq3$, we can choose $\zeta\ne0$ orthogonal to both $S\xi$ and $S\xi_0$. Applying~\eqref{eq:contact-rayleigh} to $\xi$ and $\xi_0$ with this same $\zeta$ gives
			\begin{equation*}
				\abs{R(\xi)-\lambda}\leq 2C\varepsilon\quad\text{for all }\xi\in V
				\qquad\text{with}\qquad \lambda=R(\xi_0).
			\end{equation*}

			A quadratic form vanishing on $V$ vanishes on an open cone and hence everywhere. Thus $M\mapsto\sup_{\xi\in V}\abs{\xi^{\tpose}M\xi}$ is a norm on $\sym$. By equivalence of norms and $S\leq\beta I$,
			\begin{equation*}
				\norm{H-\lambda S}_{\mathscr L(\R^d)}
				\leq C\sup_{\xi\in V}\abs{\xi^{\tpose}(H-\lambda S)\xi}\leq C\varepsilon.
			\end{equation*}
			Consequently, for every $\zeta\ne0$,
			\begin{equation*}
				\abs{R(\zeta)-\lambda}\leq\alpha^{-1}\norm{H-\lambda S}_{\mathscr L(\R^d)}\leq C\varepsilon.
			\end{equation*}
			Taking $\zeta$ orthogonal to $S\xi_0$ in~\eqref{eq:contact-rayleigh} gives $\abs{\lambda+R(\zeta)}\leq C\varepsilon$, so $2\abs\lambda\leq C\varepsilon$. We conclude that
			\begin{equation*}
				\norm H_{\mathscr L(\R^d)}\leq\norm{H-\lambda S}_{\mathscr L(\R^d)}+\beta\abs\lambda\leq C\varepsilon.
			\end{equation*}

			With $\ell=c^{-1}\abs{\log\delta}$, the definition of $\varepsilon$ in~\eqref{eq:contact-energy} gives
			\begin{equation*}
				\norm H_{\mathscr L(\R^d)}
				\leq C\bigl(h+\delta\abs{\log\delta}+\norm H_{\mathscr L(\R^d)}^2\bigr).
			\end{equation*}
			By Theorem~\ref{thm:regularization}\textup{(\ref{it:reg-cells})} and Proposition~\ref{prop:net-radii}\textup{(\ref{it:net-successive})},
			\begin{equation*}
				\norm H_{\mathscr L(\R^d)}\leq2r_{1,h}\to0
				\qquad\text{uniformly as }\delta,h\to0.
			\end{equation*}
			We can therefore absorb the quadratic term. Taking the supremum over $T,S$ gives
			\begin{equation*}
				r_{1,h}\leq h+\operatorname{diam}_{\mathscr L(\R^d)}\mathcal F_1^{\delta,h}
				\leq C\bigl(h+\delta\abs{\log\delta}\bigr).
			\end{equation*}

			\emph{The second cell when $N=2$.} For $T\in\mathcal F_2^{\delta,h}$ set
			\begin{equation*}
				Y_T=(\widehat A_{1,h},T)
				\qquad\text{and}\qquad \theta=1-r_{1,h}/\alpha.
			\end{equation*}
			For small $h$ and $\delta$ we have $\theta>0$. Since $h\leq r_{1,h}$ and $\theta^{-1}\geq1+r_{1,h}/\alpha$, the bounds~\eqref{eq:matrix-envelopes} and $T\geq\alpha I$ give
			\begin{equation*}
				\theta Y_T\leq(B_1^-,T-hI)
				\qquad\text{and}\qquad (B_1^+,T+hI)\leq\theta^{-1}Y_T.
			\end{equation*}
			Thus the tests, monotonicity and homogeneity imply
			\begin{equation*}
				\theta\Lambda(Y_T)-\delta\Id\leq\Lambda^\delta\leq\theta^{-1}\Lambda(Y_T)+\delta\Id.
			\end{equation*}
			Comparing two such matrices as in~\eqref{eq:last-radius} and using~\eqref{eq:net-radius} gives
			\begin{equation*}
				r_{2,h}\leq h+L_{\mathcal K}\Bigl((1-\theta^2)\norm{\Lambda(\alpha I)}_{\mathscr L(L^2_\diamond(\Gamma))}+2\theta\delta\Bigr).
			\end{equation*}
			Since $1-\theta^2\leq2r_{1,h}/\alpha$, the bound for $r_{2,h}$ follows.

			\textup{(\ref{it:contact-count})} For fixed $q\geq1$, part~\textup{(\ref{it:contact-rate})} gives
			\begin{equation*}
				h=o(\delta^{1/2^q})\qquad\Rightarrow\qquad
				\max\{r_{1,h},r_{2,h}\}=o(\delta^{1/2^q}).
			\end{equation*}
			The result follows from Subsection~\ref{sub:discrepancy} and Remark~\ref{rem:inexact}, taking $q=1$ for the continuous tests.
		\end{proof}

		The dependence on the mesh size in Proposition~\ref{prop:sharp-radius}\textup{(\ref{it:contact-count})} is sharp in order. Indeed, for fixed $q\geq1$ and $h,\delta\to0^+$, the number $n$ of corrections in the two-cell case of Example~\ref{ex:grid-steps} satisfies
		\begin{equation*}
			h/\delta^{1/2^q}\to\infty\qquad\Rightarrow\qquad n>q
		\end{equation*}
		for sufficiently small noise, uniformly over all admissible data and permitted approximate minimizers. The conductivity and starting centers in that example may depend on the net.

		\subsection*{Sharpness for a spherical shell and its core}

		For balls $B_r$ centered at the origin, let
		\begin{equation*}
			\Omega=B_1,\qquad \Gamma=\partial B_1,\qquad
			P_1=B_1\setminus\overline{B_a}\qquad\text{and}\qquad P_2=B_a,
		\end{equation*}
		where $0<a<1$. We use~\eqref{eq:noisy-tests} with $\mathcal K=\mathcal D^2$. Let $L=\Lambda(I)$ denote the full ND map for the unit conductivity on $B_1$. In the examples with $A=I$, we assume $\alpha<1<\beta$.

		\begin{example}[A ball of feasible matrices for the shell]\label{ex:noise-shell}
			Let $A=I$ and suppose that
			\begin{equation*}
				(1-\delta)L\leq\Lambda^\delta\leq(1+\delta)L.
			\end{equation*}
			For all sufficiently small $\delta>0$,
			\begin{equation*}
				\{\,T\in\sym:\norm{T-I}_{\mathscr L(\R^d)}\leq\omega_\delta\,\}\subseteq\mathcal F_1^\delta
				\qquad\text{with}\qquad \omega_\delta=\frac{\delta\abs{\log\delta}}{8\abs{\log a}}.
			\end{equation*}
			In particular, $r_1\geq\omega_\delta$ for every feasible choice of $\widehat A_1$.
		\end{example}
		\begin{proof}
			\emph{The energy in the core.} For comparison with the shell tests we isolate the core energy. By~\eqref{eq:derivative}, the operator
			\begin{equation*}
				Q=-\DLambda(I;I\chi_{B_a})
				\qquad\text{satisfies}\qquad
				\inner{Qf,f}=\int_{B_a}\abs{\nabla u_f^I}^2\,\di x.
			\end{equation*}
			Thus $S=L-Q$ gives the energy in the shell. We claim that
			\begin{equation}\label{eq:shell-energy}
				\Lambda_{1,0}(I)\geq L+Q
				\qquad\text{and}\qquad \Lambda_{1,\infty}(I)\leq L-Q.
			\end{equation}

			In the insulating test, the potential $u_f^I|_{P_1}$ retains the boundary pairing, so~\eqref{eq:current-flux} gives
			\begin{equation*}
				\inner{\Lambda_{1,0}(I)f,f}\geq2\inner{Lf,f}-\inner{Sf,f}=\inner{(L+Q)f,f}.
			\end{equation*}
			In the conducting test, admissible gradients vanish in the core, so by the weak form the shell flux $\nabla u_f^I|_{P_1}$ carries $f$. Its energy $\inner{Sf,f}$ gives the second bound by~\eqref{eq:current-flux}.

			\emph{Spherical harmonics.} Write $f=\sum_{\ell\geq1}f_\ell$ for the orthogonal expansion of a mean-free current in spherical harmonics. For the component of degree $\ell$ we have
			\begin{equation*}
				u_{f_\ell}^I(r\vartheta)=\frac{r^\ell}{\ell}f_\ell(\vartheta)
				\quad\text{for }\vartheta\in\partial B_1
				\qquad\text{and}\qquad Lf_\ell=\frac1\ell f_\ell.
			\end{equation*}
			The gradient is homogeneous of degree $\ell-1$, so the fraction of the energy in $B_a$ is $q_\ell=a^{2\ell+d-2}$. Gradients of distinct degrees are orthogonal on $B_a$ by integration by parts and orthogonality on the sphere. Thus
			\begin{equation*}
				Qf_\ell=\frac{q_\ell}{\ell}f_\ell
				\qquad\text{and}\qquad \norm L_{\mathscr L(L^2_\diamond(\partial B_1))}=1.
			\end{equation*}
			Thus the relative bounds imply~\eqref{eq:data-noise} and allow both $L$ and $(1+\delta)L$, with errors zero and $\delta$, respectively.

			\emph{The two endpoints.} For $0<\omega\leq1/2$, monotonicity shows that among the matrices
			\begin{equation*}
				(1-\omega)I\leq T\leq(1+\omega)I
			\end{equation*}
			the conducting test is most restrictive at the lower endpoint and the insulating test at the upper endpoint. By homogeneity,~\eqref{eq:shell-energy} and the assumed bounds on the data, it therefore suffices to show
			\begin{equation*}
				\frac{L-Q}{1-\omega}\leq(1-\delta)L+\delta\Id
				\qquad\text{and}\qquad
				\frac{L+Q}{1+\omega}\geq(1+\delta)L-\delta\Id.
			\end{equation*}
			On degree $\ell$, multiplying by $\ell$ and rearranging gives
			\begin{equation*}
				\frac{1-q_\ell}{1-\omega}\leq1+(\ell-1)\delta
				\quad\Leftrightarrow\quad\omega\leq q_\ell+(1-\omega)(\ell-1)\delta
			\end{equation*}
			and
			\begin{equation*}
				\frac{1+q_\ell}{1+\omega}\geq1-(\ell-1)\delta
				\quad\Leftrightarrow\quad\omega\leq q_\ell+(1+\omega)(\ell-1)\delta.
			\end{equation*}
			Since $1-\omega\geq1/2$, both inequalities hold if
			\begin{equation}\label{eq:shell-balance}
				\omega\leq q_\ell+\tfrac12(\ell-1)\delta\qquad\text{for all }\ell\geq1.
			\end{equation}

			The core energy controls the low degrees and the noise allowance controls the high degrees. To separate the two ranges, take
			\begin{equation*}
				s_\delta=\frac{\abs{\log\delta}}{4\abs{\log a}}
				\qquad\text{so that}\qquad
				a^{2s_\delta}=\sqrt\delta
				\quad\text{and}\quad
				\omega_\delta=\tfrac12s_\delta\delta.
			\end{equation*}
			For sufficiently small $\delta>0$,
			\begin{equation*}
				\ell-1\leq s_\delta\quad\Rightarrow\quad q_\ell\geq a^d\sqrt\delta\geq\omega_\delta
			\end{equation*}
			and
			\begin{equation*}
				\ell-1>s_\delta\quad\Rightarrow\quad\tfrac12(\ell-1)\delta>\omega_\delta.
			\end{equation*}
			Thus~\eqref{eq:shell-balance} holds with $\omega=\omega_\delta$. The entire ball lies in $\mathcal D$ for small $\delta$, and its scalar endpoints are $2\omega_\delta$ apart. The radius bound follows from~\eqref{eq:diameter}.
		\end{proof}

		The choice of $\sqrt\delta$ is inessential. Taking $a^{2s_\delta}=\delta^\gamma$ for any fixed $0<\gamma<1$ gives the same order $\delta\abs{\log\delta}$ for the radius of the feasible ball.

		\subsection*{Propagation to the core}

		Assume only~\eqref{eq:data-noise} at $A=I$ and feasibility of both shell endpoints $(1\pm\omega)I$ for some sufficiently small $\omega>0$. For any choice of center the first ball contains both endpoints, so~\eqref{eq:matrix-envelopes} gives
		\begin{equation*}
			B_1^-\leq(1-\omega)I\qquad\text{and}\qquad B_1^+\geq(1+\omega)I.
		\end{equation*}

		Since $q_\ell\leq a^d$ for every $\ell\geq1$, the energies in the two cells satisfy
		\begin{equation*}
			Q\leq a^dL,\qquad S=L-Q\geq2cQ
			\qquad\text{with}\qquad c=\tfrac12(a^{-d}-1).
		\end{equation*}
		Thus a change of size $\omega$ in the shell can compensate for an opposite change of size $c\omega$ in the core. Consider the two conductivities
		\begin{equation*}
			C_\pm=\bigl((1\pm\omega)I,(1\mp c\omega)I\bigr).
		\end{equation*}
		We show that their ND maps satisfy
		\begin{equation}\label{eq:core-comparison}
			\Lambda(C_+)\leq L\leq\Lambda(C_-).
		\end{equation}
		Indeed, using the flux $\nabla u_f^I$ in~\eqref{eq:current-flux} gives
		\begin{equation*}
			\begin{aligned}
				\Lambda(C_+)-L
				&\leq\frac{S}{1+\omega}+\frac{Q}{1-c\omega}-(S+Q)\\
				&=-\frac{\omega}{1+\omega}S+\frac{c\omega}{1-c\omega}Q\leq0,
			\end{aligned}
		\end{equation*}
		since $S\geq2cQ$ and $1+\omega\leq2(1-c\omega)$ for small $\omega$. By~\eqref{eq:nd-var}, each ND quadratic form is convex in the conductivity as a supremum of affine functions. At the midpoint $(C_++C_-)/2=I$ this gives
		\begin{equation*}
			L\leq\tfrac12\bigl(\Lambda(C_+)+\Lambda(C_-)\bigr)
			\leq\tfrac12\bigl(L+\Lambda(C_-)\bigr).
		\end{equation*}
		This proves~\eqref{eq:core-comparison}.

		Every $T\in\sym$ with $\norm{T-I}_{\mathscr L(\R^d)}\leq c\omega$ satisfies
		\begin{equation*}
			(B_1^-,T)\leq C_-\qquad\text{and}\qquad C_+\leq(B_1^+,T).
		\end{equation*}
		Hence monotonicity,~\eqref{eq:core-comparison} and the noise bound give
		\begin{equation*}
			\Lambda(B_1^+,T)\leq\Lambda(C_+)\leq L\leq\Lambda^\delta+\delta\Id
		\end{equation*}
		and
		\begin{equation*}
			\Lambda(B_1^-,T)\geq\Lambda(C_-)\geq L\geq\Lambda^\delta-\delta\Id.
		\end{equation*}
		Thus the entire ball passes both tests. It lies in $\mathcal D$ for small $\omega$, so $r_2\geq c\omega$ by~\eqref{eq:diameter}.

		In Example~\ref{ex:noise-shell} we may take $\omega=\omega_\delta$. Together with Proposition~\ref{prop:sharp-radius} this shows that both radii have order $\delta\abs{\log\delta}$ for every choice of centers, even though choosing both centers equal to $I$ gives zero reconstruction error.

		\emph{Partial data.} Let $\Gamma\subseteq\partial B_1$ be nonempty and relatively open, and let $J$ denote extension by zero as in Subsection~\ref{sub:accessible}. The same conclusions hold for all local data satisfying
		\begin{equation*}
			(1-\delta)L_\Gamma\leq\Lambda^\delta\leq(1+\delta)L_\Gamma
			\qquad\text{with}\qquad L_\Gamma=J^*LJ.
		\end{equation*}
		Since $J$ is isometric, $J^*(\,\cdot\,)J$ preserves order and the identity. Compressing the endpoint estimates in Example~\ref{ex:noise-shell} shows that both shell endpoints pass the local tests. For every choice of a locally feasible center, the first ball therefore contains both endpoints, so~\eqref{eq:matrix-envelopes} gives
		\begin{equation*}
			B_1^-\leq(1-\omega_\delta)I\qquad\text{and}\qquad B_1^+\geq(1+\omega_\delta)I.
		\end{equation*}
		Compressing~\eqref{eq:core-comparison} and applying monotonicity as above now gives the core bound for every such center. Strict convexity ensures that Proposition~\ref{prop:sharp-radius} applies.

		\emph{Finite nets.} For the same full or partial data, all finite $h$-nets and all choices of centers,
		\begin{equation*}
			r_{1,h}\geq\max\{h,\omega_\delta\}
			\qquad\text{and}\qquad
			r_{2,h}\geq\max\{h,c\omega_\delta\}.
		\end{equation*}
		By Proposition~\ref{prop:net-radii}\textup{(\ref{it:net-fixed})}, the first ball contains both shell endpoints even if its center fails the continuous tests. With the resulting bounds $B_1^\pm$, the continuous tests admit the entire core ball of radius $c\omega_\delta$. Applying the proposition with these same bounds gives $r_{2,h}\geq c\omega_\delta$. Since~\eqref{eq:net-radius} gives $r_{m,h}\geq h$, the order $h+\delta\abs{\log\delta}$ is sharp for both cells.

		For any $0<\alpha<t<\beta$, start with bounds $\alpha/t,\beta/t$, noise level $t\delta$ and spacing $h/t$. Multiply all matrices, including those of the net, by $t$ and divide the data by $t$. By homogeneity the radii scale by $t$, preserving the tests and the factors in~\eqref{eq:matrix-envelopes}.

		\subsection*{Effect of the joint correction}

		We return to full boundary data and the continuous tests~\eqref{eq:noisy-tests}. For the data in Example~\ref{ex:noise-shell}, consider the feasible starting point
		\begin{equation*}
			X_0=\widehat A=\bigl((1-\omega_\delta)I,(1-c\omega_\delta)I\bigr).
		\end{equation*}
		Both initial errors have order $\delta\abs{\log\delta}$. For fixed $\tau\geq1$, every fit in $\mathcal K$ within $\tau\delta$ has error $O(\delta)$ on each cell by~\eqref{eq:noise-rate}. Thus both matrices must change for small $\delta>0$, even for exact data. For fixed $\tau>1$, one correction suffices by Proposition~\ref{prop:sharp-radius}\textup{(\ref{it:contact-count})}.

		\emph{Sharpness of the reconstruction error.} To show that the order $O(\delta)$ in~\eqref{eq:noise-rate} is optimal on $\mathcal K$ for any method, we construct a common noisy datum for
		\begin{equation*}
			A=(tI,tI),\qquad B=(tI,bI)\qquad\text{with}\qquad \alpha\leq b<t\leq\beta.
		\end{equation*}
		Only the core changes. Monotonicity and the flux $\nabla u_f^I$ in~\eqref{eq:current-flux} give
		\begin{equation*}
			0\leq\Lambda(B)-\Lambda(A)
			\leq\frac{S}{t}+\frac{Q}{b}-\frac{L}{t}
			=(b^{-1}-t^{-1})Q.
		\end{equation*}
		Since $Q\leq a^dL$, we choose $b$ such that
		\begin{equation*}
			b^{-1}-t^{-1}=\frac{2\delta}{a^d},
			\qquad\text{that is,}\qquad
			b=\frac{ta^d}{a^d+2t\delta}.
		\end{equation*}
		Then $b\geq\alpha$ for sufficiently small $\delta>0$, and
		\begin{equation*}
			t^{-1}L=\Lambda(A)\leq\Lambda(B)\leq(t^{-1}+2\delta)L.
		\end{equation*}
		Consequently, the datum
		\begin{equation*}
			\Lambda^\delta=(t^{-1}+\delta)L
		\end{equation*}
		lies within $\delta$ of both ND maps, since $\norm L_{\mathscr L(L^2_\diamond(\partial B_1))}=1$. For $t=1$ this gives $(1+\delta)L$ as in Example~\ref{ex:noise-shell}.

		By the triangle inequality, any reconstruction $X$ from this datum satisfies
		\begin{equation*}
			\max\{\norm{X-A}_W,\norm{X-B}_W\}
			\geq\tfrac12\norm{A-B}_W
			=\frac{t^2\delta}{a^d+2t\delta}.
		\end{equation*}
		Moreover, the stability estimate~\eqref{eq:stability} gives
		\begin{equation*}
			L_{\mathcal K}\geq\frac{\norm{A-B}_W}{2\delta}=\frac{t^2}{a^d+2t\delta}.
		\end{equation*}
		Taking $t=\beta$ and letting $\delta\to0^+$ yields
		\begin{equation*}
			L_{\mathcal K}\geq\beta^2a^{-d}.
		\end{equation*}
		Both bounds hold for partial data since restriction to $\Gamma$ cannot increase either data error.

		\begin{example}[Failure of termination for $\tau=1$]\label{ex:factor}
			Take $A=I$ and $a=1/2$. For all sufficiently small $\delta>0$, there are compact, positive, self-adjoint data with error exactly $\delta$ for which
			\begin{equation*}
				\widehat A_1=\widehat A_2=(1-\omega_\delta)I
			\end{equation*}
			are feasible choices of centers. Starting at $X_0=\widehat A$, the iteration~\eqref{eq:discrepancy-iteration} has a unique minimizer at every step and generates
			\begin{equation*}
				X_k=(1-s_k)I\qquad\text{with}\qquad
				s_0=\omega_\delta\quad\text{and}\quad s_{k+1}=s_k^2.
			\end{equation*}
			The minimum norm of the linearized residual equals $\delta$ at every step, whereas the nonlinear residual norm tends to $\delta$ from above. Consequently, the iteration never terminates for $\tau=1$. For every fixed $\tau>1$, it terminates after exactly one correction for sufficiently small $\delta>0$.
		\end{example}
		\begin{proof}
			\emph{Choice of the noisy data.} For $0<s<1$, consider
			\begin{equation*}
				X=(1-s)I\qquad\text{and}\qquad Y=(1-s^2)I.
			\end{equation*}
			By homogeneity as in~\eqref{eq:scalar-correction},
			\begin{equation*}
				\Lambda(X)+\DLambda(X;Y-X)=\frac{L}{1-s}-\frac{s-s^2}{(1-s)^2}L=L.
			\end{equation*}
			For data of error $\delta$, the linearized residual at $Y$ therefore has norm $\delta$. To ensure that $Y$ is the unique minimizer, we decrease the eigenvalues of $L$ on spherical harmonics of degrees two and four by $\delta$ and increase the eigenvalue on degree three by $\delta$. For fixed $H\in W$ and suitable unit currents the quadratic form of $-\DLambda(X;H)$ gives positive multiples of the values of one affine function of the core energy fraction $q_n=a^{2n+d-2}$ from Example~\ref{ex:noise-shell}. A linearized residual norm at most $\delta$ at $Y+H$ will force this function to vanish.

			Let $\Pi_n$ denote the orthogonal projection onto the spherical harmonics of degree $n$ and set
			\begin{equation*}
				\Lambda^\delta=L+\delta(\Pi_3-\Pi_2-\Pi_4).
			\end{equation*}
			Since $L$ acts by multiplication by $1/n$ on harmonics of degree $n$, the data are compact, positive and self-adjoint for $\delta<1/4$, with
			\begin{equation*}
				\norm{\Lambda^\delta-L}_{\mathscr L(L^2_\diamond(\partial B_1))}=\delta.
			\end{equation*}

			\emph{Feasibility of the iterates.} On degree two the noise $\delta$ exceeds the relative allowance $\delta/2$ in Example~\ref{ex:noise-shell}. For feasibility of both shell endpoints $(1\pm s_0)I$, the same monotonicity and homogeneity argument with~\eqref{eq:shell-energy} requires only
			\begin{equation*}
				\frac{L-Q}{1-s_0}\leq\Lambda^\delta+\delta\Id
				\qquad\text{and}\qquad
				\frac{L+Q}{1+s_0}\geq\Lambda^\delta-\delta\Id.
			\end{equation*}
			All the operators preserve the spherical harmonic subspaces, so we check each degree separately. On degrees two through four, $q_n\geq q_4=a^{d+6}>0$, so $Q\geq s_0L$ for small $\delta$ and
			\begin{equation*}
				\frac{L-Q}{1-s_0}\leq L\leq\frac{L+Q}{1+s_0},
			\end{equation*}
			which suffices by~\eqref{eq:data-noise}. On all other degrees $\Lambda^\delta=L$, so the argument following~\eqref{eq:shell-balance} applies.

			By the propagation argument above, the feasible set on the core contains the ball about $I$ of radius $cs_0$, where
			\begin{equation*}
				c=\tfrac12(2^d-1)\geq1.
			\end{equation*}
			Thus we may choose $(1-s_0)I$ as the center on both cells. Since $\mathcal B^\delta$ is convex and contains both $X_0$ and $I$, it contains the entire segment between them, including all the proposed iterates $X_k$.

			\emph{Uniqueness of the minimizer.} Let $p_k$ denote the linearized residual in Subsection~\ref{sub:discrepancy} and set $Y=(1-s_k^2)I$. For $B\in\mathcal B^\delta$ write $H=B-Y$. By the choice of the data,
			\begin{equation*}
				p_k(B)=\delta(\Pi_2-\Pi_3+\Pi_4)+\DLambda(X_k;H).
			\end{equation*}
			Since $p_k(Y)$ has operator norm $\delta$, it suffices to show that
			\begin{equation*}
				\norm{p_k(B)}_{\mathscr L(L^2_\diamond(\partial B_1))}\leq\delta
				\qquad\Rightarrow\qquad H=0.
			\end{equation*}

			\emph{Choice of spherical harmonics.} To distribute the gradient energy equally between arbitrary orthonormal directions $v,w\in\R^d$ on each cell, set for $n=2,3,4$
			\begin{equation*}
				z=v\cdot x+\I w\cdot x
				\qquad\text{and}\qquad
				f_n=C_n\operatorname{Re}(z^n)\quad\text{on }\partial B_1,
			\end{equation*}
			where $C_n>0$ is chosen so that $\norm{f_n}_{L^2_\diamond(\partial B_1)}=1$. Since $z^n$ is a homogeneous harmonic polynomial of degree $n$, the potential at $I$ is $C_n\operatorname{Re}(z^n)/n$, with gradient
			\begin{equation*}
				\nabla u_{f_n}^I=C_n\bigl(v\operatorname{Re}(z^{n-1})-w\operatorname{Im}(z^{n-1})\bigr).
			\end{equation*}
			On each cell the real and imaginary parts of $z^{n-1}$ are orthogonal in $L^2(P_m)$ and have equal norms. Indeed, rotation through the angle $\pi/(2(n-1))$ in the plane spanned by $v$ and $w$ interchanges them up to a sign and preserves both cells.

			Consequently, the contribution from $H_m$ depends only on
			\begin{equation*}
				h_m=v^{\tpose}H_mv+w^{\tpose}H_mw
				\qquad\text{for }m=1,2.
			\end{equation*}
			The total energy at $I$ is $1/n$, of which the fraction $q_n$ lies in the core. Since $\nabla u_{f_n}^{X_k}=(1-s_k)^{-1}\nabla u_{f_n}^I$, it follows from~\eqref{eq:derivative} that
			\begin{equation*}
				\inner{\DLambda(X_k;H)f_n,f_n}
				=-\frac{(1-q_n)h_1+q_nh_2}{2n(1-s_k)^2}.
			\end{equation*}

			\emph{Alternating signs.} Introduce the affine function
			\begin{equation*}
				g(t)=(1-t)h_1+th_2.
			\end{equation*}
			Evaluating the quadratic form of $p_k(B)$ on the unit currents $f_n$ gives, under the assumed norm bound,
			\begin{equation*}
				\biggl|(-1)^n\delta-\frac{g(q_n)}{2n(1-s_k)^2}\biggr|\leq\delta
				\qquad\text{for }n=2,3,4.
			\end{equation*}
			Hence
			\begin{equation*}
				g(q_2)\geq0,\qquad g(q_3)\leq0
				\qquad\text{and}\qquad g(q_4)\geq0.
			\end{equation*}
			Since $q_4<q_3<q_2$, the value $g(q_3)$ is a convex combination of the two nonnegative endpoint values with both weights positive. Thus all three values vanish, and $g$ vanishes identically. In particular,
			\begin{equation*}
				h_1=g(0)=0\qquad\text{and}\qquad h_2=g(1)=0.
			\end{equation*}
			Taking $v,w$ from an orthonormal eigenbasis of $H_m$ shows that its eigenvalues satisfy $\lambda_i+\lambda_j=0$ whenever $i\ne j$. Since $d\geq3$, for each $i$ we can choose distinct indices $j,k$ different from $i$, giving $\lambda_i=-\lambda_j=\lambda_k=-\lambda_i$. Hence all eigenvalues vanish. Thus $H_1=H_2=0$, proving uniqueness of the minimizer $Y$.

			\emph{The nonlinear residual.} The resulting iterates satisfy
			\begin{equation*}
				\Lambda(X_k)-\Lambda^\delta=t_kL+\delta(\Pi_2-\Pi_3+\Pi_4)
				\qquad\text{with}\qquad t_k=\frac{s_k}{1-s_k}.
			\end{equation*}
			The degree-one eigenvalue is $t_k$. For $n\geq2$ the eigenvalue has absolute value at most
			\begin{equation*}
				\frac{t_k}{n}+\delta\leq\frac{t_k}{2}+\delta,
			\end{equation*}
			with equality on degree two. Consequently,
			\begin{equation}\label{eq:shell-residual}
				R_k=\norm{\Lambda(X_k)-\Lambda^\delta}_{\mathscr L(L^2_\diamond(\partial B_1))}
				=\max\bigl\{t_k,\delta+\tfrac12t_k\bigr\}.
			\end{equation}
			Since $0<s_0<1$ and $s_{k+1}=s_k^2$, we have $t_k>0$ for every $k$ and $t_k\to0$ as $k\to\infty$. Thus $R_k$ tends to $\delta$ from above, and the iteration never terminates for $\tau=1$.

			Now fix $\tau>1$. Since $t_k/s_k\to1$ as $\delta\to0^+$ for $k=0,1$, it follows from~\eqref{eq:shell-residual} that
			\begin{equation*}
				\frac{s_0}{\delta}=\frac{\abs{\log\delta}}{8\abs{\log a}}\to\infty
				\qquad\Rightarrow\qquad \frac{R_0}{\delta}\to\infty
			\end{equation*}
			and
			\begin{equation*}
				\frac{s_1}{\delta}=\frac{\delta\abs{\log\delta}^2}{64\abs{\log a}^2}\to0
				\qquad\Rightarrow\qquad \frac{R_1}{\delta}\to1.
			\end{equation*}
			Thus, for sufficiently small $\delta>0$,
			\begin{equation*}
				R_1<\tau\delta<R_0,
			\end{equation*}
			proving termination after exactly one correction.
		\end{proof}
	\end{partappendices}

	\makeatletter
	\renewcommand*{\toclevel@section}{0}
	\renewcommand*{\toclevel@subsection}{0}
	\makeatother

	\subsection*{Acknowledgments}

	The author is supported by grant 10.46540/3120-00003B from Independent Research Fund Denmark.

	\subsection*{AI disclosure}

	The author used ChatGPT 6.3 Astra to assist with developing and checking mathematical arguments. It was particularly useful for the rather technical Part~\ref{part:char} of the article. It was also used to prepare the drawings. The author takes full responsibility for the contents of the article.

	\addtocontents{toc}{\protect\addvspace{6pt}}
	\raggedbottom
	\bibliographystyle{plain}
\end{document}